\documentclass{article}
\usepackage{fontspec,graphicx}
\usepackage[paperwidth=612bp,paperheight=792bp,margin=0pt]{geometry}
\newcommand{\DefineTextFont}[2]{%
  \expandafter\newfontfamily\csname Typeface#1\endcsname{#2}[Ligatures=Common]}
\newcommand{\DefineMathFont}[2]{\expandafter\def\csname Legacy#1\endcsname{#2}}
\newcommand{\Run}[5]{%
  \hbox to 0pt{\kern#1bp\raise-#2bp\hbox{%
    \ifcsname Legacy#3\endcsname
      \font\RunFont=\csname Legacy#3\endcsname\space at #4bp\relax\RunFont
    \else
      \csname Typeface#3\endcsname\fontsize{#4bp}{#4bp}\selectfont
    \fi
    #5}\hss}\ignorespaces}
\newcommand{\Fit}[2]{\resizebox{#1bp}{\height}{#2}}
\newcommand{\Rule}[4]{%
  \hbox to 0pt{\kern#1bp\raise-#2bp\hbox{\vrule width #3bp height #4bp depth 0pt}\hss}\ignorespaces}
\newcommand{\BeginPage}{\shipout\vbox to 792bp\bgroup\offinterlineskip\hbox to 612bp\bgroup\ignorespaces}
\newcommand{\EndPage}{\hss\egroup\vss\egroup\stepcounter{page}\ignorespaces}
\newcommand{\DeclareGlyph}[2]{\expandafter\def\csname GlyphCode#1\endcsname{#2}}
\newcommand{\Glyph}[1]{\char\csname GlyphCode#1\endcsname\relax}

\DefineTextFont{RomanBold12}{lmroman12-bold.otf}
\DefineTextFont{RomanRegular10}{lmroman10-regular.otf}
\DefineTextFont{RomanRegular12}{lmroman12-regular.otf}
\DefineTextFont{RomanRegular8}{lmroman8-regular.otf}
\DefineTextFont{RomanItalic10}{lmroman10-italic.otf}
\DefineTextFont{RomanRegular9}{lmroman9-regular.otf}
\DefineTextFont{RomanItalic12}{lmroman12-italic.otf}
\DefineTextFont{RomanRegular6}{lmroman6-regular.otf}
\DefineTextFont{RomanBold10}{lmroman10-bold.otf}
\DefineTextFont{RomanRegular7}{lmroman7-regular.otf}
\DefineTextFont{SmallCaps}{lmromancaps10-regular.otf}
\DefineTextFont{Mono}{lmmono10-regular.otf}
\DefineTextFont{UnicodeMath}{latinmodern-math.otf}
\DefineMathFont{MathItalic6}{lmmi6}
\DefineMathFont{MathItalic8}{lmmi8}
\DefineMathFont{MathItalic10}{lmmi10}
\DefineMathFont{MathItalic12}{lmmi12}
\DefineMathFont{MathSymbols6}{lmsy6}
\DefineMathFont{MathSymbols8}{lmsy8}
\DefineMathFont{MathSymbols10}{lmsy10}
\DefineMathFont{LargeSymbols}{lmex10}
\DefineMathFont{AMSOperators}{msam10}
\DefineMathFont{Blackboard}{msbm10}
\DefineMathFont{Script}{rsfs10}
\DeclareGlyph{Arrow}{33}
\DeclareGlyph{CalligraphicF}{70}
\DeclareGlyph{CalligraphicG}{71}
\DeclareGlyph{CalligraphicT}{84}
\DeclareGlyph{Cap}{92}
\DeclareGlyph{Circle}{14}
\DeclareGlyph{Dot}{1}
\DeclareGlyph{DownArrow}{35}
\DeclareGlyph{Geq}{21}
\DeclareGlyph{In}{50}
\DeclareGlyph{Infinity}{49}
\DeclareGlyph{IntegralDisplay}{90}
\DeclareGlyph{IntersectionDisplay}{92}
\DeclareGlyph{LeftAngle}{104}
\DeclareGlyph{LeftBrace}{102}
\DeclareGlyph{LeftBraceBottom}{58}
\DeclareGlyph{LeftBraceMiddle}{60}
\DeclareGlyph{LeftBraceTop}{56}
\DeclareGlyph{LeftFloor}{98}
\DeclareGlyph{LeftParenBig}{16}
\DeclareGlyph{LeftParenBigg}{18}
\DeclareGlyph{LeftParenBottom}{64}
\DeclareGlyph{LeftParenExtender}{66}
\DeclareGlyph{LeftParenTop}{48}
\DeclareGlyph{Leq}{20}
\DeclareGlyph{MapstoBar}{55}
\DeclareGlyph{Minus}{0}
\DeclareGlyph{MuchLess}{28}
\DeclareGlyph{NegationSlash}{54}
\DeclareGlyph{Norm}{107}
\DeclareGlyph{Perp}{63}
\DeclareGlyph{Prime}{48}
\DeclareGlyph{ProductDisplay}{89}
\DeclareGlyph{QEDSquare}{3}
\DeclareGlyph{Radical}{112}
\DeclareGlyph{RightAngle}{105}
\DeclareGlyph{RightBrace}{103}
\DeclareGlyph{RightBraceBottom}{59}
\DeclareGlyph{RightBraceMiddle}{61}
\DeclareGlyph{RightBraceTop}{57}
\DeclareGlyph{RightFloor}{99}
\DeclareGlyph{RightParenBig}{17}
\DeclareGlyph{RightParenBigg}{19}
\DeclareGlyph{RightParenBottom}{65}
\DeclareGlyph{RightParenExtender}{67}
\DeclareGlyph{RightParenTop}{49}
\DeclareGlyph{SetMinus}{110}
\DeclareGlyph{Similar}{24}
\DeclareGlyph{Star}{3}
\DeclareGlyph{Subset}{26}
\DeclareGlyph{SumDisplay}{88}
\DeclareGlyph{SumText}{80}
\DeclareGlyph{UnionDisplay}{91}
\DeclareGlyph{UnionText}{83}
\DeclareGlyph{VerticalBar}{106}
\DeclareGlyph{Wedge}{94}
\DeclareGlyph{WideHat}{98}
\begin{document}
% Original PDF page 1
\BeginPage
\Run{80.963}{116.723}{RomanBold12}{11.955}{\Fit{450.639}{BI-LIPSCHITZ COUPLING AND POINTWISE DIMENSION RIGIDITY}}
\Run{200.048}{146.611}{RomanRegular10}{9.963}{\Fit{211.905}{YALI DU, ZHIYI WU, AND JIAOJIAO YANG}}
\Run{110.745}{175.491}{SmallCaps}{9.963}{\Fit{51.178}{Abstract.}}
\Run{166.403}{175.491}{RomanRegular10}{10.047}{\Fit{335.023}{We give quantitative conditions under which the lower and upper pointwise}}
\Run{110.745}{187.446}{RomanRegular10}{9.862}{\Fit{390.7}{dimensions of a measure are separately constant almost everywhere. The main criterion uses}}
\Run{110.745}{199.401}{RomanRegular10}{9.883}{\Fit{390.717}{bi-Lipschitz overlaps of conditional laws and conductance relative to a reversible transition}}
\Run{110.745}{211.356}{RomanRegular10}{10.062}{\Fit{391.069}{kernel. It implies a stronger measure-overlap property for every two nonzero absolutely}}
\Run{110.745}{223.312}{RomanRegular10}{9.873}{\Fit{390.724}{continuous submeasures. A discrete example separates this criterion from uniform pairwise}}
\Run{110.745}{235.267}{RomanRegular10}{10.007}{\Fit{391.073}{coupling and from conductance with product weights. For convergent series of countably}}
\Run{110.486}{247.222}{RomanRegular10}{9.862}{\Fit{392.331}{valued random variables, we also prove that both pointwise dimensions are tail measurable,}}
\Run{110.745}{259.177}{RomanRegular10}{9.963}{\Fit{33.773}{without}}
\Run{153.106}{259.177}{RomanRegular10}{9.963}{\Fit{60.891}{independence.}}
\Run{222.585}{259.177}{RomanRegular10}{9.963}{\Fit{19.427}{This}}
\Run{250.6}{259.177}{RomanRegular10}{9.963}{\Fit{29.948}{applies}}
\Run{289.136}{259.177}{RomanRegular10}{9.963}{\Fit{8.857}{to}}
\Run{306.581}{259.177}{RomanRegular10}{9.963}{\Fit{88.607}{time-inhomogeneous}}
\Run{403.776}{259.177}{RomanRegular10}{9.963}{\Fit{33.524}{Markov}}
\Run{445.888}{259.177}{RomanRegular10}{9.963}{\Fit{27.178}{chains}}
\Run{481.654}{259.177}{RomanRegular10}{9.963}{\Fit{19.646}{even}}
\Run{110.745}{271.132}{RomanRegular10}{9.963}{\Fit{390.555}{when uniform fixed-step minorization fails. We prove stability of the joint dimension}}
\Run{110.745}{283.088}{RomanRegular10}{9.963}{\Fit{390.555}{distribution under countable bi-Lipschitz mixtures and give oscillatory examples,}}
\Run{110.745}{295.043}{RomanRegular10}{9.963}{\Fit{390.555}{including a singular spectral measure. An information-concentration criterion gives exact}}
\Run{110.745}{306.998}{RomanRegular10}{9.963}{\Fit{255.461}{dimensionality. The rigidity criteria require no spectrality.}}
\Run{257.895}{354.972}{RomanRegular12}{11.955}{\Fit{9.11}{1.}}
\Run{272.863}{354.972}{SmallCaps}{11.955}{\Fit{81.248}{Introduction}}
\Run{86.835}{375.894}{RomanRegular12}{11.961}{\Fit{450.288}{Pointwise dimensions describe the small-scale distribution of mass and connect measure}}
\Run{74.88}{389.841}{RomanRegular12}{12.074}{\Fit{157.087}{theory with fractal geometry.}}
\Run{241.881}{389.841}{RomanRegular12}{12.074}{\Fit{295.285}{Their lower and upper values determine the lower and}}
\Run{74.88}{403.789}{RomanRegular12}{11.973}{\Fit{307.547}{upper Hausdorff and packing dimensions of a measure; see [}}
\Run{382.403}{403.789}{RomanRegular12}{11.955}{\Fit{11.716}{10}}
\Run{394.109}{403.789}{RomanRegular12}{11.973}{,}
\Run{401.281}{403.789}{RomanRegular12}{11.955}{\Fit{11.716}{22}}
\Run{412.987}{403.789}{RomanRegular12}{11.973}{\Fit{125.762}{]. In dynamical systems,}}
\Run{74.88}{417.737}{RomanRegular12}{12.074}{\Fit{462.311}{local dimension relates geometric scaling to entropy and Lyapunov exponents, as in the}}
\Run{74.458}{431.685}{RomanRegular12}{12.074}{\Fit{84.665}{work of Young [}}
\Run{159.1}{431.685}{RomanRegular12}{11.955}{\Fit{11.716}{25}}
\Run{170.806}{431.685}{RomanRegular12}{12.074}{\Fit{107.615}{] and Feng and Hu [}}
\Run{278.411}{431.685}{RomanRegular12}{11.955}{\Fit{11.716}{12}}
\Run{290.117}{431.685}{RomanRegular12}{12.074}{\Fit{247.252}{]. It also enters quantitative recurrence: under}}
\Run{74.88}{445.632}{RomanRegular12}{12.074}{\Fit{446.202}{suitable mixing assumptions, recurrence rates are governed by pointwise dimensions [}}
\Run{521.052}{445.632}{RomanRegular12}{11.955}{\Fit{11.716}{24}}
\Run{532.758}{445.632}{RomanRegular12}{12.074}{\Fit{6.634}{].}}
\Run{74.458}{459.58}{RomanRegular12}{11.853}{\Fit{462.71}{These connections motivate the study of local scaling for nonstationary processes, where an}}
\Run{74.88}{473.528}{RomanRegular12}{11.955}{\Fit{389.381}{invariant probability measure and an ergodic theorem may not be available.}}
\Run{86.835}{487.475}{RomanRegular12}{11.835}{\Fit{16.731}{Let}}
\Run{107.062}{487.475}{MathItalic12}{11.955}{\char22\relax}
\Run{117.605}{487.475}{RomanRegular12}{11.835}{\Fit{169.426}{be a Borel probability measure on}}
\Run{290.51}{487.475}{Blackboard}{11.955}{\char82\relax}
\Run{299.145}{483.137}{MathItalic8}{7.97}{d}
\Run{304}{487.475}{RomanRegular12}{11.835}{\Fit{233.127}{. Its lower and upper pointwise dimensions are}}
\Run{399.277}{504.752}{RomanRegular12}{11.955}{\Fit{14.968}{log}}
\Run{416.397}{504.752}{MathItalic12}{11.955}{\char22\relax}
\Run{423.439}{504.752}{RomanRegular12}{11.955}{(}
\Run{427.993}{504.752}{MathItalic12}{11.955}{B}
\Run{437.486}{504.752}{RomanRegular12}{11.955}{(}
\Run{442.041}{504.752}{MathItalic12}{11.955}{x}
\Run{448.688}{504.752}{MathItalic12}{11.955}{\char59\relax}
\Run{453.936}{504.752}{MathItalic12}{11.955}{r}
\Run{459.531}{504.752}{RomanRegular12}{11.955}{\Fit{9.11}{))}}
\Run{217.773}{504.752}{RomanRegular12}{11.955}{\Fit{14.968}{log}}
\Run{234.893}{504.752}{MathItalic12}{11.955}{\char22\relax}
\Run{241.934}{504.752}{RomanRegular12}{11.955}{(}
\Run{246.489}{504.752}{MathItalic12}{11.955}{B}
\Run{255.982}{504.752}{RomanRegular12}{11.955}{(}
\Run{260.537}{504.752}{MathItalic12}{11.955}{x}
\Run{267.184}{504.752}{MathItalic12}{11.955}{\char59\relax}
\Run{272.432}{504.752}{MathItalic12}{11.955}{r}
\Run{278.027}{504.752}{RomanRegular12}{11.955}{\Fit{9.11}{))}}
\Run{138.922}{512.84}{MathItalic12}{11.955}{d}
\Run{145.005}{515.331}{MathItalic8}{7.97}{\char22\relax}
\Run{150.597}{512.84}{RomanRegular12}{11.955}{(}
\Run{155.152}{512.84}{MathItalic12}{11.955}{x}
\Run{161.799}{512.84}{RomanRegular12}{11.955}{\Fit{51.945}{) = lim inf}}
\Run{288.322}{512.84}{MathItalic12}{11.955}{\char59\relax}
\Run{316.978}{512.84}{MathItalic12}{11.955}{d}
\Run{323.061}{514.633}{MathItalic8}{7.97}{\char22\relax}
\Run{328.653}{512.84}{RomanRegular12}{11.955}{(}
\Run{333.208}{512.84}{MathItalic12}{11.955}{x}
\Run{339.855}{512.84}{RomanRegular12}{11.955}{\Fit{56.237}{) = lim sup}}
\Run{469.826}{512.84}{MathItalic12}{11.955}{\char58\relax}
\Run{523.529}{512.84}{RomanRegular12}{11.955}{\Fit{14.968}{(1)}}
\Run{192.08}{520.035}{MathItalic8}{7.97}{r}
\Run{196.145}{520.035}{MathSymbols8}{7.97}{\Glyph{DownArrow}}
\Run{200.369}{520.035}{RomanRegular8}{7.97}{0}
\Run{241.096}{521.041}{RomanRegular12}{11.955}{\Fit{14.968}{log}}
\Run{258.216}{521.041}{MathItalic12}{11.955}{r}
\Run{422.6}{521.041}{RomanRegular12}{11.955}{\Fit{14.968}{log}}
\Run{439.72}{521.041}{MathItalic12}{11.955}{r}
\Run{371.86}{522.36}{MathItalic8}{7.97}{r}
\Run{375.925}{522.36}{MathSymbols8}{7.97}{\Glyph{DownArrow}}
\Run{380.149}{522.36}{RomanRegular8}{7.97}{0}
\Run{74.283}{539.194}{RomanRegular12}{11.955}{\Fit{325.11}{We seek verifiable conditions under which there are constants 0}}
\Run{402.716}{539.194}{MathSymbols10}{11.955}{\Glyph{Leq}}
\Run{415.341}{539.194}{MathItalic12}{11.955}{c}
\Run{420.36}{540.987}{MathSymbols8}{7.97}{\Glyph{Minus}}
\Run{430.765}{539.194}{MathSymbols10}{11.955}{\Glyph{Leq}}
\Run{443.39}{539.194}{MathItalic12}{11.955}{c}
\Run{448.422}{540.987}{RomanRegular8}{7.97}{+}
\Run{458.828}{539.194}{MathSymbols10}{11.955}{\Glyph{Leq}}
\Run{471.453}{539.194}{MathItalic12}{11.955}{d}
\Run{481.435}{539.194}{RomanRegular12}{11.955}{\Fit{47.869}{such that}}
\Run{176.814}{558.131}{MathItalic12}{11.955}{d}
\Run{182.897}{560.622}{MathItalic8}{7.97}{\char22\relax}
\Run{188.489}{558.131}{RomanRegular12}{11.955}{(}
\Run{193.044}{558.131}{MathItalic12}{11.955}{x}
\Run{199.691}{558.131}{RomanRegular12}{11.955}{\Fit{16.988}{) =}}
\Run{220.003}{558.131}{MathItalic12}{11.955}{c}
\Run{225.03}{559.925}{MathSymbols8}{7.97}{\Glyph{Minus}}
\Run{232.115}{558.131}{MathItalic12}{11.955}{\char59\relax}
\Run{260.771}{558.131}{MathItalic12}{11.955}{d}
\Run{266.854}{559.925}{MathItalic8}{7.97}{\char22\relax}
\Run{272.446}{558.131}{RomanRegular12}{11.955}{(}
\Run{277.001}{558.131}{MathItalic12}{11.955}{x}
\Run{283.648}{558.131}{RomanRegular12}{11.955}{\Fit{16.988}{) =}}
\Run{303.96}{558.131}{MathItalic12}{11.955}{c}
\Run{308.987}{559.925}{RomanRegular8}{7.97}{+}
\Run{327.778}{558.131}{RomanRegular12}{11.955}{\Fit{13.988}{for}}
\Run{345.663}{558.131}{MathItalic12}{11.955}{\char22\relax}
\Run{352.705}{558.131}{RomanRegular12}{11.955}{\Fit{68.683}{-almost every}}
\Run{425.297}{558.131}{MathItalic12}{11.955}{x}
\Run{431.944}{558.131}{MathItalic12}{11.955}{\char58\relax}
\Run{523.544}{558.131}{RomanRegular12}{11.955}{\Fit{14.956}{(2)}}
\Run{74.458}{577.069}{RomanRegular12}{12.074}{\Fit{463.042}{The two constants need not agree. Exact dimensionality is the stronger assertion that}}
\Run{74.88}{591.017}{MathItalic12}{11.955}{c}
\Run{79.917}{592.81}{MathSymbols8}{7.97}{\Glyph{Minus}}
\Run{90.323}{591.017}{RomanRegular12}{11.955}{=}
\Run{102.756}{591.017}{MathItalic12}{11.955}{c}
\Run{107.787}{592.81}{RomanRegular8}{7.97}{+}
\Run{114.871}{591.017}{RomanRegular12}{11.955}{\Fit{322.862}{, and requires additional control of fluctuations between scales.}}
\Run{86.835}{604.964}{RomanRegular12}{12.015}{\Fit{450.304}{The classical theory of self-similar measures provides some of the first explicit formulas}}
\Run{74.88}{618.912}{RomanRegular12}{12.074}{\Fit{462.25}{for pointwise dimensions. Under the open set condition, a Bernoulli self-similar measure}}
\Run{74.88}{632.86}{RomanRegular12}{12.074}{\Fit{462.274}{is exact dimensional, with its almost-everywhere pointwise dimension given by the ratio}}
\Run{74.88}{646.807}{RomanRegular12}{12.074}{\Fit{292.956}{of entropy to the Lyapunov exponent; see Hutchinson [}}
\Run{367.802}{646.807}{RomanRegular12}{11.955}{\Fit{11.716}{14}}
\Run{379.508}{646.807}{RomanRegular12}{12.074}{\Fit{83.555}{] and Falconer [}}
\Run{463.047}{646.807}{RomanRegular12}{11.955}{\Fit{11.716}{10}}
\Run{474.753}{646.807}{RomanRegular12}{12.074}{\Fit{62.374}{]. Feng and}}
\Run{74.88}{660.755}{RomanRegular12}{12.015}{\Fit{22.628}{Hu [}}
\Run{97.505}{660.755}{RomanRegular12}{11.955}{\Fit{11.716}{12}}
\Run{109.211}{660.755}{RomanRegular12}{12.015}{\Fit{428.388}{] removed the separation assumption for conformal iterated function systems: they}}
\Run{74.88}{674.703}{RomanRegular12}{12.068}{\Fit{462.296}{proved exact dimensionality for projections of ergodic symbolic measures and obtained a}}
\Run{86.835}{695.462}{RomanRegular10}{9.963}{\Fit{19.925}{2020}}
\Run{110.327}{695.462}{RomanItalic10}{9.963}{\Fit{153.813}{Mathematics Subject Classification.}}
\Run{269.121}{695.462}{RomanRegular10}{9.963}{\Fit{164.183}{28A78, 28A80, 60G30, 42C05, 37A30.}}
\Run{86.835}{707.158}{RomanItalic10}{9.862}{\Fit{99.664}{Key words and phrases.}}
\Run{191.488}{707.158}{RomanRegular10}{9.862}{\Fit{346.072}{Pointwise dimension, bi-Lipschitz coupling, conductance, tail sigma-field, Markov}}
\Run{74.88}{719.113}{RomanRegular10}{9.963}{\Fit{112.707}{chains, spectral measures.}}
\Run{303.696}{729.076}{RomanRegular9}{8.966}{1}
\Rule{138.922}{514.434}{6.083}{0.398}
\Rule{217.773}{510.05}{69.353}{0.398}
\Rule{316.978}{503.342}{6.083}{0.398}
\Rule{399.277}{510.05}{69.353}{0.398}
\Rule{176.814}{559.725}{6.083}{0.398}
\Rule{260.771}{548.634}{6.083}{0.398}
\Rule{74.88}{684.244}{59.776}{0.398}
\EndPage

% Original PDF page 2
\BeginPage
\Run{74.88}{60.932}{RomanRegular9}{8.966}{2}
\Run{242.137}{60.932}{RomanRegular9}{8.966}{\Fit{127.726}{Y. DU, Z. WU, AND J. YANG}}
\Run{74.88}{84.842}{RomanRegular12}{12.074}{\Fit{453.128}{formula involving projection entropy. In the self-affine setting, Bárány and Käenmäki [}}
\Run{527.951}{84.842}{RomanRegular12}{11.955}{4}
\Run{533.804}{84.842}{RomanRegular12}{12.074}{]}
\Run{74.88}{98.79}{RomanRegular12}{12.074}{\Fit{398.437}{established exact dimensionality for planar self-affine measures, while Feng [}}
\Run{473.299}{98.79}{RomanRegular12}{11.955}{\Fit{11.716}{11}}
\Run{485.005}{98.79}{RomanRegular12}{12.074}{\Fit{52.131}{] proved a}}
\Run{74.88}{112.738}{RomanRegular12}{12.056}{\Fit{462.519}{general exact-dimensionality theorem for projections of ergodic invariant measures under}}
\Run{74.88}{126.685}{RomanRegular12}{11.955}{\Fit{224.913}{contracting affine iterated function systems.}}
\Run{86.835}{140.633}{RomanRegular12}{12.074}{\Fit{254.178}{For Moran constructions, Cawley and Mauldin [}}
\Run{340.981}{140.633}{RomanRegular12}{11.955}{5}
\Run{346.834}{140.633}{RomanRegular12}{12.074}{\Fit{190.317}{] developed a multifractal theory, Li}}
\Run{74.88}{154.581}{RomanRegular12}{11.925}{\Fit{47.261}{and Wu [}}
\Run{122.14}{154.581}{RomanRegular12}{11.955}{\Fit{11.716}{19}}
\Run{133.846}{154.581}{RomanRegular12}{11.925}{\Fit{403.303}{] obtained pointwise-dimension formulas for general Moran measures under the}}
\Run{74.88}{168.528}{RomanRegular12}{12.074}{\Fit{276.311}{open set condition, and Käenmäki, Li and Suomala [}}
\Run{351.143}{168.528}{RomanRegular12}{11.955}{\Fit{11.716}{16}}
\Run{362.849}{168.528}{RomanRegular12}{12.074}{\Fit{96.603}{] studied local and}}
\Run{463.43}{168.528}{MathItalic12}{11.955}{L}
\Run{471.394}{164.19}{MathItalic8}{7.97}{q}
\Run{475.959}{168.528}{RomanRegular12}{12.074}{\Fit{61.155}{-dimensions}}
\Run{74.88}{182.476}{RomanRegular12}{12.068}{\Fit{203.945}{in doubling metric spaces. Li and Wu [}}
\Run{278.814}{182.476}{RomanRegular12}{11.955}{\Fit{11.716}{20}}
\Run{290.52}{182.476}{RomanRegular12}{12.068}{\Fit{246.619}{] also investigated pseudo pointwise dimensions}}
\Run{74.88}{196.424}{RomanRegular12}{12.062}{\Fit{462.219}{of a class of self-affine measures, including their dependence on the metric. These results}}
\Run{74.88}{210.371}{RomanRegular12}{11.919}{\Fit{462.635}{provide a substantial theory of local scaling, often through exact dimensionality or explicit}}
\Run{74.88}{224.319}{RomanRegular12}{11.907}{\Fit{462.262}{dimension formulas. Our question is different: we seek almost-everywhere constancy of the}}
\Run{74.88}{238.267}{RomanRegular12}{12.074}{\Fit{462.286}{lower and upper pointwise dimensions separately, without requiring them to agree. The}}
\Run{74.88}{252.215}{RomanRegular12}{11.955}{\Fit{303.028}{nonstationary examples below have precisely this behavior.}}
\Run{86.835}{266.162}{RomanRegular12}{11.835}{\Fit{385.553}{A second motivation comes from spectral measures. A probability measure on}}
\Run{475.403}{266.162}{Blackboard}{11.955}{\char82\relax}
\Run{487.09}{266.162}{RomanRegular12}{11.835}{\Fit{50.028}{is spectral}}
\Run{74.88}{280.11}{RomanRegular12}{12.074}{\Fit{6.963}{if}}
\Run{85.809}{280.11}{MathItalic12}{11.955}{L}
\Run{93.774}{275.771}{RomanRegular8}{7.97}{2}
\Run{98.506}{280.11}{RomanRegular12}{12.074}{(}
\Run{103.149}{280.11}{MathItalic12}{11.955}{\char22\relax}
\Run{110.192}{280.11}{RomanRegular12}{12.074}{\Fit{222.436}{) has an orthonormal basis of exponentials}}
\Run{336.552}{280.11}{MathItalic12}{11.955}{e}
\Run{341.977}{281.903}{MathItalic8}{7.97}{\char21\relax}
\Run{347.415}{280.11}{RomanRegular12}{12.074}{(}
\Run{352.058}{280.11}{MathItalic12}{11.955}{x}
\Run{358.711}{280.11}{RomanRegular12}{12.074}{\Fit{17.365}{) =}}
\Run{379.496}{280.11}{MathItalic12}{11.955}{e}
\Run{384.921}{275.771}{RomanRegular8}{7.97}{2}
\Run{389.153}{275.771}{MathItalic8}{7.97}{\char25\relax}
\Run{394.302}{275.771}{MathItalic8}{7.97}{i}
\Run{397.187}{275.771}{MathItalic8}{7.97}{\char21\relax}
\Run{402.128}{275.771}{MathItalic8}{7.97}{x}
\Run{407.392}{280.11}{RomanRegular12}{12.074}{\Fit{129.735}{. The Cantor example of}}
\Run{74.575}{294.058}{RomanRegular12}{11.835}{\Fit{124.589}{Jorgensen and Pedersen [}}
\Run{199.163}{294.058}{RomanRegular12}{11.955}{\Fit{11.716}{15}}
\Run{210.869}{294.058}{RomanRegular12}{11.835}{\Fit{217.99}{], the self-similar results of Łaba and Wang [}}
\Run{428.846}{294.058}{RomanRegular12}{11.955}{\Fit{11.716}{17}}
\Run{440.552}{294.058}{RomanRegular12}{11.835}{\Fit{96.576}{], the Fourier-frame}}
\Run{74.88}{308.005}{RomanRegular12}{11.883}{\Fit{202.453}{uniformity theorem of Dutkay and Lai [}}
\Run{277.29}{308.005}{RomanRegular12}{11.955}{6}
\Run{283.143}{308.005}{RomanRegular12}{11.883}{\Fit{254}{], and the Salem spectral constructions of Lai, Shi}}
\Run{74.88}{321.953}{RomanRegular12}{12.074}{\Fit{48.472}{and Xie [}}
\Run{123.354}{321.953}{RomanRegular12}{11.955}{\Fit{11.716}{18}}
\Run{135.06}{321.953}{RomanRegular12}{12.074}{\Fit{402.107}{] suggest the following question: does every compactly supported continuous}}
\Run{74.88}{335.901}{RomanRegular12}{11.937}{\Fit{224.441}{singular spectral measure on the line satisfy}}
\Run{303.311}{335.901}{RomanRegular12}{11.955}{(}
\Run{307.866}{335.901}{RomanRegular12}{11.955}{2}
\Run{313.724}{335.901}{RomanRegular12}{11.955}{)}
\Run{318.269}{335.901}{RomanRegular12}{11.937}{\Fit{220.496}{? We do not resolve this question. Instead,}}
\Run{74.458}{349.848}{RomanRegular12}{11.877}{\Fit{462.705}{we identify geometric and probabilistic mechanisms that imply the conclusion and apply to}}
\Run{74.88}{363.796}{RomanRegular12}{11.955}{\Fit{432.121}{both spectral constructions and measures for which no spectral assumption is made.}}
\Run{86.835}{377.744}{RomanRegular12}{12.021}{\Fit{401.871}{The classical notion of purity is an important antecedent. Host and Parreau [}}
\Run{488.651}{377.744}{RomanRegular12}{11.955}{\Fit{11.716}{13}}
\Run{500.357}{377.744}{RomanRegular12}{12.021}{\Fit{36.768}{] called}}
\Run{74.88}{391.691}{RomanRegular12}{12.074}{\Fit{462.676}{a measure on the circle pure when every two positive-measure sets can be connected by}}
\Run{74.88}{405.639}{RomanRegular12}{12.056}{\Fit{303.888}{a translation with positive-measure intersection. Parreau [}}
\Run{378.731}{405.639}{RomanRegular12}{11.955}{\Fit{11.716}{23}}
\Run{390.437}{405.639}{RomanRegular12}{12.056}{\Fit{147.129}{] distinguished this property}}
\Run{74.88}{419.587}{RomanRegular12}{11.889}{\Fit{462.33}{from positive overlap of translated measures and related the latter to countable translation}}
\Run{74.88}{433.535}{RomanRegular12}{12.074}{\Fit{37.888}{groups.}}
\Run{122.609}{433.535}{RomanRegular12}{12.074}{\Fit{118.955}{Purity already implies}}
\Run{246.987}{433.535}{RomanRegular12}{11.955}{(}
\Run{251.542}{433.535}{RomanRegular12}{11.955}{2}
\Run{257.4}{433.535}{RomanRegular12}{11.955}{)}
\Run{267.395}{433.535}{RomanRegular12}{12.074}{\Fit{269.763}{by the standard Hausdorff and packing dimension}}
\Run{74.88}{447.482}{RomanRegular12}{11.955}{\Fit{462.618}{characterizations. The purpose of our coupling criteria is to provide quantitative sufficient}}
\Run{74.88}{461.43}{RomanRegular12}{11.877}{\Fit{462.315}{conditions, stated in terms of conditional distributions, for a stronger overlap property. We}}
\Run{74.88}{475.378}{RomanRegular12}{11.973}{\Fit{462.304}{allow bi-Lipschitz maps in place of translations and obtain a criterion that can be verified}}
\Run{74.88}{489.325}{RomanRegular12}{11.955}{\Fit{175.156}{using a selected graph of overlaps.}}
\Run{86.835}{503.273}{RomanRegular12}{11.955}{\Fit{183.058}{For two probability measures define}}
\Run{218.325}{529.4}{Script}{11.955}{\char67\relax}
\Run{228.308}{529.4}{RomanRegular12}{11.955}{(}
\Run{232.863}{529.4}{MathItalic12}{11.955}{\char23\relax}
\Run{238.756}{529.4}{MathItalic12}{11.955}{\char59\relax}
\Run{243.993}{529.4}{MathItalic12}{11.955}{\char26\relax}
\Run{250.03}{529.4}{RomanRegular12}{11.955}{\Fit{16.988}{) =}}
\Run{285.549}{529.4}{RomanRegular12}{11.955}{\Fit{17.622}{sup}}
\Run{318.382}{529.4}{RomanRegular12}{11.955}{(}
\Run{322.937}{529.4}{MathItalic12}{11.955}{\char30\relax}
\Run{329.863}{531.193}{RomanRegular8}{7.97}{\#}
\Run{337.418}{529.4}{MathItalic12}{11.955}{\char23\relax}
\Run{346.612}{529.4}{MathSymbols10}{11.955}{\Glyph{Wedge}}
\Run{357.24}{529.4}{MathItalic12}{11.955}{\char26\relax}
\Run{363.277}{529.4}{RomanRegular12}{11.955}{\Fit{9.11}{)(}}
\Run{372.387}{529.4}{Blackboard}{11.955}{\char82\relax}
\Run{381.016}{524.463}{MathItalic8}{7.97}{d}
\Run{385.871}{529.4}{RomanRegular12}{11.955}{)}
\Run{390.426}{529.4}{MathItalic12}{11.955}{\char59\relax}
\Run{523.535}{529.4}{RomanRegular12}{11.955}{\Fit{14.968}{(3)}}
\Run{270.329}{539.805}{MathItalic8}{7.97}{\char30\relax}
\Run{275.366}{539.805}{MathSymbols8}{7.97}{\Glyph{In}}
\Run{281.009}{539.805}{RomanRegular8}{7.97}{\Fit{23.982}{BiLip(}}
\Run{304.991}{539.805}{Blackboard}{7.97}{\char82\relax}
\Run{310.75}{537.536}{MathItalic6}{5.978}{d}
\Run{315.089}{539.805}{RomanRegular8}{7.97}{)}
\Run{74.88}{564.935}{RomanRegular12}{12.074}{\Fit{24.206}{Here}}
\Run{104.111}{564.935}{MathItalic12}{11.955}{\char23\relax}
\Run{114.07}{564.935}{MathSymbols10}{11.955}{\Glyph{Wedge}}
\Run{125.463}{564.935}{MathItalic12}{11.955}{\char26\relax}
\Run{136.524}{564.935}{RomanRegular12}{12.074}{\Fit{147.953}{denotes the largest measure}}
\Run{289.49}{564.935}{MathItalic12}{11.955}{\char21\relax}
\Run{301.343}{564.935}{RomanRegular12}{12.074}{\Fit{49.228}{satisfying}}
\Run{355.588}{564.935}{MathItalic12}{11.955}{\char21\relax}
\Run{362.417}{564.935}{RomanRegular12}{12.074}{(}
\Run{367.06}{564.935}{MathItalic12}{11.955}{A}
\Run{375.835}{564.935}{RomanRegular12}{12.074}{)}
\Run{385.71}{564.935}{MathSymbols10}{11.955}{\Glyph{Leq}}
\Run{400.248}{564.935}{RomanRegular12}{11.955}{\Fit{19.511}{min}}
\Run{419.806}{564.935}{MathSymbols10}{11.955}{\Glyph{LeftBrace}}
\Run{425.784}{564.935}{MathItalic12}{11.955}{\char23\relax}
\Run{432.324}{564.935}{RomanRegular12}{12.074}{(}
\Run{436.967}{564.935}{MathItalic12}{11.955}{A}
\Run{445.743}{564.935}{RomanRegular12}{12.074}{)}
\Run{450.386}{564.935}{MathItalic12}{11.955}{\char59\relax}
\Run{455.634}{564.935}{MathItalic12}{11.955}{\char26\relax}
\Run{461.668}{564.935}{RomanRegular12}{12.074}{(}
\Run{466.311}{564.935}{MathItalic12}{11.955}{A}
\Run{475.087}{564.935}{RomanRegular12}{12.074}{)}
\Run{479.73}{564.935}{MathSymbols10}{11.955}{\Glyph{RightBrace}}
\Run{490.732}{564.935}{RomanRegular12}{12.074}{\Fit{46.826}{for every}}
\Run{74.88}{578.883}{RomanRegular12}{12.074}{\Fit{46.314}{Borel set}}
\Run{125.152}{578.883}{MathItalic12}{11.955}{A}
\Run{133.928}{578.883}{RomanRegular12}{12.074}{\Fit{26.535}{, and}}
\Run{164.417}{578.883}{MathItalic12}{11.955}{\char30\relax}
\Run{171.345}{580.676}{RomanRegular8}{7.97}{\#}
\Run{178.901}{578.883}{MathItalic12}{11.955}{\char23\relax}
\Run{189.399}{578.883}{RomanRegular12}{12.074}{\Fit{231.972}{denotes the pushforward (image) measure of}}
\Run{425.306}{578.883}{MathItalic12}{11.955}{\char23\relax}
\Run{435.804}{578.883}{RomanRegular12}{12.074}{\Fit{29.852}{under}}
\Run{469.615}{578.883}{MathItalic12}{11.955}{\char30\relax}
\Run{476.543}{578.883}{RomanRegular12}{12.074}{\Fit{61.008}{, defined by}}
\Run{73.51}{593.095}{RomanRegular12}{12.074}{(}
\Run{78.153}{593.095}{MathItalic12}{11.955}{\char30\relax}
\Run{85.081}{594.889}{RomanRegular8}{7.97}{\#}
\Run{92.636}{593.095}{MathItalic12}{11.955}{\char23\relax}
\Run{99.174}{593.095}{RomanRegular12}{12.074}{\Fit{9.292}{)(}}
\Run{108.461}{593.095}{MathItalic12}{11.955}{A}
\Run{117.236}{593.095}{RomanRegular12}{12.074}{\Fit{17.633}{) =}}
\Run{138.551}{593.095}{MathItalic12}{11.955}{\char23\relax}
\Run{145.089}{593.095}{RomanRegular12}{12.074}{(}
\Run{149.732}{593.095}{MathItalic12}{11.955}{\char30\relax}
\Run{156.661}{588.757}{MathSymbols8}{7.97}{\Glyph{Minus}}
\Run{163.244}{588.757}{RomanRegular8}{7.97}{1}
\Run{167.979}{593.095}{RomanRegular12}{12.074}{(}
\Run{172.623}{593.095}{MathItalic12}{11.955}{A}
\Run{181.398}{593.095}{RomanRegular12}{12.074}{\Fit{109.932}{)) for every Borel set}}
\Run{295.435}{593.095}{MathItalic12}{11.955}{A}
\Run{307.904}{593.095}{MathSymbols10}{11.955}{\Glyph{Subset}}
\Run{320.9}{593.095}{Blackboard}{11.955}{\char82\relax}
\Run{329.527}{588.757}{MathItalic8}{7.97}{d}
\Run{334.383}{593.095}{RomanRegular12}{12.074}{\Fit{35.437}{. Also,}}
\Run{373.996}{593.095}{RomanRegular12}{11.955}{\Fit{28.609}{BiLip}}
\Run{402.607}{593.095}{RomanRegular12}{12.074}{(}
\Run{407.25}{593.095}{Blackboard}{11.955}{\char82\relax}
\Run{415.885}{588.757}{MathItalic8}{7.97}{d}
\Run{420.74}{593.095}{RomanRegular12}{12.074}{\Fit{116.395}{) denotes the group of}}
\Run{74.88}{607.308}{RomanRegular12}{12.039}{\Fit{202.653}{global bi-Lipschitz homeomorphisms of}}
\Run{281.405}{607.308}{Blackboard}{11.955}{\char82\relax}
\Run{290.039}{602.969}{MathItalic8}{7.97}{d}
\Run{294.894}{607.308}{RomanRegular12}{12.039}{\Fit{25.809}{. Let}}
\Run{324.595}{607.308}{MathItalic12}{11.955}{X}
\Run{339.144}{607.308}{RomanRegular12}{12.039}{\Fit{44.805}{have law}}
\Run{387.833}{607.308}{MathItalic12}{11.955}{\char22\relax}
\Run{394.876}{607.308}{RomanRegular12}{12.039}{\Fit{51.921}{, and let (}}
\Run{446.788}{607.308}{MathSymbols10}{11.955}{\Glyph{CalligraphicF}}
\Run{455.381}{609.101}{MathItalic8}{7.97}{n}
\Run{461.017}{607.308}{RomanRegular12}{12.039}{\Fit{76.105}{) be increasing}}
\Run{74.88}{621.255}{RomanRegular12}{11.955}{\Fit{376.569}{sigma-fields, each generated by an at most countable partition, such that}}
\Run{455.386}{621.255}{RomanItalic12}{11.955}{X}
\Run{468.015}{621.255}{RomanRegular12}{11.955}{\Fit{69.105}{is measurable}}
\Run{74.88}{635.203}{RomanRegular12}{11.955}{\Fit{103.172}{with respect to the}}
\Run{184.021}{635.203}{UnicodeMath}{11.955}{ℙ}
\Run{191.661}{635.203}{RomanRegular12}{11.955}{\Fit{75.238}{-completion of}}
\Run{272.868}{635.203}{UnicodeMath}{11.955}{\Fit{11.812}{σ(}}
\Run{284.679}{635.203}{UnicodeMath}{13.748}{⋃}
\Run{296.132}{637.603}{RomanItalic12}{8.01}{n}
\Run{300.537}{635.203}{UnicodeMath}{11.955}{𝓕}
\Run{311.345}{637.603}{RomanItalic12}{8.01}{n}
\Run{315.75}{635.203}{UnicodeMath}{11.955}{)}
\Run{320.401}{635.203}{RomanRegular12}{11.955}{\Fit{38.81}{. Write}}
\Run{365.18}{635.203}{RomanItalic12}{11.955}{p}
\Run{371.158}{637.603}{RomanItalic12}{8.01}{\Fit{9.211}{n,i}}
\Run{386.339}{635.203}{RomanRegular12}{11.955}{\Fit{150.781}{for the probabilities of their}}
\Run{74.88}{649.15}{RomanRegular12}{11.955}{\Fit{156.888}{positive-probability atoms and}}
\Run{235.665}{649.15}{UnicodeMath}{11.955}{ν}
\Run{241.667}{651.55}{RomanItalic12}{8.01}{\Fit{9.211}{n,i}}
\Run{254.776}{649.15}{RomanRegular12}{11.955}{\Fit{208.905}{for the corresponding conditional laws of}}
\Run{467.578}{649.15}{RomanItalic12}{11.955}{X}
\Run{476.27}{649.15}{RomanRegular12}{11.955}{.}
\Run{86.835}{663.099}{RomanRegular12}{12.074}{\Fit{44.985}{For each}}
\Run{136.457}{663.099}{MathItalic12}{11.955}{n}
\Run{143.444}{663.099}{RomanRegular12}{12.074}{\Fit{132.65}{, choose a Markov kernel}}
\Run{280.727}{663.099}{MathItalic12}{11.955}{K}
\Run{290.686}{664.892}{MathItalic8}{7.97}{n}
\Run{300.973}{663.099}{RomanRegular12}{12.074}{\Fit{133.82}{reversible with respect to}}
\Run{439.438}{663.099}{MathItalic12}{11.955}{p}
\Run{445.313}{664.892}{MathItalic8}{7.97}{n}
\Run{450.95}{663.099}{RomanRegular12}{12.074}{\Fit{86.177}{, and symmetric}}
\Run{74.88}{677.046}{RomanRegular12}{12.074}{\Fit{54.118}{numbers 0}}
\Run{132.415}{677.046}{MathSymbols10}{11.955}{\Glyph{Leq}}
\Run{145.135}{677.046}{MathItalic12}{11.955}{b}
\Run{150.11}{678.84}{MathItalic8}{7.97}{n}
\Run{155.251}{678.84}{MathItalic8}{7.97}{\char59\relax}
\Run{157.602}{678.84}{MathItalic8}{7.97}{i}
\Run{160.487}{678.84}{MathItalic8}{7.97}{j}
\Run{168.285}{677.046}{MathSymbols10}{11.955}{\Glyph{Leq}}
\Run{181.005}{677.046}{Script}{11.955}{\char67\relax}
\Run{190.987}{677.046}{RomanRegular12}{12.074}{(}
\Run{195.631}{677.046}{MathItalic12}{11.955}{\char23\relax}
\Run{201.414}{678.84}{MathItalic8}{7.97}{n}
\Run{206.555}{678.84}{MathItalic8}{7.97}{\char59\relax}
\Run{208.906}{678.84}{MathItalic8}{7.97}{i}
\Run{212.286}{677.046}{MathItalic12}{11.955}{\char59\relax}
\Run{217.534}{677.046}{MathItalic12}{11.955}{\char23\relax}
\Run{223.314}{678.84}{MathItalic8}{7.97}{n}
\Run{228.455}{678.84}{MathItalic8}{7.97}{\char59\relax}
\Run{230.806}{678.84}{MathItalic8}{7.97}{j}
\Run{235.187}{677.046}{RomanRegular12}{12.074}{\Fit{39.607}{). Thus}}
\Run{278.759}{677.046}{MathItalic12}{11.955}{b}
\Run{283.736}{678.84}{MathItalic8}{7.97}{n}
\Run{288.877}{678.84}{MathItalic8}{7.97}{\char59\relax}
\Run{291.228}{678.84}{MathItalic8}{7.97}{i}
\Run{294.113}{678.84}{MathItalic8}{7.97}{j}
\Run{302.452}{677.046}{RomanRegular12}{12.074}{\Fit{235.167}{may record only an overlap that has actually}}
\Run{74.88}{690.994}{RomanRegular12}{11.955}{\Fit{92.175}{been verified. Put}}
\Run{168.677}{717.12}{MathItalic12}{11.955}{q}
\Run{173.867}{718.914}{MathItalic8}{7.97}{n}
\Run{179.008}{718.914}{MathItalic8}{7.97}{\char59\relax}
\Run{181.359}{718.914}{MathItalic8}{7.97}{i}
\Run{184.244}{718.914}{MathItalic8}{7.97}{j}
\Run{191.944}{717.12}{RomanRegular12}{11.955}{=}
\Run{204.377}{717.12}{MathItalic12}{11.955}{p}
\Run{210.244}{718.914}{MathItalic8}{7.97}{n}
\Run{215.385}{718.914}{MathItalic8}{7.97}{\char59\relax}
\Run{217.736}{718.914}{MathItalic8}{7.97}{i}
\Run{221.116}{717.12}{MathItalic12}{11.955}{K}
\Run{231.075}{718.914}{MathItalic8}{7.97}{n}
\Run{236.712}{717.12}{RomanRegular12}{11.955}{(}
\Run{241.267}{717.12}{MathItalic12}{11.955}{i}
\Run{245.26}{717.12}{MathItalic12}{11.955}{\char59\relax}
\Run{250.508}{717.12}{MathItalic12}{11.955}{j}
\Run{256.02}{717.12}{RomanRegular12}{11.955}{\Fit{16.988}{) =}}
\Run{276.32}{717.12}{MathItalic12}{11.955}{p}
\Run{282.191}{718.914}{MathItalic8}{7.97}{n}
\Run{287.332}{718.914}{MathItalic8}{7.97}{\char59\relax}
\Run{289.683}{718.914}{MathItalic8}{7.97}{j}
\Run{294.064}{717.12}{MathItalic12}{11.955}{K}
\Run{304.023}{718.914}{MathItalic8}{7.97}{n}
\Run{309.659}{717.12}{RomanRegular12}{11.955}{(}
\Run{314.214}{717.12}{MathItalic12}{11.955}{j}
\Run{319.08}{717.12}{MathItalic12}{11.955}{\char59\relax}
\Run{324.316}{717.12}{MathItalic12}{11.955}{i}
\Run{328.321}{717.12}{RomanRegular12}{11.955}{)}
\Run{332.876}{717.12}{MathItalic12}{11.955}{\char59\relax}
\Run{361.521}{717.12}{MathItalic12}{11.955}{w}
\Run{369.89}{718.914}{MathItalic8}{7.97}{n}
\Run{375.031}{718.914}{MathItalic8}{7.97}{\char59\relax}
\Run{377.382}{718.914}{MathItalic8}{7.97}{i}
\Run{380.267}{718.914}{MathItalic8}{7.97}{j}
\Run{387.967}{717.12}{RomanRegular12}{11.955}{=}
\Run{400.4}{717.12}{MathItalic12}{11.955}{q}
\Run{405.583}{718.914}{MathItalic8}{7.97}{n}
\Run{410.724}{718.914}{MathItalic8}{7.97}{\char59\relax}
\Run{413.075}{718.914}{MathItalic8}{7.97}{i}
\Run{415.96}{718.914}{MathItalic8}{7.97}{j}
\Run{420.339}{717.12}{MathItalic12}{11.955}{b}
\Run{425.316}{718.914}{MathItalic8}{7.97}{n}
\Run{430.457}{718.914}{MathItalic8}{7.97}{\char59\relax}
\Run{432.808}{718.914}{MathItalic8}{7.97}{i}
\Run{435.693}{718.914}{MathItalic8}{7.97}{j}
\Run{440.072}{717.12}{MathItalic12}{11.955}{\char58\relax}
\Run{523.531}{717.12}{RomanRegular12}{11.955}{\Fit{14.968}{(4)}}
\EndPage

% Original PDF page 3
\BeginPage
\Run{225.652}{60.932}{RomanRegular9}{8.966}{\Fit{160.687}{POINTWISE-DIMENSION RIGIDITY}}
\Run{532.5}{60.932}{RomanRegular9}{8.966}{3}
\Run{74.88}{84.842}{RomanRegular12}{11.955}{\Fit{17.072}{For}}
\Run{95.861}{84.842}{MathItalic12}{11.955}{p}
\Run{101.726}{86.635}{MathItalic8}{7.97}{n}
\Run{107.362}{84.842}{RomanRegular12}{11.955}{(}
\Run{111.917}{84.842}{MathItalic12}{11.955}{S}
\Run{119.807}{84.842}{RomanRegular12}{11.955}{\Fit{16.988}{) =}}
\Run{140.109}{76.872}{LargeSymbols}{9.963}{\Glyph{SumText}}
\Run{150.625}{87.333}{MathItalic8}{7.97}{i}
\Run{153.51}{87.333}{MathSymbols8}{7.97}{\Glyph{In}}
\Run{159.153}{87.333}{MathItalic8}{7.97}{S}
\Run{167.24}{84.842}{MathItalic12}{11.955}{p}
\Run{173.115}{86.635}{MathItalic8}{7.97}{n}
\Run{178.256}{86.635}{MathItalic8}{7.97}{\char59\relax}
\Run{180.607}{86.635}{MathItalic8}{7.97}{i}
\Run{183.987}{84.842}{RomanRegular12}{11.955}{\Fit{37.061}{, define}}
\Run{306.3}{94.063}{LargeSymbols}{9.963}{\Glyph{SumText}}
\Run{316.816}{104.524}{MathItalic8}{7.97}{i}
\Run{319.701}{104.524}{MathSymbols8}{7.97}{\Glyph{In}}
\Run{325.344}{104.524}{MathItalic8}{7.97}{S}
\Run{330.469}{104.524}{MathItalic8}{7.97}{\char59\relax}
\Run{336.725}{104.524}{MathItalic8}{7.97}{j}
\Run{341.547}{104.524}{MathItalic8}{7.97}{\char61\relax}
\Run{340.607}{104.524}{MathSymbols8}{7.97}{\Glyph{In}}
\Run{346.25}{104.524}{MathItalic8}{7.97}{S}
\Run{354.34}{102.033}{MathItalic12}{11.955}{w}
\Run{362.708}{103.826}{MathItalic8}{7.97}{n}
\Run{367.849}{103.826}{MathItalic8}{7.97}{\char59\relax}
\Run{370.2}{103.826}{MathItalic8}{7.97}{i}
\Run{373.085}{103.826}{MathItalic8}{7.97}{j}
\Run{208.544}{110.457}{RomanRegular12}{11.955}{Φ}
\Run{216.998}{112.25}{MathItalic8}{7.97}{n}
\Run{225.955}{110.457}{RomanRegular12}{11.955}{=}
\Run{252.89}{110.457}{RomanRegular12}{11.955}{\Fit{13.33}{inf}}
\Run{523.535}{110.457}{RomanRegular12}{11.955}{\Fit{14.968}{(5)}}
\Run{238.381}{118.095}{RomanRegular8}{7.97}{0}
\Run{242.613}{118.095}{MathItalic8}{7.97}{\char60\relax}
\Run{249.196}{118.095}{MathItalic8}{7.97}{p}
\Run{253.464}{119.091}{MathItalic6}{5.978}{n}
\Run{258.563}{118.095}{RomanRegular8}{7.97}{(}
\Run{261.855}{118.095}{MathItalic8}{7.97}{S}
\Run{267.45}{118.095}{RomanRegular8}{7.97}{)}
\Run{270.741}{118.095}{MathItalic8}{7.97}{\char60\relax}
\Run{277.325}{118.095}{RomanRegular8}{7.97}{1}
\Run{284.754}{118.658}{RomanRegular12}{11.955}{\Fit{19.511}{min}}
\Run{304.325}{118.658}{MathSymbols10}{11.955}{\Glyph{LeftBrace}}
\Run{310.302}{118.658}{MathItalic12}{11.955}{p}
\Run{316.175}{120.451}{MathItalic8}{7.97}{n}
\Run{321.811}{118.658}{RomanRegular12}{11.955}{(}
\Run{326.366}{118.658}{MathItalic12}{11.955}{S}
\Run{334.256}{118.658}{RomanRegular12}{11.955}{)}
\Run{338.811}{118.658}{MathItalic12}{11.955}{\char59\relax}
\Run{344.06}{118.658}{RomanRegular12}{11.955}{1}
\Run{352.572}{118.658}{MathSymbols10}{11.955}{\Glyph{Minus}}
\Run{364.527}{118.658}{MathItalic12}{11.955}{p}
\Run{370.395}{120.451}{MathItalic8}{7.97}{n}
\Run{376.032}{118.658}{RomanRegular12}{11.955}{(}
\Run{380.587}{118.658}{MathItalic12}{11.955}{S}
\Run{388.477}{118.658}{RomanRegular12}{11.955}{)}
\Run{393.032}{118.658}{MathSymbols10}{11.955}{\Glyph{RightBrace}}
\Run{400.205}{110.457}{MathItalic12}{11.955}{\char58\relax}
\Run{74.283}{135.877}{RomanRegular12}{11.955}{\Fit{46.876}{We set Φ}}
\Run{121.167}{137.671}{MathItalic8}{7.97}{n}
\Run{130.124}{135.877}{RomanRegular12}{11.955}{\Fit{296.489}{= 1 when the partition has one positive-probability atom.}}
\Run{86.835}{149.825}{RomanRegular12}{11.955}{\Fit{422.078}{The first result converts conditional overlap into a global property of the measure.}}
\Run{74.409}{169.668}{RomanBold12}{12.074}{\Fit{80.165}{Theorem 1.1.}}
\Run{159.867}{169.668}{RomanItalic12}{12.074}{\Fit{8.256}{If}}
\Run{172.834}{169.668}{RomanRegular12}{11.955}{\Fit{35.925}{lim sup}}
\Run{208.768}{172.491}{MathItalic8}{7.97}{n}
\Run{216.396}{169.668}{RomanRegular12}{12.074}{Φ}
\Run{225.02}{171.461}{MathItalic8}{7.97}{n}
\Run{235.012}{169.668}{MathItalic12}{11.955}{\char62\relax}
\Run{248.472}{169.668}{RomanRegular12}{12.074}{0}
\Run{254.447}{169.668}{RomanItalic12}{12.074}{\Fit{233.082}{, then for every two nonzero finite measures}}
\Run{492.242}{169.668}{MathItalic12}{11.955}{\char23\relax}
\Run{498.136}{169.668}{MathItalic12}{11.955}{\char59\relax}
\Run{503.372}{169.668}{MathItalic12}{11.955}{\char26\relax}
\Run{513.773}{169.668}{MathSymbols10}{11.955}{\Glyph{MuchLess}}
\Run{530.08}{169.668}{MathItalic12}{11.955}{\char22\relax}
\Run{73.983}{183.616}{RomanItalic12}{11.955}{\Fit{197.129}{there is a bi-Lipschitz homeomorphism}}
\Run{275.297}{183.616}{MathItalic12}{11.955}{\char30\relax}
\Run{286.415}{183.616}{RomanItalic12}{11.955}{\Fit{46.326}{such that}}
\Run{257.554}{202.445}{RomanRegular12}{11.955}{(}
\Run{262.109}{202.445}{MathItalic12}{11.955}{\char30\relax}
\Run{269.034}{204.238}{RomanRegular8}{7.97}{\#}
\Run{276.589}{202.445}{MathItalic12}{11.955}{\char23\relax}
\Run{285.783}{202.445}{MathSymbols10}{11.955}{\Glyph{Wedge}}
\Run{296.423}{202.445}{MathItalic12}{11.955}{\char26\relax}
\Run{302.46}{202.445}{RomanRegular12}{11.955}{\Fit{9.11}{)(}}
\Run{311.558}{202.445}{Blackboard}{11.955}{\char82\relax}
\Run{320.187}{197.509}{MathItalic8}{7.97}{d}
\Run{325.043}{202.445}{RomanRegular12}{11.955}{)}
\Run{332.921}{202.445}{MathItalic12}{11.955}{\char62\relax}
\Run{345.343}{202.445}{RomanRegular12}{11.955}{0}
\Run{351.201}{202.445}{MathItalic12}{11.955}{\char58\relax}
\Run{523.547}{202.445}{RomanRegular12}{11.955}{\Fit{14.968}{(6)}}
\Run{74.174}{221.539}{RomanItalic12}{12.074}{\Fit{217.498}{Moreover, a single countable subgroup of}}
\Run{297.107}{221.539}{RomanRegular12}{11.955}{\Fit{28.609}{BiLip}}
\Run{325.718}{221.539}{RomanRegular12}{12.074}{(}
\Run{330.362}{221.539}{Blackboard}{11.955}{\char82\relax}
\Run{338.996}{217.201}{MathItalic8}{7.97}{d}
\Run{343.851}{221.539}{RomanRegular12}{12.074}{)}
\Run{353.96}{221.539}{RomanItalic12}{12.074}{\Fit{183.17}{can be used for all such pairs. In}}
\Run{74.88}{235.487}{RomanItalic12}{11.955}{\Fit{52.914}{particular,}}
\Run{131.978}{235.487}{RomanRegular12}{11.955}{(}
\Run{136.533}{235.487}{RomanRegular12}{11.955}{2}
\Run{142.391}{235.487}{RomanRegular12}{11.955}{)}
\Run{151.13}{235.487}{RomanItalic12}{11.955}{\Fit{29.29}{holds.}}
\Run{86.835}{255.33}{RomanRegular12}{12.074}{\Fit{393.181}{Uniform pairwise coupling is an immediate sufficient condition: if for some}}
\Run{484.198}{255.33}{MathItalic12}{11.955}{\char20\relax}
\Run{494.778}{255.33}{MathItalic12}{11.955}{\char62\relax}
\Run{507.709}{255.33}{RomanRegular12}{12.074}{\Fit{29.425}{0 and}}
\Run{74.88}{269.278}{MathItalic12}{11.955}{n}
\Run{81.867}{271.071}{MathItalic8}{7.97}{k}
\Run{90.308}{269.278}{MathSymbols10}{11.955}{\Glyph{Arrow}}
\Run{105.587}{269.278}{MathSymbols10}{11.955}{\Glyph{Infinity}}
\Run{117.542}{269.278}{RomanRegular12}{11.955}{,}
\Run{229.164}{283.225}{Script}{11.955}{\char67\relax}
\Run{239.147}{283.225}{RomanRegular12}{11.955}{(}
\Run{243.702}{283.225}{MathItalic12}{11.955}{\char23\relax}
\Run{249.484}{285.019}{MathItalic8}{7.97}{n}
\Run{254.622}{286.424}{MathItalic6}{5.978}{k}
\Run{259.195}{285.019}{MathItalic8}{7.97}{\char59\relax}
\Run{261.546}{285.019}{MathItalic8}{7.97}{i}
\Run{264.928}{283.225}{MathItalic12}{11.955}{\char59\relax}
\Run{270.176}{283.225}{MathItalic12}{11.955}{\char23\relax}
\Run{275.956}{285.019}{MathItalic8}{7.97}{n}
\Run{281.095}{286.424}{MathItalic6}{5.978}{k}
\Run{285.668}{285.019}{MathItalic8}{7.97}{\char59\relax}
\Run{288.019}{285.019}{MathItalic8}{7.97}{j}
\Run{292.402}{283.225}{RomanRegular12}{11.955}{)}
\Run{300.28}{283.225}{MathSymbols10}{11.955}{\Glyph{Geq}}
\Run{312.905}{283.225}{MathItalic12}{11.955}{\char20\relax}
\Run{331.352}{283.225}{RomanRegular12}{11.955}{\Fit{30.247}{for all}}
\Run{365.496}{283.225}{MathItalic12}{11.955}{i}
\Run{369.489}{283.225}{MathItalic12}{11.955}{\char59\relax}
\Run{374.737}{283.225}{MathItalic12}{11.955}{j}
\Run{379.603}{283.225}{MathItalic12}{11.955}{\char59\relax}
\Run{523.544}{283.225}{RomanRegular12}{11.955}{\Fit{14.968}{(7)}}
\Run{74.88}{299.614}{RomanRegular12}{12.074}{\Fit{61.862}{then choose}}
\Run{141.478}{299.614}{MathItalic12}{11.955}{K}
\Run{151.437}{301.407}{MathItalic8}{7.97}{n}
\Run{156.575}{302.813}{MathItalic6}{5.978}{k}
\Run{161.646}{299.614}{RomanRegular12}{12.074}{(}
\Run{166.29}{299.614}{MathItalic12}{11.955}{i}
\Run{170.283}{299.614}{MathItalic12}{11.955}{\char59\relax}
\Run{175.531}{299.614}{MathItalic12}{11.955}{j}
\Run{181.043}{299.614}{RomanRegular12}{12.074}{\Fit{18.694}{) =}}
\Run{204.475}{299.614}{MathItalic12}{11.955}{p}
\Run{210.35}{301.407}{MathItalic8}{7.97}{n}
\Run{215.488}{302.813}{MathItalic6}{5.978}{k}
\Run{220.061}{301.407}{MathItalic8}{7.97}{\char59\relax}
\Run{222.412}{301.407}{MathItalic8}{7.97}{j}
\Run{231.538}{299.614}{RomanRegular12}{12.074}{\Fit{19.243}{and}}
\Run{255.518}{299.614}{MathItalic12}{11.955}{b}
\Run{260.495}{301.407}{MathItalic8}{7.97}{n}
\Run{265.633}{302.813}{MathItalic6}{5.978}{k}
\Run{270.206}{301.407}{MathItalic8}{7.97}{\char59\relax}
\Run{272.557}{301.407}{MathItalic8}{7.97}{i}
\Run{275.442}{301.407}{MathItalic8}{7.97}{j}
\Run{284.575}{299.614}{RomanRegular12}{12.074}{=}
\Run{298.613}{299.614}{MathItalic12}{11.955}{\char20\relax}
\Run{305.351}{299.614}{RomanRegular12}{12.074}{\Fit{207.425}{. The resulting conductance is at least}}
\Run{517.513}{299.614}{MathItalic12}{11.955}{\char20\relax}
\Run{524.256}{299.614}{MathItalic12}{11.955}{\char61\relax}
\Run{530.105}{299.614}{RomanRegular12}{12.074}{\Fit{9.292}{2.}}
\Run{74.88}{313.561}{RomanRegular12}{11.919}{\Fit{462.279}{More general reversible kernels allow one to verify overlaps only along selected edges. Zero}}
\Run{74.575}{327.509}{RomanRegular12}{11.883}{\Fit{249.429}{verification weights are permitted; the conclusion}}
\Run{327.955}{327.509}{RomanRegular12}{11.955}{(}
\Run{332.51}{327.509}{RomanRegular12}{11.955}{6}
\Run{338.368}{327.509}{RomanRegular12}{11.955}{)}
\Run{346.828}{327.509}{RomanRegular12}{11.883}{\Fit{190.299}{nevertheless implies that every actual}}
\Run{74.88}{341.457}{RomanRegular12}{11.955}{\Fit{381.538}{coupling coefficient between nonzero conditional laws is positive. Theorem}}
\Run{460.316}{341.457}{RomanRegular12}{11.955}{\Fit{14.968}{2.4}}
\Run{479.169}{341.457}{RomanRegular12}{11.955}{\Fit{57.995}{also gives a}}
\Run{74.88}{355.405}{RomanRegular12}{11.955}{\Fit{241.555}{quantitative bound for dimension sublevel sets.}}
\Run{86.835}{369.352}{RomanRegular12}{11.835}{\Fit{194.475}{The choice of kernel matters. Example}}
\Run{285.013}{369.352}{RomanRegular12}{11.835}{\Fit{14.669}{2.8}}
\Run{303.384}{369.352}{RomanRegular12}{11.835}{\Fit{233.759}{gives one measure and one increasing sequence}}
\Run{74.88}{383.3}{RomanRegular12}{12.003}{\Fit{462.282}{of observations for which uniform pairwise coupling fails and product-weight conductance}}
\Run{74.88}{397.248}{RomanRegular12}{12.074}{\Fit{297.114}{is zero at every level, whereas a reversible kernel gives Φ}}
\Run{371.987}{399.041}{MathItalic8}{7.97}{n}
\Run{381.398}{397.248}{MathSymbols10}{11.955}{\Glyph{Geq}}
\Run{394.472}{397.248}{RomanRegular12}{12.074}{1}
\Run{400.442}{397.248}{MathItalic12}{11.955}{\char61\relax}
\Run{406.295}{397.248}{RomanRegular12}{12.074}{\Fit{130.845}{64. This atomic example}}
\Run{74.88}{411.195}{RomanRegular12}{11.955}{\Fit{401.611}{separates the criteria; the dimension conclusion in that example is elementary.}}
\Run{86.835}{425.143}{RomanRegular12}{11.955}{\Fit{426.753}{Our second main result concerns discrete series and does not require independence.}}
\Run{74.409}{444.986}{RomanBold12}{11.835}{\Fit{75.405}{Theorem 1.2.}}
\Run{154.043}{444.986}{RomanItalic12}{11.835}{\Fit{15.664}{Let}}
\Run{172.988}{444.986}{RomanRegular12}{11.835}{(}
\Run{177.428}{444.986}{MathItalic12}{11.955}{Y}
\Run{184.22}{446.779}{MathItalic8}{7.97}{n}
\Run{189.856}{444.986}{RomanRegular12}{11.835}{)}
\Run{197.6}{444.986}{RomanItalic12}{11.835}{\Fit{185.665}{be countably valued random vectors in}}
\Run{386.54}{444.986}{Blackboard}{11.955}{\char82\relax}
\Run{395.174}{440.648}{MathItalic8}{7.97}{d}
\Run{400.029}{444.986}{RomanItalic12}{11.835}{\Fit{66.196}{, and suppose}}
\Run{469.507}{444.986}{MathItalic12}{11.955}{X}
\Run{483.483}{444.986}{RomanRegular12}{11.835}{=}
\Run{495.727}{437.016}{LargeSymbols}{9.963}{\Glyph{SumText}}
\Run{506.243}{447.477}{MathItalic8}{7.97}{n}
\Run{511.384}{447.477}{MathSymbols8}{7.97}{\Glyph{Geq}}
\Run{517.967}{447.477}{RomanRegular8}{7.97}{1}
\Run{524.692}{444.986}{MathItalic12}{11.955}{Y}
\Run{531.484}{446.779}{MathItalic8}{7.97}{n}
\Run{73.947}{460.111}{RomanItalic12}{11.943}{\Fit{135.814}{converges almost surely. If}}
\Run{213.943}{460.111}{MathItalic12}{11.955}{\char22\relax}
\Run{225.178}{460.111}{RomanItalic12}{11.943}{\Fit{75.215}{is its law, then}}
\Run{304.588}{460.111}{MathItalic12}{11.955}{d}
\Run{310.671}{462.602}{MathItalic8}{7.97}{\char22\relax}
\Run{316.263}{460.111}{RomanRegular12}{11.943}{(}
\Run{320.806}{460.111}{MathItalic12}{11.955}{X}
\Run{331.461}{460.111}{RomanRegular12}{11.943}{)}
\Run{340.195}{460.111}{RomanItalic12}{11.943}{\Fit{18.493}{and}}
\Run{362.883}{460.111}{MathItalic12}{11.955}{d}
\Run{368.965}{461.905}{MathItalic8}{7.97}{\char22\relax}
\Run{374.558}{460.111}{RomanRegular12}{11.943}{(}
\Run{379.101}{460.111}{MathItalic12}{11.955}{X}
\Run{389.756}{460.111}{RomanRegular12}{11.943}{)}
\Run{398.49}{460.111}{RomanItalic12}{11.943}{\Fit{138.618}{are measurable with respect}}
\Run{73.983}{474.114}{RomanItalic12}{11.913}{\Fit{174.582}{to the completed tail sigma-field of}}
\Run{252.732}{474.114}{RomanRegular12}{11.913}{(}
\Run{257.257}{474.114}{MathItalic12}{11.955}{Y}
\Run{264.049}{475.908}{MathItalic8}{7.97}{n}
\Run{269.685}{474.114}{RomanRegular12}{11.913}{)}
\Run{274.208}{474.114}{RomanItalic12}{11.913}{\Fit{241.55}{. Consequently, a trivial tail sigma-field implies}}
\Run{520.395}{474.114}{RomanRegular12}{11.955}{(}
\Run{524.95}{474.114}{RomanRegular12}{11.955}{2}
\Run{530.808}{474.114}{RomanRegular12}{11.955}{)}
\Run{535.352}{474.114}{RomanItalic12}{11.913}{.}
\Run{86.835}{493.957}{RomanRegular12}{11.955}{\Fit{450.285}{The proof uses absolute continuity of the conditional distributions with respect to}}
\Run{74.88}{507.905}{RomanRegular12}{11.955}{\Fit{462.24}{the corresponding unconditional distributions, and translation invariance of pointwise}}
\Run{74.88}{521.852}{RomanRegular12}{11.955}{\Fit{462.24}{dimensions. For independent series the conclusion follows from Kolmogorov’s zero–one}}
\Run{74.88}{535.8}{RomanRegular12}{11.955}{\Fit{462.24}{law. For series driven by finite-state time-inhomogeneous Markov chains, weak ergodicity}}
\Run{74.88}{549.748}{RomanRegular12}{11.955}{\Fit{283.043}{of the transition products is sufficient. Proposition}}
\Run{365.828}{549.748}{RomanRegular12}{11.955}{\Fit{14.968}{3.6}}
\Run{388.701}{549.748}{RomanRegular12}{11.955}{\Fit{148.419}{gives a nonatomic singular}}
\Run{74.88}{563.695}{RomanRegular12}{11.955}{\Fit{462.24}{example of pointwise dimension 1/3 with degenerating transition probabilities. Its coding}}
\Run{74.88}{577.643}{RomanRegular12}{11.955}{\Fit{344.765}{fails the uniform fixed-step minorization condition of Corollary}}
\Run{426.691}{577.643}{RomanRegular12}{11.955}{\Fit{14.968}{3.4}}
\Run{441.659}{577.643}{RomanRegular12}{11.955}{\Fit{95.461}{. The comparison}}
\Run{74.88}{591.591}{RomanRegular12}{11.955}{\Fit{310.859}{concerns the specified coding and its transition probabilities.}}
\Run{86.835}{605.539}{RomanRegular12}{12.074}{\Fit{351.525}{Two further examples describe the limitations of the conclusions.}}
\Run{448.116}{605.539}{RomanRegular12}{12.074}{\Fit{45.607}{Example}}
\Run{499.137}{605.539}{RomanRegular12}{12.074}{\Fit{15.267}{4.2}}
\Run{519.83}{605.539}{RomanRegular12}{12.074}{\Fit{17.316}{has}}
\Run{74.88}{619.487}{RomanRegular12}{12.074}{\Fit{157.916}{pointwise dimensions 0 and 1}}
\Run{232.785}{619.487}{MathItalic12}{11.955}{\char61\relax}
\Run{238.638}{619.487}{RomanRegular12}{12.074}{\Fit{298.517}{3 at every support point and satisfies pairwise coupling}}
\Run{74.458}{633.434}{RomanRegular12}{11.979}{\Fit{464.985}{with coefficient 1, but fails translation purity. No assertion about its spectrality is needed.}}
\Run{74.88}{647.382}{RomanRegular12}{11.835}{\Fit{57.924}{Proposition}}
\Run{135.815}{647.382}{RomanRegular12}{11.835}{\Fit{14.669}{4.4}}
\Run{153.495}{647.382}{RomanRegular12}{11.835}{\Fit{330.546}{constructs a singular spectral measure with pointwise dimensions 1}}
\Run{483.993}{647.382}{MathItalic12}{11.955}{\char61\relax}
\Run{489.846}{647.382}{RomanRegular12}{11.835}{\Fit{35.992}{4 and 1}}
\Run{525.824}{647.382}{MathItalic12}{11.955}{\char61\relax}
\Run{531.677}{647.382}{RomanRegular12}{11.835}{2}
\Run{74.88}{661.33}{RomanRegular12}{11.877}{\Fit{462.61}{everywhere on its support. Its conditional laws are exact translates, and its product-weight}}
\Run{74.88}{675.277}{RomanRegular12}{12.074}{\Fit{110.395}{conductance equals 1}}
\Run{185.263}{675.277}{MathItalic12}{11.955}{\char61\relax}
\Run{191.116}{675.277}{RomanRegular12}{12.074}{\Fit{346.038}{2. The proof includes completeness of its exponential orthonormal}}
\Run{74.88}{689.225}{RomanRegular12}{11.955}{\Fit{38.173}{system.}}
\Run{86.835}{703.173}{RomanRegular12}{11.973}{\Fit{37.184}{Section}}
\Run{127.916}{703.173}{RomanRegular12}{11.973}{2}
\Run{137.701}{703.173}{RomanRegular12}{11.973}{\Fit{399.47}{proves the coupling criterion, its overlap consequences, and the comparison of}}
\Run{74.88}{717.12}{RomanRegular12}{12.074}{\Fit{462.518}{graph weights. It also records the preservation of the joint dimension distribution under}}
\Rule{284.754}{107.667}{114.255}{0.398}
\Rule{304.588}{461.705}{6.083}{0.398}
\Rule{362.883}{450.614}{6.083}{0.398}
\EndPage

% Original PDF page 4
\BeginPage
\Run{74.88}{60.932}{RomanRegular9}{8.966}{4}
\Run{242.137}{60.932}{RomanRegular9}{8.966}{\Fit{127.726}{Y. DU, Z. WU, AND J. YANG}}
\Run{74.88}{84.842}{RomanRegular12}{12.074}{\Fit{216.083}{countable bi-Lipschitz mixtures. Section}}
\Run{295.938}{84.842}{RomanRegular12}{12.074}{3}
\Run{306.901}{84.842}{RomanRegular12}{12.074}{\Fit{232.545}{treats tail measurability and Markov series.}}
\Run{74.88}{98.79}{RomanRegular12}{12.074}{\Fit{37.815}{Section}}
\Run{117.45}{98.79}{RomanRegular12}{12.074}{4}
\Run{128.193}{98.79}{RomanRegular12}{12.074}{\Fit{408.985}{gives the oscillatory and spectral examples and states the remaining spectral}}
\Run{74.88}{112.738}{RomanRegular12}{12.074}{\Fit{108.468}{questions. Appendix}}
\Run{187.568}{112.738}{RomanRegular12}{12.074}{A}
\Run{200.75}{112.738}{RomanRegular12}{12.074}{\Fit{336.734}{supplies a separate information-concentration criterion for exact}}
\Run{74.88}{126.685}{RomanRegular12}{11.955}{\Fit{131.113}{dimensionality; Appendix}}
\Run{209.902}{126.685}{RomanRegular12}{11.955}{B}
\Run{222.084}{126.685}{RomanRegular12}{11.955}{\Fit{109.067}{treats periodic fibers.}}
\Run{202.062}{155.668}{RomanRegular12}{11.955}{\Fit{9.11}{2.}}
\Run{217.03}{155.668}{SmallCaps}{11.955}{\Fit{193.268}{Geometric coupling and purity}}
\Run{74.88}{176.59}{RomanRegular12}{12.05}{\Fit{18.511}{2.1.}}
\Run{99.246}{176.59}{RomanBold12}{12.05}{\Fit{296.216}{Local dimensions and common parts of measures.}}
\Run{401.317}{176.59}{RomanRegular12}{12.05}{\Fit{137.535}{Unless specified otherwise,}}
\Run{74.88}{190.537}{RomanRegular12}{12.074}{\Fit{233.192}{measures are Borel probability measures on}}
\Run{313.135}{190.537}{Blackboard}{11.955}{\char82\relax}
\Run{321.769}{186.199}{MathItalic8}{7.97}{d}
\Run{326.624}{190.537}{RomanRegular12}{12.074}{\Fit{210.84}{. We use the standard convention that}}
\Run{74.88}{204.485}{RomanRegular12}{12.074}{\Fit{462.262}{pointwise dimensions are considered only on the support of the measure. All assertions}}
\Run{74.88}{218.433}{RomanRegular12}{11.955}{\Fit{447.005}{about almost-everywhere dimensions are unaffected by the values assigned on null sets.}}
\Run{86.835}{232.38}{RomanRegular12}{11.895}{\Fit{139.199}{For finite positive measures}}
\Run{229.924}{232.38}{MathItalic12}{11.955}{\char23\relax}
\Run{235.818}{232.38}{MathItalic12}{11.955}{\char59\relax}
\Run{241.054}{232.38}{MathItalic12}{11.955}{\char26\relax}
\Run{247.093}{232.38}{RomanRegular12}{11.895}{\Fit{19.99}{, let}}
\Run{270.985}{232.38}{MathItalic12}{11.955}{\char18\relax}
\Run{280.086}{232.38}{RomanRegular12}{11.895}{=}
\Run{292.42}{232.38}{MathItalic12}{11.955}{\char23\relax}
\Run{301.606}{232.38}{RomanRegular12}{11.895}{+}
\Run{313.266}{232.38}{MathItalic12}{11.955}{\char26\relax}
\Run{323.202}{232.38}{RomanRegular12}{11.895}{\Fit{18.677}{and}}
\Run{345.77}{232.38}{MathItalic12}{11.955}{f}
\Run{356.138}{232.38}{RomanRegular12}{11.895}{=}
\Run{368.472}{232.38}{MathItalic12}{11.955}{d}
\Run{374.557}{232.38}{MathItalic12}{11.955}{\char23\relax}
\Run{381.097}{232.38}{MathItalic12}{11.955}{\char61\relax}
\Run{386.955}{232.38}{MathItalic12}{11.955}{d}
\Run{393.04}{232.38}{MathItalic12}{11.955}{\char18\relax}
\Run{398.809}{232.38}{RomanRegular12}{11.895}{,}
\Run{405.927}{232.38}{MathItalic12}{11.955}{g}
\Run{415.282}{232.38}{RomanRegular12}{11.895}{=}
\Run{427.616}{232.38}{MathItalic12}{11.955}{d}
\Run{433.701}{232.38}{MathItalic12}{11.955}{\char26\relax}
\Run{439.739}{232.38}{MathItalic12}{11.955}{\char61\relax}
\Run{445.597}{232.38}{MathItalic12}{11.955}{d}
\Run{451.682}{232.38}{MathItalic12}{11.955}{\char18\relax}
\Run{457.453}{232.38}{RomanRegular12}{11.895}{\Fit{79.985}{. Their greatest}}
\Run{74.88}{246.328}{RomanRegular12}{11.955}{\Fit{117.914}{common submeasure is}}
\Run{256.511}{262.121}{MathItalic12}{11.955}{\char23\relax}
\Run{265.705}{262.121}{MathSymbols10}{11.955}{\Glyph{Wedge}}
\Run{276.345}{262.121}{MathItalic12}{11.955}{\char26\relax}
\Run{285.694}{262.121}{RomanRegular12}{11.955}{\Fit{36.559}{= min(}}
\Run{322.253}{262.121}{MathItalic12}{11.955}{f}
\Run{328.649}{262.121}{MathItalic12}{11.955}{\char59\relax}
\Run{333.897}{262.121}{MathItalic12}{11.955}{g}
\Run{339.934}{262.121}{RomanRegular12}{11.955}{)}
\Run{346.474}{262.121}{MathItalic12}{11.955}{\char18\relax}
\Run{352.26}{262.121}{MathItalic12}{11.955}{\char58\relax}
\Run{523.554}{262.121}{RomanRegular12}{11.955}{\Fit{14.968}{(8)}}
\Run{74.88}{280.355}{RomanRegular12}{11.955}{\Fit{193.722}{For probability measures its mass is 1}}
\Run{271.256}{280.355}{MathSymbols10}{11.955}{\Glyph{Minus}}
\Run{283.223}{280.355}{MathItalic12}{11.955}{d}
\Run{289.276}{282.148}{RomanRegular8}{7.97}{\Fit{12.457}{TV}}
\Run{302.273}{280.355}{RomanRegular12}{11.955}{(}
\Run{306.828}{280.355}{MathItalic12}{11.955}{\char23\relax}
\Run{312.722}{280.355}{MathItalic12}{11.955}{\char59\relax}
\Run{317.958}{280.355}{MathItalic12}{11.955}{\char26\relax}
\Run{323.996}{280.355}{RomanRegular12}{11.955}{\Fit{41.628}{), where}}
\Run{369.521}{280.355}{MathItalic12}{11.955}{d}
\Run{375.6}{282.148}{RomanRegular8}{7.97}{\Fit{12.457}{TV}}
\Run{388.597}{280.355}{RomanRegular12}{11.955}{(}
\Run{393.152}{280.355}{MathItalic12}{11.955}{\char23\relax}
\Run{399.046}{280.355}{MathItalic12}{11.955}{\char59\relax}
\Run{404.282}{280.355}{MathItalic12}{11.955}{\char26\relax}
\Run{410.32}{280.355}{RomanRegular12}{11.955}{\Fit{37.934}{) = sup}}
\Run{448.242}{283.177}{MathItalic8}{7.97}{A}
\Run{457.075}{280.355}{MathSymbols10}{11.955}{\Glyph{VerticalBar}}
\Run{460.399}{280.355}{MathItalic12}{11.955}{\char23\relax}
\Run{466.938}{280.355}{RomanRegular12}{11.955}{(}
\Run{471.493}{280.355}{MathItalic12}{11.955}{A}
\Run{480.268}{280.355}{RomanRegular12}{11.955}{)}
\Run{487.477}{280.355}{MathSymbols10}{11.955}{\Glyph{Minus}}
\Run{499.432}{280.355}{MathItalic12}{11.955}{\char26\relax}
\Run{505.47}{280.355}{RomanRegular12}{11.955}{(}
\Run{510.025}{280.355}{MathItalic12}{11.955}{A}
\Run{518.8}{280.355}{RomanRegular12}{11.955}{)}
\Run{523.355}{280.355}{MathSymbols10}{11.955}{\Glyph{VerticalBar}}
\Run{526.678}{280.355}{RomanRegular12}{11.955}{.}
\Run{74.88}{302.331}{RomanBold12}{11.955}{\Fit{68.874}{Lemma 2.1.}}
\Run{148.739}{302.331}{RomanItalic12}{11.955}{\Fit{15.996}{Let}}
\Run{168.92}{302.331}{RomanRegular12}{11.955}{0}
\Run{178.089}{302.331}{MathSymbols10}{11.955}{\Glyph{NegationSlash}}
\Run{178.089}{302.331}{RomanRegular12}{11.955}{=}
\Run{190.523}{302.331}{MathItalic12}{11.955}{\char23\relax}
\Run{200.386}{302.331}{MathSymbols10}{11.955}{\Glyph{MuchLess}}
\Run{215.664}{302.331}{MathItalic12}{11.955}{\char22\relax}
\Run{226.89}{302.331}{RomanItalic12}{11.955}{\Fit{138.25}{be finite Borel measures on}}
\Run{369.325}{302.331}{Blackboard}{11.955}{\char82\relax}
\Run{377.907}{297.992}{MathItalic8}{7.97}{d}
\Run{382.762}{302.331}{RomanItalic12}{11.955}{\Fit{35.268}{. Then}}
\Run{260.8}{323.005}{MathItalic12}{11.955}{d}
\Run{266.883}{324.798}{MathItalic8}{7.97}{\char23\relax}
\Run{272.065}{323.005}{RomanRegular12}{11.955}{(}
\Run{276.62}{323.005}{MathItalic12}{11.955}{x}
\Run{283.267}{323.005}{RomanRegular12}{11.955}{\Fit{16.988}{) =}}
\Run{303.568}{323.005}{MathItalic12}{11.955}{d}
\Run{309.65}{324.798}{MathItalic8}{7.97}{\char22\relax}
\Run{315.243}{323.005}{RomanRegular12}{11.955}{(}
\Run{319.798}{323.005}{MathItalic12}{11.955}{x}
\Run{326.445}{323.005}{RomanRegular12}{11.955}{)}
\Run{342.955}{323.005}{RomanItalic12}{11.955}{\Fit{14.502}{for}}
\Run{361.641}{323.005}{MathItalic12}{11.955}{\char23\relax}
\Run{368.181}{323.005}{RomanItalic12}{11.955}{\Fit{68.3}{-almost every}}
\Run{440.665}{323.005}{MathItalic12}{11.955}{x}
\Run{447.312}{323.005}{MathItalic12}{11.955}{\char58\relax}
\Run{523.538}{323.005}{RomanRegular12}{11.955}{\Fit{14.968}{(9)}}
\Run{161.446}{323.005}{MathItalic12}{11.955}{d}
\Run{167.528}{325.496}{MathItalic8}{7.97}{\char23\relax}
\Run{172.71}{323.005}{RomanRegular12}{11.955}{(}
\Run{177.265}{323.005}{MathItalic12}{11.955}{x}
\Run{183.912}{323.005}{RomanRegular12}{11.955}{\Fit{16.988}{) =}}
\Run{204.224}{323.005}{MathItalic12}{11.955}{d}
\Run{210.296}{325.496}{MathItalic8}{7.97}{\char22\relax}
\Run{215.889}{323.005}{RomanRegular12}{11.955}{(}
\Run{220.444}{323.005}{MathItalic12}{11.955}{x}
\Run{227.091}{323.005}{RomanRegular12}{11.955}{)}
\Run{231.646}{323.005}{MathItalic12}{11.955}{\char59\relax}
\Run{74.246}{344.642}{RomanItalic12}{11.955}{\Fit{8.094}{If}}
\Run{86.524}{344.642}{MathItalic12}{11.955}{\char30\relax}
\Run{96.782}{344.642}{RomanRegular12}{11.955}{:}
\Run{103.345}{344.642}{Blackboard}{11.955}{\char82\relax}
\Run{111.978}{340.303}{MathItalic8}{7.97}{d}
\Run{120.154}{344.642}{MathSymbols10}{11.955}{\Glyph{Arrow}}
\Run{135.433}{344.642}{Blackboard}{11.955}{\char82\relax}
\Run{144.065}{340.303}{MathItalic8}{7.97}{d}
\Run{153.104}{344.642}{RomanItalic12}{11.955}{\Fit{197.572}{is a bi-Lipschitz homeomorphism, then}}
\Run{134.314}{365.316}{MathItalic12}{11.955}{d}
\Run{140.397}{367.807}{MathItalic8}{7.97}{\char30\relax}
\Run{145.431}{369.179}{RomanRegular6}{5.978}{\#}
\Run{151.906}{367.807}{MathItalic8}{7.97}{\char23\relax}
\Run{157.088}{365.316}{RomanRegular12}{11.955}{(}
\Run{161.643}{365.316}{MathItalic12}{11.955}{\char30\relax}
\Run{168.577}{365.316}{RomanRegular12}{11.955}{(}
\Run{173.132}{365.316}{MathItalic12}{11.955}{x}
\Run{179.779}{365.316}{RomanRegular12}{11.955}{\Fit{21.543}{)) =}}
\Run{204.634}{365.316}{MathItalic12}{11.955}{d}
\Run{210.707}{367.807}{MathItalic8}{7.97}{\char23\relax}
\Run{215.889}{365.316}{RomanRegular12}{11.955}{(}
\Run{220.444}{365.316}{MathItalic12}{11.955}{x}
\Run{227.091}{365.316}{RomanRegular12}{11.955}{)}
\Run{231.646}{365.316}{MathItalic12}{11.955}{\char59\relax}
\Run{260.8}{365.316}{MathItalic12}{11.955}{d}
\Run{266.883}{367.11}{MathItalic8}{7.97}{\char30\relax}
\Run{271.917}{368.482}{RomanRegular6}{5.978}{\#}
\Run{278.392}{367.11}{MathItalic8}{7.97}{\char23\relax}
\Run{283.574}{365.316}{RomanRegular12}{11.955}{(}
\Run{288.129}{365.316}{MathItalic12}{11.955}{\char30\relax}
\Run{295.063}{365.316}{RomanRegular12}{11.955}{(}
\Run{299.618}{365.316}{MathItalic12}{11.955}{x}
\Run{306.265}{365.316}{RomanRegular12}{11.955}{\Fit{21.543}{)) =}}
\Run{331.11}{365.316}{MathItalic12}{11.955}{d}
\Run{337.193}{367.11}{MathItalic8}{7.97}{\char23\relax}
\Run{342.375}{365.316}{RomanRegular12}{11.955}{(}
\Run{346.93}{365.316}{MathItalic12}{11.955}{x}
\Run{353.577}{365.316}{RomanRegular12}{11.955}{)}
\Run{370.087}{365.316}{RomanItalic12}{11.955}{\Fit{14.502}{for}}
\Run{388.773}{365.316}{MathItalic12}{11.955}{\char23\relax}
\Run{395.313}{365.316}{RomanItalic12}{11.955}{\Fit{68.3}{-almost every}}
\Run{467.797}{365.316}{MathItalic12}{11.955}{x}
\Run{474.444}{365.316}{MathItalic12}{11.955}{\char58\relax}
\Run{517.686}{365.316}{RomanRegular12}{11.955}{\Fit{20.826}{(10)}}
\Run{74.88}{389.239}{RomanItalic12}{11.955}{\Fit{30.797}{Proof.}}
\Run{110.656}{389.239}{RomanRegular12}{11.883}{\Fit{297.691}{By the differentiation theorem for finite Borel measures on}}
\Run{412.225}{389.239}{Blackboard}{11.955}{\char82\relax}
\Run{420.86}{384.901}{MathItalic8}{7.97}{d}
\Run{425.715}{389.239}{RomanRegular12}{11.883}{\Fit{20.93}{, for}}
\Run{450.546}{389.239}{MathItalic12}{11.955}{\char23\relax}
\Run{457.084}{389.239}{RomanRegular12}{11.883}{\Fit{67.906}{-almost every}}
\Run{528.88}{389.239}{MathItalic12}{11.955}{x}
\Run{535.533}{389.239}{RomanRegular12}{11.883}{,}
\Run{240.764}{408.254}{MathItalic12}{11.955}{\char23\relax}
\Run{247.303}{408.254}{RomanRegular12}{11.955}{(}
\Run{251.858}{408.254}{MathItalic12}{11.955}{B}
\Run{261.351}{408.254}{RomanRegular12}{11.955}{(}
\Run{265.906}{408.254}{MathItalic12}{11.955}{x}
\Run{272.553}{408.254}{MathItalic12}{11.955}{\char59\relax}
\Run{277.801}{408.254}{MathItalic12}{11.955}{r}
\Run{283.396}{408.254}{RomanRegular12}{11.955}{\Fit{9.11}{))}}
\Run{221.008}{416.341}{RomanRegular12}{11.955}{\Fit{16.259}{lim}}
\Run{222.903}{423.537}{MathItalic8}{7.97}{r}
\Run{226.968}{423.537}{MathSymbols8}{7.97}{\Glyph{DownArrow}}
\Run{231.192}{423.537}{RomanRegular8}{7.97}{0}
\Run{240.512}{424.542}{MathItalic12}{11.955}{\char22\relax}
\Run{247.554}{424.542}{RomanRegular12}{11.955}{(}
\Run{252.109}{424.542}{MathItalic12}{11.955}{B}
\Run{261.601}{424.542}{RomanRegular12}{11.955}{(}
\Run{266.156}{424.542}{MathItalic12}{11.955}{x}
\Run{272.803}{424.542}{MathItalic12}{11.955}{\char59\relax}
\Run{278.051}{424.542}{MathItalic12}{11.955}{r}
\Run{283.646}{424.542}{RomanRegular12}{11.955}{\Fit{9.11}{))}}
\Run{297.273}{416.341}{RomanRegular12}{11.955}{=}
\Run{311.147}{408.254}{MathItalic12}{11.955}{d}
\Run{317.232}{408.254}{MathItalic12}{11.955}{\char23\relax}
\Run{310.894}{424.542}{MathItalic12}{11.955}{d}
\Run{316.979}{424.542}{MathItalic12}{11.955}{\char22\relax}
\Run{325.215}{416.341}{RomanRegular12}{11.955}{(}
\Run{329.77}{416.341}{MathItalic12}{11.955}{x}
\Run{336.417}{416.341}{RomanRegular12}{11.955}{)}
\Run{344.296}{416.341}{MathSymbols10}{11.955}{\Glyph{In}}
\Run{355.593}{416.341}{RomanRegular12}{11.955}{\Fit{10.401}{(0}}
\Run{365.994}{416.341}{MathItalic12}{11.955}{\char59\relax}
\Run{371.243}{416.341}{MathSymbols10}{11.955}{\Glyph{Infinity}}
\Run{383.198}{416.341}{RomanRegular12}{11.955}{)}
\Run{387.753}{416.341}{MathItalic12}{11.955}{\char58\relax}
\Run{74.458}{444.22}{RomanRegular12}{12.021}{\Fit{293.441}{The logarithms of the two ball masses therefore differ by}}
\Run{371.775}{444.22}{MathItalic12}{11.955}{O}
\Run{380.721}{446.013}{MathItalic8}{7.97}{x}
\Run{385.986}{444.22}{RomanRegular12}{12.021}{\Fit{29.612}{(1) as}}
\Run{419.489}{444.22}{MathItalic12}{11.955}{r}
\Run{428.408}{444.22}{MathSymbols10}{11.955}{\Glyph{DownArrow}}
\Run{437.709}{444.22}{RomanRegular12}{12.021}{\Fit{79.543}{0, which proves}}
\Run{521.146}{444.22}{RomanRegular12}{11.955}{(}
\Run{525.701}{444.22}{RomanRegular12}{11.955}{9}
\Run{531.559}{444.22}{RomanRegular12}{11.955}{)}
\Run{536.104}{444.22}{RomanRegular12}{12.021}{.}
\Run{74.88}{458.168}{RomanRegular12}{11.955}{\Fit{7.795}{If}}
\Run{86.572}{458.168}{MathItalic12}{11.955}{L}
\Run{97.858}{458.168}{MathSymbols10}{11.955}{\Glyph{Geq}}
\Run{110.483}{458.168}{RomanRegular12}{11.955}{\Fit{156.123}{1 is a bi-Lipschitz constant for}}
\Run{270.515}{458.168}{MathItalic12}{11.955}{\char30\relax}
\Run{277.449}{458.168}{RomanRegular12}{11.955}{\Fit{76.86}{, the inclusions}}
\Run{203.331}{478.842}{MathItalic12}{11.955}{B}
\Run{212.823}{478.842}{RomanRegular12}{11.955}{(}
\Run{217.378}{478.842}{MathItalic12}{11.955}{x}
\Run{224.025}{478.842}{MathItalic12}{11.955}{\char59\relax}
\Run{229.274}{478.842}{MathItalic12}{11.955}{r}
\Run{234.869}{478.842}{MathItalic12}{11.955}{\char61\relax}
\Run{240.727}{478.842}{MathItalic12}{11.955}{L}
\Run{248.689}{478.842}{RomanRegular12}{11.955}{)}
\Run{256.568}{478.842}{MathSymbols10}{11.955}{\Glyph{Subset}}
\Run{269.192}{478.842}{MathItalic12}{11.955}{\char30\relax}
\Run{276.114}{473.906}{MathSymbols8}{7.97}{\Glyph{Minus}}
\Run{282.697}{473.906}{RomanRegular8}{7.97}{1}
\Run{287.433}{478.842}{RomanRegular12}{11.955}{(}
\Run{291.988}{478.842}{MathItalic12}{11.955}{B}
\Run{301.48}{478.842}{RomanRegular12}{11.955}{(}
\Run{306.035}{478.842}{MathItalic12}{11.955}{\char30\relax}
\Run{312.969}{478.842}{RomanRegular12}{11.955}{(}
\Run{317.524}{478.842}{MathItalic12}{11.955}{x}
\Run{324.171}{478.842}{RomanRegular12}{11.955}{)}
\Run{328.726}{478.842}{MathItalic12}{11.955}{\char59\relax}
\Run{333.975}{478.842}{MathItalic12}{11.955}{r}
\Run{339.57}{478.842}{RomanRegular12}{11.955}{\Fit{9.11}{))}}
\Run{352.003}{478.842}{MathSymbols10}{11.955}{\Glyph{Subset}}
\Run{364.628}{478.842}{MathItalic12}{11.955}{B}
\Run{374.12}{478.842}{RomanRegular12}{11.955}{(}
\Run{378.675}{478.842}{MathItalic12}{11.955}{x}
\Run{385.322}{478.842}{MathItalic12}{11.955}{\char59\relax}
\Run{390.57}{478.842}{MathItalic12}{11.955}{L}
\Run{398.533}{478.842}{MathItalic12}{11.955}{r}
\Run{404.128}{478.842}{RomanRegular12}{11.955}{)}
\Run{74.88}{499.517}{RomanRegular12}{12.074}{\Fit{462.298}{show that fixed multiplicative changes of radius leave the lower and upper logarithmic}}
\Run{74.88}{513.465}{RomanRegular12}{11.955}{\Fit{216.186}{scaling exponents unchanged. This gives (}}
\Run{291.066}{513.465}{RomanRegular12}{11.955}{\Fit{11.716}{10}}
\Run{302.782}{513.465}{RomanRegular12}{11.955}{\Fit{7.807}{).}}
\Run{527.851}{513.465}{AMSOperators}{11.955}{\Glyph{QEDSquare}}
\Run{86.835}{535.649}{RomanRegular12}{11.955}{\Fit{17.072}{For}}
\Run{107.816}{535.649}{MathItalic12}{11.955}{t}
\Run{115.36}{535.649}{MathSymbols10}{11.955}{\Glyph{In}}
\Run{126.658}{535.649}{Blackboard}{11.955}{\char82\relax}
\Run{139.199}{535.649}{RomanRegular12}{11.955}{\Fit{18.865}{and}}
\Run{161.961}{535.649}{MathItalic12}{11.955}{\char27\relax}
\Run{172.374}{535.649}{MathSymbols10}{11.955}{\Glyph{In}}
\Run{183.66}{535.649}{MathSymbols10}{11.955}{\Glyph{LeftBrace}}
\Run{189.638}{535.649}{MathSymbols10}{11.955}{\Glyph{Minus}}
\Run{198.939}{535.649}{MathItalic12}{11.955}{\char59\relax}
\Run{204.187}{535.649}{RomanRegular12}{11.955}{+}
\Run{213.297}{535.649}{MathSymbols10}{11.955}{\Glyph{RightBrace}}
\Run{223.172}{535.649}{RomanRegular12}{11.955}{\Fit{17.562}{put}}
\Run{182.534}{556.656}{MathItalic12}{11.955}{A}
\Run{191.309}{551.72}{MathSymbols8}{7.97}{\Glyph{Minus}}
\Run{318.707}{556.656}{MathItalic12}{11.955}{A}
\Run{327.478}{551.72}{RomanRegular8}{7.97}{+}
\Run{517.688}{556.656}{RomanRegular12}{11.955}{\Fit{20.826}{(11)}}
\Run{191.309}{559.611}{MathItalic8}{7.97}{t}
\Run{201.715}{556.656}{RomanRegular12}{11.955}{=}
\Run{214.148}{556.656}{MathSymbols10}{11.955}{\Glyph{LeftBrace}}
\Run{220.126}{556.656}{MathItalic12}{11.955}{x}
\Run{230.097}{556.656}{RomanRegular12}{11.955}{:}
\Run{236.66}{556.656}{MathItalic12}{11.955}{d}
\Run{242.746}{559.146}{MathItalic8}{7.97}{\char22\relax}
\Run{248.339}{556.656}{RomanRegular12}{11.955}{(}
\Run{252.894}{556.656}{MathItalic12}{11.955}{x}
\Run{259.541}{556.656}{RomanRegular12}{11.955}{)}
\Run{267.419}{556.656}{MathItalic12}{11.955}{\char60\relax}
\Run{279.841}{556.656}{MathItalic12}{11.955}{t}
\Run{284.073}{556.656}{MathSymbols10}{11.955}{\Glyph{RightBrace}}
\Run{290.051}{556.656}{MathItalic12}{11.955}{\char59\relax}
\Run{327.478}{559.611}{MathItalic8}{7.97}{t}
\Run{337.883}{556.656}{RomanRegular12}{11.955}{=}
\Run{350.316}{556.656}{MathSymbols10}{11.955}{\Glyph{LeftBrace}}
\Run{356.294}{556.656}{MathItalic12}{11.955}{x}
\Run{366.265}{556.656}{RomanRegular12}{11.955}{:}
\Run{372.832}{556.656}{MathItalic12}{11.955}{d}
\Run{378.914}{558.449}{MathItalic8}{7.97}{\char22\relax}
\Run{384.507}{556.656}{RomanRegular12}{11.955}{(}
\Run{389.062}{556.656}{MathItalic12}{11.955}{x}
\Run{395.709}{556.656}{RomanRegular12}{11.955}{)}
\Run{403.587}{556.656}{MathItalic12}{11.955}{\char60\relax}
\Run{416.009}{556.656}{MathItalic12}{11.955}{t}
\Run{420.241}{556.656}{MathSymbols10}{11.955}{\Glyph{RightBrace}}
\Run{426.219}{556.656}{MathItalic12}{11.955}{\char58\relax}
\Run{74.283}{577.33}{RomanRegular12}{11.883}{\Fit{29.872}{When}}
\Run{108.057}{577.33}{MathItalic12}{11.955}{\char23\relax}
\Run{117.92}{577.33}{MathSymbols10}{11.955}{\Glyph{MuchLess}}
\Run{133.199}{577.33}{MathItalic12}{11.955}{\char22\relax}
\Run{140.235}{577.33}{RomanRegular12}{11.883}{\Fit{81.749}{, membership in}}
\Run{225.893}{577.33}{MathItalic12}{11.955}{A}
\Run{234.669}{572.992}{MathItalic8}{7.97}{\char27\relax}
\Run{234.669}{580.286}{MathItalic8}{7.97}{t}
\Run{244.193}{577.33}{RomanRegular12}{11.883}{\Fit{71.426}{is determined,}}
\Run{319.525}{577.33}{MathItalic12}{11.955}{\char23\relax}
\Run{326.063}{577.33}{RomanRegular12}{11.883}{\Fit{211.076}{-almost everywhere, by the corresponding}}
\Run{74.88}{591.278}{RomanRegular12}{12.074}{\Fit{113.163}{dimension function of}}
\Run{192.183}{591.278}{MathItalic12}{11.955}{\char23\relax}
\Run{198.721}{591.278}{RomanRegular12}{12.074}{\Fit{72.166}{. Moreover, if}}
\Run{275.021}{591.278}{MathItalic12}{11.955}{\char13\relax}
\Run{285.47}{591.278}{MathSymbols10}{11.955}{\Glyph{Leq}}
\Run{298.501}{591.278}{MathItalic12}{11.955}{\char30\relax}
\Run{305.43}{593.071}{RomanRegular8}{7.97}{\#}
\Run{312.985}{591.278}{MathItalic12}{11.955}{\char23\relax}
\Run{323.666}{591.278}{RomanRegular12}{12.074}{\Fit{19.243}{and}}
\Run{347.046}{591.278}{MathItalic12}{11.955}{\char13\relax}
\Run{357.495}{591.278}{MathSymbols10}{11.955}{\Glyph{Leq}}
\Run{370.526}{591.278}{MathItalic12}{11.955}{\char26\relax}
\Run{380.707}{591.278}{RomanRegular12}{12.074}{\Fit{23.218}{with}}
\Run{408.066}{591.278}{MathItalic12}{11.955}{\char23\relax}
\Run{413.96}{591.278}{MathItalic12}{11.955}{\char59\relax}
\Run{419.196}{591.278}{MathItalic12}{11.955}{\char26\relax}
\Run{428.964}{591.278}{MathSymbols10}{11.955}{\Glyph{MuchLess}}
\Run{444.649}{591.278}{MathItalic12}{11.955}{\char22\relax}
\Run{451.694}{591.278}{RomanRegular12}{12.074}{\Fit{85.421}{, the dimensions}}
\Run{74.88}{605.226}{RomanRegular12}{12.045}{\Fit{181.071}{computed from the two sides agree}}
\Run{259.837}{605.226}{MathItalic12}{11.955}{\char13\relax}
\Run{266.559}{605.226}{RomanRegular12}{12.045}{\Fit{270.588}{-almost everywhere. This observation drives both of}}
\Run{74.88}{619.173}{RomanRegular12}{11.955}{\Fit{99.587}{our main theorems.}}
\Run{74.88}{641.149}{RomanBold12}{12.074}{\Fit{71.361}{Lemma 2.2.}}
\Run{151.765}{641.149}{RomanItalic12}{12.074}{\Fit{16.328}{Let}}
\Run{173.208}{641.149}{MathItalic12}{11.955}{\char23\relax}
\Run{179.102}{641.149}{MathItalic12}{11.955}{\char59\relax}
\Run{184.338}{641.149}{MathItalic12}{11.955}{\char26\relax}
\Run{195.492}{641.149}{MathSymbols10}{11.955}{\Glyph{MuchLess}}
\Run{212.553}{641.149}{MathItalic12}{11.955}{\char22\relax}
\Run{224.745}{641.149}{RomanItalic12}{12.074}{\Fit{144.783}{be probability measures and}}
\Run{374.665}{641.149}{MathItalic12}{11.955}{\char30\relax}
\Run{386.704}{641.149}{MathSymbols10}{11.955}{\Glyph{In}}
\Run{399.795}{641.149}{RomanRegular12}{11.955}{\Fit{28.609}{BiLip}}
\Run{428.394}{641.149}{RomanRegular12}{12.074}{(}
\Run{433.037}{641.149}{Blackboard}{11.955}{\char82\relax}
\Run{441.671}{636.811}{MathItalic8}{7.97}{d}
\Run{446.527}{641.149}{RomanRegular12}{12.074}{)}
\Run{451.173}{641.149}{RomanItalic12}{12.074}{\Fit{20.194}{. If}}
\Run{476.51}{641.149}{MathItalic12}{11.955}{A}
\Run{490.395}{641.149}{RomanRegular12}{12.074}{=}
\Run{504.792}{641.149}{MathItalic12}{11.955}{A}
\Run{513.567}{636.201}{MathSymbols8}{7.97}{\Glyph{Minus}}
\Run{513.567}{643.528}{MathItalic8}{7.97}{t}
\Run{525.802}{641.149}{RomanItalic12}{12.074}{\Fit{11.133}{or}}
\Run{74.88}{655.097}{MathItalic12}{11.955}{A}
\Run{86.979}{655.097}{RomanRegular12}{11.955}{=}
\Run{99.412}{655.097}{MathItalic12}{11.955}{A}
\Run{108.177}{650.15}{RomanRegular8}{7.97}{+}
\Run{108.177}{657.475}{MathItalic8}{7.97}{t}
\Run{115.261}{655.097}{RomanItalic12}{11.955}{\Fit{29.589}{, then}}
\Run{147.607}{675.771}{RomanRegular12}{11.955}{(}
\Run{152.162}{675.771}{MathItalic12}{11.955}{\char30\relax}
\Run{159.087}{677.565}{RomanRegular8}{7.97}{\#}
\Run{166.642}{675.771}{MathItalic12}{11.955}{\char23\relax}
\Run{175.836}{675.771}{MathSymbols10}{11.955}{\Glyph{Wedge}}
\Run{186.476}{675.771}{MathItalic12}{11.955}{\char26\relax}
\Run{192.513}{675.771}{RomanRegular12}{11.955}{\Fit{9.11}{)(}}
\Run{201.611}{675.771}{Blackboard}{11.955}{\char82\relax}
\Run{210.24}{670.835}{MathItalic8}{7.97}{d}
\Run{215.096}{675.771}{RomanRegular12}{11.955}{)}
\Run{222.974}{675.771}{MathSymbols10}{11.955}{\Glyph{Leq}}
\Run{235.587}{675.771}{RomanRegular12}{11.955}{\Fit{19.511}{min}}
\Run{255.158}{675.771}{MathSymbols10}{11.955}{\Glyph{LeftBrace}}
\Run{261.135}{675.771}{MathItalic12}{11.955}{\char23\relax}
\Run{267.675}{675.771}{RomanRegular12}{11.955}{(}
\Run{272.23}{675.771}{MathItalic12}{11.955}{A}
\Run{281.005}{675.771}{RomanRegular12}{11.955}{)}
\Run{285.56}{675.771}{MathItalic12}{11.955}{\char59\relax}
\Run{290.808}{675.771}{MathItalic12}{11.955}{\char26\relax}
\Run{296.846}{675.771}{RomanRegular12}{11.955}{(}
\Run{301.401}{675.771}{MathItalic12}{11.955}{A}
\Run{310.176}{675.771}{RomanRegular12}{11.955}{)}
\Run{314.731}{675.771}{MathSymbols10}{11.955}{\Glyph{RightBrace}}
\Run{323.362}{675.771}{RomanRegular12}{11.955}{\Fit{31.275}{+ min}}
\Run{354.697}{675.771}{MathSymbols10}{11.955}{\Glyph{LeftBrace}}
\Run{360.674}{675.771}{RomanRegular12}{11.955}{1}
\Run{369.187}{675.771}{MathSymbols10}{11.955}{\Glyph{Minus}}
\Run{381.154}{675.771}{MathItalic12}{11.955}{\char23\relax}
\Run{387.693}{675.771}{RomanRegular12}{11.955}{(}
\Run{392.248}{675.771}{MathItalic12}{11.955}{A}
\Run{401.023}{675.771}{RomanRegular12}{11.955}{)}
\Run{405.578}{675.771}{MathItalic12}{11.955}{\char59\relax}
\Run{410.815}{675.771}{RomanRegular12}{11.955}{1}
\Run{419.327}{675.771}{MathSymbols10}{11.955}{\Glyph{Minus}}
\Run{431.294}{675.771}{MathItalic12}{11.955}{\char26\relax}
\Run{437.331}{675.771}{RomanRegular12}{11.955}{(}
\Run{441.886}{675.771}{MathItalic12}{11.955}{A}
\Run{450.661}{675.771}{RomanRegular12}{11.955}{)}
\Run{455.216}{675.771}{MathSymbols10}{11.955}{\Glyph{RightBrace}}
\Run{461.194}{675.771}{MathItalic12}{11.955}{\char58\relax}
\Run{517.73}{675.771}{RomanRegular12}{11.955}{\Fit{20.826}{(12)}}
\Run{73.505}{696.446}{RomanItalic12}{11.955}{\Fit{95.642}{Consequently, with}}
\Run{173.331}{696.446}{MathItalic12}{11.955}{a}
\Run{182.799}{696.446}{RomanRegular12}{11.955}{=}
\Run{195.221}{696.446}{MathItalic12}{11.955}{\char23\relax}
\Run{201.772}{696.446}{RomanRegular12}{11.955}{(}
\Run{206.327}{696.446}{MathItalic12}{11.955}{A}
\Run{215.102}{696.446}{RomanRegular12}{11.955}{)}
\Run{223.842}{696.446}{RomanItalic12}{11.955}{\Fit{18.531}{and}}
\Run{246.557}{696.446}{MathItalic12}{11.955}{b}
\Run{254.841}{696.446}{RomanRegular12}{11.955}{=}
\Run{267.275}{696.446}{MathItalic12}{11.955}{\char26\relax}
\Run{273.312}{696.446}{RomanRegular12}{11.955}{(}
\Run{277.867}{696.446}{MathItalic12}{11.955}{A}
\Run{286.642}{696.446}{RomanRegular12}{11.955}{)}
\Run{291.197}{696.446}{RomanItalic12}{11.955}{,}
\Run{251.855}{717.12}{Script}{11.955}{\char67\relax}
\Run{261.838}{717.12}{RomanRegular12}{11.955}{(}
\Run{266.393}{717.12}{MathItalic12}{11.955}{\char23\relax}
\Run{272.286}{717.12}{MathItalic12}{11.955}{\char59\relax}
\Run{277.523}{717.12}{MathItalic12}{11.955}{\char26\relax}
\Run{283.56}{717.12}{RomanRegular12}{11.955}{)}
\Run{291.439}{717.12}{MathSymbols10}{11.955}{\Glyph{Leq}}
\Run{304.063}{717.12}{RomanRegular12}{11.955}{1}
\Run{312.575}{717.12}{MathSymbols10}{11.955}{\Glyph{Minus}}
\Run{324.531}{717.12}{MathSymbols10}{11.955}{\Glyph{VerticalBar}}
\Run{327.854}{717.12}{MathItalic12}{11.955}{a}
\Run{336.653}{717.12}{MathSymbols10}{11.955}{\Glyph{Minus}}
\Run{348.62}{717.12}{MathItalic12}{11.955}{b}
\Run{353.594}{717.12}{MathSymbols10}{11.955}{\Glyph{VerticalBar}}
\Run{356.905}{717.12}{MathItalic12}{11.955}{\char58\relax}
\Run{517.703}{717.12}{RomanRegular12}{11.955}{\Fit{20.814}{(13)}}
\Rule{161.446}{324.599}{6.083}{0.398}
\Rule{204.214}{324.599}{6.083}{0.398}
\Rule{260.8}{313.507}{6.083}{0.398}
\Rule{303.568}{313.507}{6.083}{0.398}
\Rule{134.314}{366.91}{6.083}{0.398}
\Rule{204.624}{366.91}{6.083}{0.398}
\Rule{260.8}{355.818}{6.083}{0.398}
\Rule{331.11}{355.818}{6.083}{0.398}
\Rule{240.512}{413.551}{52.245}{0.398}
\Rule{310.894}{413.551}{13.126}{0.398}
\Rule{236.663}{558.249}{6.083}{0.398}
\Rule{372.832}{547.158}{6.083}{0.398}
\EndPage

% Original PDF page 5
\BeginPage
\Run{225.652}{60.932}{RomanRegular9}{8.966}{\Fit{160.687}{POINTWISE-DIMENSION RIGIDITY}}
\Run{532.5}{60.932}{RomanRegular9}{8.966}{5}
\Run{74.88}{84.842}{RomanItalic12}{11.955}{\Fit{30.797}{Proof.}}
\Run{110.656}{84.842}{RomanRegular12}{12.074}{\Fit{16.584}{Set}}
\Run{131.595}{84.842}{MathItalic12}{11.955}{\char13\relax}
\Run{142.41}{84.842}{RomanRegular12}{12.074}{=}
\Run{155.79}{84.842}{MathItalic12}{11.955}{\char30\relax}
\Run{162.718}{86.635}{RomanRegular8}{7.97}{\#}
\Run{170.273}{84.842}{MathItalic12}{11.955}{\char23\relax}
\Run{179.777}{84.842}{MathSymbols10}{11.955}{\Glyph{Wedge}}
\Run{190.716}{84.842}{MathItalic12}{11.955}{\char26\relax}
\Run{196.75}{84.842}{RomanRegular12}{12.074}{\Fit{67.63}{. By Lemma}}
\Run{268.745}{84.842}{RomanRegular12}{12.074}{\Fit{15.255}{2.1}}
\Run{284}{84.842}{RomanRegular12}{12.074}{\Fit{43.387}{, the set}}
\Run{331.734}{84.842}{MathItalic12}{11.955}{A}
\Run{344.865}{84.842}{RomanRegular12}{12.074}{\Fit{31.913}{agrees}}
\Run{381.126}{84.842}{MathItalic12}{11.955}{\char23\relax}
\Run{387.664}{84.842}{RomanRegular12}{12.074}{\Fit{149.453}{-almost everywhere with the}}
\Run{74.88}{98.79}{RomanRegular12}{12.074}{\Fit{211.961}{corresponding dimension sublevel set for}}
\Run{290.999}{98.79}{MathItalic12}{11.955}{\char23\relax}
\Run{297.537}{98.79}{RomanRegular12}{12.074}{\Fit{94.238}{, and similarly for}}
\Run{395.926}{98.79}{MathItalic12}{11.955}{\char26\relax}
\Run{401.963}{98.79}{RomanRegular12}{12.074}{\Fit{36.51}{. Since}}
\Run{442.638}{98.79}{MathItalic12}{11.955}{\char13\relax}
\Run{453.526}{98.79}{RomanRegular12}{12.074}{\Fit{84.043}{is dominated by}}
\Run{74.88}{112.738}{RomanRegular12}{11.955}{\Fit{23.743}{both}}
\Run{102.52}{112.738}{MathItalic12}{11.955}{\char30\relax}
\Run{109.447}{114.531}{RomanRegular8}{7.97}{\#}
\Run{117.002}{112.738}{MathItalic12}{11.955}{\char23\relax}
\Run{127.439}{112.738}{RomanRegular12}{11.955}{\Fit{18.865}{and}}
\Run{150.214}{112.738}{MathItalic12}{11.955}{\char26\relax}
\Run{156.251}{112.738}{RomanRegular12}{11.955}{\Fit{45.035}{, Lemma}}
\Run{205.196}{112.738}{RomanRegular12}{11.955}{\Fit{14.968}{2.1}}
\Run{224.061}{112.738}{RomanRegular12}{11.955}{\Fit{45.92}{gives, for}}
\Run{273.878}{112.738}{MathItalic12}{11.955}{\char13\relax}
\Run{280.609}{112.738}{RomanRegular12}{11.955}{\Fit{68.683}{-almost every}}
\Run{353.189}{112.738}{MathItalic12}{11.955}{y}
\Run{359.322}{112.738}{RomanRegular12}{11.955}{,}
\Run{258.57}{132.277}{RomanBold12}{11.955}{1}
\Run{265.295}{134.07}{MathItalic8}{7.97}{A}
\Run{272.136}{132.277}{RomanRegular12}{11.955}{(}
\Run{276.691}{132.277}{MathItalic12}{11.955}{y}
\Run{282.824}{132.277}{RomanRegular12}{11.955}{\Fit{16.988}{) =}}
\Run{303.124}{132.277}{RomanBold12}{11.955}{1}
\Run{309.849}{134.07}{MathItalic8}{7.97}{A}
\Run{316.69}{132.277}{RomanRegular12}{11.955}{(}
\Run{321.245}{132.277}{MathItalic12}{11.955}{\char30\relax}
\Run{328.17}{127.341}{MathSymbols8}{7.97}{\Glyph{Minus}}
\Run{334.753}{127.341}{RomanRegular8}{7.97}{1}
\Run{339.489}{132.277}{MathItalic12}{11.955}{y}
\Run{345.622}{132.277}{RomanRegular12}{11.955}{)}
\Run{350.177}{132.277}{MathItalic12}{11.955}{\char58\relax}
\Run{74.88}{151.352}{RomanRegular12}{11.985}{\Fit{172.259}{Indeed, the relevant dimension at}}
\Run{251.04}{151.352}{MathItalic12}{11.955}{y}
\Run{261.088}{151.352}{RomanRegular12}{11.985}{\Fit{101.683}{agrees with that for}}
\Run{366.667}{151.352}{MathItalic12}{11.955}{\char26\relax}
\Run{376.616}{151.352}{RomanRegular12}{11.985}{\Fit{89.199}{and with that for}}
\Run{469.712}{151.352}{MathItalic12}{11.955}{\char30\relax}
\Run{476.64}{153.146}{RomanRegular8}{7.97}{\#}
\Run{484.195}{151.352}{MathItalic12}{11.955}{\char23\relax}
\Run{490.733}{151.352}{RomanRegular12}{11.985}{\Fit{46.39}{, and the}}
\Run{74.88}{165.3}{RomanRegular12}{12.074}{\Fit{158.111}{latter equals the dimension of}}
\Run{237.634}{165.3}{MathItalic12}{11.955}{\char23\relax}
\Run{248.836}{165.3}{RomanRegular12}{12.074}{\Fit{10.621}{at}}
\Run{264.113}{165.3}{MathItalic12}{11.955}{\char30\relax}
\Run{271.041}{160.962}{MathSymbols8}{7.97}{\Glyph{Minus}}
\Run{277.624}{160.962}{RomanRegular8}{7.97}{1}
\Run{282.36}{165.3}{MathItalic12}{11.955}{y}
\Run{288.497}{165.3}{RomanRegular12}{12.074}{\Fit{248.63}{. This is an almost-everywhere identity on the}}
\Run{74.88}{179.248}{RomanRegular12}{11.955}{\Fit{195.934}{common part, not an assumption that}}
\Run{274.711}{179.248}{MathItalic12}{11.955}{A}
\Run{287.384}{179.248}{RomanRegular12}{11.955}{\Fit{90.154}{is invariant under}}
\Run{381.447}{179.248}{MathItalic12}{11.955}{\char30\relax}
\Run{388.381}{179.248}{RomanRegular12}{11.955}{\Fit{77.123}{. Consequently}}
\Run{158.152}{198.323}{MathItalic12}{11.955}{\char13\relax}
\Run{164.871}{198.323}{RomanRegular12}{11.955}{(}
\Run{169.426}{198.323}{MathItalic12}{11.955}{A}
\Run{178.201}{198.323}{RomanRegular12}{11.955}{)}
\Run{186.079}{198.323}{MathSymbols10}{11.955}{\Glyph{Leq}}
\Run{198.704}{198.323}{RomanRegular12}{11.955}{\Fit{19.511}{min}}
\Run{218.275}{198.323}{MathSymbols10}{11.955}{\Glyph{LeftBrace}}
\Run{224.252}{198.323}{MathItalic12}{11.955}{\char23\relax}
\Run{230.792}{198.323}{RomanRegular12}{11.955}{(}
\Run{235.347}{198.323}{MathItalic12}{11.955}{A}
\Run{244.122}{198.323}{RomanRegular12}{11.955}{)}
\Run{248.677}{198.323}{MathItalic12}{11.955}{\char59\relax}
\Run{253.913}{198.323}{MathItalic12}{11.955}{\char26\relax}
\Run{259.951}{198.323}{RomanRegular12}{11.955}{(}
\Run{264.505}{198.323}{MathItalic12}{11.955}{A}
\Run{273.281}{198.323}{RomanRegular12}{11.955}{)}
\Run{277.836}{198.323}{MathSymbols10}{11.955}{\Glyph{RightBrace}}
\Run{283.813}{198.323}{MathItalic12}{11.955}{\char59\relax}
\Run{312.47}{198.323}{MathItalic12}{11.955}{\char13\relax}
\Run{319.201}{198.323}{RomanRegular12}{11.955}{(}
\Run{323.755}{198.323}{MathItalic12}{11.955}{A}
\Run{332.503}{193.387}{MathItalic8}{7.97}{c}
\Run{336.669}{198.323}{RomanRegular12}{11.955}{)}
\Run{344.547}{198.323}{MathSymbols10}{11.955}{\Glyph{Leq}}
\Run{357.172}{198.323}{RomanRegular12}{11.955}{\Fit{19.511}{min}}
\Run{376.731}{198.323}{MathSymbols10}{11.955}{\Glyph{LeftBrace}}
\Run{382.708}{198.323}{MathItalic12}{11.955}{\char23\relax}
\Run{389.248}{198.323}{RomanRegular12}{11.955}{(}
\Run{393.803}{198.323}{MathItalic12}{11.955}{A}
\Run{402.572}{193.387}{MathItalic8}{7.97}{c}
\Run{406.738}{198.323}{RomanRegular12}{11.955}{)}
\Run{411.293}{198.323}{MathItalic12}{11.955}{\char59\relax}
\Run{416.541}{198.323}{MathItalic12}{11.955}{\char26\relax}
\Run{422.579}{198.323}{RomanRegular12}{11.955}{(}
\Run{427.134}{198.323}{MathItalic12}{11.955}{A}
\Run{435.9}{193.387}{MathItalic8}{7.97}{c}
\Run{440.066}{198.323}{RomanRegular12}{11.955}{)}
\Run{444.621}{198.323}{MathSymbols10}{11.955}{\Glyph{RightBrace}}
\Run{450.598}{198.323}{MathItalic12}{11.955}{\char58\relax}
\Run{74.446}{217.399}{RomanRegular12}{12.074}{\Fit{67.727}{Adding gives}}
\Run{146.792}{217.399}{RomanRegular12}{11.955}{(}
\Run{151.347}{217.399}{RomanRegular12}{11.955}{\Fit{11.716}{12}}
\Run{163.063}{217.399}{RomanRegular12}{11.955}{)}
\Run{167.602}{217.399}{RomanRegular12}{12.074}{\Fit{156.319}{; the right-hand side equals 1}}
\Run{327.054}{217.399}{MathSymbols10}{11.955}{\Glyph{Minus}}
\Run{339.499}{217.399}{MathSymbols10}{11.955}{\Glyph{VerticalBar}}
\Run{342.823}{217.399}{MathItalic12}{11.955}{a}
\Run{352.124}{217.399}{MathSymbols10}{11.955}{\Glyph{Minus}}
\Run{364.569}{217.399}{MathItalic12}{11.955}{b}
\Run{369.543}{217.399}{MathSymbols10}{11.955}{\Glyph{VerticalBar}}
\Run{372.864}{217.399}{RomanRegular12}{12.074}{\Fit{152.721}{. Taking the supremum over}}
\Run{530.192}{217.399}{MathItalic12}{11.955}{\char30\relax}
\Run{74.88}{231.346}{RomanRegular12}{11.955}{\Fit{40.719}{proves (}}
\Run{115.599}{231.346}{RomanRegular12}{11.955}{\Fit{11.716}{13}}
\Run{127.316}{231.346}{RomanRegular12}{11.955}{\Fit{7.807}{).}}
\Run{527.822}{231.346}{AMSOperators}{11.955}{\Glyph{QEDSquare}}
\Run{74.88}{252.76}{RomanRegular12}{12.021}{\Fit{18.42}{2.2.}}
\Run{99.15}{252.76}{RomanBold12}{12.021}{\Fit{281.995}{Conditional laws and reversible overlap graphs.}}
\Run{387.007}{252.76}{RomanRegular12}{12.021}{\Fit{34.326}{Let (Ω}}
\Run{421.192}{252.76}{MathItalic12}{11.955}{\char59\relax}
\Run{426.44}{252.76}{MathSymbols10}{11.955}{\Glyph{CalligraphicF}}
\Run{436.22}{252.76}{MathItalic12}{11.955}{\char59\relax}
\Run{441.468}{252.76}{Blackboard}{11.955}{\char80\relax}
\Run{448.766}{252.76}{RomanRegular12}{12.021}{\Fit{88.378}{) carry a random}}
\Run{74.575}{266.708}{RomanRegular12}{11.967}{\Fit{31.289}{vector}}
\Run{109.743}{266.708}{MathItalic12}{11.955}{X}
\Run{124.288}{266.708}{RomanRegular12}{11.967}{\Fit{43.963}{with law}}
\Run{172.143}{266.708}{MathItalic12}{11.955}{\char22\relax}
\Run{179.186}{266.708}{RomanRegular12}{11.967}{\Fit{34.021}{. Let (}}
\Run{213.197}{266.708}{MathSymbols10}{11.955}{\Glyph{CalligraphicF}}
\Run{221.79}{268.501}{MathItalic8}{7.97}{n}
\Run{227.426}{266.708}{RomanRegular12}{11.967}{\Fit{309.708}{) be increasing sigma-fields, each generated modulo null sets}}
\Run{74.88}{280.655}{RomanRegular12}{11.955}{\Fit{239.893}{by an at most countable partition, and assume}}
\Run{273.137}{289.502}{LargeSymbols}{9.963}{\Glyph{LeftParenBigg}}
\Run{280.47}{294.085}{LargeSymbols}{9.963}{\Glyph{UnionDisplay}}
\Run{307.762}{289.502}{LargeSymbols}{9.963}{\Glyph{RightParenBigg}}
\Run{186.715}{304.048}{MathItalic12}{11.955}{\char27\relax}
\Run{193.804}{304.048}{RomanRegular12}{11.955}{(}
\Run{198.359}{304.048}{MathItalic12}{11.955}{X}
\Run{209.023}{304.048}{RomanRegular12}{11.955}{)}
\Run{216.89}{304.048}{MathSymbols10}{11.955}{\Glyph{Subset}}
\Run{229.515}{304.048}{MathSymbols10}{11.955}{\Glyph{CalligraphicF}}
\Run{238.089}{305.841}{MathSymbols8}{7.97}{\Glyph{Infinity}}
\Run{250.377}{304.048}{RomanRegular12}{11.955}{\Fit{12.362}{:=}}
\Run{266.062}{304.048}{MathItalic12}{11.955}{\char27\relax}
\Run{293.532}{304.048}{MathSymbols10}{11.955}{\Glyph{CalligraphicF}}
\Run{302.125}{305.841}{MathItalic8}{7.97}{n}
\Run{326.801}{304.048}{RomanRegular12}{11.955}{\Fit{38.053}{modulo}}
\Run{368.764}{304.048}{Blackboard}{11.955}{\char80\relax}
\Run{376.068}{304.048}{RomanRegular12}{11.955}{\Fit{45.968}{-null sets}}
\Run{422.036}{304.048}{MathItalic12}{11.955}{\char58\relax}
\Run{517.678}{304.048}{RomanRegular12}{11.955}{\Fit{20.826}{(14)}}
\Run{283.436}{315.007}{MathItalic8}{7.97}{n}
\Run{74.88}{330.363}{RomanRegular12}{11.925}{\Fit{331.787}{Index the positive-probability atoms by an at most countable set}}
\Run{410.517}{330.363}{MathItalic12}{11.955}{I}
\Run{415.68}{332.156}{MathItalic8}{7.97}{n}
\Run{421.316}{330.363}{RomanRegular12}{11.925}{\Fit{71.42}{. For an atom}}
\Run{496.617}{330.363}{MathItalic12}{11.955}{C}
\Run{504.993}{332.156}{MathItalic8}{7.97}{n}
\Run{510.134}{332.156}{MathItalic8}{7.97}{\char59\relax}
\Run{512.485}{332.156}{MathItalic8}{7.97}{i}
\Run{519.766}{330.363}{RomanRegular12}{11.925}{\Fit{17.474}{put}}
\Run{143.165}{349.438}{MathItalic12}{11.955}{p}
\Run{149.04}{351.231}{MathItalic8}{7.97}{n}
\Run{154.181}{351.231}{MathItalic8}{7.97}{\char59\relax}
\Run{156.532}{351.231}{MathItalic8}{7.97}{i}
\Run{163.233}{349.438}{RomanRegular12}{11.955}{=}
\Run{175.666}{349.438}{Blackboard}{11.955}{\char80\relax}
\Run{182.971}{349.438}{RomanRegular12}{11.955}{(}
\Run{187.526}{349.438}{MathItalic12}{11.955}{C}
\Run{195.892}{351.231}{MathItalic8}{7.97}{n}
\Run{201.033}{351.231}{MathItalic8}{7.97}{\char59\relax}
\Run{203.384}{351.231}{MathItalic8}{7.97}{i}
\Run{206.764}{349.438}{RomanRegular12}{11.955}{)}
\Run{211.319}{349.438}{MathItalic12}{11.955}{\char59\relax}
\Run{239.976}{349.438}{MathItalic12}{11.955}{\char23\relax}
\Run{245.756}{351.231}{MathItalic8}{7.97}{n}
\Run{250.897}{351.231}{MathItalic8}{7.97}{\char59\relax}
\Run{253.248}{351.231}{MathItalic8}{7.97}{i}
\Run{259.948}{349.438}{RomanRegular12}{11.955}{\Fit{38.388}{= Law(}}
\Run{298.336}{349.438}{MathItalic12}{11.955}{X}
\Run{312.324}{349.438}{MathSymbols10}{11.955}{\Glyph{VerticalBar}}
\Run{318.959}{349.438}{MathItalic12}{11.955}{C}
\Run{327.318}{351.231}{MathItalic8}{7.97}{n}
\Run{332.459}{351.231}{MathItalic8}{7.97}{\char59\relax}
\Run{334.81}{351.231}{MathItalic8}{7.97}{i}
\Run{338.19}{349.438}{RomanRegular12}{11.955}{)}
\Run{342.745}{349.438}{MathItalic12}{11.955}{\char59\relax}
\Run{371.402}{349.438}{MathItalic12}{11.955}{c}
\Run{376.436}{351.231}{MathItalic8}{7.97}{n}
\Run{381.577}{351.231}{MathItalic8}{7.97}{\char59\relax}
\Run{383.928}{351.231}{MathItalic8}{7.97}{i}
\Run{386.813}{351.231}{MathItalic8}{7.97}{j}
\Run{394.513}{349.438}{RomanRegular12}{11.955}{=}
\Run{406.946}{349.438}{Script}{11.955}{\char67\relax}
\Run{416.929}{349.438}{RomanRegular12}{11.955}{(}
\Run{421.484}{349.438}{MathItalic12}{11.955}{\char23\relax}
\Run{427.258}{351.231}{MathItalic8}{7.97}{n}
\Run{432.399}{351.231}{MathItalic8}{7.97}{\char59\relax}
\Run{434.75}{351.231}{MathItalic8}{7.97}{i}
\Run{438.13}{349.438}{MathItalic12}{11.955}{\char59\relax}
\Run{443.378}{349.438}{MathItalic12}{11.955}{\char23\relax}
\Run{449.158}{351.231}{MathItalic8}{7.97}{n}
\Run{454.299}{351.231}{MathItalic8}{7.97}{\char59\relax}
\Run{456.65}{351.231}{MathItalic8}{7.97}{j}
\Run{461.031}{349.438}{RomanRegular12}{11.955}{)}
\Run{465.586}{349.438}{MathItalic12}{11.955}{\char58\relax}
\Run{517.687}{349.438}{RomanRegular12}{11.955}{\Fit{20.826}{(15)}}
\Run{74.88}{368.514}{RomanRegular12}{11.835}{\Fit{66.571}{In particular,}}
\Run{145.24}{368.514}{MathItalic12}{11.955}{p}
\Run{151.115}{370.307}{MathItalic8}{7.97}{n}
\Run{156.256}{370.307}{MathItalic8}{7.97}{\char59\relax}
\Run{158.607}{370.307}{MathItalic8}{7.97}{i}
\Run{161.987}{368.514}{MathItalic12}{11.955}{\char23\relax}
\Run{167.771}{370.307}{MathItalic8}{7.97}{n}
\Run{172.912}{370.307}{MathItalic8}{7.97}{\char59\relax}
\Run{175.263}{370.307}{MathItalic8}{7.97}{i}
\Run{181.964}{368.514}{MathSymbols10}{11.955}{\Glyph{Leq}}
\Run{194.589}{368.514}{MathItalic12}{11.955}{\char22\relax}
\Run{201.626}{368.514}{RomanRegular12}{11.835}{\Fit{335.526}{. The common-part construction commutes with pushforward by a}}
\Run{74.88}{382.461}{RomanRegular12}{11.955}{\Fit{140.39}{Borel bijection, so applying}}
\Run{219.167}{382.461}{MathItalic12}{11.955}{\char30\relax}
\Run{226.084}{378.123}{MathSymbols8}{7.97}{\Glyph{Minus}}
\Run{232.667}{378.123}{RomanRegular8}{7.97}{1}
\Run{241.305}{382.461}{RomanRegular12}{11.955}{\Fit{55.09}{shows that}}
\Run{300.292}{382.461}{Script}{11.955}{\char67\relax}
\Run{310.275}{382.461}{RomanRegular12}{11.955}{(}
\Run{314.829}{382.461}{MathItalic12}{11.955}{\char23\relax}
\Run{320.723}{382.461}{MathItalic12}{11.955}{\char59\relax}
\Run{325.972}{382.461}{MathItalic12}{11.955}{\char26\relax}
\Run{332.009}{382.461}{RomanRegular12}{11.955}{\Fit{16.976}{) =}}
\Run{352.309}{382.461}{Script}{11.955}{\char67\relax}
\Run{362.292}{382.461}{RomanRegular12}{11.955}{(}
\Run{366.847}{382.461}{MathItalic12}{11.955}{\char26\relax}
\Run{372.884}{382.461}{MathItalic12}{11.955}{\char59\relax}
\Run{378.132}{382.461}{MathItalic12}{11.955}{\char23\relax}
\Run{384.672}{382.461}{RomanRegular12}{11.955}{\Fit{7.807}{).}}
\Run{86.835}{396.409}{RomanRegular12}{11.895}{\Fit{450.311}{The following definition allows the use of verified lower bounds instead of computing the}}
\Run{74.88}{410.357}{RomanRegular12}{11.955}{\Fit{148.352}{optimal coupling coefficients.}}
\Run{74.88}{431.419}{RomanBold12}{12.074}{\Fit{86.836}{Definition 2.3.}}
\Run{167.362}{431.419}{RomanRegular12}{12.074}{\Fit{129.784}{Choose a Markov kernel}}
\Run{302.284}{431.419}{MathItalic12}{11.955}{K}
\Run{312.243}{433.212}{MathItalic8}{7.97}{n}
\Run{323.077}{431.419}{RomanRegular12}{12.074}{\Fit{12.609}{on}}
\Run{340.879}{431.419}{MathItalic12}{11.955}{I}
\Run{346.042}{433.212}{MathItalic8}{7.97}{n}
\Run{356.876}{431.419}{RomanRegular12}{12.074}{\Fit{135.454}{reversible with respect to}}
\Run{497.533}{431.419}{MathItalic12}{11.955}{p}
\Run{503.408}{433.212}{MathItalic8}{7.97}{n}
\Run{509.044}{431.419}{RomanRegular12}{12.074}{\Fit{28.084}{, and}}
\Run{74.88}{445.366}{RomanRegular12}{11.955}{\Fit{94.757}{symmetric weights}}
\Run{173.534}{445.366}{MathItalic12}{11.955}{b}
\Run{178.513}{447.16}{MathItalic8}{7.97}{n}
\Run{183.654}{447.16}{MathItalic8}{7.97}{\char59\relax}
\Run{186.005}{447.16}{MathItalic8}{7.97}{i}
\Run{188.89}{447.16}{MathItalic8}{7.97}{j}
\Run{196.589}{445.366}{MathSymbols10}{11.955}{\Glyph{In}}
\Run{207.887}{445.366}{RomanRegular12}{11.955}{\Fit{9.182}{[0}}
\Run{217.068}{445.366}{MathItalic12}{11.955}{\char59\relax}
\Run{222.305}{445.366}{MathItalic12}{11.955}{c}
\Run{227.336}{447.16}{MathItalic8}{7.97}{n}
\Run{232.477}{447.16}{MathItalic8}{7.97}{\char59\relax}
\Run{234.828}{447.16}{MathItalic8}{7.97}{i}
\Run{237.713}{447.16}{MathItalic8}{7.97}{j}
\Run{242.092}{445.366}{RomanRegular12}{11.955}{\Fit{27.963}{]. Set}}
\Run{168.677}{464.442}{MathItalic12}{11.955}{q}
\Run{173.867}{466.235}{MathItalic8}{7.97}{n}
\Run{179.008}{466.235}{MathItalic8}{7.97}{\char59\relax}
\Run{181.359}{466.235}{MathItalic8}{7.97}{i}
\Run{184.244}{466.235}{MathItalic8}{7.97}{j}
\Run{191.944}{464.442}{RomanRegular12}{11.955}{=}
\Run{204.377}{464.442}{MathItalic12}{11.955}{p}
\Run{210.244}{466.235}{MathItalic8}{7.97}{n}
\Run{215.385}{466.235}{MathItalic8}{7.97}{\char59\relax}
\Run{217.736}{466.235}{MathItalic8}{7.97}{i}
\Run{221.116}{464.442}{MathItalic12}{11.955}{K}
\Run{231.075}{466.235}{MathItalic8}{7.97}{n}
\Run{236.712}{464.442}{RomanRegular12}{11.955}{(}
\Run{241.267}{464.442}{MathItalic12}{11.955}{i}
\Run{245.26}{464.442}{MathItalic12}{11.955}{\char59\relax}
\Run{250.508}{464.442}{MathItalic12}{11.955}{j}
\Run{256.02}{464.442}{RomanRegular12}{11.955}{\Fit{16.988}{) =}}
\Run{276.32}{464.442}{MathItalic12}{11.955}{p}
\Run{282.191}{466.235}{MathItalic8}{7.97}{n}
\Run{287.332}{466.235}{MathItalic8}{7.97}{\char59\relax}
\Run{289.683}{466.235}{MathItalic8}{7.97}{j}
\Run{294.064}{464.442}{MathItalic12}{11.955}{K}
\Run{304.023}{466.235}{MathItalic8}{7.97}{n}
\Run{309.659}{464.442}{RomanRegular12}{11.955}{(}
\Run{314.214}{464.442}{MathItalic12}{11.955}{j}
\Run{319.08}{464.442}{MathItalic12}{11.955}{\char59\relax}
\Run{324.316}{464.442}{MathItalic12}{11.955}{i}
\Run{328.321}{464.442}{RomanRegular12}{11.955}{)}
\Run{332.876}{464.442}{MathItalic12}{11.955}{\char59\relax}
\Run{361.521}{464.442}{MathItalic12}{11.955}{w}
\Run{369.89}{466.235}{MathItalic8}{7.97}{n}
\Run{375.031}{466.235}{MathItalic8}{7.97}{\char59\relax}
\Run{377.382}{466.235}{MathItalic8}{7.97}{i}
\Run{380.267}{466.235}{MathItalic8}{7.97}{j}
\Run{387.967}{464.442}{RomanRegular12}{11.955}{=}
\Run{400.4}{464.442}{MathItalic12}{11.955}{q}
\Run{405.583}{466.235}{MathItalic8}{7.97}{n}
\Run{410.724}{466.235}{MathItalic8}{7.97}{\char59\relax}
\Run{413.075}{466.235}{MathItalic8}{7.97}{i}
\Run{415.96}{466.235}{MathItalic8}{7.97}{j}
\Run{420.339}{464.442}{MathItalic12}{11.955}{b}
\Run{425.316}{466.235}{MathItalic8}{7.97}{n}
\Run{430.457}{466.235}{MathItalic8}{7.97}{\char59\relax}
\Run{432.808}{466.235}{MathItalic8}{7.97}{i}
\Run{435.693}{466.235}{MathItalic8}{7.97}{j}
\Run{440.072}{464.442}{MathItalic12}{11.955}{\char58\relax}
\Run{517.685}{464.442}{RomanRegular12}{11.955}{\Fit{20.814}{(16)}}
\Run{74.88}{483.517}{RomanRegular12}{11.955}{\Fit{17.072}{For}}
\Run{95.861}{483.517}{MathItalic12}{11.955}{p}
\Run{101.726}{485.311}{MathItalic8}{7.97}{n}
\Run{107.362}{483.517}{RomanRegular12}{11.955}{(}
\Run{111.917}{483.517}{MathItalic12}{11.955}{S}
\Run{119.807}{483.517}{RomanRegular12}{11.955}{\Fit{16.988}{) =}}
\Run{140.109}{475.547}{LargeSymbols}{9.963}{\Glyph{SumText}}
\Run{150.625}{486.008}{MathItalic8}{7.97}{i}
\Run{153.51}{486.008}{MathSymbols8}{7.97}{\Glyph{In}}
\Run{159.153}{486.008}{MathItalic8}{7.97}{S}
\Run{167.24}{483.517}{MathItalic12}{11.955}{p}
\Run{173.115}{485.311}{MathItalic8}{7.97}{n}
\Run{178.256}{485.311}{MathItalic8}{7.97}{\char59\relax}
\Run{180.607}{485.311}{MathItalic8}{7.97}{i}
\Run{183.987}{483.517}{RomanRegular12}{11.955}{\Fit{109.976}{, their conductance is}}
\Run{306.3}{492.984}{LargeSymbols}{9.963}{\Glyph{SumText}}
\Run{316.816}{503.445}{MathItalic8}{7.97}{i}
\Run{319.701}{503.445}{MathSymbols8}{7.97}{\Glyph{In}}
\Run{325.344}{503.445}{MathItalic8}{7.97}{S}
\Run{330.469}{503.445}{MathItalic8}{7.97}{\char59\relax}
\Run{336.725}{503.445}{MathItalic8}{7.97}{j}
\Run{341.547}{503.445}{MathItalic8}{7.97}{\char61\relax}
\Run{340.607}{503.445}{MathSymbols8}{7.97}{\Glyph{In}}
\Run{346.249}{503.445}{MathItalic8}{7.97}{S}
\Run{354.34}{500.954}{MathItalic12}{11.955}{w}
\Run{362.708}{502.748}{MathItalic8}{7.97}{n}
\Run{367.849}{502.748}{MathItalic8}{7.97}{\char59\relax}
\Run{370.2}{502.748}{MathItalic8}{7.97}{i}
\Run{373.085}{502.748}{MathItalic8}{7.97}{j}
\Run{208.544}{509.378}{RomanRegular12}{11.955}{Φ}
\Run{216.998}{511.172}{MathItalic8}{7.97}{n}
\Run{225.955}{509.378}{RomanRegular12}{11.955}{=}
\Run{252.89}{509.378}{RomanRegular12}{11.955}{\Fit{13.33}{inf}}
\Run{517.677}{509.378}{RomanRegular12}{11.955}{\Fit{20.826}{(17)}}
\Run{249.497}{516.485}{MathItalic8}{7.97}{S}
\Run{255.092}{516.485}{MathSymbols8}{7.97}{\Glyph{Subset}}
\Run{261.675}{516.485}{MathItalic8}{7.97}{I}
\Run{265.351}{517.481}{MathItalic6}{5.978}{n}
\Run{284.754}{517.579}{RomanRegular12}{11.955}{\Fit{19.511}{min}}
\Run{304.325}{517.579}{MathSymbols10}{11.955}{\Glyph{LeftBrace}}
\Run{310.302}{517.579}{MathItalic12}{11.955}{p}
\Run{316.175}{519.372}{MathItalic8}{7.97}{n}
\Run{321.811}{517.579}{RomanRegular12}{11.955}{(}
\Run{326.366}{517.579}{MathItalic12}{11.955}{S}
\Run{334.256}{517.579}{RomanRegular12}{11.955}{)}
\Run{338.811}{517.579}{MathItalic12}{11.955}{\char59\relax}
\Run{344.06}{517.579}{RomanRegular12}{11.955}{1}
\Run{352.572}{517.579}{MathSymbols10}{11.955}{\Glyph{Minus}}
\Run{364.527}{517.579}{MathItalic12}{11.955}{p}
\Run{370.395}{519.372}{MathItalic8}{7.97}{n}
\Run{376.032}{517.579}{RomanRegular12}{11.955}{(}
\Run{380.587}{517.579}{MathItalic12}{11.955}{S}
\Run{388.477}{517.579}{RomanRegular12}{11.955}{)}
\Run{393.032}{517.579}{MathSymbols10}{11.955}{\Glyph{RightBrace}}
\Run{400.205}{509.378}{MathItalic12}{11.955}{\char58\relax}
\Run{238.381}{524.654}{RomanRegular8}{7.97}{0}
\Run{242.613}{524.654}{MathItalic8}{7.97}{\char60\relax}
\Run{249.196}{524.654}{MathItalic8}{7.97}{p}
\Run{253.464}{525.651}{MathItalic6}{5.978}{n}
\Run{258.563}{524.654}{RomanRegular8}{7.97}{(}
\Run{261.855}{524.654}{MathItalic8}{7.97}{S}
\Run{267.45}{524.654}{RomanRegular8}{7.97}{)}
\Run{270.741}{524.654}{MathItalic8}{7.97}{\char60\relax}
\Run{277.325}{524.654}{RomanRegular8}{7.97}{1}
\Run{74.88}{542.733}{RomanRegular12}{11.835}{\Fit{7.639}{If}}
\Run{86.406}{542.733}{MathItalic12}{11.955}{I}
\Run{91.569}{544.527}{MathItalic8}{7.97}{n}
\Run{101.088}{542.733}{RomanRegular12}{11.835}{\Fit{99.224}{is a singleton, set Φ}}
\Run{200.304}{544.527}{MathItalic8}{7.97}{n}
\Run{209.261}{542.733}{RomanRegular12}{11.835}{\Fit{80.267}{= 1. The choice}}
\Run{293.412}{542.733}{MathItalic12}{11.955}{K}
\Run{303.371}{544.527}{MathItalic8}{7.97}{n}
\Run{309.007}{542.733}{RomanRegular12}{11.835}{(}
\Run{313.469}{542.733}{MathItalic12}{11.955}{i}
\Run{317.462}{542.733}{MathItalic12}{11.955}{\char59\relax}
\Run{322.71}{542.733}{MathItalic12}{11.955}{j}
\Run{328.222}{542.733}{RomanRegular12}{11.835}{\Fit{16.707}{) =}}
\Run{348.247}{542.733}{MathItalic12}{11.955}{p}
\Run{354.122}{544.527}{MathItalic8}{7.97}{n}
\Run{359.263}{544.527}{MathItalic8}{7.97}{\char59\relax}
\Run{361.614}{544.527}{MathItalic8}{7.97}{j}
\Run{369.878}{542.733}{RomanRegular12}{11.835}{\Fit{18.488}{and}}
\Run{392.243}{542.733}{MathItalic12}{11.955}{b}
\Run{397.22}{544.527}{MathItalic8}{7.97}{n}
\Run{402.361}{544.527}{MathItalic8}{7.97}{\char59\relax}
\Run{404.712}{544.527}{MathItalic8}{7.97}{i}
\Run{407.597}{544.527}{MathItalic8}{7.97}{j}
\Run{415.297}{542.733}{RomanRegular12}{11.835}{=}
\Run{427.541}{542.733}{MathItalic12}{11.955}{c}
\Run{432.579}{544.527}{MathItalic8}{7.97}{n}
\Run{437.72}{544.527}{MathItalic8}{7.97}{\char59\relax}
\Run{440.071}{544.527}{MathItalic8}{7.97}{i}
\Run{442.956}{544.527}{MathItalic8}{7.97}{j}
\Run{451.217}{542.733}{RomanRegular12}{11.835}{\Fit{85.902}{will be called the}}
\Run{74.88}{556.902}{RomanRegular12}{11.955}{\Fit{305.802}{product-weight choice, and its conductance is denoted by Φ}}
\Run{380.668}{552.563}{RomanRegular8}{7.97}{\Fit{17.168}{prod}}
\Run{398.345}{556.902}{RomanRegular12}{11.955}{.}
\Run{380.668}{559.857}{MathItalic8}{7.97}{n}
\Run{86.835}{577.964}{RomanRegular12}{12.074}{\Fit{328.893}{All sums are nonnegative and hence well defined for countable}}
\Run{420.035}{577.964}{MathItalic12}{11.955}{I}
\Run{425.197}{579.757}{MathItalic8}{7.97}{n}
\Run{430.834}{577.964}{RomanRegular12}{12.074}{\Fit{106.298}{. The normalization}}
\Run{74.88}{591.911}{RomanRegular12}{11.931}{\Fit{163.524}{uses the atom probabilities, and}}
\Run{242.298}{583.941}{LargeSymbols}{9.963}{\Glyph{SumText}}
\Run{252.814}{594.402}{MathItalic8}{7.97}{j}
\Run{259.189}{591.911}{MathItalic12}{11.955}{q}
\Run{264.379}{593.705}{MathItalic8}{7.97}{n}
\Run{269.52}{593.705}{MathItalic8}{7.97}{\char59\relax}
\Run{271.871}{593.705}{MathItalic8}{7.97}{i}
\Run{274.756}{593.705}{MathItalic8}{7.97}{j}
\Run{282.465}{591.911}{RomanRegular12}{11.931}{=}
\Run{294.864}{591.911}{MathItalic12}{11.955}{p}
\Run{300.739}{593.705}{MathItalic8}{7.97}{n}
\Run{305.88}{593.705}{MathItalic8}{7.97}{\char59\relax}
\Run{308.231}{593.705}{MathItalic8}{7.97}{i}
\Run{311.611}{591.911}{RomanRegular12}{11.931}{\Fit{225.514}{. This identity is the only row-sum estimate}}
\Run{74.88}{605.859}{RomanRegular12}{11.955}{\Fit{102.755}{needed in the proof.}}
\Run{86.835}{619.807}{RomanRegular12}{11.907}{\Fit{450.758}{Positive conductance forces overlap between all nonzero submeasures that are absolutely}}
\Run{74.88}{633.755}{RomanRegular12}{11.955}{\Fit{135.739}{continuous with respect to}}
\Run{214.517}{633.755}{MathItalic12}{11.955}{\char22\relax}
\Run{221.558}{633.755}{RomanRegular12}{11.955}{.}
\Run{74.409}{654.817}{RomanBold12}{11.955}{\Fit{77.996}{Theorem 2.4.}}
\Run{157.39}{654.817}{RomanItalic12}{11.955}{\Fit{38.878}{Assume}}
\Run{200.871}{654.817}{RomanRegular12}{11.955}{(}
\Run{205.426}{654.817}{RomanRegular12}{11.955}{\Fit{11.716}{14}}
\Run{217.142}{654.817}{RomanRegular12}{11.955}{)}
\Run{225.881}{654.817}{RomanItalic12}{11.955}{\Fit{18.531}{and}}
\Run{267.566}{673.892}{RomanRegular12}{11.955}{\Fit{35.925}{lim sup}}
\Run{517.689}{673.892}{RomanRegular12}{11.955}{\Fit{20.826}{(18)}}
\Run{274.495}{682.194}{MathItalic8}{7.97}{n}
\Run{279.636}{682.194}{MathSymbols8}{7.97}{\Glyph{Arrow}}
\Run{288.108}{682.194}{MathSymbols8}{7.97}{\Glyph{Infinity}}
\Run{305.492}{673.892}{RomanRegular12}{11.955}{Φ}
\Run{313.946}{675.685}{MathItalic8}{7.97}{n}
\Run{322.903}{673.892}{MathItalic12}{11.955}{\char62\relax}
\Run{335.336}{673.892}{RomanRegular12}{11.955}{0}
\Run{341.194}{673.892}{MathItalic12}{11.955}{\char58\relax}
\Run{73.038}{699.188}{RomanItalic12}{11.955}{\Fit{177.547}{Then there is a countable subgroup}}
\Run{254.769}{699.188}{MathItalic12}{11.955}{G}
\Run{263.99}{700.981}{RomanRegular8}{7.97}{0}
\Run{272.043}{699.188}{MathSymbols10}{11.955}{\Glyph{Leq}}
\Run{284.668}{699.188}{RomanRegular12}{11.955}{\Fit{33.164}{BiLip(}}
\Run{317.831}{699.188}{Blackboard}{11.955}{\char82\relax}
\Run{326.46}{694.849}{MathItalic8}{7.97}{d}
\Run{331.316}{699.188}{RomanRegular12}{11.955}{)}
\Run{340.055}{699.188}{RomanItalic12}{11.955}{\Fit{186.513}{with both of the following properties:}}
\Run{87.561}{717.12}{RomanRegular12}{11.955}{\Fit{12.362}{(i)}}
\Run{104.274}{717.12}{RomanItalic12}{11.955}{\Fit{78.629}{Every Borel set}}
\Run{187.088}{717.12}{MathItalic12}{11.955}{E}
\Run{200.633}{717.12}{RomanItalic12}{11.955}{\Fit{47.821}{satisfying}}
\Run{252.638}{717.12}{MathItalic12}{11.955}{g}
\Run{258.676}{717.12}{MathItalic12}{11.955}{E}
\Run{271.372}{717.12}{RomanRegular12}{11.955}{=}
\Run{283.794}{717.12}{MathItalic12}{11.955}{E}
\Run{297.351}{717.12}{RomanItalic12}{11.955}{\Fit{31.538}{for all}}
\Run{333.073}{717.12}{MathItalic12}{11.955}{g}
\Run{342.434}{717.12}{MathSymbols10}{11.955}{\Glyph{In}}
\Run{353.72}{717.12}{MathItalic12}{11.955}{G}
\Run{362.925}{718.914}{RomanRegular8}{7.97}{0}
\Run{371.842}{717.12}{RomanItalic12}{11.955}{\Fit{16.737}{has}}
\Run{392.764}{717.12}{MathItalic12}{11.955}{\char22\relax}
\Run{399.805}{717.12}{RomanRegular12}{11.955}{(}
\Run{404.36}{717.12}{MathItalic12}{11.955}{E}
\Run{413.733}{717.12}{RomanRegular12}{11.955}{)}
\Run{421.6}{717.12}{MathSymbols10}{11.955}{\Glyph{In}}
\Run{432.897}{717.12}{MathSymbols10}{11.955}{\Glyph{LeftBrace}}
\Run{438.875}{717.12}{RomanRegular12}{11.955}{0}
\Run{444.733}{717.12}{MathItalic12}{11.955}{\char59\relax}
\Run{449.981}{717.12}{RomanRegular12}{11.955}{1}
\Run{455.839}{717.12}{MathSymbols10}{11.955}{\Glyph{RightBrace}}
\Run{461.817}{717.12}{RomanItalic12}{11.955}{.}
\Rule{284.754}{506.589}{114.255}{0.398}
\EndPage

% Original PDF page 6
\BeginPage
\Run{74.88}{60.932}{RomanRegular9}{8.966}{6}
\Run{242.137}{60.932}{RomanRegular9}{8.966}{\Fit{127.726}{Y. DU, Z. WU, AND J. YANG}}
\Run{84.31}{84.842}{RomanRegular12}{11.955}{\Fit{15.613}{(ii)}}
\Run{104.263}{84.842}{RomanItalic12}{11.955}{\Fit{194.451}{For every two nonzero finite measures}}
\Run{302.899}{84.842}{MathItalic12}{11.955}{\char23\relax}
\Run{308.781}{84.842}{MathItalic12}{11.955}{\char59\relax}
\Run{314.029}{84.842}{MathItalic12}{11.955}{\char26\relax}
\Run{323.39}{84.842}{MathSymbols10}{11.955}{\Glyph{MuchLess}}
\Run{338.657}{84.842}{MathItalic12}{11.955}{\char22\relax}
\Run{345.699}{84.842}{RomanItalic12}{11.955}{\Fit{33.475}{, some}}
\Run{383.357}{84.842}{MathItalic12}{11.955}{g}
\Run{392.718}{84.842}{MathSymbols10}{11.955}{\Glyph{In}}
\Run{404.016}{84.842}{MathItalic12}{11.955}{G}
\Run{413.217}{86.635}{RomanRegular8}{7.97}{0}
\Run{422.134}{84.842}{RomanItalic12}{11.955}{\Fit{39.751}{satisfies}}
\Run{258.215}{107.348}{RomanRegular12}{11.955}{(}
\Run{262.77}{107.348}{MathItalic12}{11.955}{g}
\Run{268.373}{109.141}{RomanRegular8}{7.97}{\#}
\Run{275.928}{107.348}{MathItalic12}{11.955}{\char23\relax}
\Run{285.122}{107.348}{MathSymbols10}{11.955}{\Glyph{Wedge}}
\Run{295.75}{107.348}{MathItalic12}{11.955}{\char26\relax}
\Run{301.799}{107.348}{RomanRegular12}{11.955}{\Fit{9.098}{)(}}
\Run{310.897}{107.348}{Blackboard}{11.955}{\char82\relax}
\Run{319.526}{102.412}{MathItalic8}{7.97}{d}
\Run{324.381}{107.348}{RomanRegular12}{11.955}{)}
\Run{332.259}{107.348}{MathItalic12}{11.955}{\char62\relax}
\Run{344.693}{107.348}{RomanRegular12}{11.955}{0}
\Run{350.551}{107.348}{MathItalic12}{11.955}{\char58\relax}
\Run{517.697}{107.348}{RomanRegular12}{11.955}{\Fit{20.826}{(19)}}
\Run{74.174}{129.569}{RomanItalic12}{11.955}{\Fit{50.845}{Moreover,}}
\Run{129.204}{129.569}{RomanRegular12}{11.955}{(}
\Run{133.759}{129.569}{RomanRegular12}{11.955}{2}
\Run{139.617}{129.569}{RomanRegular12}{11.955}{)}
\Run{148.356}{129.569}{RomanItalic12}{11.955}{\Fit{159.913}{holds. Quantitatively, for every}}
\Run{312.453}{129.569}{MathItalic12}{11.955}{A}
\Run{324.552}{129.569}{RomanRegular12}{11.955}{=}
\Run{336.973}{129.569}{MathItalic12}{11.955}{A}
\Run{345.713}{124.621}{MathSymbols8}{7.97}{\Glyph{Minus}}
\Run{345.713}{131.948}{MathItalic8}{7.97}{t}
\Run{356.982}{129.569}{RomanItalic12}{11.955}{\Fit{10.915}{or}}
\Run{372.081}{129.569}{MathItalic12}{11.955}{A}
\Run{384.18}{129.569}{RomanRegular12}{11.955}{=}
\Run{396.613}{129.569}{MathItalic12}{11.955}{A}
\Run{405.373}{124.623}{RomanRegular8}{7.97}{+}
\Run{405.373}{131.948}{MathItalic8}{7.97}{t}
\Run{412.457}{129.569}{RomanItalic12}{11.955}{\Fit{23.91}{, put}}
\Run{440.552}{129.569}{MathItalic12}{11.955}{a}
\Run{450.02}{129.569}{RomanRegular12}{11.955}{=}
\Run{462.454}{129.569}{MathItalic12}{11.955}{\char22\relax}
\Run{469.495}{129.569}{RomanRegular12}{11.955}{(}
\Run{474.05}{129.569}{MathItalic12}{11.955}{A}
\Run{482.825}{129.569}{RomanRegular12}{11.955}{)}
\Run{491.565}{129.569}{RomanItalic12}{11.955}{\Fit{18.531}{and}}
\Run{246.032}{142.6}{LargeSymbols}{9.963}{\Glyph{SumDisplay}}
\Run{199.837}{152.563}{MathItalic12}{11.955}{\char34\relax}
\Run{205.315}{154.356}{MathItalic8}{7.97}{n}
\Run{210.951}{152.563}{RomanRegular12}{11.955}{(}
\Run{215.506}{152.563}{MathItalic12}{11.955}{A}
\Run{224.281}{152.563}{RomanRegular12}{11.955}{\Fit{16.988}{) =}}
\Run{263.869}{152.563}{MathItalic12}{11.955}{p}
\Run{269.744}{154.356}{MathItalic8}{7.97}{n}
\Run{274.885}{154.356}{MathItalic8}{7.97}{\char59\relax}
\Run{277.236}{154.356}{MathItalic8}{7.97}{i}
\Run{282.609}{152.563}{RomanRegular12}{11.955}{\Fit{19.511}{min}}
\Run{302.18}{152.563}{MathSymbols10}{11.955}{\Glyph{LeftBrace}}
\Run{308.157}{152.563}{MathItalic12}{11.955}{\char23\relax}
\Run{313.938}{154.356}{MathItalic8}{7.97}{n}
\Run{319.079}{154.356}{MathItalic8}{7.97}{\char59\relax}
\Run{321.43}{154.356}{MathItalic8}{7.97}{i}
\Run{324.81}{152.563}{RomanRegular12}{11.955}{(}
\Run{329.365}{152.563}{MathItalic12}{11.955}{A}
\Run{338.14}{152.563}{RomanRegular12}{11.955}{)}
\Run{342.695}{152.563}{MathItalic12}{11.955}{\char59\relax}
\Run{347.943}{152.563}{RomanRegular12}{11.955}{1}
\Run{356.455}{152.563}{MathSymbols10}{11.955}{\Glyph{Minus}}
\Run{368.411}{152.563}{MathItalic12}{11.955}{\char23\relax}
\Run{374.182}{154.356}{MathItalic8}{7.97}{n}
\Run{379.323}{154.356}{MathItalic8}{7.97}{\char59\relax}
\Run{381.674}{154.356}{MathItalic8}{7.97}{i}
\Run{385.054}{152.563}{RomanRegular12}{11.955}{(}
\Run{389.609}{152.563}{MathItalic12}{11.955}{A}
\Run{398.384}{152.563}{RomanRegular12}{11.955}{)}
\Run{402.939}{152.563}{MathSymbols10}{11.955}{\Glyph{RightBrace}}
\Run{408.917}{152.563}{MathItalic12}{11.955}{\char58\relax}
\Run{517.685}{152.563}{RomanRegular12}{11.955}{\Fit{20.826}{(20)}}
\Run{244.577}{164.651}{MathItalic8}{7.97}{i}
\Run{247.462}{164.651}{MathSymbols8}{7.97}{\Glyph{In}}
\Run{253.105}{164.651}{MathItalic8}{7.97}{I}
\Run{256.778}{165.647}{MathItalic6}{5.978}{n}
\Run{72.716}{184.042}{RomanItalic12}{11.955}{\Fit{50.69}{Whenever}}
\Run{127.59}{184.042}{RomanRegular12}{11.955}{Φ}
\Run{136.036}{185.836}{MathItalic8}{7.97}{n}
\Run{144.993}{184.042}{MathItalic12}{11.955}{\char62\relax}
\Run{157.426}{184.042}{RomanRegular12}{11.955}{0}
\Run{163.285}{184.042}{RomanItalic12}{11.955}{,}
\Run{177.619}{206.04}{RomanRegular12}{11.955}{\Fit{19.511}{min}}
\Run{197.19}{206.04}{MathSymbols10}{11.955}{\Glyph{LeftBrace}}
\Run{203.167}{206.04}{MathItalic12}{11.955}{a}
\Run{209.312}{206.04}{MathItalic12}{11.955}{\char59\relax}
\Run{214.549}{206.04}{RomanRegular12}{11.955}{1}
\Run{223.073}{206.04}{MathSymbols10}{11.955}{\Glyph{Minus}}
\Run{235.028}{206.04}{MathItalic12}{11.955}{a}
\Run{241.173}{206.04}{MathSymbols10}{11.955}{\Glyph{RightBrace}}
\Run{250.474}{206.04}{MathSymbols10}{11.955}{\Glyph{Leq}}
\Run{263.087}{206.04}{RomanRegular12}{11.955}{\Fit{33.295}{(1 + Φ}}
\Run{296.359}{201.104}{MathSymbols8}{7.97}{\Glyph{Minus}}
\Run{302.942}{201.104}{RomanRegular8}{7.97}{1}
\Run{370.389}{206.04}{MathItalic12}{11.955}{\char34\relax}
\Run{375.857}{207.833}{MathItalic8}{7.97}{n}
\Run{381.493}{206.04}{RomanRegular12}{11.955}{(}
\Run{386.048}{206.04}{MathItalic12}{11.955}{A}
\Run{394.823}{206.04}{RomanRegular12}{11.955}{)}
\Run{402.702}{206.04}{MathSymbols10}{11.955}{\Glyph{Minus}}
\Run{410.006}{206.04}{MathSymbols10}{11.955}{\Glyph{Arrow}}
\Run{425.285}{206.04}{RomanRegular12}{11.955}{0}
\Run{431.143}{206.04}{MathItalic12}{11.955}{\char58\relax}
\Run{517.687}{206.04}{RomanRegular12}{11.955}{\Fit{20.826}{(21)}}
\Run{296.359}{208.995}{MathItalic8}{7.97}{n}
\Run{307.678}{206.04}{RomanRegular12}{11.955}{)}
\Run{312.233}{206.04}{MathItalic12}{11.955}{\char34\relax}
\Run{317.708}{207.833}{MathItalic8}{7.97}{n}
\Run{323.345}{206.04}{RomanRegular12}{11.955}{(}
\Run{327.9}{206.04}{MathItalic12}{11.955}{A}
\Run{336.675}{206.04}{RomanRegular12}{11.955}{)}
\Run{341.23}{206.04}{MathItalic12}{11.955}{\char59\relax}
\Run{74.879}{228.772}{RomanItalic12}{11.955}{\Fit{30.797}{Proof.}}
\Run{110.656}{228.772}{RomanRegular12}{12.074}{\Fit{151.807}{Fix a dimension sublevel set}}
\Run{267.492}{228.772}{MathItalic12}{11.955}{A}
\Run{276.268}{228.772}{RomanRegular12}{12.074}{\Fit{35.156}{, write}}
\Run{316.448}{228.772}{MathItalic12}{11.955}{a}
\Run{322.593}{230.565}{MathItalic8}{7.97}{i}
\Run{331.206}{228.772}{RomanRegular12}{12.074}{=}
\Run{345.725}{228.772}{MathItalic12}{11.955}{\char23\relax}
\Run{351.509}{230.565}{MathItalic8}{7.97}{n}
\Run{356.65}{230.565}{MathItalic8}{7.97}{\char59\relax}
\Run{359.001}{230.565}{MathItalic8}{7.97}{i}
\Run{362.38}{228.772}{RomanRegular12}{12.074}{(}
\Run{367.024}{228.772}{MathItalic12}{11.955}{A}
\Run{375.799}{228.772}{RomanRegular12}{12.074}{\Fit{50.802}{), and let}}
\Run{431.618}{228.772}{MathItalic12}{11.955}{S}
\Run{444.745}{228.772}{RomanRegular12}{12.074}{=}
\Run{459.264}{228.772}{MathSymbols10}{11.955}{\Glyph{LeftBrace}}
\Run{465.242}{228.772}{MathItalic12}{11.955}{i}
\Run{474.467}{228.772}{RomanRegular12}{12.074}{:}
\Run{483.015}{228.772}{MathItalic12}{11.955}{a}
\Run{489.16}{230.565}{MathItalic8}{7.97}{i}
\Run{497.773}{228.772}{MathSymbols10}{11.955}{\Glyph{Geq}}
\Run{512.304}{228.772}{RomanRegular12}{12.074}{1}
\Run{518.274}{228.772}{MathItalic12}{11.955}{\char61\relax}
\Run{524.127}{228.772}{RomanRegular12}{12.074}{2}
\Run{530.097}{228.772}{MathSymbols10}{11.955}{\Glyph{RightBrace}}
\Run{536.075}{228.772}{RomanRegular12}{12.074}{.}
\Run{74.88}{242.719}{RomanRegular12}{11.943}{\Fit{37.81}{Lemma}}
\Run{116.592}{242.719}{RomanRegular12}{11.943}{\Fit{14.938}{2.2}}
\Run{135.431}{242.719}{RomanRegular12}{11.943}{\Fit{24.734}{gives}}
\Run{164.052}{242.719}{MathItalic12}{11.955}{b}
\Run{169.029}{244.513}{MathItalic8}{7.97}{n}
\Run{174.17}{244.513}{MathItalic8}{7.97}{\char59\relax}
\Run{176.521}{244.513}{MathItalic8}{7.97}{i}
\Run{179.406}{244.513}{MathItalic8}{7.97}{j}
\Run{187.11}{242.719}{MathSymbols10}{11.955}{\Glyph{Leq}}
\Run{199.733}{242.719}{RomanRegular12}{11.943}{1}
\Run{208.232}{242.719}{MathSymbols10}{11.955}{\Glyph{Minus}}
\Run{220.187}{242.719}{MathItalic12}{11.955}{a}
\Run{226.334}{244.513}{MathItalic8}{7.97}{i}
\Run{232.373}{242.719}{RomanRegular12}{11.943}{+}
\Run{244.118}{242.719}{MathItalic12}{11.955}{a}
\Run{250.263}{244.513}{MathItalic8}{7.97}{j}
\Run{258.549}{242.719}{RomanRegular12}{11.943}{\Fit{26.607}{when}}
\Run{289.064}{242.719}{MathItalic12}{11.955}{i}
\Run{296.381}{242.719}{MathSymbols10}{11.955}{\Glyph{In}}
\Run{307.678}{242.719}{MathItalic12}{11.955}{S}
\Run{319.476}{242.719}{RomanRegular12}{11.943}{\Fit{18.828}{and}}
\Run{342.202}{242.719}{MathItalic12}{11.955}{j}
\Run{352.436}{242.719}{MathItalic12}{11.955}{\char61\relax}
\Run{351.049}{242.719}{MathSymbols10}{11.955}{\Glyph{In}}
\Run{362.347}{242.719}{MathItalic12}{11.955}{S}
\Run{370.232}{242.719}{RomanRegular12}{11.943}{\Fit{166.895}{. Reversibility and the row sums}}
\Run{74.575}{256.667}{RomanRegular12}{11.955}{\Fit{24.389}{yield}}
\Run{188.262}{269.034}{LargeSymbols}{9.963}{\Glyph{SumDisplay}}
\Run{264.352}{269.034}{LargeSymbols}{9.963}{\Glyph{SumDisplay}}
\Run{214.967}{278.997}{MathItalic12}{11.955}{w}
\Run{223.335}{280.79}{MathItalic8}{7.97}{n}
\Run{228.476}{280.79}{MathItalic8}{7.97}{\char59\relax}
\Run{230.827}{280.79}{MathItalic8}{7.97}{i}
\Run{233.712}{280.79}{MathItalic8}{7.97}{j}
\Run{241.411}{278.997}{MathSymbols10}{11.955}{\Glyph{Leq}}
\Run{291.057}{278.997}{MathItalic12}{11.955}{q}
\Run{296.247}{280.79}{MathItalic8}{7.97}{n}
\Run{301.388}{280.79}{MathItalic8}{7.97}{\char59\relax}
\Run{303.739}{280.79}{MathItalic8}{7.97}{i}
\Run{306.624}{280.79}{MathItalic8}{7.97}{j}
\Run{311.003}{278.997}{RomanRegular12}{11.955}{\Fit{10.413}{(1}}
\Run{324.07}{278.997}{MathSymbols10}{11.955}{\Glyph{Minus}}
\Run{336.025}{278.997}{MathItalic12}{11.955}{a}
\Run{342.165}{280.79}{MathItalic8}{7.97}{i}
\Run{348.203}{278.997}{RomanRegular12}{11.955}{+}
\Run{359.967}{278.997}{MathItalic12}{11.955}{a}
\Run{366.109}{280.79}{MathItalic8}{7.97}{j}
\Run{370.491}{278.997}{RomanRegular12}{11.955}{)}
\Run{177.941}{291.616}{MathItalic8}{7.97}{i}
\Run{180.826}{291.616}{MathSymbols8}{7.97}{\Glyph{In}}
\Run{186.469}{291.616}{MathItalic8}{7.97}{S}
\Run{191.594}{291.616}{MathItalic8}{7.97}{\char59\relax}
\Run{197.85}{291.616}{MathItalic8}{7.97}{j}
\Run{202.672}{291.616}{MathItalic8}{7.97}{\char61\relax}
\Run{201.732}{291.616}{MathSymbols8}{7.97}{\Glyph{In}}
\Run{207.375}{291.616}{MathItalic8}{7.97}{S}
\Run{254.031}{291.616}{MathItalic8}{7.97}{i}
\Run{256.916}{291.616}{MathSymbols8}{7.97}{\Glyph{In}}
\Run{262.559}{291.616}{MathItalic8}{7.97}{S}
\Run{267.684}{291.616}{MathItalic8}{7.97}{\char59\relax}
\Run{273.94}{291.616}{MathItalic8}{7.97}{j}
\Run{278.762}{291.616}{MathItalic8}{7.97}{\char61\relax}
\Run{277.822}{291.616}{MathSymbols8}{7.97}{\Glyph{In}}
\Run{283.465}{291.616}{MathItalic8}{7.97}{S}
\Run{341.042}{299.642}{LargeSymbols}{9.963}{\Glyph{SumDisplay}}
\Run{254.031}{299.642}{LargeSymbols}{9.963}{\Glyph{SumDisplay}}
\Run{270.414}{309.604}{MathItalic12}{11.955}{p}
\Run{276.289}{311.398}{MathItalic8}{7.97}{n}
\Run{281.43}{311.398}{MathItalic8}{7.97}{\char59\relax}
\Run{283.781}{311.398}{MathItalic8}{7.97}{i}
\Run{287.161}{309.604}{RomanRegular12}{11.955}{\Fit{10.413}{(1}}
\Run{300.228}{309.604}{MathSymbols10}{11.955}{\Glyph{Minus}}
\Run{312.183}{309.604}{MathItalic12}{11.955}{a}
\Run{318.323}{311.398}{MathItalic8}{7.97}{i}
\Run{321.704}{309.604}{RomanRegular12}{11.955}{\Fit{16.319}{) +}}
\Run{357.792}{309.604}{MathItalic12}{11.955}{p}
\Run{363.667}{311.398}{MathItalic8}{7.97}{n}
\Run{368.808}{311.398}{MathItalic8}{7.97}{\char59\relax}
\Run{371.159}{311.398}{MathItalic8}{7.97}{j}
\Run{375.54}{309.604}{MathItalic12}{11.955}{a}
\Run{381.685}{311.398}{MathItalic8}{7.97}{j}
\Run{389.388}{309.604}{RomanRegular12}{11.955}{=}
\Run{401.821}{309.604}{MathItalic12}{11.955}{\char34\relax}
\Run{407.292}{311.398}{MathItalic8}{7.97}{n}
\Run{412.928}{309.604}{RomanRegular12}{11.955}{(}
\Run{417.483}{309.604}{MathItalic12}{11.955}{A}
\Run{426.258}{309.604}{RomanRegular12}{11.955}{)}
\Run{430.813}{309.604}{MathItalic12}{11.955}{\char58\relax}
\Run{241.411}{309.604}{MathSymbols10}{11.955}{\Glyph{Leq}}
\Run{254.164}{321.692}{MathItalic8}{7.97}{i}
\Run{257.049}{321.692}{MathSymbols8}{7.97}{\Glyph{In}}
\Run{262.692}{321.692}{MathItalic8}{7.97}{S}
\Run{340.674}{322.224}{MathItalic8}{7.97}{j}
\Run{345.504}{322.224}{MathItalic8}{7.97}{\char61\relax}
\Run{344.555}{322.224}{MathSymbols8}{7.97}{\Glyph{In}}
\Run{350.198}{322.224}{MathItalic8}{7.97}{S}
\Run{74.458}{342.782}{RomanRegular12}{11.835}{\Fit{25.225}{Thus}}
\Run{102.532}{342.782}{RomanRegular12}{11.955}{\Fit{19.511}{min}}
\Run{122.103}{342.782}{MathSymbols10}{11.955}{\Glyph{LeftBrace}}
\Run{128.08}{342.782}{MathItalic12}{11.955}{p}
\Run{133.953}{344.575}{MathItalic8}{7.97}{n}
\Run{139.589}{342.782}{RomanRegular12}{11.835}{(}
\Run{144.05}{342.782}{MathItalic12}{11.955}{S}
\Run{151.946}{342.782}{RomanRegular12}{11.835}{)}
\Run{156.407}{342.782}{MathItalic12}{11.955}{\char59\relax}
\Run{161.651}{342.782}{RomanRegular12}{11.835}{1}
\Run{167.878}{342.782}{MathSymbols10}{11.955}{\Glyph{Minus}}
\Run{177.669}{342.782}{MathItalic12}{11.955}{p}
\Run{183.544}{344.575}{MathItalic8}{7.97}{n}
\Run{189.18}{342.782}{RomanRegular12}{11.835}{(}
\Run{193.641}{342.782}{MathItalic12}{11.955}{S}
\Run{201.536}{342.782}{RomanRegular12}{11.835}{)}
\Run{205.998}{342.782}{MathSymbols10}{11.955}{\Glyph{RightBrace}}
\Run{215.299}{342.782}{MathSymbols10}{11.955}{\Glyph{Leq}}
\Run{227.912}{342.782}{MathItalic12}{11.955}{\char34\relax}
\Run{233.393}{344.575}{MathItalic8}{7.97}{n}
\Run{239.03}{342.782}{RomanRegular12}{11.835}{(}
\Run{243.491}{342.782}{MathItalic12}{11.955}{A}
\Run{252.266}{342.782}{RomanRegular12}{11.835}{)}
\Run{256.728}{342.782}{MathItalic12}{11.955}{\char61\relax}
\Run{262.581}{342.782}{RomanRegular12}{11.835}{Φ}
\Run{270.866}{344.575}{MathItalic8}{7.97}{n}
\Run{276.502}{342.782}{RomanRegular12}{11.835}{\Fit{13.075}{; if}}
\Run{292.418}{342.782}{MathItalic12}{11.955}{S}
\Run{303.155}{342.782}{RomanRegular12}{11.835}{\Fit{236.243}{is empty or full the same assertion is immediate.}}
\Run{74.446}{356.73}{RomanRegular12}{11.955}{\Fit{22.5}{Also}}
\Run{273.016}{363.883}{LargeSymbols}{9.963}{\Glyph{SumDisplay}}
\Run{289.399}{373.845}{MathItalic12}{11.955}{p}
\Run{295.274}{375.639}{MathItalic8}{7.97}{n}
\Run{300.415}{375.639}{MathItalic8}{7.97}{\char59\relax}
\Run{302.766}{375.639}{MathItalic8}{7.97}{i}
\Run{306.146}{373.845}{MathSymbols10}{11.955}{\Glyph{VerticalBar}}
\Run{309.47}{373.845}{MathItalic12}{11.955}{a}
\Run{315.611}{375.639}{MathItalic8}{7.97}{i}
\Run{321.649}{373.845}{MathSymbols10}{11.955}{\Glyph{Minus}}
\Run{333.604}{373.845}{RomanBold12}{11.955}{1}
\Run{340.329}{375.639}{MathItalic8}{7.97}{S}
\Run{346.423}{373.845}{RomanRegular12}{11.955}{(}
\Run{350.978}{373.845}{MathItalic12}{11.955}{i}
\Run{354.971}{373.845}{RomanRegular12}{11.955}{)}
\Run{359.526}{373.845}{MathSymbols10}{11.955}{\Glyph{VerticalBar}}
\Run{366.173}{373.845}{RomanRegular12}{11.955}{=}
\Run{378.606}{373.845}{MathItalic12}{11.955}{\char34\relax}
\Run{384.067}{375.639}{MathItalic8}{7.97}{n}
\Run{389.703}{373.845}{RomanRegular12}{11.955}{(}
\Run{394.258}{373.845}{MathItalic12}{11.955}{A}
\Run{403.033}{373.845}{RomanRegular12}{11.955}{)}
\Run{407.588}{373.845}{MathItalic12}{11.955}{\char58\relax}
\Run{201.166}{373.845}{MathSymbols10}{11.955}{\Glyph{VerticalBar}}
\Run{204.49}{373.845}{MathItalic12}{11.955}{a}
\Run{213.289}{373.845}{MathSymbols10}{11.955}{\Glyph{Minus}}
\Run{225.244}{373.845}{MathItalic12}{11.955}{p}
\Run{231.118}{375.639}{MathItalic8}{7.97}{n}
\Run{236.755}{373.845}{RomanRegular12}{11.955}{(}
\Run{241.31}{373.845}{MathItalic12}{11.955}{S}
\Run{249.2}{373.845}{RomanRegular12}{11.955}{)}
\Run{253.755}{373.845}{MathSymbols10}{11.955}{\Glyph{VerticalBar}}
\Run{260.402}{373.845}{MathSymbols10}{11.955}{\Glyph{Leq}}
\Run{278.769}{385.756}{MathItalic8}{7.97}{i}
\Run{74.458}{402.324}{RomanRegular12}{12.056}{\Fit{209.174}{These inequalities prove the first part of}}
\Run{288.372}{402.324}{RomanRegular12}{11.955}{(}
\Run{292.927}{402.324}{RomanRegular12}{11.955}{\Fit{11.716}{21}}
\Run{304.643}{402.324}{RomanRegular12}{11.955}{)}
\Run{309.183}{402.324}{RomanRegular12}{12.056}{\Fit{227.959}{. By Lévy’s upward martingale convergence}}
\Run{74.88}{416.272}{RomanRegular12}{11.955}{\Fit{72.855}{theorem and (}}
\Run{147.735}{416.272}{RomanRegular12}{11.955}{\Fit{11.716}{14}}
\Run{159.451}{416.272}{RomanRegular12}{11.955}{\Fit{87.632}{), for every Borel}}
\Run{250.992}{416.272}{MathItalic12}{11.955}{E}
\Run{260.353}{416.272}{RomanRegular12}{11.955}{,}
\Run{168.805}{438.379}{Blackboard}{11.955}{\char69\relax}
\Run{176.779}{438.379}{RomanRegular12}{11.955}{(}
\Run{181.334}{438.379}{RomanBold12}{11.955}{1}
\Run{188.053}{440.239}{MathSymbols8}{7.97}{\Glyph{LeftBrace}}
\Run{192.285}{440.239}{MathItalic8}{7.97}{X}
\Run{199.873}{440.239}{MathSymbols8}{7.97}{\Glyph{In}}
\Run{205.515}{440.239}{MathItalic8}{7.97}{E}
\Run{212.171}{440.239}{MathSymbols8}{7.97}{\Glyph{RightBrace}}
\Run{220.225}{438.379}{MathSymbols10}{11.955}{\Glyph{VerticalBar}}
\Run{226.872}{438.379}{MathSymbols10}{11.955}{\Glyph{CalligraphicF}}
\Run{235.46}{440.172}{MathItalic8}{7.97}{n}
\Run{241.096}{438.379}{RomanRegular12}{11.955}{)}
\Run{248.974}{438.379}{MathSymbols10}{11.955}{\Glyph{Minus}}
\Run{256.279}{438.379}{MathSymbols10}{11.955}{\Glyph{Arrow}}
\Run{271.558}{438.379}{RomanBold12}{11.955}{1}
\Run{278.276}{440.239}{MathSymbols8}{7.97}{\Glyph{LeftBrace}}
\Run{282.508}{440.239}{MathItalic8}{7.97}{X}
\Run{290.096}{440.239}{MathSymbols8}{7.97}{\Glyph{In}}
\Run{295.738}{440.239}{MathItalic8}{7.97}{E}
\Run{302.394}{440.239}{MathSymbols8}{7.97}{\Glyph{RightBrace}}
\Run{318.834}{438.379}{RomanRegular12}{11.955}{\Fit{104.524}{almost surely and in}}
\Run{427.256}{438.379}{MathItalic12}{11.955}{L}
\Run{435.211}{433.443}{RomanRegular8}{7.97}{1}
\Run{439.943}{438.379}{MathItalic12}{11.955}{\char58\relax}
\Run{517.676}{438.379}{RomanRegular12}{11.955}{\Fit{20.826}{(22)}}
\Run{74.88}{460.376}{RomanRegular12}{12.074}{\Fit{153.819}{Dominated convergence gives}}
\Run{233.154}{460.376}{MathItalic12}{11.955}{\char34\relax}
\Run{238.632}{462.17}{MathItalic8}{7.97}{n}
\Run{244.268}{460.376}{RomanRegular12}{12.074}{(}
\Run{248.912}{460.376}{MathItalic12}{11.955}{E}
\Run{258.278}{460.376}{RomanRegular12}{12.074}{)}
\Run{267.212}{460.376}{MathSymbols10}{11.955}{\Glyph{Arrow}}
\Run{283.458}{460.376}{RomanRegular12}{12.074}{\Fit{111.749}{0, with the definition}}
\Run{399.72}{460.376}{RomanRegular12}{11.955}{(}
\Run{404.275}{460.376}{RomanRegular12}{11.955}{\Fit{11.716}{20}}
\Run{415.991}{460.376}{RomanRegular12}{11.955}{)}
\Run{425.003}{460.376}{RomanRegular12}{12.074}{\Fit{97.237}{used for any Borel}}
\Run{526.708}{460.376}{MathItalic12}{11.955}{E}
\Run{536.075}{460.376}{RomanRegular12}{12.074}{.}
\Run{74.446}{474.324}{RomanRegular12}{12.074}{\Fit{172.366}{Along a subsequence on which Φ}}
\Run{246.817}{476.117}{MathItalic8}{7.97}{n}
\Run{256.585}{474.324}{RomanRegular12}{12.074}{\Fit{94.225}{is bounded below,}}
\Run{355.003}{474.324}{RomanRegular12}{11.955}{(}
\Run{359.558}{474.324}{RomanRegular12}{11.955}{\Fit{11.716}{21}}
\Run{371.274}{474.324}{RomanRegular12}{11.955}{)}
\Run{379.946}{474.324}{RomanRegular12}{12.074}{\Fit{29.583}{forces}}
\Run{413.663}{474.324}{MathItalic12}{11.955}{\char22\relax}
\Run{420.706}{474.324}{RomanRegular12}{12.074}{(}
\Run{425.349}{474.324}{MathItalic12}{11.955}{A}
\Run{434.124}{474.324}{RomanRegular12}{12.074}{)}
\Run{442.48}{474.324}{MathSymbols10}{11.955}{\Glyph{In}}
\Run{454.172}{474.324}{MathSymbols10}{11.955}{\Glyph{LeftBrace}}
\Run{460.141}{474.324}{RomanRegular12}{12.074}{0}
\Run{466.111}{474.324}{MathItalic12}{11.955}{\char59\relax}
\Run{471.355}{474.324}{RomanRegular12}{12.074}{1}
\Run{477.325}{474.324}{MathSymbols10}{11.955}{\Glyph{RightBrace}}
\Run{483.303}{474.324}{RomanRegular12}{12.074}{\Fit{53.838}{. Rational}}
\Run{74.88}{488.272}{RomanRegular12}{11.889}{\Fit{93.88}{sublevel sets prove}}
\Run{172.684}{488.272}{RomanRegular12}{11.955}{(}
\Run{177.239}{488.272}{RomanRegular12}{11.955}{2}
\Run{183.097}{488.272}{RomanRegular12}{11.955}{)}
\Run{187.642}{488.272}{RomanRegular12}{11.889}{\Fit{349.497}{; the standard almost-everywhere bounds on pointwise dimensions of}}
\Run{74.88}{502.219}{RomanRegular12}{11.955}{\Fit{62.562}{measures on}}
\Run{141.351}{502.219}{Blackboard}{11.955}{\char82\relax}
\Run{149.978}{497.881}{MathItalic8}{7.97}{d}
\Run{158.736}{502.219}{RomanRegular12}{11.955}{\Fit{29.924}{give 0}}
\Run{191.983}{502.219}{MathSymbols10}{11.955}{\Glyph{Leq}}
\Run{204.608}{502.219}{MathItalic12}{11.955}{c}
\Run{209.629}{504.013}{MathSymbols8}{7.97}{\Glyph{Minus}}
\Run{220.035}{502.219}{MathSymbols10}{11.955}{\Glyph{Leq}}
\Run{232.66}{502.219}{MathItalic12}{11.955}{c}
\Run{237.692}{504.013}{RomanRegular8}{7.97}{+}
\Run{248.097}{502.219}{MathSymbols10}{11.955}{\Glyph{Leq}}
\Run{260.722}{502.219}{MathItalic12}{11.955}{d}
\Run{266.807}{502.219}{RomanRegular12}{11.955}{.}
\Run{86.835}{516.167}{RomanRegular12}{11.895}{\Fit{291.761}{For the stronger assertions, for every unordered pair with}}
\Run{382.455}{516.167}{MathItalic12}{11.955}{b}
\Run{387.432}{517.96}{MathItalic8}{7.97}{n}
\Run{392.573}{517.96}{MathItalic8}{7.97}{\char59\relax}
\Run{394.924}{517.96}{MathItalic8}{7.97}{i}
\Run{397.809}{517.96}{MathItalic8}{7.97}{j}
\Run{405.509}{516.167}{MathItalic12}{11.955}{\char62\relax}
\Run{417.935}{516.167}{RomanRegular12}{11.895}{\Fit{42.596}{0 choose}}
\Run{464.431}{516.167}{MathItalic12}{11.955}{\char30\relax}
\Run{471.359}{517.96}{MathItalic8}{7.97}{n}
\Run{476.5}{517.96}{MathItalic8}{7.97}{\char59\relax}
\Run{478.851}{517.96}{MathItalic8}{7.97}{i}
\Run{481.736}{517.96}{MathItalic8}{7.97}{j}
\Run{490.015}{516.167}{RomanRegular12}{11.895}{\Fit{47.425}{such that}}
\Run{221.866}{539.027}{RomanRegular12}{11.955}{\Fit{9.11}{((}}
\Run{230.976}{539.027}{MathItalic12}{11.955}{\char30\relax}
\Run{237.898}{540.82}{MathItalic8}{7.97}{n}
\Run{243.039}{540.82}{MathItalic8}{7.97}{\char59\relax}
\Run{245.39}{540.82}{MathItalic8}{7.97}{i}
\Run{248.275}{540.82}{MathItalic8}{7.97}{j}
\Run{252.654}{539.027}{RomanRegular12}{11.955}{)}
\Run{257.206}{540.82}{RomanRegular8}{7.97}{\#}
\Run{264.761}{539.027}{MathItalic12}{11.955}{\char23\relax}
\Run{270.545}{540.82}{MathItalic8}{7.97}{n}
\Run{275.686}{540.82}{MathItalic8}{7.97}{\char59\relax}
\Run{278.037}{540.82}{MathItalic8}{7.97}{i}
\Run{284.074}{539.027}{MathSymbols10}{11.955}{\Glyph{Wedge}}
\Run{294.702}{539.027}{MathItalic12}{11.955}{\char23\relax}
\Run{300.484}{540.82}{MathItalic8}{7.97}{n}
\Run{305.625}{540.82}{MathItalic8}{7.97}{\char59\relax}
\Run{307.976}{540.82}{MathItalic8}{7.97}{j}
\Run{312.357}{539.027}{RomanRegular12}{11.955}{\Fit{9.11}{)(}}
\Run{321.467}{539.027}{Blackboard}{11.955}{\char82\relax}
\Run{330.096}{534.091}{MathItalic8}{7.97}{d}
\Run{334.951}{539.027}{RomanRegular12}{11.955}{)}
\Run{342.829}{539.027}{MathSymbols10}{11.955}{\Glyph{Geq}}
\Run{355.454}{539.027}{MathItalic12}{11.955}{b}
\Run{360.421}{540.82}{MathItalic8}{7.97}{n}
\Run{365.562}{540.82}{MathItalic8}{7.97}{\char59\relax}
\Run{367.913}{540.82}{MathItalic8}{7.97}{i}
\Run{370.798}{540.82}{MathItalic8}{7.97}{j}
\Run{375.177}{539.027}{MathItalic12}{11.955}{\char61\relax}
\Run{381.035}{539.027}{RomanRegular12}{11.955}{2}
\Run{386.893}{539.027}{MathItalic12}{11.955}{\char59\relax}
\Run{74.88}{561.025}{RomanRegular12}{12.074}{\Fit{232.058}{and use its inverse for the reversed pair. Let}}
\Run{310.904}{561.025}{MathItalic12}{11.955}{G}
\Run{320.137}{562.818}{RomanRegular8}{7.97}{0}
\Run{328.846}{561.025}{RomanRegular12}{12.074}{\Fit{208.303}{be the countable group generated by all}}
\Run{74.88}{574.972}{RomanRegular12}{11.835}{\Fit{128.666}{these maps. If a Borel set}}
\Run{207.192}{574.972}{MathItalic12}{11.955}{E}
\Run{220.196}{574.972}{RomanRegular12}{11.835}{\Fit{87.953}{is invariant under}}
\Run{311.77}{574.972}{MathItalic12}{11.955}{G}
\Run{321.004}{576.766}{RomanRegular8}{7.97}{0}
\Run{325.736}{574.972}{RomanRegular12}{11.835}{\Fit{178.998}{, its indicator has the same value at}}
\Run{508.348}{574.972}{MathItalic12}{11.955}{x}
\Run{518.637}{574.972}{RomanRegular12}{11.835}{\Fit{18.488}{and}}
\Run{74.88}{588.92}{MathItalic12}{11.955}{\char30\relax}
\Run{81.808}{590.713}{MathItalic8}{7.97}{n}
\Run{86.949}{590.713}{MathItalic8}{7.97}{\char59\relax}
\Run{89.3}{590.713}{MathItalic8}{7.97}{i}
\Run{92.185}{590.713}{MathItalic8}{7.97}{j}
\Run{96.563}{588.92}{RomanRegular12}{11.835}{(}
\Run{101.025}{588.92}{MathItalic12}{11.955}{x}
\Run{107.677}{588.92}{RomanRegular12}{11.835}{\Fit{189.988}{). Splitting the common measure over}}
\Run{301.217}{588.92}{MathItalic12}{11.955}{E}
\Run{314.164}{588.92}{RomanRegular12}{11.835}{\Fit{18.488}{and}}
\Run{336.229}{588.92}{MathItalic12}{11.955}{E}
\Run{345.595}{584.582}{MathItalic8}{7.97}{c}
\Run{353.342}{588.92}{RomanRegular12}{11.835}{\Fit{184.235}{therefore gives the overlap inequality}}
\Run{74.88}{602.868}{RomanRegular12}{11.955}{\Fit{51.216}{of Lemma}}
\Run{130.005}{602.868}{RomanRegular12}{11.955}{\Fit{14.968}{2.2}}
\Run{144.973}{602.868}{RomanRegular12}{11.955}{\Fit{29.912}{, with}}
\Run{178.783}{602.868}{MathItalic12}{11.955}{b}
\Run{183.746}{604.661}{MathItalic8}{7.97}{n}
\Run{188.887}{604.661}{MathItalic8}{7.97}{\char59\relax}
\Run{191.238}{604.661}{MathItalic8}{7.97}{i}
\Run{194.123}{604.661}{MathItalic8}{7.97}{j}
\Run{198.502}{602.868}{MathItalic12}{11.955}{\char61\relax}
\Run{204.36}{602.868}{RomanRegular12}{11.955}{\Fit{62.765}{2 in place of}}
\Run{271.022}{602.868}{MathItalic12}{11.955}{c}
\Run{276.053}{604.661}{MathItalic8}{7.97}{n}
\Run{281.194}{604.661}{MathItalic8}{7.97}{\char59\relax}
\Run{283.545}{604.661}{MathItalic8}{7.97}{i}
\Run{286.43}{604.661}{MathItalic8}{7.97}{j}
\Run{290.809}{602.868}{RomanRegular12}{11.955}{\Fit{234.37}{. Repeating the preceding cut argument gives}}
\Run{199.981}{625.329}{RomanRegular12}{11.955}{\Fit{19.511}{min}}
\Run{219.552}{625.329}{MathSymbols10}{11.955}{\Glyph{LeftBrace}}
\Run{225.529}{625.329}{MathItalic12}{11.955}{\char22\relax}
\Run{232.571}{625.329}{RomanRegular12}{11.955}{(}
\Run{237.126}{625.329}{MathItalic12}{11.955}{E}
\Run{246.487}{625.329}{RomanRegular12}{11.955}{)}
\Run{251.042}{625.329}{MathItalic12}{11.955}{\char59\relax}
\Run{256.29}{625.329}{RomanRegular12}{11.955}{1}
\Run{264.802}{625.329}{MathSymbols10}{11.955}{\Glyph{Minus}}
\Run{276.757}{625.329}{MathItalic12}{11.955}{\char22\relax}
\Run{283.799}{625.329}{RomanRegular12}{11.955}{(}
\Run{288.354}{625.329}{MathItalic12}{11.955}{E}
\Run{297.727}{625.329}{RomanRegular12}{11.955}{)}
\Run{302.282}{625.329}{MathSymbols10}{11.955}{\Glyph{RightBrace}}
\Run{311.583}{625.329}{MathSymbols10}{11.955}{\Glyph{Leq}}
\Run{324.208}{625.329}{RomanRegular12}{11.955}{\Fit{39.141}{(1 + 2Φ}}
\Run{363.311}{620.393}{MathSymbols8}{7.97}{\Glyph{Minus}}
\Run{369.894}{620.393}{RomanRegular8}{7.97}{1}
\Run{363.311}{628.285}{MathItalic8}{7.97}{n}
\Run{374.63}{625.329}{RomanRegular12}{11.955}{)}
\Run{379.185}{625.329}{MathItalic12}{11.955}{\char34\relax}
\Run{384.66}{627.122}{MathItalic8}{7.97}{n}
\Run{390.297}{625.329}{RomanRegular12}{11.955}{(}
\Run{394.852}{625.329}{MathItalic12}{11.955}{E}
\Run{404.225}{625.329}{RomanRegular12}{11.955}{)}
\Run{408.78}{625.329}{MathItalic12}{11.955}{\char58\relax}
\Run{74.458}{647.327}{RomanRegular12}{11.955}{\Fit{78.498}{This proves (i).}}
\Run{86.835}{661.274}{RomanRegular12}{11.955}{\Fit{147.408}{Suppose (ii) fails for nonzero}}
\Run{238.128}{661.274}{MathItalic12}{11.955}{\char23\relax}
\Run{244.022}{661.274}{MathItalic12}{11.955}{\char59\relax}
\Run{249.258}{661.274}{MathItalic12}{11.955}{\char26\relax}
\Run{258.619}{661.274}{MathSymbols10}{11.955}{\Glyph{MuchLess}}
\Run{273.898}{661.274}{MathItalic12}{11.955}{\char22\relax}
\Run{280.94}{661.274}{RomanRegular12}{11.955}{\Fit{35.112}{. Then}}
\Run{319.938}{661.274}{MathItalic12}{11.955}{g}
\Run{325.53}{663.068}{RomanRegular8}{7.97}{\#}
\Run{333.085}{661.274}{MathItalic12}{11.955}{\char23\relax}
\Run{342.948}{661.274}{MathSymbols10}{11.955}{\Glyph{Perp}}
\Run{355.573}{661.274}{MathItalic12}{11.955}{\char26\relax}
\Run{365.496}{661.274}{RomanRegular12}{11.955}{\Fit{44.868}{for every}}
\Run{414.261}{661.274}{MathItalic12}{11.955}{g}
\Run{423.61}{661.274}{MathSymbols10}{11.955}{\Glyph{In}}
\Run{434.908}{661.274}{MathItalic12}{11.955}{G}
\Run{444.123}{663.068}{RomanRegular8}{7.97}{0}
\Run{448.855}{661.274}{RomanRegular12}{11.955}{\Fit{89.903}{. By countability,}}
\Run{74.88}{675.222}{RomanRegular12}{11.973}{\Fit{97.092}{there is a Borel set}}
\Run{175.876}{675.222}{MathItalic12}{11.955}{F}
\Run{188.978}{675.222}{RomanRegular12}{11.973}{\Fit{48}{such that}}
\Run{240.872}{675.222}{MathItalic12}{11.955}{\char26\relax}
\Run{246.91}{675.222}{RomanRegular12}{11.973}{(}
\Run{251.476}{675.222}{MathItalic12}{11.955}{F}
\Run{260.68}{670.884}{MathItalic8}{7.97}{c}
\Run{264.846}{675.222}{RomanRegular12}{11.973}{\Fit{57.509}{) = 0 and (}}
\Run{322.337}{675.222}{MathItalic12}{11.955}{g}
\Run{327.942}{677.015}{RomanRegular8}{7.97}{\#}
\Run{335.497}{675.222}{MathItalic12}{11.955}{\char23\relax}
\Run{342.035}{675.222}{RomanRegular12}{11.973}{\Fit{9.137}{)(}}
\Run{351.167}{675.222}{MathItalic12}{11.955}{F}
\Run{360.371}{675.222}{RomanRegular12}{11.973}{\Fit{60.447}{) = 0 for all}}
\Run{424.696}{675.222}{MathItalic12}{11.955}{g}
\Run{434.057}{675.222}{MathSymbols10}{11.955}{\Glyph{In}}
\Run{445.343}{675.222}{MathItalic12}{11.955}{G}
\Run{454.576}{677.015}{RomanRegular8}{7.97}{0}
\Run{459.308}{675.222}{RomanRegular12}{11.973}{\Fit{78.122}{. The Borel set}}
\Run{74.88}{689.17}{MathItalic12}{11.955}{U}
\Run{87.399}{689.17}{RomanRegular12}{11.835}{=}
\Run{99.643}{681.2}{LargeSymbols}{9.963}{\Glyph{UnionText}}
\Run{107.945}{691.66}{MathItalic8}{7.97}{g}
\Run{112.265}{691.66}{MathSymbols8}{7.97}{\Glyph{In}}
\Run{117.908}{691.66}{MathItalic8}{7.97}{G}
\Run{124.505}{692.767}{RomanRegular6}{5.978}{0}
\Run{131.147}{689.17}{MathItalic12}{11.955}{g}
\Run{137.184}{689.17}{MathItalic12}{11.955}{F}
\Run{149.947}{689.17}{RomanRegular12}{11.835}{\Fit{7.709}{is}}
\Run{161.22}{689.17}{MathItalic12}{11.955}{G}
\Run{170.454}{690.963}{RomanRegular8}{7.97}{0}
\Run{175.186}{689.17}{RomanRegular12}{11.835}{\Fit{112.146}{-invariant and satisfies}}
\Run{290.878}{689.17}{MathItalic12}{11.955}{\char26\relax}
\Run{296.916}{689.17}{RomanRegular12}{11.835}{(}
\Run{301.377}{689.17}{MathItalic12}{11.955}{U}
\Run{310.576}{689.17}{RomanRegular12}{11.835}{)}
\Run{318.358}{689.17}{MathItalic12}{11.955}{\char62\relax}
\Run{330.784}{689.17}{RomanRegular12}{11.835}{\Fit{27.791}{0 and}}
\Run{362.126}{689.17}{MathItalic12}{11.955}{\char23\relax}
\Run{368.664}{689.17}{RomanRegular12}{11.835}{(}
\Run{373.125}{689.17}{MathItalic12}{11.955}{U}
\Run{382.324}{689.17}{RomanRegular12}{11.835}{\Fit{154.816}{) = 0. Since both measures are}}
\Run{74.88}{703.173}{RomanRegular12}{11.943}{\Fit{257.239}{nonzero and absolutely continuous with respect to}}
\Run{335.985}{703.173}{MathItalic12}{11.955}{\char22\relax}
\Run{343.028}{703.173}{RomanRegular12}{11.943}{\Fit{57.115}{, we have 0}}
\Run{403.463}{703.173}{MathItalic12}{11.955}{\char60\relax}
\Run{415.896}{703.173}{MathItalic12}{11.955}{\char22\relax}
\Run{422.932}{703.173}{RomanRegular12}{11.943}{(}
\Run{427.475}{703.173}{MathItalic12}{11.955}{U}
\Run{436.674}{703.173}{RomanRegular12}{11.943}{)}
\Run{444.538}{703.173}{MathItalic12}{11.955}{\char60\relax}
\Run{456.963}{703.173}{RomanRegular12}{11.943}{\Fit{80.178}{1, contradicting}}
\Run{73.51}{717.12}{RomanRegular12}{11.955}{\Fit{15.613}{(i).}}
\Run{527.822}{717.12}{AMSOperators}{11.955}{\Glyph{QEDSquare}}
\EndPage

% Original PDF page 7
\BeginPage
\Run{225.652}{60.932}{RomanRegular9}{8.966}{\Fit{160.687}{POINTWISE-DIMENSION RIGIDITY}}
\Run{532.5}{60.932}{RomanRegular9}{8.966}{7}
\Run{86.835}{84.842}{RomanRegular12}{12.021}{\Fit{450.339}{The invariance assertion in (i) concerns invariant Borel sets; it does not assert that the}}
\Run{74.88}{98.79}{RomanRegular12}{11.907}{\Fit{71.75}{maps preserve}}
\Run{150.525}{98.79}{MathItalic12}{11.955}{\char22\relax}
\Run{161.458}{98.79}{RomanRegular12}{11.907}{\Fit{216.413}{or are globally nonsingular with respect to}}
\Run{381.716}{98.79}{MathItalic12}{11.955}{\char22\relax}
\Run{388.759}{98.79}{RomanRegular12}{11.907}{\Fit{148.375}{. The overlap assertion (ii) is}}
\Run{74.88}{112.738}{RomanRegular12}{11.943}{\Fit{408.551}{the property used below. The proof also works with any prescribed subgroup of}}
\Run{487.303}{112.738}{RomanRegular12}{11.955}{\Fit{28.609}{BiLip}}
\Run{515.914}{112.738}{RomanRegular12}{11.943}{(}
\Run{520.457}{112.738}{Blackboard}{11.955}{\char82\relax}
\Run{529.091}{108.399}{MathItalic8}{7.97}{d}
\Run{533.947}{112.738}{RomanRegular12}{11.943}{)}
\Run{74.88}{126.685}{RomanRegular12}{11.955}{\Fit{267.259}{if all verified overlaps use maps from that subgroup.}}
\Run{86.835}{140.633}{RomanRegular12}{11.955}{\Fit{338.727}{Uniform pairwise coupling follows by choosing the product kernel.}}
\Run{74.88}{161.847}{RomanBold12}{11.955}{\Fit{80.769}{Corollary 2.5.}}
\Run{160.635}{161.847}{RomanItalic12}{11.955}{\Fit{40.349}{Suppose}}
\Run{205.574}{161.847}{RomanRegular12}{11.955}{(}
\Run{210.129}{161.847}{RomanRegular12}{11.955}{\Fit{11.716}{14}}
\Run{221.845}{161.847}{RomanRegular12}{11.955}{)}
\Run{230.585}{161.847}{RomanItalic12}{11.955}{\Fit{100.579}{holds and, for some}}
\Run{335.348}{161.847}{MathItalic12}{11.955}{\char20\relax}
\Run{345.414}{161.847}{MathItalic12}{11.955}{\char62\relax}
\Run{357.848}{161.847}{RomanRegular12}{11.955}{0}
\Run{367.89}{161.847}{RomanItalic12}{11.955}{\Fit{18.531}{and}}
\Run{390.605}{161.847}{MathItalic12}{11.955}{n}
\Run{397.485}{163.64}{MathItalic8}{7.97}{k}
\Run{405.926}{161.847}{MathSymbols10}{11.955}{\Glyph{Arrow}}
\Run{421.205}{161.847}{MathSymbols10}{11.955}{\Glyph{Infinity}}
\Run{433.16}{161.847}{RomanItalic12}{11.955}{,}
\Run{295.902}{181.187}{MathItalic12}{11.955}{c}
\Run{300.94}{182.98}{MathItalic8}{7.97}{n}
\Run{306.078}{184.386}{MathItalic6}{5.978}{k}
\Run{310.651}{182.98}{MathItalic8}{7.97}{\char59\relax}
\Run{313.002}{182.98}{MathItalic8}{7.97}{i}
\Run{315.887}{182.98}{MathItalic8}{7.97}{j}
\Run{323.59}{181.187}{MathSymbols10}{11.955}{\Glyph{Geq}}
\Run{336.215}{181.187}{MathItalic12}{11.955}{\char20\relax}
\Run{342.957}{181.187}{MathItalic12}{11.955}{\char58\relax}
\Run{517.683}{181.187}{RomanRegular12}{11.955}{\Fit{20.826}{(23)}}
\Run{272.767}{181.187}{RomanRegular12}{11.955}{\Fit{13.33}{inf}}
\Run{265.801}{188.294}{MathItalic8}{7.97}{i}
\Run{268.686}{188.294}{MathItalic8}{7.97}{\char59\relax}
\Run{271.037}{188.294}{MathItalic8}{7.97}{j}
\Run{274.927}{188.294}{MathSymbols8}{7.97}{\Glyph{In}}
\Run{280.57}{188.294}{MathItalic8}{7.97}{I}
\Run{284.238}{189.29}{MathItalic6}{5.978}{n}
\Run{288.838}{191.382}{MathItalic6}{5.978}{k}
\Run{73.038}{207.003}{RomanItalic12}{11.955}{\Fit{167.528}{Then all conclusions of Theorem}}
\Run{244.751}{207.003}{RomanItalic12}{11.955}{\Fit{15.542}{2.4}}
\Run{264.477}{207.003}{RomanItalic12}{11.955}{\Fit{24.508}{hold.}}
\Run{74.88}{228.217}{RomanItalic12}{11.955}{\Fit{30.797}{Proof.}}
\Run{110.223}{228.217}{RomanRegular12}{12.074}{\Fit{182.744}{At the distinguished levels choose}}
\Run{298.624}{228.217}{MathItalic12}{11.955}{K}
\Run{308.583}{230.01}{MathItalic8}{7.97}{n}
\Run{314.219}{228.217}{RomanRegular12}{12.074}{(}
\Run{318.862}{228.217}{MathItalic12}{11.955}{i}
\Run{322.855}{228.217}{MathItalic12}{11.955}{\char59\relax}
\Run{328.103}{228.217}{MathItalic12}{11.955}{j}
\Run{333.616}{228.217}{RomanRegular12}{12.074}{\Fit{20.243}{) =}}
\Run{360.145}{228.217}{MathItalic12}{11.955}{p}
\Run{366.02}{230.01}{MathItalic8}{7.97}{n}
\Run{371.161}{230.01}{MathItalic8}{7.97}{\char59\relax}
\Run{373.512}{230.01}{MathItalic8}{7.97}{j}
\Run{383.545}{228.217}{RomanRegular12}{12.074}{\Fit{19.243}{and}}
\Run{408.435}{228.217}{MathItalic12}{11.955}{b}
\Run{413.412}{230.01}{MathItalic8}{7.97}{n}
\Run{418.553}{230.01}{MathItalic8}{7.97}{\char59\relax}
\Run{420.904}{230.01}{MathItalic8}{7.97}{i}
\Run{423.789}{230.01}{MathItalic8}{7.97}{j}
\Run{434.467}{228.217}{RomanRegular12}{12.074}{=}
\Run{450.054}{228.217}{MathItalic12}{11.955}{\char20\relax}
\Run{456.792}{228.217}{RomanRegular12}{12.074}{.}
\Run{470.559}{228.217}{RomanRegular12}{12.074}{\Fit{66.581}{For a cut of}}
\Run{74.88}{242.164}{RomanRegular12}{12.074}{\Fit{57.069}{probability}}
\Run{136.712}{242.164}{MathItalic12}{11.955}{p}
\Run{142.587}{242.164}{RomanRegular12}{12.074}{\Fit{81.69}{, its quotient is}}
\Run{229.052}{242.164}{MathItalic12}{11.955}{\char20\relax}
\Run{235.795}{242.164}{MathItalic12}{11.955}{p}
\Run{241.666}{242.164}{RomanRegular12}{12.074}{\Fit{10.621}{(1}}
\Run{255.532}{242.164}{MathSymbols10}{11.955}{\Glyph{Minus}}
\Run{268.085}{242.164}{MathItalic12}{11.955}{p}
\Run{273.958}{242.164}{RomanRegular12}{12.074}{)}
\Run{278.601}{242.164}{MathItalic12}{11.955}{\char61\relax}
\Run{286.456}{242.164}{RomanRegular12}{11.955}{\Fit{19.511}{min}}
\Run{306.014}{242.164}{MathSymbols10}{11.955}{\Glyph{LeftBrace}}
\Run{311.992}{242.164}{MathItalic12}{11.955}{p}
\Run{317.862}{242.164}{MathItalic12}{11.955}{\char59\relax}
\Run{323.111}{242.164}{RomanRegular12}{12.074}{1}
\Run{332.334}{242.164}{MathSymbols10}{11.955}{\Glyph{Minus}}
\Run{344.887}{242.164}{MathItalic12}{11.955}{p}
\Run{350.757}{242.164}{MathSymbols10}{11.955}{\Glyph{RightBrace}}
\Run{361.548}{242.164}{RomanRegular12}{12.074}{=}
\Run{375.646}{242.164}{MathItalic12}{11.955}{\char20\relax}
\Run{384.385}{242.164}{RomanRegular12}{11.955}{\Fit{21.794}{max}}
\Run{406.383}{242.164}{MathSymbols10}{11.955}{\Glyph{LeftBrace}}
\Run{412.36}{242.164}{MathItalic12}{11.955}{p}
\Run{418.23}{242.164}{MathItalic12}{11.955}{\char59\relax}
\Run{423.464}{242.164}{RomanRegular12}{12.074}{1}
\Run{432.687}{242.164}{MathSymbols10}{11.955}{\Glyph{Minus}}
\Run{445.24}{242.164}{MathItalic12}{11.955}{p}
\Run{451.11}{242.164}{MathSymbols10}{11.955}{\Glyph{RightBrace}}
\Run{461.894}{242.164}{MathSymbols10}{11.955}{\Glyph{Geq}}
\Run{476.013}{242.164}{MathItalic12}{11.955}{\char20\relax}
\Run{482.755}{242.164}{MathItalic12}{11.955}{\char61\relax}
\Run{488.602}{242.164}{RomanRegular12}{12.074}{\Fit{48.96}{2. Apply}}
\Run{74.458}{256.112}{RomanRegular12}{11.955}{\Fit{45.525}{Theorem}}
\Run{123.881}{256.112}{RomanRegular12}{11.955}{\Fit{14.968}{2.4}}
\Run{138.849}{256.112}{RomanRegular12}{11.955}{.}
\Run{527.835}{256.112}{AMSOperators}{11.955}{\Glyph{QEDSquare}}
\Run{74.234}{277.326}{RomanItalic12}{12.074}{\Fit{39.961}{Remark}}
\Run{120.572}{277.326}{RomanRegular12}{12.074}{\Fit{15.267}{2.6}}
\Run{135.84}{277.326}{RomanItalic12}{12.074}{.}
\Run{145.217}{277.326}{RomanRegular12}{12.074}{\Fit{83.946}{Under Theorem}}
\Run{234.504}{277.326}{RomanRegular12}{12.074}{\Fit{15.267}{2.4}}
\Run{249.771}{277.326}{RomanRegular12}{12.074}{\Fit{130.845}{, every actual coefficient}}
\Run{385.93}{277.326}{MathItalic12}{11.955}{c}
\Run{390.968}{279.119}{MathItalic8}{7.97}{n}
\Run{396.109}{279.119}{MathItalic8}{7.97}{\char59\relax}
\Run{398.46}{279.119}{MathItalic8}{7.97}{i}
\Run{401.345}{279.119}{MathItalic8}{7.97}{j}
\Run{411.069}{277.326}{RomanRegular12}{12.074}{\Fit{75.215}{is positive, by}}
\Run{491.727}{277.326}{RomanRegular12}{11.955}{(}
\Run{496.282}{277.326}{RomanRegular12}{11.955}{\Fit{11.716}{19}}
\Run{507.998}{277.326}{RomanRegular12}{11.955}{)}
\Run{517.883}{277.326}{RomanRegular12}{12.074}{\Fit{19.243}{and}}
\Run{74.88}{291.273}{MathItalic12}{11.955}{\char23\relax}
\Run{80.663}{293.067}{MathItalic8}{7.97}{n}
\Run{85.804}{293.067}{MathItalic8}{7.97}{\char59\relax}
\Run{88.155}{293.067}{MathItalic8}{7.97}{i}
\Run{91.535}{291.273}{MathItalic12}{11.955}{\char59\relax}
\Run{96.783}{291.273}{MathItalic12}{11.955}{\char23\relax}
\Run{102.563}{293.067}{MathItalic8}{7.97}{n}
\Run{107.704}{293.067}{MathItalic8}{7.97}{\char59\relax}
\Run{110.055}{293.067}{MathItalic8}{7.97}{j}
\Run{120.434}{291.273}{MathSymbols10}{11.955}{\Glyph{MuchLess}}
\Run{138.391}{291.273}{MathItalic12}{11.955}{\char22\relax}
\Run{145.431}{291.273}{RomanRegular12}{12.074}{.}
\Run{158.674}{291.273}{RomanRegular12}{12.074}{\Fit{308.248}{There need not be a uniform lower bound over all pairs.}}
\Run{476.848}{291.273}{RomanRegular12}{12.074}{\Fit{61.935}{In contrast,}}
\Run{74.575}{305.221}{RomanRegular12}{12.074}{\Fit{101.14}{verification weights}}
\Run{180.558}{305.221}{MathItalic12}{11.955}{b}
\Run{185.535}{307.014}{MathItalic8}{7.97}{n}
\Run{190.676}{307.014}{MathItalic8}{7.97}{\char59\relax}
\Run{193.027}{307.014}{MathItalic8}{7.97}{i}
\Run{195.912}{307.014}{MathItalic8}{7.97}{j}
\Run{205.147}{305.221}{RomanRegular12}{12.074}{\Fit{331.99}{and kernel entries may vanish: the theorem need only use the}}
\Run{74.88}{319.169}{RomanRegular12}{11.847}{\Fit{462.309}{selected edges. For equal atom probabilities, a simple random walk on a regular graph with}}
\Run{74.88}{333.117}{RomanRegular12}{11.955}{\Fit{104.775}{conductance at least}}
\Run{183.565}{333.117}{MathItalic12}{11.955}{h}
\Run{194.205}{333.117}{RomanRegular12}{11.955}{\Fit{173.47}{and verified edge overlaps at least}}
\Run{371.572}{333.117}{MathItalic12}{11.955}{\char20\relax}
\Run{382.224}{333.117}{RomanRegular12}{11.955}{\Fit{37.133}{gives Φ}}
\Run{419.312}{334.91}{MathItalic8}{7.97}{n}
\Run{428.269}{333.117}{MathSymbols10}{11.955}{\Glyph{Geq}}
\Run{440.894}{333.117}{MathItalic12}{11.955}{\char20\relax}
\Run{447.636}{333.117}{MathItalic12}{11.955}{h}
\Run{454.379}{333.117}{RomanRegular12}{11.955}{.}
\Run{86.835}{354.33}{RomanRegular12}{11.955}{\Fit{393.876}{Nonconstant pointwise dimensions force every such graph test to degenerate.}}
\Run{74.88}{375.544}{RomanBold12}{12.074}{\Fit{82.677}{Corollary 2.7.}}
\Run{162.703}{375.544}{RomanItalic12}{12.074}{\Fit{374.402}{If either pointwise dimension is not essentially constant, then for every}}
\Run{74.126}{389.491}{RomanItalic12}{11.871}{\Fit{462.696}{information-generating sequence as above and every choice of reversible kernels and verified}}
\Run{74.114}{403.439}{RomanItalic12}{11.955}{\Fit{40.349}{weights,}}
\Run{118.647}{403.439}{RomanRegular12}{11.955}{Φ}
\Run{127.102}{405.232}{MathItalic8}{7.97}{n}
\Run{136.059}{403.439}{MathSymbols10}{11.955}{\Glyph{Arrow}}
\Run{151.338}{403.439}{RomanRegular12}{11.955}{0}
\Run{157.196}{403.439}{RomanItalic12}{11.955}{.}
\Run{74.88}{424.653}{RomanItalic12}{11.955}{\Fit{30.797}{Proof.}}
\Run{110.656}{424.653}{RomanRegular12}{11.835}{\Fit{428.118}{Choose a rational dimension sublevel set with measure strictly between zero and one,}}
\Run{74.88}{438.6}{RomanRegular12}{11.955}{\Fit{59.633}{and apply (}}
\Run{134.513}{438.6}{RomanRegular12}{11.955}{\Fit{11.716}{21}}
\Run{146.229}{438.6}{RomanRegular12}{11.955}{\Fit{7.807}{).}}
\Run{527.851}{438.6}{AMSOperators}{11.955}{\Glyph{QEDSquare}}
\Run{74.88}{460.544}{RomanRegular12}{11.835}{\Fit{17.855}{2.3.}}
\Run{98.582}{460.544}{RomanBold12}{11.835}{\Fit{216.818}{A strict comparison of graph weights.}}
\Run{321.258}{460.544}{RomanRegular12}{11.835}{\Fit{216.232}{The next example separates the criteria for}}
\Run{74.88}{474.492}{RomanRegular12}{11.865}{\Fit{462.285}{a fixed observation sequence. Its measure is atomic, so it tests the assumptions rather than}}
\Run{74.88}{488.44}{RomanRegular12}{11.955}{\Fit{208.857}{providing a new dimension computation.}}
\Run{74.88}{509.653}{RomanBold12}{11.835}{\Fit{73.741}{Example 2.8.}}
\Run{152.745}{509.653}{RomanRegular12}{11.835}{\Fit{300.775}{There are a compactly supported atomic probability measure}}
\Run{456.237}{509.653}{MathItalic12}{11.955}{\char22\relax}
\Run{466.071}{509.653}{RomanRegular12}{11.835}{\Fit{71.058}{and increasing}}
\Run{74.88}{523.601}{RomanRegular12}{11.955}{\Fit{270.056}{countably generated atomic sigma-fields determining}}
\Run{348.833}{523.601}{MathItalic12}{11.955}{X}
\Run{362.809}{523.601}{MathSymbols10}{11.955}{\Glyph{Similar}}
\Run{375.434}{523.601}{MathItalic12}{11.955}{\char22\relax}
\Run{386.385}{523.601}{RomanRegular12}{11.955}{\Fit{122.983}{such that, at every level}}
\Run{513.277}{523.601}{MathItalic12}{11.955}{n}
\Run{520.271}{523.601}{RomanRegular12}{11.955}{,}
\Run{237.4}{542.941}{RomanRegular12}{11.955}{\Fit{13.33}{inf}}
\Run{323.631}{542.941}{RomanRegular12}{11.955}{Φ}
\Run{332.072}{538.005}{RomanRegular8}{7.97}{\Fit{17.168}{prod}}
\Run{353.07}{542.941}{RomanRegular12}{11.955}{\Fit{18.291}{= 0}}
\Run{371.361}{542.941}{MathItalic12}{11.955}{\char59\relax}
\Run{332.072}{545.897}{MathItalic8}{7.97}{n}
\Run{239.928}{549.871}{MathItalic8}{7.97}{i}
\Run{242.813}{549.871}{MathItalic8}{7.97}{\char59\relax}
\Run{245.164}{549.871}{MathItalic8}{7.97}{j}
\Run{253.568}{542.941}{MathItalic12}{11.955}{c}
\Run{258.606}{544.735}{MathItalic8}{7.97}{n}
\Run{263.747}{544.735}{MathItalic8}{7.97}{\char59\relax}
\Run{266.098}{544.735}{MathItalic8}{7.97}{i}
\Run{268.983}{544.735}{MathItalic8}{7.97}{j}
\Run{276.683}{542.941}{RomanRegular12}{11.955}{\Fit{18.291}{= 0}}
\Run{294.974}{542.941}{MathItalic12}{11.955}{\char59\relax}
\Run{74.458}{567.772}{RomanRegular12}{11.835}{\Fit{197.112}{whereas suitable reversible kernels with}}
\Run{275.229}{567.772}{MathItalic12}{11.955}{b}
\Run{280.206}{569.566}{MathItalic8}{7.97}{n}
\Run{285.347}{569.566}{MathItalic8}{7.97}{\char59\relax}
\Run{287.698}{569.566}{MathItalic8}{7.97}{i}
\Run{290.583}{569.566}{MathItalic8}{7.97}{j}
\Run{298.283}{567.772}{RomanRegular12}{11.835}{=}
\Run{310.527}{567.772}{MathItalic12}{11.955}{c}
\Run{315.565}{569.566}{MathItalic8}{7.97}{n}
\Run{320.706}{569.566}{MathItalic8}{7.97}{\char59\relax}
\Run{323.057}{569.566}{MathItalic8}{7.97}{i}
\Run{325.942}{569.566}{MathItalic8}{7.97}{j}
\Run{333.971}{567.772}{RomanRegular12}{11.835}{\Fit{43.935}{satisfy Φ}}
\Run{377.901}{569.566}{MathItalic8}{7.97}{n}
\Run{386.858}{567.772}{MathSymbols10}{11.955}{\Glyph{Geq}}
\Run{399.478}{567.772}{RomanRegular12}{11.835}{1}
\Run{405.213}{567.772}{MathItalic12}{11.955}{\char61\relax}
\Run{411.066}{567.772}{RomanRegular12}{11.835}{\Fit{102.633}{64. Every individual}}
\Run{517.327}{567.772}{MathItalic12}{11.955}{c}
\Run{522.365}{569.566}{MathItalic8}{7.97}{n}
\Run{527.506}{569.566}{MathItalic8}{7.97}{\char59\relax}
\Run{529.857}{569.566}{MathItalic8}{7.97}{i}
\Run{532.742}{569.566}{MathItalic8}{7.97}{j}
\Run{74.88}{581.72}{RomanRegular12}{11.955}{\Fit{54.432}{is positive.}}
\Run{74.88}{602.934}{RomanItalic12}{11.955}{\Fit{30.797}{Proof.}}
\Run{110.662}{602.934}{RomanRegular12}{11.955}{\Fit{43.409}{For each}}
\Run{157.969}{602.934}{MathItalic12}{11.955}{k}
\Run{167.784}{602.934}{MathSymbols10}{11.955}{\Glyph{Geq}}
\Run{180.409}{602.934}{RomanRegular12}{11.955}{\Fit{72.903}{0 choose the 2}}
\Run{253.298}{598.595}{MathItalic8}{7.97}{k}
\Run{262.32}{602.934}{RomanRegular12}{11.955}{\Fit{73.62}{distinct points}}
\Run{210.93}{622.274}{MathItalic12}{11.955}{x}
\Run{217.582}{624.067}{MathItalic8}{7.97}{k}
\Run{222.205}{624.067}{MathItalic8}{7.97}{\char59\relax}
\Run{224.556}{624.067}{MathItalic8}{7.97}{r}
\Run{232.432}{622.274}{RomanRegular12}{11.955}{\Fit{18.291}{= 2}}
\Run{250.71}{617.338}{MathSymbols8}{7.97}{\Glyph{Minus}}
\Run{257.293}{617.338}{MathItalic8}{7.97}{k}
\Run{265.073}{622.274}{RomanRegular12}{11.955}{+}
\Run{276.837}{622.274}{MathItalic12}{11.955}{r}
\Run{282.432}{622.274}{RomanRegular12}{11.955}{2}
\Run{288.288}{617.338}{MathSymbols8}{7.97}{\Glyph{Minus}}
\Run{294.871}{617.338}{RomanRegular8}{7.97}{3}
\Run{299.103}{617.338}{MathItalic8}{7.97}{k}
\Run{303.726}{617.338}{MathSymbols8}{7.97}{\Glyph{Minus}}
\Run{310.309}{617.338}{RomanRegular8}{7.97}{2}
\Run{315.049}{622.274}{MathItalic12}{11.955}{\char59\relax}
\Run{343.706}{622.274}{RomanRegular12}{11.955}{0}
\Run{352.887}{622.274}{MathSymbols10}{11.955}{\Glyph{Leq}}
\Run{365.5}{622.274}{MathItalic12}{11.955}{r}
\Run{374.419}{622.274}{MathItalic12}{11.955}{\char60\relax}
\Run{386.852}{622.274}{RomanRegular12}{11.955}{2}
\Run{392.698}{617.338}{MathItalic8}{7.97}{k}
\Run{397.818}{622.274}{MathItalic12}{11.955}{\char59\relax}
\Run{74.88}{641.879}{RomanRegular12}{12.074}{\Fit{141.027}{and give each point mass 2}}
\Run{215.886}{637.541}{MathSymbols8}{7.97}{\Glyph{Minus}}
\Run{222.469}{637.541}{RomanRegular8}{7.97}{2}
\Run{226.701}{637.541}{MathItalic8}{7.97}{k}
\Run{231.324}{637.541}{MathSymbols8}{7.97}{\Glyph{Minus}}
\Run{237.907}{637.541}{RomanRegular8}{7.97}{1}
\Run{242.647}{641.879}{RomanRegular12}{12.074}{\Fit{232.131}{. The blocks are disjoint, and their masses 2}}
\Run{474.767}{637.541}{MathSymbols8}{7.97}{\Glyph{Minus}}
\Run{481.35}{637.541}{MathItalic8}{7.97}{k}
\Run{485.973}{637.541}{MathSymbols8}{7.97}{\Glyph{Minus}}
\Run{492.556}{637.541}{RomanRegular8}{7.97}{1}
\Run{501.253}{641.879}{RomanRegular12}{12.074}{\Fit{35.876}{sum to}}
\Run{74.88}{655.827}{RomanRegular12}{11.865}{\Fit{61.753}{one. Realize}}
\Run{140.538}{655.827}{MathItalic12}{11.955}{X}
\Run{155.101}{655.827}{RomanRegular12}{11.865}{\Fit{133.326}{by first choosing the block}}
\Run{292.313}{655.827}{MathItalic12}{11.955}{J}
\Run{303.221}{655.827}{RomanRegular12}{11.865}{=}
\Run{315.521}{655.827}{MathItalic12}{11.955}{k}
\Run{325.919}{655.827}{RomanRegular12}{11.865}{\Fit{211.235}{and then a uniform binary word of length}}
\Run{74.88}{669.775}{MathItalic12}{11.955}{k}
\Run{81.36}{669.775}{RomanRegular12}{11.955}{\Fit{25.536}{. Let}}
\Run{110.793}{669.775}{MathSymbols10}{11.955}{\Glyph{CalligraphicF}}
\Run{119.387}{671.568}{MathItalic8}{7.97}{n}
\Run{128.925}{669.775}{RomanRegular12}{11.955}{\Fit{29.924}{reveal}}
\Run{162.746}{669.775}{MathItalic12}{11.955}{J}
\Run{174.223}{669.775}{RomanRegular12}{11.955}{\Fit{86.568}{and the first min}}
\Run{260.851}{669.775}{MathSymbols10}{11.955}{\Glyph{LeftBrace}}
\Run{266.828}{669.775}{MathItalic12}{11.955}{n}
\Run{273.822}{669.775}{MathItalic12}{11.955}{\char59\relax}
\Run{279.07}{669.775}{MathItalic12}{11.955}{J}
\Run{286.638}{669.775}{MathSymbols10}{11.955}{\Glyph{RightBrace}}
\Run{296.513}{669.775}{RomanRegular12}{11.955}{\Fit{175.191}{bits. These sigma-fields determine}}
\Run{475.614}{669.775}{MathItalic12}{11.955}{X}
\Run{486.266}{669.775}{RomanRegular12}{11.955}{.}
\Run{86.835}{683.723}{RomanRegular12}{12.009}{\Fit{148.541}{Call a conditional atom type}}
\Run{239.252}{683.723}{MathItalic12}{11.955}{r}
\Run{248.76}{683.723}{RomanRegular12}{12.009}{\Fit{187.95}{if its conditional law is uniform on 2}}
\Run{436.688}{679.384}{MathItalic8}{7.97}{r}
\Run{445.15}{683.723}{RomanRegular12}{12.009}{\Fit{91.967}{points. Its type is}}
\Run{74.88}{697.67}{MathItalic12}{11.955}{r}
\Run{83.799}{697.67}{RomanRegular12}{11.955}{\Fit{16.988}{= (}}
\Run{100.787}{697.67}{MathItalic12}{11.955}{J}
\Run{111.009}{697.67}{MathSymbols10}{11.955}{\Glyph{Minus}}
\Run{122.976}{697.67}{MathItalic12}{11.955}{n}
\Run{129.97}{697.67}{RomanRegular12}{11.955}{)}
\Run{134.508}{699.463}{RomanRegular8}{7.97}{+}
\Run{141.592}{697.67}{RomanRegular12}{11.955}{\Fit{207.614}{. The total probabilities of the types are}}
\Run{194.959}{717.12}{MathItalic12}{11.955}{a}
\Run{201.104}{718.914}{RomanRegular8}{7.97}{0}
\Run{209.157}{717.12}{RomanRegular12}{11.955}{\Fit{18.291}{= 1}}
\Run{230.103}{717.12}{MathSymbols10}{11.955}{\Glyph{Minus}}
\Run{242.058}{717.12}{RomanRegular12}{11.955}{2}
\Run{247.9}{712.184}{MathSymbols8}{7.97}{\Glyph{Minus}}
\Run{254.483}{712.184}{MathItalic8}{7.97}{n}
\Run{259.624}{712.184}{MathSymbols8}{7.97}{\Glyph{Minus}}
\Run{266.207}{712.184}{RomanRegular8}{7.97}{1}
\Run{270.944}{717.12}{MathItalic12}{11.955}{\char59\relax}
\Run{299.601}{717.12}{MathItalic12}{11.955}{a}
\Run{305.745}{718.914}{MathItalic8}{7.97}{r}
\Run{313.62}{717.12}{RomanRegular12}{11.955}{\Fit{18.291}{= 2}}
\Run{331.899}{712.184}{MathSymbols8}{7.97}{\Glyph{Minus}}
\Run{338.482}{712.184}{MathItalic8}{7.97}{n}
\Run{343.623}{712.184}{MathSymbols8}{7.97}{\Glyph{Minus}}
\Run{350.206}{712.184}{MathItalic8}{7.97}{r}
\Run{354.263}{712.184}{MathSymbols8}{7.97}{\Glyph{Minus}}
\Run{360.846}{712.184}{RomanRegular8}{7.97}{1}
\Run{377.292}{717.12}{RomanRegular12}{11.955}{(}
\Run{381.847}{717.12}{MathItalic12}{11.955}{r}
\Run{390.766}{717.12}{MathSymbols10}{11.955}{\Glyph{Geq}}
\Run{403.39}{717.12}{RomanRegular12}{11.955}{\Fit{10.413}{1)}}
\Run{413.803}{717.12}{MathItalic12}{11.955}{\char58\relax}
\EndPage

% Original PDF page 8
\BeginPage
\Run{74.88}{60.932}{RomanRegular9}{8.966}{8}
\Run{242.137}{60.932}{RomanRegular9}{8.966}{\Fit{127.726}{Y. DU, Z. WU, AND J. YANG}}
\Run{74.458}{85.196}{RomanRegular12}{12.074}{\Fit{121.638}{Two uniform laws on 2}}
\Run{196.083}{80.857}{MathItalic8}{7.97}{r}
\Run{205.148}{85.196}{RomanRegular12}{12.074}{\Fit{29.73}{and 2}}
\Run{234.867}{80.857}{MathItalic8}{7.97}{s}
\Run{243.792}{85.196}{RomanRegular12}{12.074}{\Fit{265.97}{distinct points have optimal bi-Lipschitz overlap 2}}
\Run{509.726}{80.857}{MathSymbols8}{7.97}{\Glyph{Minus}}
\Run{516.309}{80.857}{MathSymbols8}{7.97}{\Glyph{VerticalBar}}
\Run{518.661}{80.857}{MathItalic8}{7.97}{r}
\Run{522.725}{80.857}{MathSymbols8}{7.97}{\Glyph{Minus}}
\Run{529.309}{80.857}{MathItalic8}{7.97}{s}
\Run{533.222}{80.857}{MathSymbols8}{7.97}{\Glyph{VerticalBar}}
\Run{536.075}{85.196}{RomanRegular12}{12.074}{.}
\Run{74.88}{99.143}{RomanRegular12}{11.835}{\Fit{462.715}{Indeed, the smaller support can be mapped increasingly to a subset of the larger support by}}
\Run{74.88}{113.091}{RomanRegular12}{11.835}{\Fit{462.27}{a piecewise linear bi-Lipschitz homeomorphism. Conversely, matching atoms cannot produce}}
\Run{74.88}{127.039}{RomanRegular12}{11.979}{\Fit{155.919}{a greater common mass. Thus}}
\Run{234.694}{127.039}{MathItalic12}{11.955}{c}
\Run{239.732}{128.832}{MathItalic8}{7.97}{n}
\Run{244.873}{128.832}{MathItalic8}{7.97}{\char59\relax}
\Run{247.224}{128.832}{MathItalic8}{7.97}{i}
\Run{250.109}{128.832}{MathItalic8}{7.97}{j}
\Run{257.822}{127.039}{RomanRegular12}{11.979}{\Fit{18.365}{= 2}}
\Run{276.175}{122.7}{MathSymbols8}{7.97}{\Glyph{Minus}}
\Run{282.758}{122.7}{MathSymbols8}{7.97}{\Glyph{VerticalBar}}
\Run{285.109}{122.7}{MathItalic8}{7.97}{r}
\Run{289.166}{122.7}{RomanRegular8}{7.97}{(}
\Run{292.466}{122.7}{MathItalic8}{7.97}{i}
\Run{295.351}{122.7}{RomanRegular8}{7.97}{)}
\Run{298.643}{122.7}{MathSymbols8}{7.97}{\Glyph{Minus}}
\Run{305.226}{122.7}{MathItalic8}{7.97}{r}
\Run{309.283}{122.7}{RomanRegular8}{7.97}{(}
\Run{312.574}{122.7}{MathItalic8}{7.97}{j}
\Run{316.464}{122.7}{RomanRegular8}{7.97}{)}
\Run{319.756}{122.7}{MathSymbols8}{7.97}{\Glyph{VerticalBar}}
\Run{322.604}{127.039}{RomanRegular12}{11.979}{\Fit{214.554}{, proving positivity and failure of uniform}}
\Run{74.88}{140.986}{RomanRegular12}{11.859}{\Fit{183.682}{pairwise coupling. For a single atom}}
\Run{262.442}{140.986}{MathItalic12}{11.955}{i}
\Run{270.342}{140.986}{RomanRegular12}{11.859}{\Fit{35.268}{of type}}
\Run{309.512}{140.986}{MathItalic12}{11.955}{r}
\Run{315.112}{140.986}{RomanRegular12}{11.859}{\Fit{222.35}{, the product-weight cut quotient is at most}}
\Run{74.88}{146.964}{LargeSymbols}{9.963}{\Glyph{SumText}}
\Run{491.218}{154.934}{RomanRegular12}{11.955}{\Fit{21.543}{= 0.}}
\Run{85.396}{157.425}{MathItalic8}{7.97}{s}
\Run{89.309}{157.425}{MathSymbols8}{7.97}{\Glyph{Geq}}
\Run{95.893}{157.425}{RomanRegular8}{7.97}{0}
\Run{102.623}{154.934}{MathItalic12}{11.955}{a}
\Run{108.768}{156.727}{MathItalic8}{7.97}{s}
\Run{113.182}{154.934}{RomanRegular12}{11.955}{2}
\Run{119.035}{150.596}{MathSymbols8}{7.97}{\Glyph{Minus}}
\Run{125.618}{150.596}{MathSymbols8}{7.97}{\Glyph{VerticalBar}}
\Run{127.969}{150.596}{MathItalic8}{7.97}{r}
\Run{132.034}{150.596}{MathSymbols8}{7.97}{\Glyph{Minus}}
\Run{138.618}{150.596}{MathItalic8}{7.97}{s}
\Run{142.531}{150.596}{MathSymbols8}{7.97}{\Glyph{VerticalBar}}
\Run{145.383}{154.934}{RomanRegular12}{11.955}{\Fit{115.954}{. This tends to zero as}}
\Run{265.246}{154.934}{MathItalic12}{11.955}{r}
\Run{274.164}{154.934}{MathSymbols10}{11.955}{\Glyph{Arrow}}
\Run{289.443}{154.934}{MathSymbols10}{11.955}{\Glyph{Infinity}}
\Run{305.296}{154.934}{RomanRegular12}{11.955}{\Fit{164.946}{by dominated convergence, so Φ}}
\Run{470.22}{150.596}{RomanRegular8}{7.97}{\Fit{17.168}{prod}}
\Run{470.22}{157.89}{MathItalic8}{7.97}{n}
\Run{86.835}{168.882}{RomanRegular12}{11.955}{\Fit{228.631}{Define symmetric flows on the type space by}}
\Run{394.29}{178.462}{LargeSymbols}{9.963}{\Glyph{SumDisplay}}
\Run{410.757}{188.425}{MathItalic12}{11.955}{Q}
\Run{420.028}{190.218}{MathItalic8}{7.97}{r}
\Run{423.615}{190.218}{MathItalic8}{7.97}{\char59\relax}
\Run{425.974}{190.218}{MathItalic8}{7.97}{s}
\Run{430.381}{188.425}{MathItalic12}{11.955}{\char59\relax}
\Run{178.368}{188.425}{MathItalic12}{11.955}{Q}
\Run{187.639}{190.218}{MathItalic8}{7.97}{r}
\Run{191.226}{190.218}{MathItalic8}{7.97}{\char59\relax}
\Run{193.577}{190.218}{MathItalic8}{7.97}{r}
\Run{197.641}{190.218}{RomanRegular8}{7.97}{\Fit{10.815}{+1}}
\Run{212.274}{188.425}{RomanRegular12}{11.955}{=}
\Run{224.707}{188.425}{MathItalic12}{11.955}{Q}
\Run{233.97}{190.218}{MathItalic8}{7.97}{r}
\Run{238.035}{190.218}{RomanRegular8}{7.97}{\Fit{10.815}{+1}}
\Run{248.842}{190.218}{MathItalic8}{7.97}{\char59\relax}
\Run{251.193}{190.218}{MathItalic8}{7.97}{r}
\Run{259.075}{188.425}{RomanRegular12}{11.955}{=}
\Run{271.508}{188.425}{MathItalic12}{11.955}{a}
\Run{277.646}{190.218}{MathItalic8}{7.97}{r}
\Run{281.703}{190.218}{RomanRegular8}{7.97}{\Fit{10.815}{+1}}
\Run{293.021}{188.425}{MathItalic12}{11.955}{\char61\relax}
\Run{298.879}{188.425}{RomanRegular12}{11.955}{2}
\Run{304.737}{188.425}{MathItalic12}{11.955}{\char59\relax}
\Run{333.394}{188.425}{MathItalic12}{11.955}{Q}
\Run{342.654}{190.218}{MathItalic8}{7.97}{r}
\Run{346.241}{190.218}{MathItalic8}{7.97}{\char59\relax}
\Run{348.6}{190.218}{MathItalic8}{7.97}{r}
\Run{356.468}{188.425}{RomanRegular12}{11.955}{=}
\Run{368.901}{188.425}{MathItalic12}{11.955}{a}
\Run{375.039}{190.218}{MathItalic8}{7.97}{r}
\Run{382.25}{188.425}{MathSymbols10}{11.955}{\Glyph{Minus}}
\Run{394.206}{200.601}{MathItalic8}{7.97}{s}
\Run{398.119}{200.601}{MathSymbols8}{7.97}{\Glyph{NegationSlash}}
\Run{398.119}{200.601}{RomanRegular8}{7.97}{=}
\Run{404.703}{200.601}{MathItalic8}{7.97}{r}
\Run{74.458}{218.373}{RomanRegular12}{12.074}{\Fit{178.793}{with all other entries zero. Then}}
\Run{258.43}{210.403}{LargeSymbols}{9.963}{\Glyph{SumText}}
\Run{268.946}{220.864}{MathItalic8}{7.97}{s}
\Run{275.353}{218.373}{MathItalic12}{11.955}{Q}
\Run{284.624}{220.166}{MathItalic8}{7.97}{r}
\Run{288.211}{220.166}{MathItalic8}{7.97}{\char59\relax}
\Run{290.562}{220.166}{MathItalic8}{7.97}{s}
\Run{300.482}{218.373}{RomanRegular12}{12.074}{=}
\Run{315.274}{218.373}{MathItalic12}{11.955}{a}
\Run{321.419}{220.166}{MathItalic8}{7.97}{r}
\Run{331.159}{218.373}{RomanRegular12}{12.074}{\Fit{19.243}{and}}
\Run{355.581}{218.373}{MathItalic12}{11.955}{Q}
\Run{364.853}{220.166}{MathItalic8}{7.97}{r}
\Run{368.44}{220.166}{MathItalic8}{7.97}{\char59\relax}
\Run{370.791}{220.166}{MathItalic8}{7.97}{r}
\Run{380.851}{218.373}{MathSymbols10}{11.955}{\Glyph{Geq}}
\Run{395.652}{218.373}{MathItalic12}{11.955}{a}
\Run{401.8}{220.166}{MathItalic8}{7.97}{r}
\Run{406.354}{218.373}{MathItalic12}{11.955}{\char61\relax}
\Run{412.207}{218.373}{RomanRegular12}{12.074}{\Fit{124.919}{4. This type chain has}}
\Run{74.88}{232.321}{RomanRegular12}{11.967}{\Fit{114.748}{conductance at least 1}}
\Run{189.615}{232.321}{MathItalic12}{11.955}{\char61\relax}
\Run{195.468}{232.321}{RomanRegular12}{11.967}{\Fit{341.98}{4. To see this, replace a cut by its complement if needed so that it}}
\Run{74.88}{246.268}{RomanRegular12}{11.871}{\Fit{339.867}{does not contain 0. Each consecutive interval in the cut starting at}}
\Run{418.601}{246.268}{MathItalic12}{11.955}{r}
\Run{427.52}{246.268}{MathSymbols10}{11.955}{\Glyph{Geq}}
\Run{440.142}{246.268}{RomanRegular12}{11.871}{\Fit{97.309}{1 has mass at most}}
\Run{74.587}{260.216}{RomanRegular12}{11.877}{2}
\Run{80.364}{260.216}{MathItalic12}{11.955}{a}
\Run{86.509}{262.009}{MathItalic8}{7.97}{r}
\Run{91.063}{260.216}{RomanRegular12}{11.877}{\Fit{157.669}{, while its left boundary flow is}}
\Run{252.62}{260.216}{MathItalic12}{11.955}{a}
\Run{258.765}{262.009}{MathItalic8}{7.97}{r}
\Run{263.319}{260.216}{MathItalic12}{11.955}{\char61\relax}
\Run{269.172}{260.216}{RomanRegular12}{11.877}{\Fit{269.601}{2. Summing over these intervals proves the assertion,}}
\Run{74.88}{274.164}{RomanRegular12}{11.955}{\Fit{132.416}{including for infinite cuts.}}
\Run{86.835}{288.111}{RomanRegular12}{11.955}{\Fit{213.639}{Lift the flows to the conditional atoms by}}
\Run{258.953}{301.843}{MathItalic12}{11.955}{p}
\Run{264.828}{303.636}{MathItalic8}{7.97}{n}
\Run{269.969}{303.636}{MathItalic8}{7.97}{\char59\relax}
\Run{272.32}{303.636}{MathItalic8}{7.97}{i}
\Run{281.514}{301.843}{MathItalic12}{11.955}{p}
\Run{287.389}{303.636}{MathItalic8}{7.97}{n}
\Run{292.53}{303.636}{MathItalic8}{7.97}{\char59\relax}
\Run{294.881}{303.636}{MathItalic8}{7.97}{j}
\Run{180.179}{309.93}{MathItalic12}{11.955}{q}
\Run{185.369}{311.724}{MathItalic8}{7.97}{n}
\Run{190.51}{311.724}{MathItalic8}{7.97}{\char59\relax}
\Run{192.861}{311.724}{MathItalic8}{7.97}{i}
\Run{195.746}{311.724}{MathItalic8}{7.97}{j}
\Run{203.445}{309.93}{RomanRegular12}{11.955}{=}
\Run{215.878}{309.93}{MathItalic12}{11.955}{Q}
\Run{225.142}{311.79}{MathItalic8}{7.97}{r}
\Run{229.207}{311.79}{RomanRegular8}{7.97}{(}
\Run{232.498}{311.79}{MathItalic8}{7.97}{i}
\Run{235.384}{311.79}{RomanRegular8}{7.97}{)}
\Run{238.675}{311.79}{MathItalic8}{7.97}{\char59\relax}
\Run{241.026}{311.79}{MathItalic8}{7.97}{r}
\Run{245.083}{311.79}{RomanRegular8}{7.97}{(}
\Run{248.375}{311.79}{MathItalic8}{7.97}{j}
\Run{252.264}{311.79}{RomanRegular8}{7.97}{)}
\Run{302.168}{309.93}{MathItalic12}{11.955}{\char59\relax}
\Run{330.825}{309.93}{MathItalic12}{11.955}{K}
\Run{340.783}{311.724}{MathItalic8}{7.97}{n}
\Run{346.42}{309.93}{RomanRegular12}{11.955}{(}
\Run{350.975}{309.93}{MathItalic12}{11.955}{i}
\Run{354.968}{309.93}{MathItalic12}{11.955}{\char59\relax}
\Run{360.216}{309.93}{MathItalic12}{11.955}{j}
\Run{365.728}{309.93}{RomanRegular12}{11.955}{\Fit{16.988}{) =}}
\Run{386.028}{309.93}{MathItalic12}{11.955}{q}
\Run{391.214}{311.724}{MathItalic8}{7.97}{n}
\Run{396.355}{311.724}{MathItalic8}{7.97}{\char59\relax}
\Run{398.706}{311.724}{MathItalic8}{7.97}{i}
\Run{401.591}{311.724}{MathItalic8}{7.97}{j}
\Run{405.97}{309.93}{MathItalic12}{11.955}{\char61\relax}
\Run{411.828}{309.93}{MathItalic12}{11.955}{p}
\Run{417.698}{311.724}{MathItalic8}{7.97}{n}
\Run{422.839}{311.724}{MathItalic8}{7.97}{\char59\relax}
\Run{425.19}{311.724}{MathItalic8}{7.97}{i}
\Run{428.57}{309.93}{MathItalic12}{11.955}{\char58\relax}
\Run{257.242}{318.131}{MathItalic12}{11.955}{a}
\Run{263.387}{319.991}{MathItalic8}{7.97}{r}
\Run{267.444}{319.991}{RomanRegular8}{7.97}{(}
\Run{270.735}{319.991}{MathItalic8}{7.97}{i}
\Run{273.629}{319.991}{RomanRegular8}{7.97}{)}
\Run{279.802}{318.131}{MathItalic12}{11.955}{a}
\Run{285.947}{319.991}{MathItalic8}{7.97}{r}
\Run{290.012}{319.991}{RomanRegular8}{7.97}{(}
\Run{293.303}{319.991}{MathItalic8}{7.97}{j}
\Run{297.185}{319.991}{RomanRegular8}{7.97}{)}
\Run{74.458}{336.478}{RomanRegular12}{11.991}{\Fit{463.013}{This gives a reversible Markov kernel. We verify that the lifted flows have conductance at}}
\Run{74.88}{350.426}{RomanRegular12}{11.955}{\Fit{33.235}{least 1}}
\Run{108.115}{350.426}{MathItalic12}{11.955}{\char61\relax}
\Run{113.974}{350.426}{RomanRegular12}{11.955}{\Fit{67.164}{32. For a cut}}
\Run{185.047}{350.426}{MathItalic12}{11.955}{S}
\Run{196.835}{350.426}{RomanRegular12}{11.955}{\Fit{13.007}{let}}
\Run{213.752}{350.426}{MathItalic12}{11.955}{z}
\Run{219.155}{352.219}{MathItalic8}{7.97}{r}
\Run{227.612}{350.426}{RomanRegular12}{11.955}{\Fit{119.014}{be the fraction of type-}}
\Run{346.626}{350.426}{MathItalic12}{11.955}{r}
\Run{356.13}{350.426}{RomanRegular12}{11.955}{\Fit{69.603}{probability in}}
\Run{429.631}{350.426}{MathItalic12}{11.955}{S}
\Run{437.533}{350.426}{RomanRegular12}{11.955}{\Fit{47.474}{, and put}}
\Run{346.262}{360.67}{LargeSymbols}{9.963}{\Glyph{SumDisplay}}
\Run{156.194}{370.633}{MathItalic12}{11.955}{m}
\Run{169.763}{370.633}{RomanRegular12}{11.955}{\Fit{31.932}{= min}}
\Run{201.755}{370.633}{MathSymbols10}{11.955}{\Glyph{LeftBrace}}
\Run{207.733}{370.633}{MathItalic12}{11.955}{p}
\Run{213.6}{372.426}{MathItalic8}{7.97}{n}
\Run{219.236}{370.633}{RomanRegular12}{11.955}{(}
\Run{223.791}{370.633}{MathItalic12}{11.955}{S}
\Run{231.681}{370.633}{RomanRegular12}{11.955}{)}
\Run{236.236}{370.633}{MathItalic12}{11.955}{\char59\relax}
\Run{241.485}{370.633}{RomanRegular12}{11.955}{1}
\Run{249.997}{370.633}{MathSymbols10}{11.955}{\Glyph{Minus}}
\Run{261.952}{370.633}{MathItalic12}{11.955}{p}
\Run{267.82}{372.426}{MathItalic8}{7.97}{n}
\Run{273.457}{370.633}{RomanRegular12}{11.955}{(}
\Run{278.012}{370.633}{MathItalic12}{11.955}{S}
\Run{285.902}{370.633}{RomanRegular12}{11.955}{)}
\Run{290.457}{370.633}{MathSymbols10}{11.955}{\Glyph{RightBrace}}
\Run{296.435}{370.633}{MathItalic12}{11.955}{\char59\relax}
\Run{325.091}{370.633}{MathItalic12}{11.955}{e}
\Run{333.843}{370.633}{RomanRegular12}{11.955}{=}
\Run{362.645}{370.633}{MathItalic12}{11.955}{a}
\Run{368.79}{372.426}{MathItalic8}{7.97}{r}
\Run{375.337}{370.633}{RomanRegular12}{11.955}{\Fit{19.511}{min}}
\Run{394.908}{370.633}{MathSymbols10}{11.955}{\Glyph{LeftBrace}}
\Run{400.885}{370.633}{MathItalic12}{11.955}{z}
\Run{406.321}{372.426}{MathItalic8}{7.97}{r}
\Run{410.875}{370.633}{MathItalic12}{11.955}{\char59\relax}
\Run{416.123}{370.633}{RomanRegular12}{11.955}{1}
\Run{424.635}{370.633}{MathSymbols10}{11.955}{\Glyph{Minus}}
\Run{436.591}{370.633}{MathItalic12}{11.955}{z}
\Run{442.022}{372.426}{MathItalic8}{7.97}{r}
\Run{446.577}{370.633}{MathSymbols10}{11.955}{\Glyph{RightBrace}}
\Run{452.555}{370.633}{MathItalic12}{11.955}{\char58\relax}
\Run{351.429}{381.592}{MathItalic8}{7.97}{r}
\Run{74.458}{397.814}{RomanRegular12}{12.074}{\Fit{209.157}{The within-type contribution is at least}}
\Run{287.986}{389.844}{LargeSymbols}{9.963}{\Glyph{SumText}}
\Run{298.502}{400.305}{MathItalic8}{7.97}{r}
\Run{303.057}{397.814}{RomanRegular12}{12.074}{(}
\Run{307.7}{397.814}{MathItalic12}{11.955}{a}
\Run{313.845}{399.607}{MathItalic8}{7.97}{r}
\Run{318.4}{397.814}{MathItalic12}{11.955}{\char61\relax}
\Run{324.252}{397.814}{RomanRegular12}{12.074}{\Fit{10.621}{4)}}
\Run{334.866}{397.814}{MathItalic12}{11.955}{z}
\Run{340.304}{399.607}{MathItalic8}{7.97}{r}
\Run{344.858}{397.814}{RomanRegular12}{12.074}{\Fit{10.621}{(1}}
\Run{358.459}{397.814}{MathSymbols10}{11.955}{\Glyph{Minus}}
\Run{370.749}{397.814}{MathItalic12}{11.955}{z}
\Run{376.183}{399.607}{MathItalic8}{7.97}{r}
\Run{380.737}{397.814}{RomanRegular12}{12.074}{)}
\Run{389.528}{397.814}{MathSymbols10}{11.955}{\Glyph{Geq}}
\Run{402.978}{397.814}{MathItalic12}{11.955}{e}
\Run{408.405}{397.814}{MathItalic12}{11.955}{\char61\relax}
\Run{414.252}{397.814}{RomanRegular12}{12.074}{\Fit{93.823}{8. Rounding each}}
\Run{512.443}{397.814}{MathItalic12}{11.955}{z}
\Run{517.881}{399.607}{MathItalic8}{7.97}{r}
\Run{526.823}{397.814}{RomanRegular12}{12.074}{\Fit{10.621}{at}}
\Run{74.294}{411.762}{RomanRegular12}{12.074}{1}
\Run{80.264}{411.762}{MathItalic12}{11.955}{\char61\relax}
\Run{86.117}{411.762}{RomanRegular12}{12.074}{\Fit{254.739}{2 gives a type cut whose smaller mass is at least}}
\Run{344.999}{411.762}{MathItalic12}{11.955}{m}
\Run{358.078}{411.762}{MathSymbols10}{11.955}{\Glyph{Minus}}
\Run{370.212}{411.762}{MathItalic12}{11.955}{e}
\Run{375.632}{411.762}{RomanRegular12}{12.074}{\Fit{161.501}{. Across each boundary of this}}
\Run{74.88}{425.709}{RomanRegular12}{11.943}{\Fit{64.918}{rounded cut,}}
\Run{143.69}{425.709}{MathItalic12}{11.955}{z}
\Run{149.128}{427.503}{MathItalic8}{7.97}{r}
\Run{153.683}{425.709}{RomanRegular12}{11.943}{\Fit{10.392}{(1}}
\Run{166.72}{425.709}{MathSymbols10}{11.955}{\Glyph{Minus}}
\Run{178.675}{425.709}{MathItalic12}{11.955}{z}
\Run{184.11}{427.503}{MathItalic8}{7.97}{s}
\Run{188.524}{425.709}{RomanRegular12}{11.943}{\Fit{16.286}{) +}}
\Run{207.46}{425.709}{MathItalic12}{11.955}{z}
\Run{212.898}{427.503}{MathItalic8}{7.97}{s}
\Run{217.312}{425.709}{RomanRegular12}{11.943}{\Fit{10.392}{(1}}
\Run{230.349}{425.709}{MathSymbols10}{11.955}{\Glyph{Minus}}
\Run{242.304}{425.709}{MathItalic12}{11.955}{z}
\Run{247.739}{427.503}{MathItalic8}{7.97}{r}
\Run{252.294}{425.709}{RomanRegular12}{11.943}{)}
\Run{260.158}{425.709}{MathSymbols10}{11.955}{\Glyph{Geq}}
\Run{272.777}{425.709}{RomanRegular12}{11.943}{1}
\Run{278.618}{425.709}{MathItalic12}{11.955}{\char61\relax}
\Run{284.471}{425.709}{RomanRegular12}{11.943}{\Fit{252.657}{4. The type conductance therefore gives a second}}
\Run{74.88}{439.657}{RomanRegular12}{11.865}{\Fit{70.255}{lower bound (}}
\Run{145.127}{439.657}{MathItalic12}{11.955}{m}
\Run{158.015}{439.657}{MathSymbols10}{11.955}{\Glyph{Minus}}
\Run{169.97}{439.657}{MathItalic12}{11.955}{e}
\Run{175.384}{439.657}{RomanRegular12}{11.865}{)}
\Run{179.868}{439.657}{MathItalic12}{11.955}{\char61\relax}
\Run{185.721}{439.657}{RomanRegular12}{11.865}{\Fit{139.038}{16 for the lifted cut flow. If}}
\Run{328.641}{439.657}{MathItalic12}{11.955}{e}
\Run{337.392}{439.657}{MathSymbols10}{11.955}{\Glyph{Geq}}
\Run{350.017}{439.657}{MathItalic12}{11.955}{m}
\Run{360.263}{439.657}{MathItalic12}{11.955}{\char61\relax}
\Run{366.099}{439.657}{RomanRegular12}{11.865}{\Fit{137.943}{2 the first bound is at least}}
\Run{507.922}{439.657}{MathItalic12}{11.955}{m}
\Run{518.168}{439.657}{MathItalic12}{11.955}{\char61\relax}
\Run{524.014}{439.657}{RomanRegular12}{11.865}{\Fit{14.743}{16;}}
\Run{74.88}{453.605}{RomanRegular12}{11.835}{\Fit{156.445}{otherwise the second is at least}}
\Run{235.152}{453.605}{MathItalic12}{11.955}{m}
\Run{245.398}{453.605}{MathItalic12}{11.955}{\char61\relax}
\Run{251.244}{453.605}{RomanRegular12}{11.835}{\Fit{286.248}{32. Finally, the only nonzero flows join equal or adjacent}}
\Run{74.88}{467.553}{RomanRegular12}{11.955}{\Fit{80.052}{types, on which}}
\Run{158.841}{467.553}{MathItalic12}{11.955}{c}
\Run{163.876}{469.346}{MathItalic8}{7.97}{n}
\Run{169.017}{469.346}{MathItalic8}{7.97}{\char59\relax}
\Run{171.368}{469.346}{MathItalic8}{7.97}{i}
\Run{174.253}{469.346}{MathItalic8}{7.97}{j}
\Run{181.953}{467.553}{MathSymbols10}{11.955}{\Glyph{Geq}}
\Run{194.578}{467.553}{RomanRegular12}{11.955}{1}
\Run{200.436}{467.553}{MathItalic12}{11.955}{\char61\relax}
\Run{206.294}{467.553}{RomanRegular12}{11.955}{\Fit{236.223}{2. Hence the overlap conductance is at least 1}}
\Run{442.517}{467.553}{MathItalic12}{11.955}{\char61\relax}
\Run{448.375}{467.553}{RomanRegular12}{11.955}{\Fit{14.968}{64.}}
\Run{527.877}{467.553}{AMSOperators}{11.955}{\Glyph{QEDSquare}}
\Run{86.835}{487.945}{RomanRegular12}{11.835}{\Fit{450.742}{The example concerns the specified filtration. It does not assert that the same atomic law}}
\Run{74.88}{501.892}{RomanRegular12}{11.835}{\Fit{462.282}{fails pairwise coupling for every possible filtration. It also distinguishes a vanishing infimum}}
\Run{74.88}{515.84}{RomanRegular12}{11.955}{\Fit{171.055}{from a zero individual coefficient.}}
\Run{74.88}{537.525}{RomanRegular12}{11.877}{\Fit{17.983}{2.4.}}
\Run{98.716}{537.525}{RomanBold12}{11.877}{\Fit{228.149}{Comparison with Host–Parreau purity.}}
\Run{332.717}{537.525}{RomanRegular12}{11.877}{\Fit{28.225}{Write}}
\Run{364.709}{537.525}{MathItalic12}{11.955}{T}
\Run{371.57}{539.318}{MathItalic8}{7.97}{t}
\Run{375.126}{537.525}{RomanRegular12}{11.877}{(}
\Run{379.619}{537.525}{MathItalic12}{11.955}{x}
\Run{386.271}{537.525}{RomanRegular12}{11.877}{\Fit{16.815}{) =}}
\Run{406.407}{537.525}{MathItalic12}{11.955}{x}
\Run{415.719}{537.525}{RomanRegular12}{11.877}{+}
\Run{427.365}{537.525}{MathItalic12}{11.955}{t}
\Run{431.592}{537.525}{RomanRegular12}{11.877}{\Fit{25.275}{. Let}}
\Run{460.77}{537.525}{MathSymbols10}{11.955}{\Glyph{CalligraphicG}}
\Run{472.497}{537.525}{RomanRegular12}{11.877}{\Fit{64.627}{be the group}}
\Run{74.88}{551.472}{RomanRegular12}{11.835}{\Fit{191.418}{of all bi-Lipschitz homeomorphisms of}}
\Run{270.152}{551.472}{Blackboard}{11.955}{\char82\relax}
\Run{278.786}{547.134}{MathItalic8}{7.97}{d}
\Run{283.642}{551.472}{RomanRegular12}{11.835}{\Fit{253.513}{. We separate a set-theoretic purity property from}}
\Run{74.88}{565.42}{RomanRegular12}{11.955}{\Fit{290.99}{the stronger requirement of positive overlap of measures.}}
\Run{74.88}{586.559}{RomanBold12}{11.835}{\Fit{82.06}{Definition 2.9.}}
\Run{161.849}{586.559}{RomanRegular12}{11.835}{\Fit{60.537}{We say that}}
\Run{226.125}{586.559}{MathItalic12}{11.955}{\char22\relax}
\Run{236.965}{586.559}{RomanRegular12}{11.835}{\Fit{7.709}{is}}
\Run{248.47}{586.559}{RomanItalic12}{11.835}{\Fit{82.88}{bi-Lipschitz pure}}
\Run{335.568}{586.559}{RomanRegular12}{11.835}{\Fit{70.507}{if for all Borel}}
\Run{409.863}{586.559}{MathItalic12}{11.955}{E}
\Run{419.236}{586.559}{MathItalic12}{11.955}{\char59\relax}
\Run{424.472}{586.559}{MathItalic12}{11.955}{F}
\Run{437.474}{586.559}{RomanRegular12}{11.835}{\Fit{22.307}{with}}
\Run{463.578}{586.559}{MathItalic12}{11.955}{\char22\relax}
\Run{470.621}{586.559}{RomanRegular12}{11.835}{(}
\Run{475.082}{586.559}{MathItalic12}{11.955}{E}
\Run{484.448}{586.559}{RomanRegular12}{11.835}{)}
\Run{488.91}{586.559}{MathItalic12}{11.955}{\char22\relax}
\Run{495.952}{586.559}{RomanRegular12}{11.835}{(}
\Run{500.414}{586.559}{MathItalic12}{11.955}{F}
\Run{509.617}{586.559}{RomanRegular12}{11.835}{)}
\Run{517.399}{586.559}{MathItalic12}{11.955}{\char62\relax}
\Run{529.825}{586.559}{RomanRegular12}{11.835}{\Fit{8.928}{0,}}
\Run{74.88}{600.507}{RomanRegular12}{11.955}{\Fit{58.329}{there exists}}
\Run{137.119}{600.507}{MathItalic12}{11.955}{\char30\relax}
\Run{147.364}{600.507}{MathSymbols10}{11.955}{\Glyph{In}}
\Run{158.662}{600.507}{MathSymbols10}{11.955}{\Glyph{CalligraphicG}}
\Run{170.39}{600.507}{RomanRegular12}{11.955}{\Fit{47.869}{such that}}
\Run{261.558}{614.836}{MathItalic12}{11.955}{\char22\relax}
\Run{268.6}{614.836}{RomanRegular12}{11.955}{(}
\Run{273.155}{614.836}{MathItalic12}{11.955}{\char30\relax}
\Run{280.089}{614.836}{RomanRegular12}{11.955}{(}
\Run{284.643}{614.836}{MathItalic12}{11.955}{E}
\Run{294.016}{614.836}{RomanRegular12}{11.955}{)}
\Run{301.225}{614.836}{MathSymbols10}{11.955}{\Glyph{Cap}}
\Run{311.854}{614.836}{MathItalic12}{11.955}{F}
\Run{321.059}{614.836}{RomanRegular12}{11.955}{)}
\Run{328.938}{614.836}{MathItalic12}{11.955}{\char62\relax}
\Run{341.371}{614.836}{RomanRegular12}{11.955}{0}
\Run{347.217}{614.836}{MathItalic12}{11.955}{\char58\relax}
\Run{517.71}{614.836}{RomanRegular12}{11.955}{\Fit{20.826}{(24)}}
\Run{74.283}{631.606}{RomanRegular12}{11.859}{\Fit{60.984}{We say that}}
\Run{139.16}{631.606}{MathItalic12}{11.955}{\char22\relax}
\Run{150.112}{631.606}{RomanRegular12}{11.859}{\Fit{16.705}{has}}
\Run{170.722}{631.606}{RomanItalic12}{11.859}{\Fit{87.724}{translation purity}}
\Run{263.046}{631.606}{RomanRegular12}{11.859}{\Fit{160.272}{if the same assertion holds with}}
\Run{427.203}{631.606}{MathItalic12}{11.955}{\char30\relax}
\Run{434.131}{631.606}{RomanRegular12}{11.859}{(}
\Run{438.61}{631.606}{MathItalic12}{11.955}{x}
\Run{445.262}{631.606}{RomanRegular12}{11.859}{\Fit{16.775}{) =}}
\Run{465.364}{631.606}{MathItalic12}{11.955}{x}
\Run{474.677}{631.606}{RomanRegular12}{11.859}{+}
\Run{486.297}{631.606}{MathItalic12}{11.955}{t}
\Run{494.432}{631.606}{RomanRegular12}{11.859}{\Fit{42.691}{for some}}
\Run{74.88}{645.554}{MathItalic12}{11.955}{t}
\Run{82.436}{645.554}{MathSymbols10}{11.955}{\Glyph{In}}
\Run{93.721}{645.554}{Blackboard}{11.955}{\char82\relax}
\Run{102.353}{641.215}{MathItalic8}{7.97}{d}
\Run{107.208}{645.554}{RomanRegular12}{11.955}{.}
\Run{86.835}{666.693}{RomanRegular12}{12.068}{\Fit{365.629}{The translation-purity formulation originates with Host and Parreau [}}
\Run{452.393}{666.693}{RomanRegular12}{11.955}{\Fit{11.716}{13}}
\Run{464.099}{666.693}{RomanRegular12}{12.068}{\Fit{74.653}{] on the circle;}}
\Run{74.88}{680.641}{RomanRegular12}{12.074}{\Fit{91.518}{see also Parreau [}}
\Run{166.384}{680.641}{RomanRegular12}{11.955}{\Fit{11.716}{23}}
\Run{178.09}{680.641}{RomanRegular12}{12.074}{\Fit{359.074}{], who stresses that purity need not imply translation ergodicity. We}}
\Run{74.88}{694.589}{RomanRegular12}{11.955}{\Fit{342.78}{use its evident Euclidean analogue. The measure-overlap condition}}
\Run{244.095}{703.571}{LargeSymbols}{9.963}{\Glyph{LeftParenBig}}
\Run{317.762}{703.571}{LargeSymbols}{9.963}{\Glyph{RightParenBig}}
\Run{250.045}{715.128}{MathItalic12}{11.955}{T}
\Run{256.906}{716.921}{MathItalic8}{7.97}{t}
\Run{260.462}{715.128}{RomanRegular12}{11.955}{(}
\Run{265.017}{715.128}{MathItalic12}{11.955}{\char22\relax}
\Run{272.059}{715.128}{MathSymbols10}{11.955}{\Glyph{VerticalBar}}
\Run{275.378}{716.921}{MathItalic8}{7.97}{E}
\Run{282.529}{715.128}{RomanRegular12}{11.955}{)}
\Run{289.738}{715.128}{MathSymbols10}{11.955}{\Glyph{Wedge}}
\Run{300.366}{715.128}{MathItalic12}{11.955}{\char22\relax}
\Run{307.408}{715.128}{MathSymbols10}{11.955}{\Glyph{VerticalBar}}
\Run{310.728}{716.921}{MathItalic8}{7.97}{F}
\Run{323.712}{715.128}{RomanRegular12}{11.955}{(}
\Run{328.267}{715.128}{Blackboard}{11.955}{\char82\relax}
\Run{336.898}{710.192}{MathItalic8}{7.97}{d}
\Run{341.754}{715.128}{RomanRegular12}{11.955}{)}
\Run{349.632}{715.128}{MathItalic12}{11.955}{\char62\relax}
\Run{362.054}{715.128}{RomanRegular12}{11.955}{0}
\Run{517.687}{715.128}{RomanRegular12}{11.955}{\Fit{20.826}{(25)}}
\Rule{257.242}{307.141}{20.169}{0.398}
\Rule{279.802}{307.141}{21.17}{0.398}
\EndPage

% Original PDF page 9
\BeginPage
\Run{225.652}{60.932}{RomanRegular9}{8.966}{\Fit{160.687}{POINTWISE-DIMENSION RIGIDITY}}
\Run{532.5}{60.932}{RomanRegular9}{8.966}{9}
\Run{74.88}{84.842}{RomanRegular12}{11.955}{\Fit{105.17}{requires more than (}}
\Run{180.05}{84.842}{RomanRegular12}{11.955}{\Fit{11.716}{24}}
\Run{191.766}{84.842}{RomanRegular12}{11.955}{\Fit{190.685}{) and should not be confused with it.}}
\Run{74.88}{106.042}{RomanBold12}{12.074}{\Fit{78.117}{Lemma 2.10.}}
\Run{158.46}{106.042}{RomanItalic12}{12.074}{\Fit{16.328}{Let}}
\Run{179.815}{106.042}{MathSymbols10}{11.955}{\Glyph{CalligraphicG}}
\Run{186.926}{107.836}{RomanRegular8}{7.97}{0}
\Run{196.719}{106.042}{RomanItalic12}{12.074}{\Fit{213.644}{be any group of Borel automorphisms of}}
\Run{415.406}{106.042}{Blackboard}{11.955}{\char82\relax}
\Run{424.04}{101.704}{MathItalic8}{7.97}{d}
\Run{428.896}{106.042}{RomanItalic12}{12.074}{\Fit{108.237}{. Suppose every two}}
\Run{74.88}{119.99}{RomanItalic12}{12.074}{\Fit{42.997}{positive-}}
\Run{117.876}{119.99}{MathItalic12}{11.955}{\char22\relax}
\Run{129.573}{119.99}{RomanItalic12}{12.074}{\Fit{19.206}{sets}}
\Run{153.432}{119.99}{MathItalic12}{11.955}{E}
\Run{162.805}{119.99}{MathItalic12}{11.955}{\char59\relax}
\Run{168.041}{119.99}{MathItalic12}{11.955}{F}
\Run{181.899}{119.99}{RomanItalic12}{12.074}{\Fit{32.925}{satisfy}}
\Run{219.477}{119.99}{MathItalic12}{11.955}{\char22\relax}
\Run{226.52}{119.99}{RomanRegular12}{12.074}{(}
\Run{231.163}{119.99}{MathItalic12}{11.955}{g}
\Run{237.2}{119.99}{MathItalic12}{11.955}{E}
\Run{249.574}{119.99}{MathSymbols10}{11.955}{\Glyph{Cap}}
\Run{260.549}{119.99}{MathItalic12}{11.955}{F}
\Run{269.746}{119.99}{RomanRegular12}{12.074}{)}
\Run{278.578}{119.99}{MathItalic12}{11.955}{\char62\relax}
\Run{291.872}{119.99}{RomanRegular12}{12.074}{0}
\Run{302.505}{119.99}{RomanItalic12}{12.074}{\Fit{45.655}{for some}}
\Run{352.806}{119.99}{MathItalic12}{11.955}{g}
\Run{363.028}{119.99}{MathSymbols10}{11.955}{\Glyph{In}}
\Run{375.198}{119.99}{MathSymbols10}{11.955}{\Glyph{CalligraphicG}}
\Run{382.3}{121.783}{RomanRegular8}{7.97}{0}
\Run{387.033}{119.99}{RomanItalic12}{12.074}{\Fit{120.772}{. Then for every Borel}}
\Run{512.449}{119.99}{MathItalic12}{11.955}{E}
\Run{526.468}{119.99}{RomanItalic12}{12.074}{\Fit{9.755}{of}}
\Run{74.88}{133.938}{RomanItalic12}{11.955}{\Fit{223.275}{positive measure there exist countably many}}
\Run{302.34}{133.938}{MathItalic12}{11.955}{g}
\Run{307.932}{135.731}{MathItalic8}{7.97}{j}
\Run{315.635}{133.938}{MathSymbols10}{11.955}{\Glyph{In}}
\Run{326.933}{133.938}{MathSymbols10}{11.955}{\Glyph{CalligraphicG}}
\Run{334.037}{135.731}{RomanRegular8}{7.97}{0}
\Run{342.954}{133.938}{RomanItalic12}{11.955}{\Fit{46.326}{such that}}
\Run{271.737}{144.045}{LargeSymbols}{9.963}{\Glyph{LeftParenBigg}}
\Run{280.888}{148.628}{LargeSymbols}{9.963}{\Glyph{UnionDisplay}}
\Run{315.121}{144.045}{LargeSymbols}{9.963}{\Glyph{RightParenBigg}}
\Run{264.694}{158.59}{MathItalic12}{11.955}{\char22\relax}
\Run{295.768}{158.59}{MathItalic12}{11.955}{g}
\Run{301.373}{160.384}{MathItalic8}{7.97}{j}
\Run{305.755}{158.59}{MathItalic12}{11.955}{E}
\Run{325.776}{158.59}{RomanRegular12}{11.955}{\Fit{18.291}{= 1}}
\Run{344.067}{158.59}{MathItalic12}{11.955}{\char58\relax}
\Run{517.693}{158.59}{RomanRegular12}{11.955}{\Fit{20.826}{(26)}}
\Run{279.071}{170.561}{MathItalic8}{7.97}{j}
\Run{282.96}{170.561}{MathSymbols8}{7.97}{\Glyph{Geq}}
\Run{289.544}{170.561}{RomanRegular8}{7.97}{1}
\Run{74.88}{190.322}{RomanItalic12}{11.955}{\Fit{30.797}{Proof.}}
\Run{110.656}{190.322}{RomanRegular12}{12.074}{\Fit{17.413}{Let}}
\Run{132.598}{190.322}{MathItalic12}{11.955}{a}
\Run{143.274}{190.322}{RomanRegular12}{12.074}{\Fit{106.2}{be the supremum of}}
\Run{254.003}{190.322}{MathItalic12}{11.955}{\char22\relax}
\Run{261.046}{190.322}{RomanRegular12}{12.074}{(}
\Run{265.69}{182.352}{LargeSymbols}{9.963}{\Glyph{UnionText}}
\Run{273.992}{185.507}{MathItalic8}{7.97}{m}
\Run{273.992}{193.278}{MathItalic8}{7.97}{j}
\Run{277.881}{193.278}{RomanRegular8}{7.97}{\Fit{10.815}{=1}}
\Run{291.187}{190.322}{MathItalic12}{11.955}{g}
\Run{296.792}{192.116}{MathItalic8}{7.97}{j}
\Run{301.174}{190.322}{MathItalic12}{11.955}{E}
\Run{310.541}{190.322}{RomanRegular12}{12.074}{\Fit{151.77}{) over all finite collections in}}
\Run{466.829}{190.322}{MathSymbols10}{11.955}{\Glyph{CalligraphicG}}
\Run{473.941}{192.116}{RomanRegular8}{7.97}{0}
\Run{478.673}{190.322}{RomanRegular12}{12.074}{\Fit{58.46}{. Choose a}}
\Run{74.88}{204.27}{RomanRegular12}{12.074}{\Fit{276.652}{sequence of finite collections with masses tending to}}
\Run{356.22}{204.27}{MathItalic12}{11.955}{a}
\Run{362.365}{204.27}{RomanRegular12}{12.074}{\Fit{45.412}{, and let}}
\Run{412.469}{204.27}{MathItalic12}{11.955}{U}
\Run{426.363}{204.27}{RomanRegular12}{12.074}{\Fit{110.993}{be the union of their}}
\Run{74.88}{218.218}{RomanRegular12}{11.925}{\Fit{69.327}{images. Then}}
\Run{148.103}{218.218}{MathItalic12}{11.955}{\char22\relax}
\Run{155.146}{218.218}{RomanRegular12}{11.925}{(}
\Run{159.675}{218.218}{MathItalic12}{11.955}{U}
\Run{168.874}{218.218}{RomanRegular12}{11.925}{\Fit{16.915}{) =}}
\Run{189.105}{218.218}{MathItalic12}{11.955}{a}
\Run{195.25}{218.218}{RomanRegular12}{11.925}{\Fit{16.19}{. If}}
\Run{215.343}{218.218}{MathItalic12}{11.955}{a}
\Run{224.812}{218.218}{MathItalic12}{11.955}{\char60\relax}
\Run{237.234}{218.218}{RomanRegular12}{11.925}{\Fit{178.491}{1, the assumed property applied to}}
\Run{419.601}{218.218}{MathItalic12}{11.955}{E}
\Run{432.863}{218.218}{RomanRegular12}{11.925}{\Fit{18.771}{and}}
\Run{455.524}{218.218}{MathItalic12}{11.955}{U}
\Run{464.723}{213.879}{MathItalic8}{7.97}{c}
\Run{472.785}{218.218}{RomanRegular12}{11.925}{\Fit{45.036}{produces}}
\Run{521.72}{218.218}{MathItalic12}{11.955}{g}
\Run{527.757}{218.218}{MathItalic12}{11.955}{E}
\Run{74.458}{232.165}{RomanRegular12}{11.955}{\Fit{22.763}{with}}
\Run{101.118}{232.165}{MathItalic12}{11.955}{\char22\relax}
\Run{108.16}{232.165}{RomanRegular12}{11.955}{(}
\Run{112.715}{232.165}{MathItalic12}{11.955}{g}
\Run{118.752}{232.165}{MathItalic12}{11.955}{E}
\Run{130.779}{232.165}{MathSymbols10}{11.955}{\Glyph{Cap}}
\Run{141.407}{232.165}{MathItalic12}{11.955}{U}
\Run{150.6}{227.827}{MathItalic8}{7.97}{c}
\Run{154.766}{232.165}{RomanRegular12}{11.955}{)}
\Run{162.644}{232.165}{MathItalic12}{11.955}{\char62\relax}
\Run{175.066}{232.165}{RomanRegular12}{11.955}{\Fit{165.867}{0, contradicting the definition of}}
\Run{344.842}{232.165}{MathItalic12}{11.955}{a}
\Run{350.987}{232.165}{RomanRegular12}{11.955}{\Fit{34.204}{. Thus}}
\Run{389.088}{232.165}{MathItalic12}{11.955}{a}
\Run{398.556}{232.165}{RomanRegular12}{11.955}{\Fit{49.507}{= 1 and (}}
\Run{448.063}{232.165}{RomanRegular12}{11.955}{\Fit{11.716}{26}}
\Run{459.779}{232.165}{RomanRegular12}{11.955}{\Fit{46.243}{) follows.}}
\Run{527.888}{232.165}{AMSOperators}{11.955}{\Glyph{QEDSquare}}
\Run{86.835}{252.688}{RomanRegular12}{12.074}{\Fit{181.866}{For a nonzero finite Borel measure}}
\Run{272.926}{252.688}{MathItalic12}{11.955}{\char22\relax}
\Run{279.969}{252.688}{RomanRegular12}{12.074}{\Fit{260.776}{, we use the standard lower and upper Hausdorff}}
\Run{74.88}{266.635}{RomanRegular12}{11.955}{\Fit{127.992}{dimensions of a measure:}}
\Run{180.922}{285.952}{RomanRegular12}{11.955}{\Fit{19.511}{dim}}
\Run{200.49}{288.443}{MathItalic8}{7.97}{H}
\Run{208.559}{285.952}{MathItalic12}{11.955}{\char22\relax}
\Run{218.924}{285.952}{RomanRegular12}{11.955}{\Fit{25.763}{= inf}}
\Run{245.524}{285.952}{MathSymbols10}{11.955}{\Glyph{LeftBrace}}
\Run{251.502}{285.952}{RomanRegular12}{11.955}{\Fit{19.511}{dim}}
\Run{271.07}{287.746}{MathItalic8}{7.97}{H}
\Run{281.131}{285.952}{MathItalic12}{11.955}{E}
\Run{293.815}{285.952}{RomanRegular12}{11.955}{:}
\Run{300.391}{285.952}{MathItalic12}{11.955}{E}
\Run{313.661}{285.952}{RomanRegular12}{11.955}{\Fit{27.15}{Borel}}
\Run{340.811}{285.952}{MathItalic12}{11.955}{\char59\relax}
\Run{349.957}{285.952}{MathItalic12}{11.955}{\char22\relax}
\Run{356.999}{285.952}{RomanRegular12}{11.955}{(}
\Run{361.554}{285.952}{MathItalic12}{11.955}{E}
\Run{370.926}{285.952}{RomanRegular12}{11.955}{)}
\Run{378.805}{285.952}{MathItalic12}{11.955}{\char62\relax}
\Run{391.226}{285.952}{RomanRegular12}{11.955}{0}
\Run{397.084}{285.952}{MathSymbols10}{11.955}{\Glyph{RightBrace}}
\Run{403.062}{285.952}{MathItalic12}{11.955}{\char59\relax}
\Run{180.922}{305.589}{RomanRegular12}{11.955}{\Fit{19.511}{dim}}
\Run{200.49}{307.382}{MathItalic8}{7.97}{H}
\Run{208.559}{305.589}{MathItalic12}{11.955}{\char22\relax}
\Run{218.924}{305.589}{RomanRegular12}{11.955}{\Fit{25.763}{= inf}}
\Run{245.524}{305.589}{MathSymbols10}{11.955}{\Glyph{LeftBrace}}
\Run{251.502}{305.589}{RomanRegular12}{11.955}{\Fit{19.511}{dim}}
\Run{271.07}{307.382}{MathItalic8}{7.97}{H}
\Run{281.131}{305.589}{MathItalic12}{11.955}{E}
\Run{293.815}{305.589}{RomanRegular12}{11.955}{:}
\Run{300.391}{305.589}{MathItalic12}{11.955}{E}
\Run{313.661}{305.589}{RomanRegular12}{11.955}{\Fit{27.15}{Borel}}
\Run{340.811}{305.589}{MathItalic12}{11.955}{\char59\relax}
\Run{349.957}{305.589}{MathItalic12}{11.955}{\char22\relax}
\Run{356.999}{305.589}{RomanRegular12}{11.955}{(}
\Run{361.554}{305.589}{Blackboard}{11.955}{\char82\relax}
\Run{370.184}{300.653}{MathItalic8}{7.97}{d}
\Run{377.696}{305.589}{MathSymbols10}{11.955}{\Glyph{SetMinus}}
\Run{386.328}{305.589}{MathItalic12}{11.955}{E}
\Run{395.701}{305.589}{RomanRegular12}{11.955}{\Fit{26.158}{) = 0}}
\Run{421.859}{305.589}{MathSymbols10}{11.955}{\Glyph{RightBrace}}
\Run{427.836}{305.589}{MathItalic12}{11.955}{\char58\relax}
\Run{74.458}{326.982}{RomanRegular12}{12.074}{\Fit{217.485}{The lower and upper packing dimensions}}
\Run{296.6}{326.982}{RomanRegular12}{11.955}{\Fit{19.511}{dim}}
\Run{316.168}{329.473}{MathItalic8}{7.97}{P}
\Run{323.211}{326.982}{MathItalic12}{11.955}{\char22\relax}
\Run{334.915}{326.982}{RomanRegular12}{12.074}{\Fit{19.243}{and}}
\Run{358.814}{326.982}{RomanRegular12}{11.955}{\Fit{19.511}{dim}}
\Run{378.382}{328.776}{MathItalic8}{7.97}{P}
\Run{385.425}{326.982}{MathItalic12}{11.955}{\char22\relax}
\Run{397.129}{326.982}{RomanRegular12}{12.074}{\Fit{140.454}{are defined analogously by}}
\Run{74.88}{340.93}{RomanRegular12}{11.955}{\Fit{69.591}{replacing dim}}
\Run{144.523}{342.723}{MathItalic8}{7.97}{H}
\Run{154.584}{340.93}{MathItalic12}{11.955}{E}
\Run{167.854}{340.93}{RomanRegular12}{11.955}{\Fit{46.171}{with dim}}
\Run{214.084}{342.723}{MathItalic8}{7.97}{P}
\Run{223.12}{340.93}{MathItalic12}{11.955}{E}
\Run{232.493}{340.93}{RomanRegular12}{11.955}{.}
\Run{74.88}{362.13}{RomanBold12}{11.853}{\Fit{98.81}{Proposition 2.11.}}
\Run{178.673}{362.13}{RomanItalic12}{11.853}{\Fit{7.956}{If}}
\Run{190.741}{362.13}{MathItalic12}{11.955}{\char22\relax}
\Run{201.976}{362.13}{RomanItalic12}{11.853}{\Fit{124.806}{is bi-Lipschitz pure, then}}
\Run{331.577}{362.13}{RomanRegular12}{11.955}{(}
\Run{336.132}{362.13}{RomanRegular12}{11.955}{2}
\Run{341.99}{362.13}{RomanRegular12}{11.955}{)}
\Run{350.726}{362.13}{RomanItalic12}{11.853}{\Fit{186.398}{holds. The same conclusion holds, in}}
\Run{74.88}{376.078}{RomanItalic12}{11.955}{\Fit{256.81}{particular, under Host–Parreau translation purity.}}
\Run{74.88}{397.278}{RomanItalic12}{11.955}{\Fit{30.797}{Proof.}}
\Run{110.232}{397.278}{RomanRegular12}{11.955}{\Fit{342.433}{The standard local-dimension characterisations (see, for example, [}}
\Run{452.664}{397.278}{RomanRegular12}{11.955}{\Fit{11.716}{22}}
\Run{464.38}{397.278}{RomanRegular12}{11.955}{,}
\Run{471.542}{397.278}{RomanRegular12}{11.955}{\Fit{11.716}{10}}
\Run{483.258}{397.278}{RomanRegular12}{11.955}{\Fit{27.318}{]) are}}
\Run{245.534}{416.978}{MathItalic12}{11.955}{d}
\Run{251.617}{419.468}{MathItalic8}{7.97}{\char22\relax}
\Run{257.209}{416.978}{MathItalic12}{11.955}{\char59\relax}
\Run{348.091}{416.978}{RomanRegular12}{11.955}{\Fit{19.511}{dim}}
\Run{367.659}{418.771}{MathItalic8}{7.97}{H}
\Run{375.727}{416.978}{MathItalic12}{11.955}{\char22\relax}
\Run{386.092}{416.978}{RomanRegular12}{11.955}{\Fit{46.47}{= ess sup}}
\Run{434.563}{416.978}{MathItalic12}{11.955}{d}
\Run{440.646}{419.468}{MathItalic8}{7.97}{\char22\relax}
\Run{446.239}{416.978}{MathItalic12}{11.955}{\char59\relax}
\Run{517.683}{416.978}{RomanRegular12}{11.955}{\Fit{20.826}{(27)}}
\Run{162.51}{416.978}{RomanRegular12}{11.955}{\Fit{19.511}{dim}}
\Run{182.078}{419.468}{MathItalic8}{7.97}{H}
\Run{190.146}{416.978}{MathItalic12}{11.955}{\char22\relax}
\Run{200.511}{416.978}{RomanRegular12}{11.955}{\Fit{42.178}{= ess inf}}
\Run{225.691}{422.955}{MathItalic8}{7.97}{\char22\relax}
\Run{412.997}{425.28}{MathItalic8}{7.97}{\char22\relax}
\Run{163.535}{442.654}{RomanRegular12}{11.955}{\Fit{19.511}{dim}}
\Run{183.103}{445.145}{MathItalic8}{7.97}{P}
\Run{190.146}{442.654}{MathItalic12}{11.955}{\char22\relax}
\Run{200.511}{442.654}{RomanRegular12}{11.955}{\Fit{42.178}{= ess inf}}
\Run{245.534}{442.654}{MathItalic12}{11.955}{d}
\Run{251.617}{444.447}{MathItalic8}{7.97}{\char22\relax}
\Run{257.209}{442.654}{MathItalic12}{11.955}{\char59\relax}
\Run{349.116}{442.654}{RomanRegular12}{11.955}{\Fit{19.511}{dim}}
\Run{368.684}{444.447}{MathItalic8}{7.97}{P}
\Run{375.727}{442.654}{MathItalic12}{11.955}{\char22\relax}
\Run{386.092}{442.654}{RomanRegular12}{11.955}{\Fit{46.47}{= ess sup}}
\Run{434.563}{442.654}{MathItalic12}{11.955}{d}
\Run{440.646}{444.447}{MathItalic8}{7.97}{\char22\relax}
\Run{446.239}{442.654}{MathItalic12}{11.955}{\char58\relax}
\Run{225.691}{448.632}{MathItalic8}{7.97}{\char22\relax}
\Run{412.997}{450.956}{MathItalic8}{7.97}{\char22\relax}
\Run{74.88}{468.834}{RomanRegular12}{12.074}{\Fit{57.752}{By Lemma}}
\Run{136.986}{468.834}{RomanRegular12}{12.074}{\Fit{21.242}{2.10}}
\Run{158.228}{468.834}{RomanRegular12}{12.074}{\Fit{136.027}{, for any positive-measure}}
\Run{298.582}{468.834}{MathItalic12}{11.955}{E}
\Run{312.3}{468.834}{RomanRegular12}{12.074}{\Fit{150.539}{there is a full-measure union}}
\Run{467.192}{468.834}{MathItalic12}{11.955}{U}
\Run{480.477}{468.834}{RomanRegular12}{12.074}{=}
\Run{493.85}{460.864}{LargeSymbols}{9.963}{\Glyph{UnionText}}
\Run{502.152}{471.325}{MathItalic8}{7.97}{j}
\Run{508.527}{468.834}{MathItalic12}{11.955}{\char30\relax}
\Run{515.455}{470.627}{MathItalic8}{7.97}{j}
\Run{519.837}{468.834}{RomanRegular12}{12.074}{(}
\Run{524.481}{468.834}{MathItalic12}{11.955}{E}
\Run{533.847}{468.834}{RomanRegular12}{12.074}{)}
\Run{74.458}{482.782}{RomanRegular12}{11.835}{\Fit{22.307}{with}}
\Run{100.686}{482.782}{MathItalic12}{11.955}{\char30\relax}
\Run{107.614}{484.575}{MathItalic8}{7.97}{j}
\Run{115.917}{482.782}{RomanRegular12}{11.835}{\Fit{421.229}{bi-Lipschitz. Since Hausdorff and packing dimensions are bi-Lipschitz invariant and}}
\Run{74.88}{496.73}{RomanRegular12}{11.955}{\Fit{156.553}{stable under countable unions,}}
\Run{147.395}{516.047}{RomanRegular12}{11.955}{\Fit{19.511}{dim}}
\Run{166.963}{517.84}{MathItalic8}{7.97}{H}
\Run{175.032}{516.047}{MathItalic12}{11.955}{\char22\relax}
\Run{185.397}{516.047}{MathSymbols10}{11.955}{\Glyph{Leq}}
\Run{198.022}{516.047}{RomanRegular12}{11.955}{\Fit{19.499}{dim}}
\Run{217.583}{517.84}{MathItalic8}{7.97}{H}
\Run{227.644}{516.047}{MathItalic12}{11.955}{U}
\Run{240.161}{516.047}{RomanRegular12}{11.955}{\Fit{31.944}{= dim}}
\Run{272.157}{517.84}{MathItalic8}{7.97}{H}
\Run{282.218}{516.047}{MathItalic12}{11.955}{E}
\Run{291.591}{516.047}{MathItalic12}{11.955}{\char59\relax}
\Run{320.24}{516.047}{RomanRegular12}{11.955}{\Fit{19.511}{dim}}
\Run{339.808}{517.84}{MathItalic8}{7.97}{P}
\Run{346.851}{516.047}{MathItalic12}{11.955}{\char22\relax}
\Run{357.216}{516.047}{MathSymbols10}{11.955}{\Glyph{Leq}}
\Run{369.841}{516.047}{RomanRegular12}{11.955}{\Fit{19.511}{dim}}
\Run{389.402}{517.84}{MathItalic8}{7.97}{P}
\Run{398.438}{516.047}{MathItalic12}{11.955}{U}
\Run{410.955}{516.047}{RomanRegular12}{11.955}{\Fit{31.944}{= dim}}
\Run{442.951}{517.84}{MathItalic8}{7.97}{P}
\Run{451.987}{516.047}{MathItalic12}{11.955}{E}
\Run{461.36}{516.047}{MathItalic12}{11.955}{\char58\relax}
\Run{74.458}{535.364}{RomanRegular12}{12.074}{\Fit{174.488}{Taking the infimum over all such}}
\Run{253.351}{535.364}{MathItalic12}{11.955}{E}
\Run{267.141}{535.364}{RomanRegular12}{12.074}{\Fit{29.583}{yields}}
\Run{301.15}{535.364}{RomanRegular12}{11.955}{\Fit{19.511}{dim}}
\Run{320.718}{537.157}{MathItalic8}{7.97}{H}
\Run{328.786}{535.364}{MathItalic12}{11.955}{\char22\relax}
\Run{340.036}{535.364}{MathSymbols10}{11.955}{\Glyph{Leq}}
\Run{353.545}{535.364}{RomanRegular12}{11.955}{\Fit{19.511}{dim}}
\Run{373.113}{537.854}{MathItalic8}{7.97}{H}
\Run{381.182}{535.364}{MathItalic12}{11.955}{\char22\relax}
\Run{392.648}{535.364}{RomanRegular12}{12.074}{\Fit{19.243}{and}}
\Run{416.309}{535.364}{RomanRegular12}{11.955}{\Fit{19.511}{dim}}
\Run{435.877}{537.157}{MathItalic8}{7.97}{P}
\Run{442.92}{535.364}{MathItalic12}{11.955}{\char22\relax}
\Run{454.17}{535.364}{MathSymbols10}{11.955}{\Glyph{Leq}}
\Run{467.679}{535.364}{RomanRegular12}{11.955}{\Fit{19.511}{dim}}
\Run{487.247}{537.854}{MathItalic8}{7.97}{P}
\Run{494.29}{535.364}{MathItalic12}{11.955}{\char22\relax}
\Run{501.333}{535.364}{RomanRegular12}{12.074}{\Fit{35.79}{. Both}}
\Run{74.88}{549.311}{RomanRegular12}{12.056}{\Fit{438.92}{reverse inequalities are automatic; hence equality holds in both cases. The identities}}
\Run{517.679}{549.311}{RomanRegular12}{11.955}{(}
\Run{522.234}{549.311}{RomanRegular12}{11.955}{\Fit{11.716}{27}}
\Run{533.95}{549.311}{RomanRegular12}{11.955}{)}
\Run{74.575}{563.259}{RomanRegular12}{11.955}{\Fit{239.522}{yield the desired almost-everywhere constancy.}}
\Run{527.833}{563.259}{AMSOperators}{11.955}{\Glyph{QEDSquare}}
\Run{86.835}{583.781}{RomanRegular12}{11.955}{\Fit{237.191}{The overlap conclusion implies purity directly.}}
\Run{74.88}{604.982}{RomanBold12}{12.074}{\Fit{89.579}{Corollary 2.12.}}
\Run{169.618}{604.982}{RomanItalic12}{12.074}{\Fit{82.019}{Under Theorem}}
\Run{256.148}{604.982}{RomanItalic12}{12.074}{\Fit{15.853}{2.4}}
\Run{272.001}{604.982}{RomanItalic12}{12.074}{,}
\Run{280.167}{604.982}{MathItalic12}{11.955}{\char22\relax}
\Run{291.727}{604.982}{RomanItalic12}{12.074}{\Fit{245.41}{is bi-Lipschitz pure. If all verified overlaps use}}
\Run{73.983}{618.929}{RomanItalic12}{11.955}{\Fit{62.92}{translations,}}
\Run{141.088}{618.929}{MathItalic12}{11.955}{\char22\relax}
\Run{152.313}{618.929}{RomanItalic12}{11.955}{\Fit{113.586}{has translation purity.}}
\Run{74.88}{640.129}{RomanItalic12}{11.955}{\Fit{30.797}{Proof.}}
\Run{110.223}{640.13}{RomanRegular12}{11.997}{\Fit{31.434}{Apply}}
\Run{145.66}{640.13}{RomanRegular12}{11.955}{(}
\Run{150.215}{640.13}{RomanRegular12}{11.955}{\Fit{11.716}{19}}
\Run{161.931}{640.13}{RomanRegular12}{11.955}{)}
\Run{170.37}{640.13}{RomanRegular12}{11.997}{\Fit{10.486}{to}}
\Run{184.747}{640.13}{MathItalic12}{11.955}{\char22\relax}
\Run{191.789}{640.13}{MathSymbols10}{11.955}{\Glyph{VerticalBar}}
\Run{195.111}{641.923}{MathItalic8}{7.97}{E}
\Run{206.16}{640.13}{RomanRegular12}{11.997}{\Fit{18.997}{and}}
\Run{229.051}{640.13}{MathItalic12}{11.955}{\char22\relax}
\Run{236.093}{640.13}{MathSymbols10}{11.955}{\Glyph{VerticalBar}}
\Run{239.415}{641.923}{MathItalic8}{7.97}{F}
\Run{246.449}{640.13}{RomanRegular12}{11.997}{\Fit{248.916}{. The positive common measure is supported on}}
\Run{499.246}{640.13}{MathItalic12}{11.955}{g}
\Run{505.283}{640.13}{MathItalic12}{11.955}{E}
\Run{517.298}{640.13}{MathSymbols10}{11.955}{\Glyph{Cap}}
\Run{527.927}{640.13}{MathItalic12}{11.955}{F}
\Run{74.88}{654.077}{RomanRegular12}{12.074}{\Fit{107.517}{and is dominated by}}
\Run{186.576}{654.077}{MathItalic12}{11.955}{\char22\relax}
\Run{193.618}{654.077}{MathSymbols10}{11.955}{\Glyph{VerticalBar}}
\Run{196.939}{655.87}{MathItalic8}{7.97}{F}
\Run{203.973}{654.077}{RomanRegular12}{12.074}{\Fit{18.267}{, so}}
\Run{226.423}{654.077}{MathItalic12}{11.955}{\char22\relax}
\Run{233.466}{654.077}{RomanRegular12}{12.074}{(}
\Run{238.11}{654.077}{MathItalic12}{11.955}{g}
\Run{244.147}{654.077}{MathItalic12}{11.955}{E}
\Run{256.366}{654.077}{MathSymbols10}{11.955}{\Glyph{Cap}}
\Run{267.197}{654.077}{MathItalic12}{11.955}{F}
\Run{276.391}{654.077}{RomanRegular12}{12.074}{)}
\Run{284.846}{654.077}{MathItalic12}{11.955}{\char62\relax}
\Run{297.763}{654.077}{RomanRegular12}{12.074}{\Fit{239.399}{0. For translation overlaps the selected group}}
\Run{74.88}{668.025}{RomanRegular12}{11.955}{\Fit{119.684}{consists of translations.}}
\Run{527.839}{668.025}{AMSOperators}{11.955}{\Glyph{QEDSquare}}
\Run{74.234}{689.225}{RomanItalic12}{12.074}{\Fit{39.961}{Remark}}
\Run{120.853}{689.225}{RomanRegular12}{12.074}{\Fit{21.242}{2.13}}
\Run{142.095}{689.225}{RomanItalic12}{12.074}{.}
\Run{151.631}{689.225}{RomanRegular12}{12.074}{\Fit{385.962}{Translation purity implies bi-Lipschitz purity, but the converse fails by}}
\Run{74.88}{703.173}{RomanRegular12}{12.056}{\Fit{45.473}{Example}}
\Run{124.243}{703.173}{RomanRegular12}{12.056}{\Fit{15.222}{4.2}}
\Run{139.466}{703.173}{RomanRegular12}{12.056}{\Fit{399.344}{. Purity and the stronger measure-overlap assertion should be kept separate;}}
\Run{74.88}{717.12}{RomanRegular12}{11.835}{\Fit{347.605}{Parreau’s examples on the circle distinguish their translation versions [}}
\Run{422.447}{717.12}{RomanRegular12}{11.955}{\Fit{11.716}{23}}
\Run{434.153}{717.12}{RomanRegular12}{11.835}{\Fit{69.148}{]. Proposition}}
\Run{506.16}{717.12}{RomanRegular12}{11.835}{\Fit{20.409}{2.11}}
\Run{529.44}{717.12}{RomanRegular12}{11.835}{\Fit{7.709}{is}}
\Rule{180.922}{287.546}{19.568}{0.398}
\Rule{180.922}{296.041}{19.568}{0.398}
\Rule{296.6}{328.576}{19.568}{0.398}
\Rule{358.814}{317.434}{19.568}{0.398}
\Rule{162.51}{418.571}{19.568}{0.398}
\Rule{245.534}{418.571}{6.083}{0.398}
\Rule{348.091}{407.429}{19.568}{0.398}
\Rule{434.563}{418.571}{6.083}{0.398}
\Rule{163.535}{444.248}{19.568}{0.398}
\Rule{245.534}{433.156}{6.083}{0.398}
\Rule{349.116}{433.106}{19.568}{0.398}
\Rule{434.563}{433.156}{6.083}{0.398}
\Rule{147.395}{506.498}{19.568}{0.398}
\Rule{320.24}{506.498}{19.568}{0.398}
\Rule{301.15}{525.815}{19.568}{0.398}
\Rule{353.545}{536.957}{19.568}{0.398}
\Rule{416.309}{525.815}{19.568}{0.398}
\Rule{467.679}{536.957}{19.568}{0.398}
\EndPage

% Original PDF page 10
\BeginPage
\Run{74.88}{60.932}{RomanRegular9}{8.966}{\Fit{9.217}{10}}
\Run{242.137}{60.932}{RomanRegular9}{8.966}{\Fit{127.726}{Y. DU, Z. WU, AND J. YANG}}
\Run{74.88}{84.842}{RomanRegular12}{11.835}{\Fit{462.727}{an application of the classical dimension characterizations. The quantitative conditional-law}}
\Run{74.88}{98.79}{RomanRegular12}{11.955}{\Fit{342.553}{hypotheses provide sufficient conditions for the stronger property (}}
\Run{417.433}{98.79}{RomanRegular12}{11.955}{\Fit{11.716}{19}}
\Run{429.149}{98.79}{RomanRegular12}{11.955}{\Fit{7.807}{).}}
\Run{74.88}{119.911}{RomanRegular12}{11.835}{\Fit{17.855}{2.5.}}
\Run{98.582}{119.911}{RomanBold12}{11.835}{\Fit{186.38}{Countable bi-Lipschitz mixtures.}}
\Run{290.819}{119.911}{RomanRegular12}{11.835}{\Fit{246.401}{The entire joint distribution of the two dimensions}}
\Run{74.88}{133.859}{RomanRegular12}{11.955}{\Fit{389.847}{is preserved when pieces of a measure are transported by bi-Lipschitz maps.}}
\Run{74.409}{154.981}{RomanBold12}{12.074}{\Fit{87.031}{Theorem 2.14.}}
\Run{166.744}{154.981}{RomanItalic12}{12.074}{\Fit{16.328}{Let}}
\Run{187.782}{154.981}{MathItalic12}{11.955}{\char23\relax}
\Run{199.066}{154.981}{RomanItalic12}{12.074}{\Fit{175.647}{be a Borel probability measure on}}
\Run{379.444}{154.981}{Blackboard}{11.955}{\char82\relax}
\Run{388.078}{150.642}{MathItalic8}{7.97}{d}
\Run{392.934}{154.981}{RomanItalic12}{12.074}{\Fit{21.047}{, let}}
\Run{418.725}{154.981}{RomanRegular12}{12.074}{(}
\Run{423.367}{154.981}{MathItalic12}{11.955}{w}
\Run{431.735}{156.774}{MathItalic8}{7.97}{j}
\Run{436.117}{154.981}{RomanRegular12}{12.074}{)}
\Run{440.76}{156.774}{MathItalic8}{7.97}{j}
\Run{444.649}{156.774}{MathSymbols8}{7.97}{\Glyph{Geq}}
\Run{451.233}{156.774}{RomanRegular8}{7.97}{1}
\Run{460.709}{154.981}{RomanItalic12}{12.074}{\Fit{76.409}{be nonnegative}}
\Run{74.198}{169.193}{RomanItalic12}{11.955}{\Fit{128.231}{Borel functions such that}}
\Run{206.612}{161.223}{LargeSymbols}{9.963}{\Glyph{SumText}}
\Run{217.128}{171.684}{MathItalic8}{7.97}{j}
\Run{223.503}{169.193}{MathItalic12}{11.955}{w}
\Run{231.871}{170.986}{MathItalic8}{7.97}{j}
\Run{239.574}{169.193}{RomanRegular12}{11.955}{\Fit{18.291}{= 1}}
\Run{262.05}{169.193}{MathItalic12}{11.955}{\char23\relax}
\Run{268.589}{169.193}{RomanItalic12}{11.955}{\Fit{139.888}{-almost everywhere, and let}}
\Run{412.661}{169.193}{MathItalic12}{11.955}{\char30\relax}
\Run{419.563}{170.986}{MathItalic8}{7.97}{j}
\Run{427.266}{169.193}{MathSymbols10}{11.955}{\Glyph{In}}
\Run{438.564}{169.193}{RomanRegular12}{11.955}{\Fit{33.164}{BiLip(}}
\Run{471.727}{169.193}{Blackboard}{11.955}{\char82\relax}
\Run{480.354}{164.855}{MathItalic8}{7.97}{d}
\Run{485.21}{169.193}{RomanRegular12}{11.955}{)}
\Run{489.765}{169.193}{RomanItalic12}{11.955}{\Fit{41.7}{. Define}}
\Run{280.392}{180.458}{LargeSymbols}{9.963}{\Glyph{SumDisplay}}
\Run{257.446}{190.421}{MathItalic12}{11.955}{\char22\relax}
\Run{267.811}{190.421}{RomanRegular12}{11.955}{=}
\Run{294.94}{190.421}{RomanRegular12}{11.955}{(}
\Run{299.495}{190.421}{MathItalic12}{11.955}{\char30\relax}
\Run{306.42}{192.214}{MathItalic8}{7.97}{j}
\Run{310.803}{190.421}{RomanRegular12}{11.955}{)}
\Run{315.355}{192.214}{RomanRegular8}{7.97}{\#}
\Run{322.91}{190.421}{RomanRegular12}{11.955}{(}
\Run{327.465}{190.421}{MathItalic12}{11.955}{w}
\Run{335.83}{192.214}{MathItalic8}{7.97}{j}
\Run{340.212}{190.421}{MathItalic12}{11.955}{\char23\relax}
\Run{346.751}{190.421}{RomanRegular12}{11.955}{)}
\Run{351.306}{190.421}{MathItalic12}{11.955}{\char58\relax}
\Run{517.687}{190.421}{RomanRegular12}{11.955}{\Fit{20.826}{(28)}}
\Run{280.235}{202.391}{MathItalic8}{7.97}{j}
\Run{284.124}{202.391}{MathSymbols8}{7.97}{\Glyph{Geq}}
\Run{290.708}{202.391}{RomanRegular8}{7.97}{1}
\Run{73.038}{219.401}{RomanItalic12}{11.955}{\Fit{328.78}{Then the joint law of the two pointwise dimensions is preserved:}}
\Run{245.192}{238.58}{RomanRegular12}{11.955}{(}
\Run{249.747}{238.58}{MathItalic12}{11.955}{d}
\Run{255.827}{241.071}{MathItalic8}{7.97}{\char22\relax}
\Run{261.419}{238.58}{MathItalic12}{11.955}{\char59\relax}
\Run{266.663}{238.58}{MathItalic12}{11.955}{d}
\Run{272.746}{240.374}{MathItalic8}{7.97}{\char22\relax}
\Run{278.339}{238.58}{RomanRegular12}{11.955}{)}
\Run{282.891}{240.374}{RomanRegular8}{7.97}{\#}
\Run{290.446}{238.58}{MathItalic12}{11.955}{\char22\relax}
\Run{300.811}{238.58}{RomanRegular12}{11.955}{\Fit{16.988}{= (}}
\Run{317.799}{238.58}{MathItalic12}{11.955}{d}
\Run{323.871}{241.071}{MathItalic8}{7.97}{\char23\relax}
\Run{329.053}{238.58}{MathItalic12}{11.955}{\char59\relax}
\Run{334.297}{238.58}{MathItalic12}{11.955}{d}
\Run{340.379}{240.374}{MathItalic8}{7.97}{\char23\relax}
\Run{345.561}{238.58}{RomanRegular12}{11.955}{)}
\Run{350.114}{240.374}{RomanRegular8}{7.97}{\#}
\Run{357.669}{238.58}{MathItalic12}{11.955}{\char23\relax}
\Run{363.563}{238.58}{MathItalic12}{11.955}{\char58\relax}
\Run{517.677}{238.58}{RomanRegular12}{11.955}{\Fit{20.826}{(29)}}
\Run{74.246}{257.815}{RomanItalic12}{11.955}{\Fit{68.181}{In particular,}}
\Run{146.611}{257.815}{RomanRegular12}{11.955}{(}
\Run{151.166}{257.815}{RomanRegular12}{11.955}{2}
\Run{157.024}{257.815}{RomanRegular12}{11.955}{)}
\Run{165.763}{257.815}{RomanItalic12}{11.955}{\Fit{44.39}{holds for}}
\Run{214.337}{257.815}{MathItalic12}{11.955}{\char22\relax}
\Run{225.563}{257.815}{RomanItalic12}{11.955}{\Fit{126.881}{if and only if it holds for}}
\Run{356.628}{257.815}{MathItalic12}{11.955}{\char23\relax}
\Run{363.167}{257.815}{RomanItalic12}{11.955}{\Fit{133.3}{, with the same constants.}}
\Run{74.88}{278.937}{RomanItalic12}{11.955}{\Fit{30.797}{Proof.}}
\Run{110.656}{278.937}{RomanRegular12}{12.074}{\Fit{19.401}{Put}}
\Run{134.399}{278.937}{MathItalic12}{11.955}{\char23\relax}
\Run{140.183}{280.73}{MathItalic8}{7.97}{j}
\Run{148.636}{278.937}{RomanRegular12}{12.074}{=}
\Run{161.993}{278.937}{MathItalic12}{11.955}{w}
\Run{170.361}{280.73}{MathItalic8}{7.97}{j}
\Run{174.743}{278.937}{MathItalic12}{11.955}{\char23\relax}
\Run{185.623}{278.937}{RomanRegular12}{12.074}{\Fit{19.243}{and}}
\Run{209.203}{278.937}{MathItalic12}{11.955}{\char22\relax}
\Run{216.246}{280.73}{MathItalic8}{7.97}{j}
\Run{224.698}{278.937}{RomanRegular12}{12.074}{\Fit{18.011}{= (}}
\Run{242.699}{278.937}{MathItalic12}{11.955}{\char30\relax}
\Run{249.627}{280.73}{MathItalic8}{7.97}{j}
\Run{254.009}{278.937}{RomanRegular12}{12.074}{)}
\Run{258.652}{280.73}{RomanRegular8}{7.97}{\#}
\Run{266.208}{278.937}{MathItalic12}{11.955}{\char23\relax}
\Run{271.991}{280.73}{MathItalic8}{7.97}{j}
\Run{276.374}{278.937}{RomanRegular12}{12.074}{\Fit{37.034}{. Then}}
\Run{317.753}{278.937}{MathItalic12}{11.955}{\char23\relax}
\Run{323.537}{280.73}{MathItalic8}{7.97}{j}
\Run{331.99}{278.937}{MathSymbols10}{11.955}{\Glyph{MuchLess}}
\Run{348.01}{278.937}{MathItalic12}{11.955}{\char23\relax}
\Run{358.895}{278.937}{RomanRegular12}{12.074}{\Fit{19.243}{and}}
\Run{382.475}{278.937}{MathItalic12}{11.955}{\char22\relax}
\Run{389.518}{280.73}{MathItalic8}{7.97}{j}
\Run{397.97}{278.937}{MathSymbols10}{11.955}{\Glyph{MuchLess}}
\Run{414.002}{278.937}{MathItalic12}{11.955}{\char22\relax}
\Run{421.039}{278.937}{RomanRegular12}{12.074}{\Fit{48.485}{. Lemma}}
\Run{473.865}{278.937}{RomanRegular12}{12.074}{\Fit{15.267}{2.1}}
\Run{493.473}{278.937}{RomanRegular12}{12.074}{\Fit{43.887}{gives for}}
\Run{74.88}{292.884}{MathItalic12}{11.955}{\char23\relax}
\Run{80.663}{294.678}{MathItalic8}{7.97}{j}
\Run{85.045}{292.884}{RomanRegular12}{11.955}{\Fit{68.683}{-almost every}}
\Run{157.625}{292.884}{MathItalic12}{11.955}{x}
\Run{164.272}{292.884}{RomanRegular12}{11.955}{,}
\Run{311.376}{297.972}{LargeSymbols}{9.963}{\Glyph{RightParenBig}}
\Run{333.073}{297.972}{LargeSymbols}{9.963}{\Glyph{LeftParenBig}}
\Run{398.309}{297.972}{LargeSymbols}{9.963}{\Glyph{RightParenBig}}
\Run{204.489}{297.972}{LargeSymbols}{9.963}{\Glyph{LeftParenBig}}
\Run{320.647}{309.529}{RomanRegular12}{11.955}{=}
\Run{339.023}{309.529}{MathItalic12}{11.955}{d}
\Run{345.105}{312.019}{MathItalic8}{7.97}{\char23\relax}
\Run{350.287}{309.529}{RomanRegular12}{11.955}{(}
\Run{354.842}{309.529}{MathItalic12}{11.955}{x}
\Run{361.489}{309.529}{RomanRegular12}{11.955}{)}
\Run{366.044}{309.529}{MathItalic12}{11.955}{\char59\relax}
\Run{371.288}{309.529}{MathItalic12}{11.955}{d}
\Run{377.371}{311.322}{MathItalic8}{7.97}{\char23\relax}
\Run{382.553}{309.529}{RomanRegular12}{11.955}{(}
\Run{387.108}{309.529}{MathItalic12}{11.955}{x}
\Run{393.755}{309.529}{RomanRegular12}{11.955}{)}
\Run{404.259}{309.529}{MathItalic12}{11.955}{\char58\relax}
\Run{210.439}{309.529}{MathItalic12}{11.955}{d}
\Run{216.522}{312.019}{MathItalic8}{7.97}{\char22\relax}
\Run{222.114}{309.529}{RomanRegular12}{11.955}{(}
\Run{226.669}{309.529}{MathItalic12}{11.955}{\char30\relax}
\Run{233.594}{311.322}{MathItalic8}{7.97}{j}
\Run{237.977}{309.529}{RomanRegular12}{11.955}{(}
\Run{242.532}{309.529}{MathItalic12}{11.955}{x}
\Run{249.179}{309.529}{RomanRegular12}{11.955}{\Fit{9.11}{))}}
\Run{258.289}{309.529}{MathItalic12}{11.955}{\char59\relax}
\Run{263.53}{309.529}{MathItalic12}{11.955}{d}
\Run{269.612}{311.322}{MathItalic8}{7.97}{\char22\relax}
\Run{275.205}{309.529}{RomanRegular12}{11.955}{(}
\Run{279.76}{309.529}{MathItalic12}{11.955}{\char30\relax}
\Run{286.685}{311.322}{MathItalic8}{7.97}{j}
\Run{291.067}{309.529}{RomanRegular12}{11.955}{(}
\Run{295.622}{309.529}{MathItalic12}{11.955}{x}
\Run{302.269}{309.529}{RomanRegular12}{11.955}{\Fit{9.11}{))}}
\Run{74.88}{328.768}{RomanRegular12}{11.967}{\Fit{195.834}{For every bounded Borel test function}}
\Run{274.598}{328.768}{MathItalic12}{11.955}{h}
\Run{285.235}{328.768}{RomanRegular12}{11.967}{\Fit{25.48}{on [0}}
\Run{310.706}{328.768}{MathItalic12}{11.955}{\char59\relax}
\Run{315.954}{328.768}{MathSymbols10}{11.955}{\Glyph{Infinity}}
\Run{327.905}{328.768}{RomanRegular12}{11.967}{]}
\Run{331.164}{324.43}{RomanRegular8}{7.97}{2}
\Run{335.896}{328.768}{RomanRegular12}{11.967}{\Fit{159.119}{, integrate this identity against}}
\Run{498.879}{328.768}{MathItalic12}{11.955}{\char23\relax}
\Run{504.663}{330.562}{MathItalic8}{7.97}{j}
\Run{509.045}{328.768}{RomanRegular12}{11.967}{\Fit{28.079}{, sum}}
\Run{74.88}{342.716}{RomanRegular12}{11.955}{\Fit{21.137}{over}}
\Run{99.926}{342.716}{MathItalic12}{11.955}{j}
\Run{105.438}{342.716}{RomanRegular12}{11.955}{\Fit{46.243}{, and use}}
\Run{155.574}{334.746}{LargeSymbols}{9.963}{\Glyph{SumText}}
\Run{527.849}{342.716}{AMSOperators}{11.955}{\Glyph{QEDSquare}}
\Run{166.09}{345.207}{MathItalic8}{7.97}{j}
\Run{172.465}{342.716}{MathItalic12}{11.955}{w}
\Run{180.833}{344.509}{MathItalic8}{7.97}{j}
\Run{188.536}{342.716}{RomanRegular12}{11.955}{\Fit{94.183}{= 1. This proves (}}
\Run{282.719}{342.716}{RomanRegular12}{11.955}{\Fit{11.716}{29}}
\Run{294.435}{342.716}{RomanRegular12}{11.955}{\Fit{7.807}{).}}
\Run{127.306}{367.427}{SmallCaps}{11.955}{\Fit{357.389}{3. Discrete series and time-inhomogeneous Markov chains}}
\Run{74.88}{388.349}{RomanRegular12}{11.835}{\Fit{17.855}{3.1.}}
\Run{98.582}{388.349}{RomanBold12}{11.835}{\Fit{239.137}{Tail measurability without independence.}}
\Run{343.565}{388.349}{RomanRegular12}{11.835}{\Fit{82.235}{For a sequence (}}
\Run{425.707}{388.349}{MathItalic12}{11.955}{Y}
\Run{432.499}{390.142}{MathItalic8}{7.97}{n}
\Run{438.135}{388.349}{RomanRegular12}{11.835}{\Fit{98.989}{), its completed tail}}
\Run{74.88}{402.296}{RomanRegular12}{11.955}{\Fit{90.525}{sigma-field means}}
\Run{266.475}{409.299}{LargeSymbols}{9.963}{\Glyph{IntersectionDisplay}}
\Run{368.895}{411.458}{Blackboard}{7.97}{\char80\relax}
\Run{374.263}{419.262}{MathItalic12}{11.955}{\char59\relax}
\Run{234.485}{419.262}{MathSymbols10}{11.955}{\Glyph{CalligraphicT}}
\Run{240.996}{421.055}{MathItalic8}{7.97}{Y}
\Run{251.605}{419.262}{RomanRegular12}{11.955}{=}
\Run{281.982}{419.262}{MathItalic12}{11.955}{\char27\relax}
\Run{289.071}{419.262}{RomanRegular12}{11.955}{(}
\Run{293.626}{419.262}{MathItalic12}{11.955}{Y}
\Run{300.409}{421.055}{MathItalic8}{7.97}{n}
\Run{305.55}{421.055}{RomanRegular8}{7.97}{\Fit{10.815}{+1}}
\Run{316.865}{419.262}{MathItalic12}{11.955}{\char59\relax}
\Run{322.113}{419.262}{MathItalic12}{11.955}{Y}
\Run{328.901}{421.055}{MathItalic8}{7.97}{n}
\Run{334.042}{421.055}{RomanRegular8}{7.97}{\Fit{10.815}{+2}}
\Run{345.358}{419.262}{MathItalic12}{11.955}{\char59\relax}
\Run{350.606}{419.262}{MathItalic12}{11.955}{\char58\relax}
\Run{355.843}{419.262}{MathItalic12}{11.955}{\char58\relax}
\Run{361.091}{419.262}{MathItalic12}{11.955}{\char58\relax}
\Run{364.343}{419.262}{RomanRegular12}{11.955}{)}
\Run{264.031}{431.233}{MathItalic8}{7.97}{n}
\Run{269.172}{431.233}{MathSymbols8}{7.97}{\Glyph{Geq}}
\Run{275.755}{431.233}{RomanRegular8}{7.97}{1}
\Run{74.458}{445.596}{RomanRegular12}{11.835}{\Fit{184.189}{where the bars denote completion by}}
\Run{262.197}{445.596}{Blackboard}{11.955}{\char80\relax}
\Run{269.503}{445.596}{RomanRegular12}{11.835}{\Fit{267.642}{-null sets. Tail triviality has the same meaning before}}
\Run{74.88}{459.543}{RomanRegular12}{11.835}{\Fit{462.258}{or after completion: representatives in a decreasing sequence of sigma-fields can be combined}}
\Run{74.88}{473.491}{RomanRegular12}{11.955}{\Fit{290.93}{by a limsup to give a representative in their intersection.}}
\Run{86.835}{487.439}{RomanRegular12}{11.835}{\Fit{450.285}{The local dimensions of a discrete series depend only on its tail, even when the summands}}
\Run{74.88}{501.386}{RomanRegular12}{11.955}{\Fit{75.437}{are dependent.}}
\Run{74.409}{522.508}{RomanBold12}{11.835}{\Fit{75.756}{Theorem 3.1.}}
\Run{154.629}{522.508}{RomanItalic12}{11.835}{\Fit{15.664}{Let}}
\Run{173.867}{522.508}{RomanRegular12}{11.835}{(}
\Run{178.299}{522.508}{MathItalic12}{11.955}{Y}
\Run{185.091}{524.301}{MathItalic8}{7.97}{n}
\Run{190.727}{522.508}{RomanRegular12}{11.835}{)}
\Run{198.753}{522.508}{RomanItalic12}{11.835}{\Fit{187.083}{be countably valued random vectors in}}
\Run{389.387}{522.508}{Blackboard}{11.955}{\char82\relax}
\Run{398.022}{518.17}{MathItalic8}{7.97}{d}
\Run{406.443}{522.508}{RomanItalic12}{11.835}{\Fit{59.494}{and suppose}}
\Run{469.507}{522.508}{MathItalic12}{11.955}{X}
\Run{483.483}{522.508}{RomanRegular12}{11.835}{=}
\Run{495.727}{514.538}{LargeSymbols}{9.963}{\Glyph{SumText}}
\Run{506.243}{524.999}{MathItalic8}{7.97}{n}
\Run{511.384}{524.999}{MathSymbols8}{7.97}{\Glyph{Geq}}
\Run{517.967}{524.999}{RomanRegular8}{7.97}{1}
\Run{524.692}{522.508}{MathItalic12}{11.955}{Y}
\Run{531.484}{524.301}{MathItalic8}{7.97}{n}
\Run{324.322}{528.485}{LargeSymbols}{9.963}{\Glyph{SumText}}
\Run{73.947}{536.456}{RomanItalic12}{12.045}{\Fit{145.76}{converges almost surely. Set}}
\Run{223.88}{536.456}{MathItalic12}{11.955}{\char22\relax}
\Run{234.247}{536.456}{RomanRegular12}{12.045}{=}
\Run{246.813}{536.456}{RomanRegular12}{11.955}{\Fit{21.304}{Law}}
\Run{268.212}{536.456}{RomanRegular12}{12.045}{(}
\Run{272.833}{536.456}{MathItalic12}{11.955}{X}
\Run{283.488}{536.456}{RomanRegular12}{12.045}{)}
\Run{288.111}{536.456}{RomanItalic12}{12.045}{,}
\Run{295.935}{536.456}{MathItalic12}{11.955}{T}
\Run{302.796}{538.249}{MathItalic8}{7.97}{n}
\Run{311.757}{536.456}{RomanRegular12}{12.045}{=}
\Run{334.838}{538.946}{MathItalic8}{7.97}{j}
\Run{338.727}{538.946}{MathItalic8}{7.97}{\char62\relax}
\Run{345.311}{538.946}{MathItalic8}{7.97}{n}
\Run{352.938}{536.456}{MathItalic12}{11.955}{Y}
\Run{359.73}{538.249}{MathItalic8}{7.97}{j}
\Run{364.112}{536.456}{RomanItalic12}{12.045}{\Fit{26.635}{, and}}
\Run{394.933}{536.456}{MathItalic12}{11.955}{\char26\relax}
\Run{400.971}{538.249}{MathItalic8}{7.97}{n}
\Run{409.932}{536.456}{RomanRegular12}{12.045}{=}
\Run{422.497}{536.456}{RomanRegular12}{11.955}{\Fit{21.304}{Law}}
\Run{443.896}{536.456}{RomanRegular12}{12.045}{(}
\Run{448.517}{536.456}{MathItalic12}{11.955}{T}
\Run{455.378}{538.249}{MathItalic8}{7.97}{n}
\Run{461.014}{536.456}{RomanRegular12}{12.045}{)}
\Run{465.637}{536.456}{RomanItalic12}{12.045}{\Fit{58.294}{. For every}}
\Run{528.106}{536.456}{MathItalic12}{11.955}{n}
\Run{535.094}{536.456}{RomanItalic12}{12.045}{,}
\Run{73.983}{550.403}{RomanItalic12}{11.955}{\Fit{70.392}{almost surely,}}
\Run{210.304}{554.473}{LargeSymbols}{9.963}{\Glyph{LeftParenBig}}
\Run{284.368}{554.473}{LargeSymbols}{9.963}{\Glyph{RightParenBig}}
\Run{306.064}{554.473}{LargeSymbols}{9.963}{\Glyph{LeftParenBig}}
\Run{392.495}{554.473}{LargeSymbols}{9.963}{\Glyph{RightParenBig}}
\Run{216.254}{566.029}{MathItalic12}{11.955}{d}
\Run{222.337}{568.52}{MathItalic8}{7.97}{\char22\relax}
\Run{227.929}{566.029}{RomanRegular12}{11.955}{(}
\Run{232.484}{566.029}{MathItalic12}{11.955}{X}
\Run{243.148}{566.029}{RomanRegular12}{11.955}{)}
\Run{247.703}{566.029}{MathItalic12}{11.955}{\char59\relax}
\Run{252.933}{566.029}{MathItalic12}{11.955}{d}
\Run{259.016}{567.823}{MathItalic8}{7.97}{\char22\relax}
\Run{264.608}{566.029}{RomanRegular12}{11.955}{(}
\Run{269.163}{566.029}{MathItalic12}{11.955}{X}
\Run{279.827}{566.029}{RomanRegular12}{11.955}{)}
\Run{293.638}{566.03}{RomanRegular12}{11.955}{=}
\Run{312.014}{566.03}{MathItalic12}{11.955}{d}
\Run{318.097}{568.52}{MathItalic8}{7.97}{\char26\relax}
\Run{322.433}{569.516}{MathItalic6}{5.978}{n}
\Run{328.03}{566.029}{RomanRegular12}{11.955}{(}
\Run{332.585}{566.029}{MathItalic12}{11.955}{T}
\Run{339.444}{567.823}{MathItalic8}{7.97}{n}
\Run{345.08}{566.029}{RomanRegular12}{11.955}{)}
\Run{349.635}{566.029}{MathItalic12}{11.955}{\char59\relax}
\Run{354.876}{566.029}{MathItalic12}{11.955}{d}
\Run{360.959}{567.823}{MathItalic8}{7.97}{\char26\relax}
\Run{365.296}{568.819}{MathItalic6}{5.978}{n}
\Run{370.893}{566.029}{RomanRegular12}{11.955}{(}
\Run{375.448}{566.029}{MathItalic12}{11.955}{T}
\Run{382.306}{567.823}{MathItalic8}{7.97}{n}
\Run{387.942}{566.029}{RomanRegular12}{11.955}{)}
\Run{398.444}{566.03}{MathItalic12}{11.955}{\char58\relax}
\Run{517.685}{566.03}{RomanRegular12}{11.955}{\Fit{20.814}{(30)}}
\Run{73.505}{584.761}{RomanItalic12}{11.889}{\Fit{224.662}{Consequently, both pointwise dimensions are}}
\Run{302.348}{584.761}{MathSymbols10}{11.955}{\Glyph{CalligraphicT}}
\Run{308.86}{586.554}{MathItalic8}{7.97}{Y}
\Run{316.148}{584.761}{RomanItalic12}{11.889}{\Fit{75.896}{-measurable. If}}
\Run{396.219}{584.761}{MathSymbols10}{11.955}{\Glyph{CalligraphicT}}
\Run{402.73}{586.554}{MathItalic8}{7.97}{Y}
\Run{414.203}{584.761}{RomanItalic12}{11.889}{\Fit{71.782}{is trivial, then}}
\Run{490.761}{584.761}{RomanRegular12}{11.955}{(}
\Run{495.316}{584.761}{RomanRegular12}{11.955}{2}
\Run{501.174}{584.761}{RomanRegular12}{11.955}{)}
\Run{509.903}{584.761}{RomanItalic12}{11.889}{\Fit{28.968}{holds.}}
\Run{74.88}{605.882}{RomanItalic12}{11.955}{\Fit{30.797}{Proof.}}
\Run{110.235}{605.882}{RomanRegular12}{11.871}{\Fit{81.607}{The partial sum}}
\Run{195.736}{605.882}{MathItalic12}{11.955}{S}
\Run{202.935}{607.676}{MathItalic8}{7.97}{n}
\Run{211.892}{605.882}{RomanRegular12}{11.871}{=}
\Run{224.19}{597.912}{LargeSymbols}{9.963}{\Glyph{SumText}}
\Run{234.707}{608.373}{MathItalic8}{7.97}{j}
\Run{238.596}{608.373}{MathSymbols8}{7.97}{\Glyph{Leq}}
\Run{245.18}{608.373}{MathItalic8}{7.97}{n}
\Run{252.806}{605.882}{MathItalic12}{11.955}{Y}
\Run{259.598}{607.676}{MathItalic8}{7.97}{j}
\Run{267.878}{605.882}{RomanRegular12}{11.871}{\Fit{156.271}{has countable range. For every}}
\Run{428.019}{605.882}{MathItalic12}{11.955}{s}
\Run{437.431}{605.882}{RomanRegular12}{11.871}{\Fit{22.444}{with}}
\Run{463.772}{605.882}{Blackboard}{11.955}{\char80\relax}
\Run{471.078}{605.882}{RomanRegular12}{11.871}{(}
\Run{475.567}{605.882}{MathItalic12}{11.955}{S}
\Run{482.766}{607.676}{MathItalic8}{7.97}{n}
\Run{491.723}{605.882}{RomanRegular12}{11.871}{=}
\Run{504.021}{605.882}{MathItalic12}{11.955}{s}
\Run{509.535}{605.882}{RomanRegular12}{11.871}{)}
\Run{517.345}{605.882}{MathItalic12}{11.955}{\char62\relax}
\Run{529.77}{605.882}{RomanRegular12}{11.871}{\Fit{8.982}{0,}}
\Run{74.458}{619.83}{RomanRegular12}{11.955}{\Fit{26.015}{write}}
\Run{169.716}{634.128}{MathItalic12}{11.955}{\char22\relax}
\Run{176.759}{635.921}{MathItalic8}{7.97}{n}
\Run{181.9}{635.921}{MathItalic8}{7.97}{\char59\relax}
\Run{184.251}{635.921}{MathItalic8}{7.97}{s}
\Run{191.984}{634.128}{RomanRegular12}{11.955}{\Fit{38.388}{= Law(}}
\Run{230.372}{634.128}{MathItalic12}{11.955}{X}
\Run{244.36}{634.128}{MathSymbols10}{11.955}{\Glyph{VerticalBar}}
\Run{250.995}{634.128}{MathItalic12}{11.955}{S}
\Run{258.179}{635.921}{MathItalic8}{7.97}{n}
\Run{267.136}{634.128}{RomanRegular12}{11.955}{=}
\Run{279.569}{634.128}{MathItalic12}{11.955}{s}
\Run{285.081}{634.128}{RomanRegular12}{11.955}{)}
\Run{289.636}{634.128}{MathItalic12}{11.955}{\char59\relax}
\Run{318.292}{634.128}{MathItalic12}{11.955}{\char26\relax}
\Run{324.321}{635.921}{MathItalic8}{7.97}{n}
\Run{329.462}{635.921}{MathItalic8}{7.97}{\char59\relax}
\Run{331.813}{635.921}{MathItalic8}{7.97}{s}
\Run{339.547}{634.128}{RomanRegular12}{11.955}{\Fit{38.388}{= Law(}}
\Run{377.935}{634.128}{MathItalic12}{11.955}{T}
\Run{384.785}{635.921}{MathItalic8}{7.97}{n}
\Run{393.742}{634.128}{MathSymbols10}{11.955}{\Glyph{VerticalBar}}
\Run{400.389}{634.128}{MathItalic12}{11.955}{S}
\Run{407.583}{635.921}{MathItalic8}{7.97}{n}
\Run{416.54}{634.128}{RomanRegular12}{11.955}{=}
\Run{428.973}{634.128}{MathItalic12}{11.955}{s}
\Run{434.485}{634.128}{RomanRegular12}{11.955}{)}
\Run{439.04}{634.128}{MathItalic12}{11.955}{\char58\relax}
\Run{74.458}{650.866}{RomanRegular12}{11.955}{\Fit{116.731}{These measures satisfy}}
\Run{189.032}{670.046}{MathItalic12}{11.955}{\char22\relax}
\Run{196.075}{671.839}{MathItalic8}{7.97}{n}
\Run{201.216}{671.839}{MathItalic8}{7.97}{\char59\relax}
\Run{203.567}{671.839}{MathItalic8}{7.97}{s}
\Run{211.301}{670.046}{MathSymbols10}{11.955}{\Glyph{MuchLess}}
\Run{226.58}{670.046}{MathItalic12}{11.955}{\char22\relax}
\Run{233.621}{670.046}{MathItalic12}{11.955}{\char59\relax}
\Run{262.278}{670.046}{MathItalic12}{11.955}{\char26\relax}
\Run{268.313}{671.839}{MathItalic8}{7.97}{n}
\Run{273.454}{671.839}{MathItalic8}{7.97}{\char59\relax}
\Run{275.805}{671.839}{MathItalic8}{7.97}{s}
\Run{283.539}{670.046}{MathSymbols10}{11.955}{\Glyph{MuchLess}}
\Run{298.818}{670.046}{MathItalic12}{11.955}{\char26\relax}
\Run{304.853}{671.839}{MathItalic8}{7.97}{n}
\Run{310.489}{670.046}{MathItalic12}{11.955}{\char59\relax}
\Run{339.146}{670.046}{MathItalic12}{11.955}{\char22\relax}
\Run{346.188}{671.839}{MathItalic8}{7.97}{n}
\Run{351.329}{671.839}{MathItalic8}{7.97}{\char59\relax}
\Run{353.68}{671.839}{MathItalic8}{7.97}{s}
\Run{361.413}{670.046}{RomanRegular12}{11.955}{\Fit{16.988}{= (}}
\Run{378.401}{670.046}{MathItalic12}{11.955}{T}
\Run{385.252}{671.839}{MathItalic8}{7.97}{s}
\Run{389.666}{670.046}{RomanRegular12}{11.955}{)}
\Run{394.219}{671.839}{RomanRegular8}{7.97}{\#}
\Run{401.774}{670.046}{MathItalic12}{11.955}{\char26\relax}
\Run{407.811}{671.839}{MathItalic8}{7.97}{n}
\Run{412.952}{671.839}{MathItalic8}{7.97}{\char59\relax}
\Run{415.303}{671.839}{MathItalic8}{7.97}{s}
\Run{419.716}{670.046}{MathItalic12}{11.955}{\char59\relax}
\Run{74.458}{689.225}{RomanRegular12}{12.074}{\Fit{30.51}{where}}
\Run{109.085}{689.225}{MathItalic12}{11.955}{T}
\Run{115.946}{691.018}{MathItalic8}{7.97}{s}
\Run{120.36}{689.225}{RomanRegular12}{12.074}{(}
\Run{125.003}{689.225}{MathItalic12}{11.955}{x}
\Run{131.655}{689.225}{RomanRegular12}{12.074}{\Fit{17.621}{) =}}
\Run{152.948}{689.225}{MathItalic12}{11.955}{x}
\Run{162.4}{689.225}{RomanRegular12}{12.074}{+}
\Run{174.488}{689.225}{MathItalic12}{11.955}{s}
\Run{180.002}{689.225}{RomanRegular12}{12.074}{\Fit{47.802}{. Lemma}}
\Run{231.913}{689.225}{RomanRegular12}{12.074}{\Fit{15.267}{2.1}}
\Run{247.18}{689.225}{RomanRegular12}{12.074}{\Fit{133.479}{, applied conditionally on}}
\Run{384.734}{689.225}{MathItalic12}{11.955}{S}
\Run{391.933}{691.018}{MathItalic8}{7.97}{n}
\Run{401.25}{689.225}{RomanRegular12}{12.074}{=}
\Run{414.218}{689.225}{MathItalic12}{11.955}{s}
\Run{419.732}{689.225}{RomanRegular12}{12.074}{\Fit{32.766}{, gives}}
\Run{456.609}{689.225}{RomanRegular12}{11.955}{(}
\Run{461.164}{689.225}{RomanRegular12}{11.955}{\Fit{11.716}{30}}
\Run{472.88}{689.225}{RomanRegular12}{11.955}{)}
\Run{477.42}{689.225}{RomanRegular12}{12.074}{\Fit{59.703}{. There are}}
\Run{74.88}{703.173}{RomanRegular12}{12.033}{\Fit{109.65}{countably many such}}
\Run{188.406}{703.173}{MathItalic12}{11.955}{s}
\Run{197.807}{703.173}{RomanRegular12}{12.033}{\Fit{105.968}{and countably many}}
\Run{307.641}{703.173}{MathItalic12}{11.955}{n}
\Run{314.628}{703.173}{RomanRegular12}{12.033}{\Fit{222.508}{, so the identities hold simultaneously off a}}
\Run{74.88}{717.12}{RomanRegular12}{11.835}{\Fit{462.258}{single null set. Their right sides are measurable with respect to the corresponding completed}}
\Rule{249.744}{240.174}{6.083}{0.398}
\Rule{266.663}{229.082}{6.083}{0.398}
\Rule{317.788}{240.174}{6.083}{0.398}
\Rule{334.297}{229.082}{6.083}{0.398}
\Rule{210.439}{311.123}{6.083}{0.398}
\Rule{263.53}{300.031}{6.083}{0.398}
\Rule{339.023}{311.123}{6.083}{0.398}
\Rule{371.288}{300.031}{6.083}{0.398}
\Rule{281.982}{409.1}{86.912}{0.398}
\Rule{216.254}{567.623}{6.083}{0.398}
\Rule{252.933}{556.532}{6.083}{0.398}
\Rule{312.014}{567.623}{6.083}{0.398}
\Rule{354.876}{556.532}{6.083}{0.398}
\EndPage

% Original PDF page 11
\BeginPage
\Run{225.652}{60.932}{RomanRegular9}{8.966}{\Fit{160.687}{POINTWISE-DIMENSION RIGIDITY}}
\Run{527.9}{60.932}{RomanRegular9}{8.966}{\Fit{9.217}{11}}
\Run{74.88}{84.842}{RomanRegular12}{11.835}{\Fit{462.622}{tail sigma-fields. Triviality makes each of the two measurable real random variables constant}}
\Run{74.88}{98.79}{RomanRegular12}{11.955}{\Fit{70.38}{almost surely.}}
\Run{527.827}{98.79}{AMSOperators}{11.955}{\Glyph{QEDSquare}}
\Run{86.835}{118.715}{RomanRegular12}{11.883}{\Fit{451.941}{The independent case follows without restrictions on the digit cardinalities, probabilities,}}
\Run{74.88}{132.663}{RomanRegular12}{11.955}{\Fit{123.653}{or geometric separation.}}
\Run{456.444}{145.546}{LargeSymbols}{9.963}{\Glyph{SumText}}
\Run{74.88}{153.517}{RomanBold12}{11.835}{\Fit{77.912}{Corollary 3.2.}}
\Run{156.881}{153.517}{RomanItalic12}{11.835}{\Fit{7.932}{If}}
\Run{167.929}{153.517}{RomanRegular12}{11.835}{(}
\Run{172.319}{153.517}{MathItalic12}{11.955}{Y}
\Run{179.111}{155.31}{MathItalic8}{7.97}{n}
\Run{184.748}{153.517}{RomanRegular12}{11.835}{)}
\Run{192.328}{153.517}{RomanItalic12}{11.835}{\Fit{261.023}{are independent countably valued random vectors and}}
\Run{466.96}{156.007}{MathItalic8}{7.97}{n}
\Run{474.589}{153.516}{MathItalic12}{11.955}{Y}
\Run{481.381}{155.31}{MathItalic8}{7.97}{n}
\Run{490.134}{153.517}{RomanItalic12}{11.835}{\Fit{46.993}{converges}}
\Run{73.983}{167.464}{RomanItalic12}{11.955}{\Fit{151.688}{almost surely, its law satisfies}}
\Run{230.321}{167.464}{RomanRegular12}{11.955}{(}
\Run{234.876}{167.464}{RomanRegular12}{11.955}{2}
\Run{240.734}{167.464}{RomanRegular12}{11.955}{)}
\Run{245.289}{167.464}{RomanItalic12}{11.955}{.}
\Run{74.88}{188.318}{RomanItalic12}{11.955}{\Fit{30.797}{Proof.}}
\Run{110.22}{188.318}{RomanRegular12}{11.955}{\Fit{80.65}{Apply Theorem}}
\Run{194.767}{188.318}{RomanRegular12}{11.955}{\Fit{14.968}{3.1}}
\Run{213.632}{188.318}{RomanRegular12}{11.955}{\Fit{164.647}{and Kolmogorov’s zero–one law.}}
\Run{527.875}{188.318}{AMSOperators}{11.955}{\Glyph{QEDSquare}}
\Run{74.88}{209.239}{RomanBold12}{11.955}{\Fit{443.514}{3.2. Common components and a uniform fixed-step minorization condition.}}
\Run{528.345}{209.239}{RomanRegular12}{11.955}{A}
\Run{74.88}{223.187}{RomanRegular12}{11.955}{\Fit{462.24}{common component directly verifies pairwise coupling and provides quantitative overlap}}
\Run{74.88}{237.134}{RomanRegular12}{11.955}{\Fit{166.034}{at the chosen observation levels.}}
\Run{74.409}{257.988}{RomanBold12}{12.074}{\Fit{79.604}{Theorem 3.3.}}
\Run{159.062}{257.988}{RomanItalic12}{12.074}{\Fit{41.168}{Suppose}}
\Run{204.91}{257.988}{RomanRegular12}{11.955}{(}
\Run{209.465}{257.988}{RomanRegular12}{11.955}{\Fit{11.716}{14}}
\Run{221.181}{257.988}{RomanRegular12}{11.955}{)}
\Run{230.017}{257.988}{RomanItalic12}{12.074}{\Fit{149.77}{holds. Assume that there are}}
\Run{384.063}{257.988}{MathItalic12}{11.955}{\char20\relax}
\Run{394.333}{257.988}{MathItalic12}{11.955}{\char62\relax}
\Run{406.962}{257.988}{RomanRegular12}{12.074}{0}
\Run{417.23}{257.988}{RomanItalic12}{12.074}{\Fit{18.901}{and}}
\Run{440.426}{257.988}{MathItalic12}{11.955}{n}
\Run{447.413}{259.782}{MathItalic8}{7.97}{k}
\Run{456.061}{257.988}{MathSymbols10}{11.955}{\Glyph{Arrow}}
\Run{471.543}{257.988}{MathSymbols10}{11.955}{\Glyph{Infinity}}
\Run{487.795}{257.988}{RomanItalic12}{12.074}{\Fit{50.936}{such that,}}
\Run{74.88}{271.936}{RomanItalic12}{11.955}{\Fit{40.803}{for each}}
\Run{119.867}{271.936}{MathItalic12}{11.955}{k}
\Run{126.347}{271.936}{RomanItalic12}{11.955}{\Fit{115.38}{, a probability measure}}
\Run{245.911}{271.936}{MathItalic12}{11.955}{\char27\relax}
\Run{252.555}{273.729}{MathItalic8}{7.97}{k}
\Run{261.859}{271.936}{RomanItalic12}{11.955}{\Fit{111.638}{and bi-Lipschitz maps}}
\Run{377.681}{271.936}{MathItalic12}{11.955}{\char30\relax}
\Run{384.614}{273.729}{MathItalic8}{7.97}{k}
\Run{389.237}{273.729}{MathItalic8}{7.97}{\char59\relax}
\Run{391.588}{273.729}{MathItalic8}{7.97}{i}
\Run{399.153}{271.936}{RomanItalic12}{11.955}{\Fit{32.279}{satisfy}}
\Run{232.044}{290.766}{MathItalic12}{11.955}{\char23\relax}
\Run{237.828}{292.559}{MathItalic8}{7.97}{n}
\Run{242.966}{293.965}{MathItalic6}{5.978}{k}
\Run{247.539}{292.559}{MathItalic8}{7.97}{\char59\relax}
\Run{249.89}{292.559}{MathItalic8}{7.97}{i}
\Run{256.593}{290.766}{MathSymbols10}{11.955}{\Glyph{Geq}}
\Run{269.218}{290.766}{MathItalic12}{11.955}{\char20\relax}
\Run{275.96}{290.766}{RomanRegular12}{11.955}{(}
\Run{280.515}{290.766}{MathItalic12}{11.955}{\char30\relax}
\Run{287.432}{292.559}{MathItalic8}{7.97}{k}
\Run{292.055}{292.559}{MathItalic8}{7.97}{\char59\relax}
\Run{294.406}{292.559}{MathItalic8}{7.97}{i}
\Run{297.787}{290.766}{RomanRegular12}{11.955}{)}
\Run{302.339}{292.559}{RomanRegular8}{7.97}{\#}
\Run{309.894}{290.766}{MathItalic12}{11.955}{\char27\relax}
\Run{316.548}{292.559}{MathItalic8}{7.97}{k}
\Run{333.623}{290.766}{RomanRegular12}{11.955}{(}
\Run{338.178}{290.766}{MathItalic12}{11.955}{i}
\Run{345.495}{290.766}{MathSymbols10}{11.955}{\Glyph{In}}
\Run{356.78}{290.766}{MathItalic12}{11.955}{I}
\Run{361.943}{292.559}{MathItalic8}{7.97}{n}
\Run{367.081}{293.965}{MathItalic6}{5.978}{k}
\Run{372.152}{290.766}{RomanRegular12}{11.955}{)}
\Run{376.707}{290.766}{MathItalic12}{11.955}{\char58\relax}
\Run{517.683}{290.766}{RomanRegular12}{11.955}{\Fit{20.826}{(31)}}
\Run{73.038}{309.595}{RomanItalic12}{11.973}{\Fit{167.995}{Then all conclusions of Theorem}}
\Run{245.218}{309.595}{RomanItalic12}{11.973}{\Fit{15.588}{2.4}}
\Run{264.991}{309.595}{RomanItalic12}{11.973}{\Fit{272.161}{hold. If the maps are translations, every two nonzero}}
\Run{74.88}{323.543}{RomanItalic12}{12.074}{\Fit{26.523}{finite}}
\Run{106.177}{323.543}{MathItalic12}{11.955}{\char23\relax}
\Run{112.071}{323.543}{MathItalic12}{11.955}{\char59\relax}
\Run{117.307}{323.543}{MathItalic12}{11.955}{\char26\relax}
\Run{127.768}{323.543}{MathSymbols10}{11.955}{\Glyph{MuchLess}}
\Run{144.135}{323.543}{MathItalic12}{11.955}{\char22\relax}
\Run{155.948}{323.543}{RomanItalic12}{12.074}{\Fit{286.969}{have positive overlap after a translation; in particular,}}
\Run{447.808}{323.543}{MathItalic12}{11.955}{\char22\relax}
\Run{459.626}{323.543}{RomanItalic12}{12.074}{\Fit{77.495}{has translation}}
\Run{74.88}{337.49}{RomanItalic12}{11.955}{\Fit{33.929}{purity.}}
\Run{74.88}{358.344}{RomanItalic12}{11.955}{\Fit{30.797}{Proof.}}
\Run{110.235}{358.344}{RomanRegular12}{11.919}{\Fit{45.93}{The map}}
\Run{160.066}{358.344}{MathItalic12}{11.955}{\char30\relax}
\Run{166.994}{360.137}{MathItalic8}{7.97}{k}
\Run{171.617}{360.137}{MathItalic8}{7.97}{\char59\relax}
\Run{173.968}{360.137}{MathItalic8}{7.97}{j}
\Run{181.009}{358.344}{MathSymbols10}{11.955}{\Glyph{Circle}}
\Run{189.641}{358.344}{MathItalic12}{11.955}{\char30\relax}
\Run{196.574}{353.396}{MathSymbols8}{7.97}{\Glyph{Minus}}
\Run{203.157}{353.396}{RomanRegular8}{7.97}{1}
\Run{196.574}{361.355}{MathItalic8}{7.97}{k}
\Run{201.197}{361.355}{MathItalic8}{7.97}{\char59\relax}
\Run{203.548}{361.355}{MathItalic8}{7.97}{i}
\Run{211.799}{358.344}{RomanRegular12}{11.919}{\Fit{183.457}{carries the minorizing component of}}
\Run{399.144}{358.344}{MathItalic12}{11.955}{\char23\relax}
\Run{404.928}{360.137}{MathItalic8}{7.97}{n}
\Run{410.066}{361.543}{MathItalic6}{5.978}{k}
\Run{414.639}{360.137}{MathItalic8}{7.97}{\char59\relax}
\Run{416.99}{360.137}{MathItalic8}{7.97}{i}
\Run{424.279}{358.344}{RomanRegular12}{11.919}{\Fit{48.877}{to that of}}
\Run{477.045}{358.344}{MathItalic12}{11.955}{\char23\relax}
\Run{482.829}{360.137}{MathItalic8}{7.97}{n}
\Run{487.967}{361.543}{MathItalic6}{5.978}{k}
\Run{492.54}{360.137}{MathItalic8}{7.97}{\char59\relax}
\Run{494.891}{360.137}{MathItalic8}{7.97}{j}
\Run{499.275}{358.344}{RomanRegular12}{11.919}{\Fit{37.861}{, giving}}
\Run{74.88}{372.292}{MathItalic12}{11.955}{c}
\Run{79.917}{374.085}{MathItalic8}{7.97}{n}
\Run{85.056}{375.491}{MathItalic6}{5.978}{k}
\Run{89.629}{374.085}{MathItalic8}{7.97}{\char59\relax}
\Run{91.98}{374.085}{MathItalic8}{7.97}{i}
\Run{94.865}{374.085}{MathItalic8}{7.97}{j}
\Run{103.143}{372.292}{MathSymbols10}{11.955}{\Glyph{Geq}}
\Run{116.342}{372.292}{MathItalic12}{11.955}{\char20\relax}
\Run{123.077}{372.292}{RomanRegular12}{12.074}{\Fit{94.384}{. Apply Corollary}}
\Run{221.705}{372.292}{RomanRegular12}{12.074}{\Fit{15.267}{2.5}}
\Run{236.972}{372.292}{RomanRegular12}{12.074}{\Fit{300.2}{. If the maps are translations, the selected maps and the}}
\Run{74.88}{386.239}{RomanRegular12}{11.835}{\Fit{204.317}{countable group in the proof of Theorem}}
\Run{282.864}{386.239}{RomanRegular12}{11.835}{\Fit{14.669}{2.4}}
\Run{301.2}{386.239}{RomanRegular12}{11.835}{\Fit{214.979}{can all be chosen to consist of translations.}}
\Run{527.822}{386.239}{AMSOperators}{11.955}{\Glyph{QEDSquare}}
\Run{86.835}{406.165}{RomanRegular12}{12.074}{\Fit{450.336}{For independent series, conditioning on any finite prefix gives a translate of the same}}
\Run{74.88}{420.112}{RomanRegular12}{11.907}{\Fit{71.738}{tail law. Thus}}
\Run{150.513}{420.112}{RomanRegular12}{11.955}{(}
\Run{155.068}{420.112}{RomanRegular12}{11.955}{\Fit{11.716}{31}}
\Run{166.784}{420.112}{RomanRegular12}{11.955}{)}
\Run{175.221}{420.112}{RomanRegular12}{11.907}{\Fit{53}{holds with}}
\Run{232.112}{420.112}{MathItalic12}{11.955}{\char20\relax}
\Run{242.171}{420.112}{RomanRegular12}{11.907}{\Fit{294.995}{= 1, and the preceding translation-overlap conclusion also}}
\Run{74.88}{434.06}{RomanRegular12}{11.955}{\Fit{339.803}{holds. The following finite-state version includes dependent digits.}}
\Run{74.88}{454.914}{RomanBold12}{11.955}{\Fit{80.733}{Corollary 3.4.}}
\Run{162.151}{454.914}{RomanItalic12}{11.955}{\Fit{16.594}{Let}}
\Run{185.282}{454.914}{RomanRegular12}{11.955}{(}
\Run{189.837}{454.914}{RomanItalic12}{11.955}{D}
\Run{198.659}{457.314}{RomanItalic12}{8.01}{n}
\Run{203.065}{454.914}{RomanRegular12}{11.955}{)}
\Run{214.157}{454.914}{RomanItalic12}{11.955}{\Fit{322.963}{be a possibly time-inhomogeneous Markov chain on a finite}}
\Run{74.88}{468.862}{RomanItalic12}{11.955}{\Fit{157.881}{state space. Suppose there are}}
\Run{237.783}{468.862}{UnicodeMath}{11.955}{\Fit{19.308}{ℓ≥}}
\Run{262.112}{468.862}{RomanItalic12}{11.955}{\Fit{59.298}{1, a state s}}
\Run{321.41}{468.862}{UnicodeMath}{11.955}{∗}
\Run{327.388}{468.862}{RomanItalic12}{11.955}{\Fit{27.139}{, and}}
\Run{359.548}{468.862}{UnicodeMath}{11.955}{κ}
\Run{370.905}{468.862}{RomanItalic12}{11.955}{\Fit{166.215}{> 0 such that, for every time n}}
\Run{74.88}{482.809}{RomanItalic12}{11.955}{\Fit{101.021}{and possible state i,}}
\Run{236.603}{496.757}{Blackboard}{11.955}{\char80\relax}
\Run{243.908}{496.757}{RomanRegular12}{11.955}{(}
\Run{248.463}{496.757}{MathItalic12}{11.955}{D}
\Run{258.181}{498.55}{MathItalic8}{7.97}{n}
\Run{263.322}{498.55}{RomanRegular8}{7.97}{+}
\Run{269.905}{498.55}{MathItalic8}{7.97}{\char96\relax}
\Run{277.184}{496.757}{RomanRegular12}{11.955}{=}
\Run{289.617}{496.757}{MathItalic12}{11.955}{s}
\Run{295.123}{498.55}{MathSymbols8}{7.97}{\Glyph{Star}}
\Run{303.177}{496.757}{MathSymbols10}{11.955}{\Glyph{VerticalBar}}
\Run{309.824}{496.757}{MathItalic12}{11.955}{D}
\Run{319.538}{498.55}{MathItalic8}{7.97}{n}
\Run{328.495}{496.757}{RomanRegular12}{11.955}{=}
\Run{340.928}{496.757}{MathItalic12}{11.955}{i}
\Run{344.921}{496.757}{RomanRegular12}{11.955}{)}
\Run{352.8}{496.757}{MathSymbols10}{11.955}{\Glyph{Geq}}
\Run{365.413}{496.757}{MathItalic12}{11.955}{\char20\relax}
\Run{372.155}{496.757}{MathItalic12}{11.955}{\char58\relax}
\Run{517.698}{496.757}{RomanRegular12}{11.955}{\Fit{20.814}{(32)}}
\Run{74.246}{513.145}{RomanItalic12}{11.883}{\Fit{7.997}{If}}
\Run{86.435}{513.145}{MathItalic12}{11.955}{X}
\Run{100.428}{513.145}{RomanRegular12}{11.883}{=}
\Run{112.763}{505.175}{LargeSymbols}{9.963}{\Glyph{SumText}}
\Run{123.279}{515.636}{MathItalic8}{7.97}{n}
\Run{130.908}{513.145}{MathItalic12}{11.955}{a}
\Run{137.053}{514.939}{MathItalic8}{7.97}{n}
\Run{142.689}{513.145}{RomanRegular12}{11.883}{(}
\Run{147.187}{513.145}{MathItalic12}{11.955}{D}
\Run{156.906}{514.939}{MathItalic8}{7.97}{n}
\Run{162.542}{513.145}{RomanRegular12}{11.883}{)}
\Run{171.235}{513.145}{RomanItalic12}{11.883}{\Fit{256.315}{converges almost surely for deterministic functions}}
\Run{431.723}{513.145}{MathItalic12}{11.955}{a}
\Run{437.868}{514.939}{MathItalic8}{7.97}{n}
\Run{447.699}{513.145}{RomanItalic12}{11.883}{\Fit{69.807}{with values in}}
\Run{521.701}{513.145}{Blackboard}{11.955}{\char82\relax}
\Run{530.335}{508.807}{MathItalic8}{7.97}{d}
\Run{535.191}{513.145}{RomanItalic12}{11.883}{,}
\Run{73.983}{527.093}{RomanItalic12}{11.955}{\Fit{103.114}{then its law satisfies}}
\Run{181.747}{527.093}{RomanRegular12}{11.955}{(}
\Run{186.302}{527.093}{RomanRegular12}{11.955}{2}
\Run{192.16}{527.093}{RomanRegular12}{11.955}{)}
\Run{200.899}{527.093}{RomanItalic12}{11.955}{\Fit{256.905}{and the translation-overlap conclusion of Theorem}}
\Run{461.989}{527.093}{RomanItalic12}{11.955}{\Fit{15.542}{3.3}}
\Run{477.531}{527.093}{RomanItalic12}{11.955}{.}
\Run{74.88}{547.947}{RomanItalic12}{11.955}{\Fit{30.797}{Proof.}}
\Run{110.656}{547.947}{RomanRegular12}{11.925}{\Fit{18.497}{Use}}
\Run{133.068}{547.947}{MathSymbols10}{11.955}{\Glyph{CalligraphicF}}
\Run{141.66}{549.74}{MathItalic8}{7.97}{n}
\Run{150.63}{547.947}{RomanRegular12}{11.925}{=}
\Run{163.023}{547.947}{MathItalic12}{11.955}{\char27\relax}
\Run{170.105}{547.947}{RomanRegular12}{11.925}{(}
\Run{174.634}{547.947}{MathItalic12}{11.955}{D}
\Run{184.354}{549.74}{RomanRegular8}{7.97}{1}
\Run{189.086}{547.947}{MathItalic12}{11.955}{\char59\relax}
\Run{194.334}{547.947}{MathItalic12}{11.955}{\char58\relax}
\Run{199.571}{547.947}{MathItalic12}{11.955}{\char58\relax}
\Run{204.819}{547.947}{MathItalic12}{11.955}{\char58\relax}
\Run{210.067}{547.947}{MathItalic12}{11.955}{\char59\relax}
\Run{215.304}{547.947}{MathItalic12}{11.955}{D}
\Run{225.026}{549.74}{MathItalic8}{7.97}{n}
\Run{230.662}{547.947}{RomanRegular12}{11.925}{\Fit{183.023}{). Conditional on a prefix ending at}}
\Run{417.557}{547.947}{MathItalic12}{11.955}{i}
\Run{421.55}{547.947}{RomanRegular12}{11.925}{\Fit{101.432}{, the paths reaching}}
\Run{526.874}{547.947}{MathItalic12}{11.955}{s}
\Run{532.388}{549.74}{MathSymbols8}{7.97}{\Glyph{Star}}
\Run{74.88}{561.894}{RomanRegular12}{11.835}{\Fit{23.268}{after}}
\Run{101.893}{561.894}{MathItalic12}{11.955}{\char96\relax}
\Run{110.556}{561.894}{RomanRegular12}{11.835}{\Fit{216.466}{further steps have total probability at least}}
\Run{330.737}{561.894}{MathItalic12}{11.955}{\char20\relax}
\Run{337.475}{561.894}{RomanRegular12}{11.835}{\Fit{124.753}{. Since there are at most}}
\Run{465.97}{561.894}{MathItalic12}{11.955}{M}
\Run{482.295}{561.894}{RomanRegular12}{11.835}{\Fit{56.448}{such paths,}}
\Run{74.458}{575.842}{RomanRegular12}{12.074}{\Fit{30.51}{where}}
\Run{109.045}{575.842}{MathItalic12}{11.955}{M}
\Run{125.693}{575.842}{RomanRegular12}{12.074}{\Fit{85.165}{depends only on}}
\Run{214.923}{575.842}{MathItalic12}{11.955}{\char96\relax}
\Run{223.908}{575.842}{RomanRegular12}{12.074}{\Fit{313.589}{and the state space, one path has conditional probability at}}
\Run{74.88}{589.79}{RomanRegular12}{11.847}{\Fit{23.057}{least}}
\Run{101.837}{589.79}{MathItalic12}{11.955}{\char20\relax}
\Run{108.58}{589.79}{MathItalic12}{11.955}{\char61\relax}
\Run{113.792}{589.79}{MathItalic12}{11.955}{M}
\Run{126.352}{589.79}{RomanRegular12}{11.847}{\Fit{342.597}{. Given this path, the remaining series has a law depending only on}}
\Run{472.824}{589.79}{MathItalic12}{11.955}{n}
\Run{482.469}{589.79}{RomanRegular12}{11.847}{+}
\Run{494.068}{589.79}{MathItalic12}{11.955}{\char96\relax}
\Run{502.884}{589.79}{RomanRegular12}{11.847}{\Fit{18.526}{and}}
\Run{525.308}{589.79}{MathItalic12}{11.955}{s}
\Run{530.822}{591.583}{MathSymbols8}{7.97}{\Glyph{Star}}
\Run{535.554}{589.79}{RomanRegular12}{11.847}{;}
\Run{74.88}{603.738}{RomanRegular12}{11.955}{\Fit{414.104}{the prefix and the selected path contribute a deterministic shift. Apply Theorem}}
\Run{492.882}{603.738}{RomanRegular12}{11.955}{\Fit{14.968}{3.3}}
\Run{511.747}{603.738}{RomanRegular12}{11.955}{\Fit{22.763}{with}}
\Run{74.88}{617.685}{RomanRegular12}{11.955}{\Fit{63.231}{translations.}}
\Run{527.839}{617.685}{AMSOperators}{11.955}{\Glyph{QEDSquare}}
\Run{74.88}{638.607}{RomanRegular12}{12.068}{\Fit{18.566}{3.3.}}
\Run{99.293}{638.607}{RomanBold12}{12.068}{\Fit{349.792}{Weak ergodicity and degenerating transition probabilities.}}
\Run{454.945}{638.607}{RomanRegular12}{12.068}{\Fit{82.353}{For a stochastic}}
\Run{74.88}{652.554}{RomanRegular12}{11.955}{\Fit{34.156}{matrix}}
\Run{112.933}{652.554}{RomanItalic12}{11.955}{P}
\Run{124.757}{652.554}{RomanRegular12}{11.955}{\Fit{353.539}{on a finite state space define its Dobrushin contraction coefficient by}}
\Run{289.03}{666.411}{LargeSymbols}{9.963}{\Glyph{SumDisplay}}
\Run{279.989}{668.285}{RomanRegular12}{11.955}{1}
\Run{215.156}{676.373}{MathItalic12}{11.955}{\char14\relax}
\Run{220.787}{676.373}{RomanRegular12}{11.955}{(}
\Run{225.342}{676.373}{MathItalic12}{11.955}{P}
\Run{234.511}{676.373}{RomanRegular12}{11.955}{\Fit{42.106}{) = max}}
\Run{305.413}{676.373}{MathSymbols10}{11.955}{\Glyph{VerticalBar}}
\Run{308.737}{676.373}{MathItalic12}{11.955}{P}
\Run{317.906}{676.373}{RomanRegular12}{11.955}{(}
\Run{322.461}{676.373}{MathItalic12}{11.955}{i}
\Run{326.454}{676.373}{MathItalic12}{11.955}{\char59\relax}
\Run{331.703}{676.373}{MathItalic12}{11.955}{s}
\Run{337.214}{676.373}{RomanRegular12}{11.955}{)}
\Run{344.423}{676.373}{MathSymbols10}{11.955}{\Glyph{Minus}}
\Run{356.378}{676.373}{MathItalic12}{11.955}{P}
\Run{365.548}{676.373}{RomanRegular12}{11.955}{(}
\Run{370.103}{676.373}{MathItalic12}{11.955}{j}
\Run{374.968}{676.373}{MathItalic12}{11.955}{\char59\relax}
\Run{380.217}{676.373}{MathItalic12}{11.955}{s}
\Run{385.728}{676.373}{RomanRegular12}{11.955}{)}
\Run{390.283}{676.373}{MathSymbols10}{11.955}{\Glyph{VerticalBar}}
\Run{393.607}{676.373}{MathItalic12}{11.955}{\char58\relax}
\Run{261.246}{683.303}{MathItalic8}{7.97}{i}
\Run{264.131}{683.303}{MathItalic8}{7.97}{\char59\relax}
\Run{266.482}{683.303}{MathItalic8}{7.97}{j}
\Run{279.989}{684.574}{RomanRegular12}{11.955}{2}
\Run{294.267}{687.332}{MathItalic8}{7.97}{s}
\Run{74.88}{703.173}{RomanRegular12}{12.074}{\Fit{84.982}{For every vector}}
\Run{163.93}{703.173}{MathItalic12}{11.955}{f}
\Run{170.976}{703.173}{RomanRegular12}{12.074}{\Fit{120.748}{, its oscillation satisfies}}
\Run{295.796}{703.173}{RomanRegular12}{11.955}{\Fit{15.673}{osc}}
\Run{311.469}{703.173}{RomanRegular12}{12.074}{(}
\Run{316.112}{703.173}{MathItalic12}{11.955}{P}
\Run{325.282}{703.173}{MathItalic12}{11.955}{f}
\Run{332.33}{703.173}{RomanRegular12}{12.074}{)}
\Run{340.596}{703.173}{MathSymbols10}{11.955}{\Glyph{Leq}}
\Run{353.52}{703.173}{MathItalic12}{11.955}{\char14\relax}
\Run{359.151}{703.173}{RomanRegular12}{12.074}{(}
\Run{363.794}{703.173}{MathItalic12}{11.955}{P}
\Run{372.965}{703.173}{RomanRegular12}{12.074}{)}
\Run{379.601}{703.173}{RomanRegular12}{11.955}{\Fit{15.673}{osc}}
\Run{395.274}{703.173}{RomanRegular12}{12.074}{(}
\Run{399.917}{703.173}{MathItalic12}{11.955}{f}
\Run{406.963}{703.173}{RomanRegular12}{12.074}{\Fit{79.812}{). In particular}}
\Run{490.837}{703.173}{MathItalic12}{11.955}{\char14\relax}
\Run{496.47}{703.173}{RomanRegular12}{12.074}{(}
\Run{501.113}{703.173}{MathItalic12}{11.955}{P}
\Run{510.283}{703.173}{MathItalic12}{11.955}{Q}
\Run{519.556}{703.173}{RomanRegular12}{12.074}{)}
\Run{527.822}{703.173}{MathSymbols10}{11.955}{\Glyph{Leq}}
\Run{74.88}{717.12}{MathItalic12}{11.955}{\char14\relax}
\Run{80.511}{717.12}{RomanRegular12}{11.955}{(}
\Run{85.066}{717.12}{MathItalic12}{11.955}{P}
\Run{94.236}{717.12}{RomanRegular12}{11.955}{)}
\Run{98.79}{717.12}{MathItalic12}{11.955}{\char14\relax}
\Run{104.433}{717.12}{RomanRegular12}{11.955}{(}
\Run{108.988}{717.12}{MathItalic12}{11.955}{Q}
\Run{118.265}{717.12}{RomanRegular12}{11.955}{\Fit{7.807}{).}}
\Rule{279.989}{673.583}{5.853}{0.398}
\EndPage

% Original PDF page 12
\BeginPage
\Run{74.88}{60.932}{RomanRegular9}{8.966}{\Fit{9.217}{12}}
\Run{242.137}{60.932}{RomanRegular9}{8.966}{\Fit{127.726}{Y. DU, Z. WU, AND J. YANG}}
\Run{86.835}{84.842}{RomanRegular12}{11.835}{\Fit{450.355}{Weak ergodicity of the forward transition products is sufficient for tail triviality and hence}}
\Run{74.88}{98.79}{RomanRegular12}{11.955}{\Fit{164.348}{for pointwise-dimension rigidity.}}
\Run{74.88}{121.121}{RomanBold12}{11.955}{\Fit{93.286}{Proposition 3.5.}}
\Run{175.691}{121.121}{RomanItalic12}{11.955}{\Fit{16.594}{Let}}
\Run{199.81}{121.121}{RomanRegular12}{11.955}{(}
\Run{204.365}{121.121}{RomanItalic12}{11.955}{D}
\Run{213.188}{123.521}{RomanItalic12}{8.01}{n}
\Run{217.593}{121.121}{RomanRegular12}{11.955}{)}
\Run{229.673}{121.121}{RomanItalic12}{11.955}{\Fit{307.447}{be a finite-state time-inhomogeneous Markov chain with}}
\Run{74.88}{135.069}{RomanItalic12}{11.955}{\Fit{109.557}{transition matrices P}}
\Run{184.437}{137.469}{RomanItalic12}{8.01}{n}
\Run{188.843}{135.069}{UnicodeMath}{11.955}{\Fit{63.004}{(i, j) = ℙ(𝐷}}
\Run{251.847}{137.469}{UnicodeMath}{8.01}{\Fit{14.69}{n+1}}
\Run{270.506}{135.069}{UnicodeMath}{11.955}{\Fit{38.089}{= j ∣ 𝐷}}
\Run{308.596}{137.469}{RomanItalic12}{8.01}{n}
\Run{316.97}{135.069}{UnicodeMath}{11.955}{\Fit{24.568}{= i).}}
\Run{345.722}{135.069}{RomanItalic12}{11.955}{\Fit{159.913}{Suppose that for every fixed m,}}
\Run{209.916}{156.366}{MathItalic12}{11.955}{\char14\relax}
\Run{215.547}{156.366}{RomanRegular12}{11.955}{(}
\Run{220.102}{156.366}{MathItalic12}{11.955}{P}
\Run{227.647}{158.159}{MathItalic8}{7.97}{m}
\Run{235.635}{156.366}{MathItalic12}{11.955}{P}
\Run{243.181}{158.159}{MathItalic8}{7.97}{m}
\Run{250.673}{158.159}{RomanRegular8}{7.97}{\Fit{10.815}{+1}}
\Run{263.982}{156.366}{MathSymbols10}{11.955}{\Glyph{Dot}}
\Run{269.302}{156.366}{MathSymbols10}{11.955}{\Glyph{Dot}}
\Run{274.61}{156.366}{MathSymbols10}{11.955}{\Glyph{Dot}}
\Run{279.93}{156.366}{MathItalic12}{11.955}{P}
\Run{287.468}{158.159}{MathItalic8}{7.97}{n}
\Run{292.609}{158.159}{MathSymbols8}{7.97}{\Glyph{Minus}}
\Run{299.192}{158.159}{RomanRegular8}{7.97}{1}
\Run{303.925}{156.366}{RomanRegular12}{11.955}{)}
\Run{311.803}{156.366}{MathSymbols10}{11.955}{\Glyph{Minus}}
\Run{319.108}{156.366}{MathSymbols10}{11.955}{\Glyph{Arrow}}
\Run{334.387}{156.366}{RomanRegular12}{11.955}{0}
\Run{352.2}{156.366}{RomanRegular12}{11.955}{(}
\Run{356.755}{156.366}{MathItalic12}{11.955}{n}
\Run{367.072}{156.366}{MathSymbols10}{11.955}{\Glyph{Arrow}}
\Run{382.339}{156.366}{MathSymbols10}{11.955}{\Glyph{Infinity}}
\Run{394.294}{156.366}{RomanRegular12}{11.955}{)}
\Run{398.849}{156.366}{MathItalic12}{11.955}{\char58\relax}
\Run{517.696}{156.366}{RomanRegular12}{11.955}{\Fit{20.826}{(33)}}
\Run{73.038}{177.662}{RomanItalic12}{11.895}{\Fit{190.483}{Then the completed tail sigma-field of}}
\Run{267.711}{177.662}{RomanRegular12}{11.895}{(}
\Run{272.214}{177.662}{MathItalic12}{11.955}{D}
\Run{281.933}{179.455}{MathItalic8}{7.97}{n}
\Run{287.57}{177.662}{RomanRegular12}{11.895}{)}
\Run{296.269}{177.662}{RomanItalic12}{11.895}{\Fit{240.879}{is trivial. Every almost surely convergent series}}
\Run{74.88}{183.64}{LargeSymbols}{9.963}{\Glyph{SumText}}
\Run{85.396}{194.1}{MathItalic8}{7.97}{n}
\Run{93.025}{191.61}{MathItalic12}{11.955}{a}
\Run{99.169}{193.403}{MathItalic8}{7.97}{n}
\Run{104.806}{191.61}{RomanRegular12}{11.955}{(}
\Run{109.361}{191.61}{MathItalic12}{11.955}{D}
\Run{119.077}{193.403}{MathItalic8}{7.97}{n}
\Run{124.714}{191.61}{RomanRegular12}{11.955}{)}
\Run{133.453}{191.61}{RomanItalic12}{11.955}{\Fit{367.503}{therefore has separately constant lower and upper pointwise dimensions.}}
\Run{74.88}{213.941}{RomanItalic12}{11.955}{\Fit{30.797}{Proof.}}
\Run{110.656}{213.941}{RomanRegular12}{11.997}{\Fit{17.192}{Let}}
\Run{131.741}{213.941}{MathItalic12}{11.955}{A}
\Run{144.412}{213.941}{RomanRegular12}{11.997}{\Fit{273.319}{be a tail event. The Markov property gives functions}}
\Run{421.589}{213.941}{MathItalic12}{11.955}{h}
\Run{428.328}{215.734}{MathItalic8}{7.97}{n}
\Run{437.86}{213.941}{RomanRegular12}{11.997}{\Fit{84.85}{with values in [0}}
\Run{522.708}{213.941}{MathItalic12}{11.955}{\char59\relax}
\Run{527.952}{213.941}{RomanRegular12}{11.997}{\Fit{9.174}{1]}}
\Run{74.88}{227.889}{RomanRegular12}{11.955}{\Fit{47.869}{such that}}
\Run{229.768}{244.304}{Blackboard}{11.955}{\char69\relax}
\Run{237.742}{244.304}{RomanRegular12}{11.955}{(}
\Run{242.297}{244.304}{RomanBold12}{11.955}{1}
\Run{249.015}{246.097}{MathItalic8}{7.97}{A}
\Run{259.177}{244.304}{MathSymbols10}{11.955}{\Glyph{VerticalBar}}
\Run{265.824}{244.304}{MathItalic12}{11.955}{D}
\Run{275.538}{246.097}{RomanRegular8}{7.97}{1}
\Run{280.27}{244.304}{MathItalic12}{11.955}{\char59\relax}
\Run{285.518}{244.304}{MathItalic12}{11.955}{\char58\relax}
\Run{290.755}{244.304}{MathItalic12}{11.955}{\char58\relax}
\Run{296.003}{244.304}{MathItalic12}{11.955}{\char58\relax}
\Run{301.251}{244.304}{MathItalic12}{11.955}{\char59\relax}
\Run{306.488}{244.304}{MathItalic12}{11.955}{D}
\Run{316.21}{246.097}{MathItalic8}{7.97}{n}
\Run{321.847}{244.304}{RomanRegular12}{11.955}{\Fit{16.988}{) =}}
\Run{342.147}{244.304}{MathItalic12}{11.955}{h}
\Run{348.884}{246.097}{MathItalic8}{7.97}{n}
\Run{354.52}{244.304}{RomanRegular12}{11.955}{(}
\Run{359.075}{244.304}{MathItalic12}{11.955}{D}
\Run{368.792}{246.097}{MathItalic8}{7.97}{n}
\Run{374.428}{244.304}{RomanRegular12}{11.955}{)}
\Run{378.983}{244.304}{MathItalic12}{11.955}{\char58\relax}
\Run{74.88}{263.159}{RomanRegular12}{12.074}{\Fit{17.438}{For}}
\Run{97.325}{263.159}{MathItalic12}{11.955}{n}
\Run{109.531}{263.159}{MathItalic12}{11.955}{\char62\relax}
\Run{123.866}{263.159}{MathItalic12}{11.955}{m}
\Run{134.089}{263.159}{RomanRegular12}{12.074}{\Fit{146.027}{, on states possible at time}}
\Run{285.117}{263.159}{MathItalic12}{11.955}{m}
\Run{295.356}{263.159}{RomanRegular12}{12.074}{,}
\Run{303.967}{263.159}{MathItalic12}{11.955}{h}
\Run{310.705}{264.953}{MathItalic8}{7.97}{m}
\Run{323.91}{263.159}{RomanRegular12}{12.074}{=}
\Run{338.414}{263.159}{MathItalic12}{11.955}{P}
\Run{345.959}{264.953}{MathItalic8}{7.97}{m}
\Run{355.94}{263.159}{MathSymbols10}{11.955}{\Glyph{Dot}}
\Run{361.26}{263.159}{MathSymbols10}{11.955}{\Glyph{Dot}}
\Run{366.568}{263.159}{MathSymbols10}{11.955}{\Glyph{Dot}}
\Run{371.888}{263.159}{MathItalic12}{11.955}{P}
\Run{379.425}{264.953}{MathItalic8}{7.97}{n}
\Run{384.566}{264.953}{MathSymbols8}{7.97}{\Glyph{Minus}}
\Run{391.149}{264.953}{RomanRegular8}{7.97}{1}
\Run{395.882}{263.159}{MathItalic12}{11.955}{h}
\Run{402.621}{264.953}{MathItalic8}{7.97}{n}
\Run{408.257}{263.159}{RomanRegular12}{12.074}{\Fit{128.87}{. The oscillation of this}}
\Run{74.88}{277.107}{RomanRegular12}{11.949}{\Fit{107.167}{expression is at most}}
\Run{185.943}{277.107}{MathItalic12}{11.955}{\char14\relax}
\Run{191.576}{277.107}{RomanRegular12}{11.949}{(}
\Run{196.124}{277.107}{MathItalic12}{11.955}{P}
\Run{203.669}{278.9}{MathItalic8}{7.97}{m}
\Run{213.65}{277.107}{MathSymbols10}{11.955}{\Glyph{Dot}}
\Run{218.97}{277.107}{MathSymbols10}{11.955}{\Glyph{Dot}}
\Run{224.278}{277.107}{MathSymbols10}{11.955}{\Glyph{Dot}}
\Run{229.598}{277.107}{MathItalic12}{11.955}{P}
\Run{237.136}{278.9}{MathItalic8}{7.97}{n}
\Run{242.277}{278.9}{MathSymbols8}{7.97}{\Glyph{Minus}}
\Run{248.86}{278.9}{RomanRegular8}{7.97}{1}
\Run{253.593}{277.107}{RomanRegular12}{11.949}{\Fit{145.708}{), which tends to zero. Thus}}
\Run{403.208}{277.107}{MathItalic12}{11.955}{h}
\Run{409.947}{278.9}{MathItalic8}{7.97}{m}
\Run{421.842}{277.107}{RomanRegular12}{11.949}{\Fit{115.288}{is constant on possible}}
\Run{74.88}{291.055}{RomanRegular12}{11.835}{\Fit{84.743}{states and equals}}
\Run{162.846}{291.055}{Blackboard}{11.955}{\char80\relax}
\Run{170.152}{291.055}{RomanRegular12}{11.835}{(}
\Run{174.613}{291.055}{MathItalic12}{11.955}{A}
\Run{183.388}{291.055}{RomanRegular12}{11.835}{\Fit{25.752}{). As}}
\Run{212.375}{291.055}{MathItalic12}{11.955}{m}
\Run{225.944}{291.055}{MathSymbols10}{11.955}{\Glyph{Arrow}}
\Run{241.223}{291.055}{MathSymbols10}{11.955}{\Glyph{Infinity}}
\Run{253.166}{291.055}{RomanRegular12}{11.835}{\Fit{190.621}{, upward martingale convergence gives}}
\Run{447.02}{291.055}{RomanBold12}{11.835}{1}
\Run{453.588}{292.848}{MathItalic8}{7.97}{A}
\Run{463.75}{291.055}{RomanRegular12}{11.835}{=}
\Run{475.994}{291.055}{Blackboard}{11.955}{\char80\relax}
\Run{483.3}{291.055}{RomanRegular12}{11.835}{(}
\Run{487.761}{291.055}{MathItalic12}{11.955}{A}
\Run{496.536}{291.055}{RomanRegular12}{11.835}{\Fit{40.913}{) almost}}
\Run{74.88}{305.003}{RomanRegular12}{11.859}{\Fit{462.275}{surely. Null-set completion does not change this conclusion. The last assertion follows from}}
\Run{74.458}{318.95}{RomanRegular12}{11.955}{\Fit{45.525}{Theorem}}
\Run{123.881}{318.95}{RomanRegular12}{11.955}{\Fit{14.968}{3.1}}
\Run{138.849}{318.95}{RomanRegular12}{11.955}{\Fit{368.77}{, since the digit tail sigma-field is contained in the state tail sigma-field.}}
\Run{527.859}{318.95}{AMSOperators}{11.955}{\Glyph{QEDSquare}}
\Run{86.835}{341.897}{RomanRegular12}{11.955}{\Fit{50.738}{Condition}}
\Run{141.456}{341.897}{RomanRegular12}{11.955}{\Fit{20.826}{(32)}}
\Run{166.164}{341.897}{RomanRegular12}{11.955}{\Fit{370.955}{implies contraction on the sets of states having positive probability, and}}
\Run{74.88}{355.845}{RomanRegular12}{11.955}{\Fit{267.302}{hence tail triviality by the argument of Proposition}}
\Run{346.604}{355.845}{RomanRegular12}{11.955}{\Fit{14.968}{3.5}}
\Run{361.571}{355.845}{RomanRegular12}{11.955}{\Fit{119.148}{. If the minorization in}}
\Run{485.141}{355.845}{RomanRegular12}{11.955}{\Fit{20.826}{(32)}}
\Run{510.388}{355.845}{RomanRegular12}{11.955}{\Fit{26.732}{holds}}
\Run{74.88}{369.792}{RomanRegular12}{11.955}{\Fit{271.577}{for every state in the full state space, it also implies}}
\Run{350.883}{369.792}{RomanRegular12}{11.955}{\Fit{20.826}{(33)}}
\Run{371.709}{369.792}{RomanRegular12}{11.955}{\Fit{165.411}{. The converse implication from}}
\Run{74.88}{383.74}{RomanRegular12}{11.955}{\Fit{20.826}{(33)}}
\Run{99.603}{383.74}{RomanRegular12}{11.955}{\Fit{10.413}{to}}
\Run{113.914}{383.74}{RomanRegular12}{11.955}{\Fit{20.826}{(32)}}
\Run{138.637}{383.74}{RomanRegular12}{11.955}{\Fit{191.128}{fails, as the following example shows.}}
\Run{74.88}{406.071}{RomanBold12}{11.895}{\Fit{92.791}{Proposition 3.6.}}
\Run{172.654}{406.071}{RomanItalic12}{11.895}{\Fit{15.824}{Let}}
\Run{192.656}{406.071}{RomanRegular12}{11.895}{(}
\Run{197.095}{406.071}{MathItalic12}{11.955}{D}
\Run{206.814}{407.864}{MathItalic8}{7.97}{n}
\Run{212.451}{406.071}{RomanRegular12}{11.895}{)}
\Run{221.138}{406.071}{RomanItalic12}{11.895}{\Fit{110.083}{be a Markov chain on}}
\Run{335.388}{406.071}{MathSymbols10}{11.955}{\Glyph{LeftBrace}}
\Run{341.366}{406.071}{RomanRegular12}{11.895}{0}
\Run{347.16}{406.071}{MathItalic12}{11.955}{\char59\relax}
\Run{352.405}{406.071}{RomanRegular12}{11.895}{1}
\Run{358.199}{406.071}{MathSymbols10}{11.955}{\Glyph{RightBrace}}
\Run{364.177}{406.071}{RomanItalic12}{11.895}{\Fit{172.954}{, initially uniform, with transition}}
\Run{74.114}{420.018}{RomanItalic12}{11.955}{\Fit{42.895}{matrices}}
\Run{254.029}{424.707}{LargeSymbols}{9.963}{\Glyph{LeftParenTop}}
\Run{372.938}{424.707}{LargeSymbols}{9.963}{\Glyph{RightParenTop}}
\Run{295.109}{431.01}{RomanRegular12}{11.955}{1}
\Run{344.954}{431.01}{RomanRegular12}{11.955}{1}
\Run{262.746}{439.098}{RomanRegular12}{11.955}{1}
\Run{271.258}{439.098}{MathSymbols10}{11.955}{\Glyph{Minus}}
\Run{254.029}{442.242}{LargeSymbols}{9.963}{\Glyph{LeftParenExtender}}
\Run{372.938}{442.242}{LargeSymbols}{9.963}{\Glyph{RightParenExtender}}
\Run{284.406}{447.299}{MathItalic12}{11.955}{n}
\Run{294.054}{447.299}{RomanRegular12}{11.955}{\Fit{17.622}{+ 3}}
\Run{334.251}{447.299}{MathItalic12}{11.955}{n}
\Run{343.899}{447.299}{RomanRegular12}{11.955}{\Fit{17.622}{+ 3}}
\Run{254.029}{448.219}{LargeSymbols}{9.963}{\Glyph{LeftParenExtender}}
\Run{372.938}{448.219}{LargeSymbols}{9.963}{\Glyph{RightParenExtender}}
\Run{225.1}{451.208}{MathItalic12}{11.955}{P}
\Run{232.646}{453.001}{MathItalic8}{7.97}{n}
\Run{241.603}{451.208}{RomanRegular12}{11.955}{=}
\Run{517.678}{451.208}{RomanRegular12}{11.955}{\Fit{20.826}{(34)}}
\Run{254.029}{454.595}{LargeSymbols}{9.963}{\Glyph{LeftParenBottom}}
\Run{372.938}{454.595}{LargeSymbols}{9.963}{\Glyph{RightParenBottom}}
\Run{383.648}{451.208}{MathItalic12}{11.955}{\char58\relax}
\Run{355.187}{455.748}{RomanRegular12}{11.955}{2}
\Run{284.877}{455.748}{RomanRegular12}{11.955}{2}
\Run{322.823}{463.836}{RomanRegular12}{11.955}{1}
\Run{331.335}{463.836}{MathSymbols10}{11.955}{\Glyph{Minus}}
\Run{274.174}{472.036}{MathItalic12}{11.955}{n}
\Run{283.822}{472.036}{RomanRegular12}{11.955}{\Fit{17.622}{+ 3}}
\Run{344.484}{472.036}{MathItalic12}{11.955}{n}
\Run{354.132}{472.036}{RomanRegular12}{11.955}{\Fit{17.622}{+ 3}}
\Run{74.246}{487.827}{RomanItalic12}{11.955}{\Fit{15.996}{Let}}
\Run{94.426}{487.827}{RomanRegular12}{11.955}{(}
\Run{98.981}{487.827}{MathItalic12}{11.955}{U}
\Run{106.934}{489.621}{MathItalic8}{7.97}{n}
\Run{112.57}{487.827}{RomanRegular12}{11.955}{)}
\Run{121.309}{487.827}{RomanItalic12}{11.955}{\Fit{375.716}{be independent fair Bernoulli variables, independent of the chain, and set}}
\Run{237.03}{505.456}{LargeSymbols}{9.963}{\Glyph{SumDisplay}}
\Run{255.393}{507.331}{RomanRegular12}{11.955}{2}
\Run{261.251}{507.331}{MathItalic12}{11.955}{U}
\Run{269.196}{509.124}{MathItalic8}{7.97}{n}
\Run{277.489}{507.331}{RomanRegular12}{11.955}{+}
\Run{289.253}{507.331}{MathItalic12}{11.955}{D}
\Run{298.97}{509.124}{MathItalic8}{7.97}{n}
\Run{209.844}{515.418}{MathItalic12}{11.955}{X}
\Run{223.82}{515.418}{RomanRegular12}{11.955}{=}
\Run{305.802}{515.419}{MathItalic12}{11.955}{\char59\relax}
\Run{334.961}{515.419}{MathItalic12}{11.955}{\char22\relax}
\Run{345.314}{515.419}{RomanRegular12}{11.955}{\Fit{38.388}{= Law(}}
\Run{383.702}{515.419}{MathItalic12}{11.955}{X}
\Run{394.366}{515.419}{RomanRegular12}{11.955}{)}
\Run{398.921}{515.419}{MathItalic12}{11.955}{\char58\relax}
\Run{517.696}{515.419}{RomanRegular12}{11.955}{\Fit{20.826}{(35)}}
\Run{274.255}{523.619}{RomanRegular12}{11.955}{8}
\Run{280.108}{520.165}{MathItalic8}{7.97}{n}
\Run{236.246}{527.389}{MathItalic8}{7.97}{n}
\Run{241.387}{527.389}{MathSymbols8}{7.97}{\Glyph{Geq}}
\Run{247.97}{527.389}{RomanRegular8}{7.97}{1}
\Run{74.88}{547.041}{RomanItalic12}{11.955}{\Fit{106.341}{The four-state chain}}
\Run{186.344}{547.041}{RomanRegular12}{11.955}{(}
\Run{190.899}{547.041}{RomanItalic12}{11.955}{D}
\Run{199.722}{549.441}{RomanItalic12}{8.01}{n}
\Run{204.127}{547.041}{RomanRegular12}{11.955}{,}
\Run{211.276}{547.041}{RomanItalic12}{11.955}{U}
\Run{219.968}{549.441}{RomanItalic12}{8.01}{n}
\Run{224.373}{547.041}{RomanRegular12}{11.955}{)}
\Run{234.051}{547.041}{RomanItalic12}{11.955}{\Fit{40.349}{satisfies}}
\Run{279.522}{547.041}{RomanItalic12}{11.955}{\Fit{21.519}{(33)}}
\Run{306.164}{547.041}{RomanItalic12}{11.955}{\Fit{230.956}{but fails the uniform fixed-step minorization}}
\Run{74.88}{560.989}{RomanItalic12}{11.955}{\Fit{47.522}{condition}}
\Run{126.586}{560.989}{RomanItalic12}{11.955}{\Fit{21.519}{(32)}}
\Run{148.106}{560.989}{RomanItalic12}{11.955}{\Fit{41.867}{. Its law}}
\Run{194.157}{560.989}{UnicodeMath}{11.955}{µ}
\Run{204.988}{560.989}{RomanItalic12}{11.955}{\Fit{271.694}{is compactly supported, nonatomic and singular, and}}
\Run{198.67}{587.275}{MathItalic12}{11.955}{d}
\Run{204.752}{589.765}{MathItalic8}{7.97}{\char22\relax}
\Run{210.345}{587.275}{RomanRegular12}{11.955}{(}
\Run{214.9}{587.275}{MathItalic12}{11.955}{x}
\Run{221.547}{587.275}{RomanRegular12}{11.955}{\Fit{16.988}{) =}}
\Run{241.848}{587.275}{MathItalic12}{11.955}{d}
\Run{247.931}{589.068}{MathItalic8}{7.97}{\char22\relax}
\Run{253.523}{587.275}{RomanRegular12}{11.955}{(}
\Run{258.078}{587.275}{MathItalic12}{11.955}{x}
\Run{264.725}{587.275}{RomanRegular12}{11.955}{\Fit{16.988}{) =}}
\Run{286.222}{579.187}{RomanRegular12}{11.955}{1}
\Run{305.226}{587.275}{RomanItalic12}{11.955}{\Fit{14.502}{for}}
\Run{323.912}{587.275}{MathItalic12}{11.955}{\char22\relax}
\Run{330.954}{587.275}{RomanItalic12}{11.955}{\Fit{68.3}{-almost every}}
\Run{403.438}{587.275}{MathItalic12}{11.955}{x}
\Run{410.085}{587.275}{MathItalic12}{11.955}{\char58\relax}
\Run{286.222}{595.475}{RomanRegular12}{11.955}{3}
\Run{74.88}{613.091}{RomanItalic12}{11.955}{\Fit{30.797}{Proof.}}
\Run{110.656}{613.091}{RomanRegular12}{12.062}{\Fit{426.487}{For a two-state stochastic matrix, multiplication multiplies the difference between}}
\Run{74.88}{627.038}{RomanRegular12}{12.074}{\Fit{462.274}{its two rows by the signed difference of the rows of the next factor. Here that factor is}}
\Run{74.88}{640.986}{MathItalic12}{11.955}{n}
\Run{81.874}{640.986}{MathItalic12}{11.955}{\char61\relax}
\Run{87.732}{640.986}{RomanRegular12}{11.955}{(}
\Run{92.287}{640.986}{MathItalic12}{11.955}{n}
\Run{101.935}{640.986}{RomanRegular12}{11.955}{\Fit{119.48}{+ 3). Consequently, for}}
\Run{225.312}{640.986}{MathItalic12}{11.955}{n}
\Run{235.63}{640.986}{MathItalic12}{11.955}{\char62\relax}
\Run{248.063}{640.986}{MathItalic12}{11.955}{m}
\Run{258.309}{640.986}{RomanRegular12}{11.955}{,}
\Run{255.605}{658.453}{MathItalic8}{7.97}{n}
\Run{260.746}{658.453}{MathSymbols8}{7.97}{\Glyph{Minus}}
\Run{267.329}{658.453}{RomanRegular8}{7.97}{1}
\Run{257.219}{661.441}{LargeSymbols}{9.963}{\Glyph{ProductDisplay}}
\Run{285.888}{663.316}{MathItalic12}{11.955}{j}
\Run{166.651}{671.404}{MathItalic12}{11.955}{\char14\relax}
\Run{172.282}{671.404}{RomanRegular12}{11.955}{(}
\Run{176.837}{671.404}{MathItalic12}{11.955}{P}
\Run{184.381}{673.197}{MathItalic8}{7.97}{m}
\Run{194.362}{671.404}{MathSymbols10}{11.955}{\Glyph{Dot}}
\Run{199.682}{671.404}{MathSymbols10}{11.955}{\Glyph{Dot}}
\Run{204.99}{671.404}{MathSymbols10}{11.955}{\Glyph{Dot}}
\Run{210.31}{671.404}{MathItalic12}{11.955}{P}
\Run{217.848}{673.197}{MathItalic8}{7.97}{n}
\Run{222.989}{673.197}{MathSymbols8}{7.97}{\Glyph{Minus}}
\Run{229.572}{673.197}{RomanRegular8}{7.97}{1}
\Run{234.305}{671.404}{RomanRegular12}{11.955}{\Fit{16.988}{) =}}
\Run{275.753}{679.605}{MathItalic12}{11.955}{j}
\Run{283.918}{679.605}{RomanRegular12}{11.955}{\Fit{17.634}{+ 3}}
\Run{306.056}{671.404}{RomanRegular12}{11.955}{=}
\Run{319.677}{663.316}{MathItalic12}{11.955}{m}
\Run{329.923}{663.316}{RomanRegular12}{11.955}{(}
\Run{334.478}{663.316}{MathItalic12}{11.955}{m}
\Run{347.377}{663.316}{RomanRegular12}{11.955}{\Fit{26.732}{+ 1)(}}
\Run{374.109}{663.316}{MathItalic12}{11.955}{m}
\Run{387.009}{663.316}{RomanRegular12}{11.955}{\Fit{22.189}{+ 2)}}
\Run{324.554}{679.605}{MathItalic12}{11.955}{n}
\Run{331.548}{679.605}{RomanRegular12}{11.955}{(}
\Run{336.103}{679.605}{MathItalic12}{11.955}{n}
\Run{345.751}{679.605}{RomanRegular12}{11.955}{\Fit{26.732}{+ 1)(}}
\Run{372.482}{679.605}{MathItalic12}{11.955}{n}
\Run{382.142}{679.605}{RomanRegular12}{11.955}{\Fit{22.177}{+ 2)}}
\Run{413.662}{671.404}{MathSymbols10}{11.955}{\Glyph{Minus}}
\Run{420.967}{671.404}{MathSymbols10}{11.955}{\Glyph{Arrow}}
\Run{436.245}{671.404}{RomanRegular12}{11.955}{0}
\Run{442.103}{671.404}{MathItalic12}{11.955}{\char58\relax}
\Run{254.604}{683.315}{MathItalic8}{7.97}{j}
\Run{258.493}{683.315}{RomanRegular8}{7.97}{=}
\Run{265.077}{683.315}{MathItalic8}{7.97}{m}
\Run{74.88}{703.172}{RomanRegular12}{11.955}{\Fit{369.1}{The same Dobrushin coefficient holds for the transition products of (}}
\Run{443.98}{703.172}{RomanItalic12}{11.955}{D}
\Run{452.803}{705.572}{RomanItalic12}{8.01}{n}
\Run{457.209}{703.172}{RomanRegular12}{11.955}{,}
\Run{464.358}{703.172}{RomanItalic12}{11.955}{U}
\Run{473.049}{705.572}{RomanItalic12}{8.01}{n}
\Run{477.455}{703.172}{RomanRegular12}{11.955}{\Fit{59.665}{), since the}}
\Run{74.88}{717.12}{RomanRegular12}{11.955}{\Fit{267.268}{last U coordinate is freshly uniform. For any fixed}}
\Run{347.218}{717.12}{UnicodeMath}{11.955}{ℓ}
\Run{357.273}{717.12}{RomanRegular12}{11.955}{\Fit{179.847}{and proposed terminal state, start}}
\Run{74.88}{731.068}{RomanRegular12}{11.955}{\Fit{462.24}{from the opposite D state. Reaching that terminal state requires a change in D, whose}}
\Run{74.88}{745.016}{RomanRegular12}{11.955}{\Fit{139.84}{probability during the next}}
\Run{218.617}{745.016}{UnicodeMath}{11.955}{ℓ}
\Run{227.5}{745.016}{RomanRegular12}{11.955}{\Fit{118.631}{transitions is at most 2}}
\Run{346.132}{745.016}{UnicodeMath}{11.955}{ℓ}
\Run{351.117}{745.016}{RomanRegular12}{11.955}{\Fit{77.458}{/(n + 3). Thus}}
\Run{432.472}{745.016}{RomanRegular12}{11.955}{\Fit{20.826}{(32)}}
\Run{457.195}{745.016}{RomanRegular12}{11.955}{\Fit{23.803}{fails.}}
\Rule{284.406}{436.308}{27.259}{0.398}
\Rule{334.251}{436.308}{27.259}{0.398}
\Rule{274.174}{461.046}{27.259}{0.398}
\Rule{344.484}{461.046}{27.259}{0.398}
\Rule{255.393}{512.629}{49.213}{0.398}
\Rule{198.67}{588.868}{6.083}{0.398}
\Rule{241.848}{577.777}{6.083}{0.398}
\Rule{286.222}{584.485}{5.853}{0.398}
\Rule{275.753}{668.614}{25.787}{0.398}
\Rule{319.677}{668.614}{89.469}{0.398}
\EndPage

% Original PDF page 13
\BeginPage
\Run{225.652}{60.932}{RomanRegular9}{8.966}{\Fit{160.687}{POINTWISE-DIMENSION RIGIDITY}}
\Run{527.9}{60.932}{RomanRegular9}{8.966}{\Fit{9.217}{13}}
\Run{86.413}{84.842}{RomanRegular12}{11.835}{\Fit{58.944}{The digits 2}}
\Run{145.35}{84.842}{MathItalic12}{11.955}{U}
\Run{153.301}{86.635}{MathItalic8}{7.97}{n}
\Run{159.726}{84.842}{RomanRegular12}{11.835}{+}
\Run{169.437}{84.842}{MathItalic12}{11.955}{D}
\Run{179.156}{86.635}{MathItalic8}{7.97}{n}
\Run{187.78}{84.842}{RomanRegular12}{11.835}{\Fit{46.033}{belong to}}
\Run{236.781}{84.842}{MathSymbols10}{11.955}{\Glyph{LeftBrace}}
\Run{242.759}{84.842}{RomanRegular12}{11.835}{0}
\Run{248.495}{84.842}{MathItalic12}{11.955}{\char59\relax}
\Run{253.739}{84.842}{RomanRegular12}{11.835}{1}
\Run{259.475}{84.842}{MathItalic12}{11.955}{\char59\relax}
\Run{264.719}{84.842}{RomanRegular12}{11.835}{2}
\Run{270.455}{84.842}{MathItalic12}{11.955}{\char59\relax}
\Run{275.699}{84.842}{RomanRegular12}{11.835}{3}
\Run{281.435}{84.842}{MathSymbols10}{11.955}{\Glyph{RightBrace}}
\Run{287.413}{84.842}{RomanRegular12}{11.835}{\Fit{45.786}{. A level-}}
\Run{333.208}{84.842}{MathItalic12}{11.955}{n}
\Run{343.183}{84.842}{RomanRegular12}{11.835}{\Fit{155.625}{cylinder has diameter at most 3}}
\Run{498.779}{84.842}{MathItalic12}{11.955}{\char61\relax}
\Run{504.632}{84.842}{RomanRegular12}{11.835}{\Fit{10.205}{(7}}
\Run{515.618}{84.842}{MathSymbols10}{11.955}{\Glyph{Dot}}
\Run{519.727}{84.842}{RomanRegular12}{11.835}{8}
\Run{525.463}{80.504}{MathItalic8}{7.97}{n}
\Run{531.1}{84.842}{RomanRegular12}{11.835}{\Fit{7.651}{),}}
\Run{74.88}{98.79}{RomanRegular12}{12.074}{\Fit{267.336}{and distinct such cylinders have distance at least 4}}
\Run{342.202}{98.79}{MathItalic12}{11.955}{\char61\relax}
\Run{348.055}{98.79}{RomanRegular12}{12.074}{\Fit{10.621}{(7}}
\Run{361.489}{98.79}{MathSymbols10}{11.955}{\Glyph{Dot}}
\Run{367.63}{98.79}{RomanRegular12}{12.074}{8}
\Run{373.6}{94.451}{MathItalic8}{7.97}{n}
\Run{379.237}{98.79}{RomanRegular12}{12.074}{\Fit{157.892}{). Therefore the ball of radius}}
\Run{74.294}{112.738}{RomanRegular12}{11.955}{1}
\Run{80.152}{112.738}{MathItalic12}{11.955}{\char61\relax}
\Run{86.01}{112.738}{RomanRegular12}{11.955}{\Fit{10.413}{(2}}
\Run{99.077}{112.738}{MathSymbols10}{11.955}{\Glyph{Dot}}
\Run{105.055}{112.738}{RomanRegular12}{11.955}{8}
\Run{110.893}{108.399}{MathItalic8}{7.97}{n}
\Run{116.529}{112.738}{RomanRegular12}{11.955}{\Fit{267.199}{) about any support point contains exactly its level-}}
\Run{383.728}{112.738}{MathItalic12}{11.955}{n}
\Run{394.631}{112.738}{RomanRegular12}{11.955}{\Fit{66.172}{cylinder. Let}}
\Run{238.809}{133.33}{MathItalic12}{11.955}{R}
\Run{247.719}{135.123}{MathItalic8}{7.97}{n}
\Run{256.676}{133.33}{RomanRegular12}{11.955}{=}
\Run{269.109}{133.33}{MathSymbols10}{11.955}{\Glyph{Minus}}
\Run{280.395}{133.33}{RomanRegular12}{11.955}{\Fit{14.968}{log}}
\Run{297.515}{133.33}{Blackboard}{11.955}{\char80\relax}
\Run{304.82}{133.33}{RomanRegular12}{11.955}{(}
\Run{309.375}{133.33}{MathItalic12}{11.955}{D}
\Run{319.079}{135.123}{RomanRegular8}{7.97}{1}
\Run{323.811}{133.33}{MathItalic12}{11.955}{\char59\relax}
\Run{329.059}{133.33}{MathItalic12}{11.955}{\char58\relax}
\Run{334.296}{133.33}{MathItalic12}{11.955}{\char58\relax}
\Run{339.544}{133.33}{MathItalic12}{11.955}{\char58\relax}
\Run{344.792}{133.33}{MathItalic12}{11.955}{\char59\relax}
\Run{350.029}{133.33}{MathItalic12}{11.955}{D}
\Run{359.751}{135.123}{MathItalic8}{7.97}{n}
\Run{365.387}{133.33}{RomanRegular12}{11.955}{)}
\Run{369.942}{133.33}{MathItalic12}{11.955}{\char59\relax}
\Run{74.458}{153.922}{RomanRegular12}{11.997}{\Fit{462.703}{where the probability denotes that of the realized prefix. Its expectation is the entropy of}}
\Run{74.88}{167.87}{RomanRegular12}{11.955}{\Fit{202.605}{that prefix. The entropy chain rule and}}
\Run{281.382}{167.87}{MathItalic12}{11.955}{h}
\Run{288.125}{167.87}{RomanRegular12}{11.955}{(}
\Run{292.68}{167.87}{MathItalic12}{11.955}{t}
\Run{296.912}{167.87}{RomanRegular12}{11.955}{\Fit{16.988}{) =}}
\Run{317.224}{167.87}{MathSymbols10}{11.955}{\Glyph{Minus}}
\Run{326.525}{167.87}{MathItalic12}{11.955}{t}
\Run{332.742}{167.87}{RomanRegular12}{11.955}{\Fit{14.968}{log}}
\Run{349.862}{167.87}{MathItalic12}{11.955}{t}
\Run{356.748}{167.87}{MathSymbols10}{11.955}{\Glyph{Minus}}
\Run{368.715}{167.87}{RomanRegular12}{11.955}{\Fit{10.413}{(1}}
\Run{381.782}{167.87}{MathSymbols10}{11.955}{\Glyph{Minus}}
\Run{393.737}{167.87}{MathItalic12}{11.955}{t}
\Run{397.969}{167.87}{RomanRegular12}{11.955}{\Fit{32.088}{) log(1}}
\Run{432.711}{167.87}{MathSymbols10}{11.955}{\Glyph{Minus}}
\Run{444.666}{167.87}{MathItalic12}{11.955}{t}
\Run{448.899}{167.87}{RomanRegular12}{11.955}{\Fit{28.621}{) give}}
\Run{202.347}{179.496}{LargeSymbols}{9.963}{\Glyph{SumDisplay}}
\Run{125.901}{189.459}{Blackboard}{11.955}{\char69\relax}
\Run{133.875}{189.459}{MathItalic12}{11.955}{R}
\Run{142.782}{191.252}{MathItalic8}{7.97}{n}
\Run{151.739}{189.459}{MathSymbols10}{11.955}{\Glyph{Leq}}
\Run{164.364}{189.459}{RomanRegular12}{11.955}{\Fit{34.742}{log 2 +}}
\Run{219.339}{189.459}{RomanRegular12}{11.955}{\Fit{21.794}{max}}
\Run{241.337}{189.459}{MathSymbols10}{11.955}{\Glyph{LeftBrace}}
\Run{247.314}{189.459}{MathItalic12}{11.955}{h}
\Run{254.057}{189.459}{RomanRegular12}{11.955}{\Fit{10.413}{(1}}
\Run{264.47}{189.459}{MathItalic12}{11.955}{\char61\relax}
\Run{270.328}{189.459}{RomanRegular12}{11.955}{(}
\Run{274.883}{189.459}{MathItalic12}{11.955}{j}
\Run{283.048}{189.459}{RomanRegular12}{11.955}{\Fit{26.732}{+ 3))}}
\Run{309.78}{189.459}{MathItalic12}{11.955}{\char59\relax}
\Run{315.028}{189.459}{MathItalic12}{11.955}{h}
\Run{321.771}{189.459}{RomanRegular12}{11.955}{\Fit{10.413}{(2}}
\Run{332.184}{189.459}{MathItalic12}{11.955}{\char61\relax}
\Run{338.042}{189.459}{RomanRegular12}{11.955}{(}
\Run{342.597}{189.459}{MathItalic12}{11.955}{j}
\Run{350.763}{189.459}{RomanRegular12}{11.955}{\Fit{26.744}{+ 3))}}
\Run{377.506}{189.459}{MathSymbols10}{11.955}{\Glyph{RightBrace}}
\Run{386.796}{189.459}{RomanRegular12}{11.955}{=}
\Run{399.229}{189.459}{MathItalic12}{11.955}{O}
\Run{408.494}{189.459}{RomanRegular12}{11.955}{\Fit{28.788}{((log(}}
\Run{437.282}{189.459}{MathItalic12}{11.955}{n}
\Run{446.942}{189.459}{RomanRegular12}{11.955}{\Fit{26.732}{+ 2))}}
\Run{473.562}{184.523}{RomanRegular8}{7.97}{2}
\Run{478.295}{189.459}{RomanRegular12}{11.955}{)}
\Run{482.85}{189.459}{MathItalic12}{11.955}{\char58\relax}
\Run{201.738}{201.369}{MathItalic8}{7.97}{j}
\Run{205.627}{201.369}{MathItalic8}{7.97}{\char60\relax}
\Run{212.211}{201.369}{MathItalic8}{7.97}{n}
\Run{310.594}{213.459}{LargeSymbols}{9.963}{\Glyph{SumText}}
\Run{74.88}{221.43}{RomanRegular12}{12.074}{\Fit{49.497}{For every}}
\Run{128.89}{221.43}{MathItalic12}{11.955}{\char34\relax}
\Run{138.741}{221.43}{MathItalic12}{11.955}{\char62\relax}
\Run{152.227}{221.43}{RomanRegular12}{12.074}{\Fit{153.868}{0, Markov’s inequality makes}}
\Run{321.11}{223.92}{MathItalic8}{7.97}{k}
\Run{328.223}{221.43}{Blackboard}{11.955}{\char80\relax}
\Run{335.529}{221.43}{RomanRegular12}{12.074}{(}
\Run{340.172}{221.43}{MathItalic12}{11.955}{R}
\Run{349.082}{223.732}{RomanRegular8}{7.97}{2}
\Run{353.316}{221.463}{MathItalic6}{5.978}{k}
\Run{362.765}{221.43}{MathItalic12}{11.955}{\char62\relax}
\Run{376.25}{221.43}{MathItalic12}{11.955}{\char34\relax}
\Run{381.724}{221.43}{RomanRegular12}{12.074}{2}
\Run{387.695}{217.091}{MathItalic8}{7.97}{k}
\Run{392.814}{221.43}{RomanRegular12}{12.074}{\Fit{144.32}{) finite. Borel–Cantelli and}}
\Run{74.88}{235.377}{RomanRegular12}{11.997}{\Fit{80.865}{monotonicity of}}
\Run{159.609}{235.377}{MathItalic12}{11.955}{R}
\Run{168.519}{237.171}{MathItalic8}{7.97}{n}
\Run{178.044}{235.377}{RomanRegular12}{11.997}{\Fit{29.146}{imply}}
\Run{211.076}{235.377}{MathItalic12}{11.955}{R}
\Run{219.986}{237.171}{MathItalic8}{7.97}{n}
\Run{225.622}{235.377}{MathItalic12}{11.955}{\char61\relax}
\Run{231.48}{235.377}{MathItalic12}{11.955}{n}
\Run{241.797}{235.377}{MathSymbols10}{11.955}{\Glyph{Arrow}}
\Run{257.059}{235.377}{RomanRegular12}{11.997}{\Fit{210.765}{0 almost surely. Independence of the fair}}
\Run{471.709}{235.377}{MathItalic12}{11.955}{U}
\Run{484.796}{235.377}{RomanRegular12}{11.997}{\Fit{52.754}{digits now}}
\Run{74.88}{249.325}{RomanRegular12}{11.955}{\Fit{24.783}{gives}}
\Run{237.694}{254.807}{LargeSymbols}{9.963}{\Glyph{LeftParenBig}}
\Run{323.894}{254.807}{LargeSymbols}{9.963}{\Glyph{RightParenBig}}
\Run{202.252}{266.364}{MathSymbols10}{11.955}{\Glyph{Minus}}
\Run{213.55}{266.364}{RomanRegular12}{11.955}{\Fit{14.968}{log}}
\Run{230.658}{266.364}{MathItalic12}{11.955}{\char22\relax}
\Run{243.644}{266.364}{MathItalic12}{11.955}{B}
\Run{253.136}{266.364}{RomanRegular12}{11.955}{(}
\Run{257.691}{266.364}{MathItalic12}{11.955}{X}
\Run{267.71}{266.364}{MathItalic12}{11.955}{\char59\relax}
\Run{272.946}{266.364}{RomanRegular12}{11.955}{\Fit{10.413}{(2}}
\Run{286.013}{266.364}{MathSymbols10}{11.955}{\Glyph{Dot}}
\Run{292.003}{266.364}{RomanRegular12}{11.955}{8}
\Run{297.834}{261.428}{MathItalic8}{7.97}{n}
\Run{303.47}{266.364}{RomanRegular12}{11.955}{)}
\Run{308.023}{261.428}{MathSymbols8}{7.97}{\Glyph{Minus}}
\Run{314.606}{261.428}{RomanRegular8}{7.97}{1}
\Run{319.342}{266.364}{RomanRegular12}{11.955}{)}
\Run{333.165}{266.364}{RomanRegular12}{11.955}{=}
\Run{345.598}{266.364}{MathItalic12}{11.955}{n}
\Run{354.577}{266.364}{RomanRegular12}{11.955}{\Fit{34.742}{log 2 +}}
\Run{391.985}{266.364}{MathItalic12}{11.955}{R}
\Run{400.86}{268.157}{MathItalic8}{7.97}{n}
\Run{406.496}{266.364}{MathItalic12}{11.955}{\char58\relax}
\Run{74.88}{285.777}{RomanRegular12}{11.979}{\Fit{462.476}{Interpolation between these successive radii proves the dimension formula. Every cylinder}}
\Run{74.88}{299.725}{RomanRegular12}{12.074}{\Fit{101.042}{has mass at most 2}}
\Run{175.908}{295.387}{MathSymbols8}{7.97}{\Glyph{Minus}}
\Run{182.491}{295.387}{MathItalic8}{7.97}{n}
\Run{188.131}{299.725}{RomanRegular12}{12.074}{\Fit{281.664}{, proving nonatomicity. The support has a cover by 4}}
\Run{469.74}{295.387}{MathItalic8}{7.97}{n}
\Run{479.506}{299.725}{RomanRegular12}{12.074}{\Fit{57.63}{intervals of}}
\Run{74.88}{313.673}{RomanRegular12}{11.955}{\Fit{41.628}{length 3}}
\Run{116.508}{313.673}{MathItalic12}{11.955}{\char61\relax}
\Run{122.366}{313.673}{RomanRegular12}{11.955}{\Fit{10.413}{(7}}
\Run{135.433}{313.673}{MathSymbols10}{11.955}{\Glyph{Dot}}
\Run{141.423}{313.673}{RomanRegular12}{11.955}{8}
\Run{147.247}{309.334}{MathItalic8}{7.97}{n}
\Run{152.883}{313.673}{RomanRegular12}{11.955}{\Fit{178.945}{), so it has Lebesgue measure zero.}}
\Run{527.834}{313.673}{AMSOperators}{11.955}{\Glyph{QEDSquare}}
\Run{86.835}{335.757}{RomanRegular12}{12.003}{\Fit{450.629}{This example verifies the additional scope of the tail criterion for a specified dependent}}
\Run{74.88}{349.705}{RomanRegular12}{11.955}{\Fit{453.987}{coding. We make no claim that its law fails every possible coupling or minorization test.}}
\Run{159.75}{378.453}{RomanRegular12}{11.955}{\Fit{9.11}{4.}}
\Run{174.718}{378.453}{SmallCaps}{11.955}{\Fit{277.528}{Oscillatory examples and spectral measures}}
\Run{74.88}{399.374}{RomanRegular12}{11.835}{\Fit{17.855}{4.1.}}
\Run{98.582}{399.374}{RomanBold12}{11.835}{\Fit{285.873}{An oscillatory measure without translation purity.}}
\Run{390.313}{399.374}{RomanRegular12}{11.835}{\Fit{146.99}{We now construct an example}}
\Run{74.88}{413.322}{RomanRegular12}{11.943}{\Fit{462.29}{that simultaneously tests the strengths of the conclusions and separates our criterion from}}
\Run{74.88}{427.27}{RomanRegular12}{11.901}{\Fit{462.293}{Host–Parreau translation purity. Its upper pointwise dimension is positive and differs from}}
\Run{74.88}{441.217}{RomanRegular12}{11.955}{\Fit{153.349}{its lower pointwise dimension.}}
\Run{86.835}{455.165}{RomanRegular12}{11.955}{\Fit{80.124}{Choose integers}}
\Run{170.868}{455.165}{MathItalic12}{11.955}{b}
\Run{175.835}{456.958}{MathItalic8}{7.97}{n}
\Run{184.792}{455.165}{MathSymbols10}{11.955}{\Glyph{Geq}}
\Run{197.417}{455.165}{RomanRegular12}{11.955}{\Fit{45.525}{8 and let}}
\Run{246.851}{455.165}{MathItalic12}{11.955}{P}
\Run{254.382}{456.958}{MathItalic8}{7.97}{n}
\Run{263.339}{455.165}{RomanRegular12}{11.955}{=}
\Run{275.772}{455.165}{MathItalic12}{11.955}{b}
\Run{280.742}{456.958}{RomanRegular8}{7.97}{1}
\Run{287.467}{455.165}{MathSymbols10}{11.955}{\Glyph{Dot}}
\Run{292.787}{455.165}{MathSymbols10}{11.955}{\Glyph{Dot}}
\Run{298.095}{455.165}{MathSymbols10}{11.955}{\Glyph{Dot}}
\Run{303.415}{455.165}{MathItalic12}{11.955}{b}
\Run{308.384}{456.958}{MathItalic8}{7.97}{n}
\Run{314.021}{455.165}{RomanRegular12}{11.955}{\Fit{64.056}{. We require}}
\Run{232.39}{473.483}{MathItalic12}{11.955}{n}
\Run{241.38}{473.483}{RomanRegular12}{11.955}{\Fit{22.966}{log 2}}
\Run{354.904}{473.483}{MathItalic12}{11.955}{n}
\Run{363.894}{473.483}{RomanRegular12}{11.955}{\Fit{22.966}{log 2}}
\Run{196.717}{481.571}{RomanRegular12}{11.955}{\Fit{31.633}{lim inf}}
\Run{268.848}{481.571}{RomanRegular12}{11.955}{\Fit{18.291}{= 0}}
\Run{287.139}{481.571}{MathItalic12}{11.955}{\char59\relax}
\Run{315.796}{481.571}{RomanRegular12}{11.955}{\Fit{35.925}{lim sup}}
\Run{391.361}{481.571}{RomanRegular12}{11.955}{=}
\Run{404.982}{473.483}{RomanRegular12}{11.955}{1}
\Run{517.679}{481.571}{RomanRegular12}{11.955}{\Fit{20.826}{(36)}}
\Run{201.922}{487.549}{MathItalic8}{7.97}{n}
\Run{207.063}{487.549}{MathSymbols8}{7.97}{\Glyph{Arrow}}
\Run{215.535}{487.549}{MathSymbols8}{7.97}{\Glyph{Infinity}}
\Run{233.216}{489.772}{RomanRegular12}{11.955}{\Fit{14.968}{log}}
\Run{250.336}{489.772}{MathItalic12}{11.955}{P}
\Run{257.869}{491.565}{MathItalic8}{7.97}{n}
\Run{355.729}{489.772}{RomanRegular12}{11.955}{\Fit{14.968}{log}}
\Run{372.849}{489.772}{MathItalic12}{11.955}{P}
\Run{380.383}{491.565}{MathItalic8}{7.97}{n}
\Run{404.982}{489.772}{RomanRegular12}{11.955}{3}
\Run{412.031}{481.571}{MathItalic12}{11.955}{\char58\relax}
\Run{322.712}{489.873}{MathItalic8}{7.97}{n}
\Run{327.853}{489.873}{MathSymbols8}{7.97}{\Glyph{Arrow}}
\Run{336.325}{489.873}{MathSymbols8}{7.97}{\Glyph{Infinity}}
\Run{468.773}{509.335}{MathItalic6}{5.978}{k}
\Run{474.271}{510.741}{RomanRegular12}{12.074}{\Fit{26.523}{, and}}
\Run{504.737}{510.741}{MathItalic12}{11.955}{b}
\Run{509.714}{512.534}{MathItalic8}{7.97}{n}
\Run{518.753}{510.741}{RomanRegular12}{12.074}{\Fit{18.669}{= 8}}
\Run{74.88}{510.741}{RomanRegular12}{12.074}{\Fit{195.182}{For example, take exceptional indices}}
\Run{274.001}{510.741}{MathItalic12}{11.955}{N}
\Run{283.375}{512.534}{RomanRegular8}{7.97}{1}
\Run{291.51}{510.741}{MathSymbols10}{11.955}{\Glyph{Geq}}
\Run{304.211}{510.741}{RomanRegular12}{12.074}{\Fit{29.169}{3 and}}
\Run{337.319}{510.741}{MathItalic12}{11.955}{N}
\Run{346.692}{512.534}{MathItalic8}{7.97}{k}
\Run{351.315}{512.534}{RomanRegular8}{7.97}{\Fit{10.815}{+1}}
\Run{366.035}{510.741}{RomanRegular12}{12.074}{=}
\Run{378.725}{510.741}{MathItalic12}{11.955}{N}
\Run{389.347}{506.402}{RomanRegular8}{7.97}{5}
\Run{388.099}{513.696}{MathItalic8}{7.97}{k}
\Run{394.08}{510.741}{RomanRegular12}{12.074}{\Fit{25.193}{, put}}
\Run{423.219}{510.741}{MathItalic12}{11.955}{b}
\Run{428.196}{512.534}{MathItalic8}{7.97}{N}
\Run{434.918}{513.94}{MathItalic6}{5.978}{k}
\Run{443.392}{510.741}{RomanRegular12}{12.074}{\Fit{18.669}{= 8}}
\Run{462.051}{506.402}{MathItalic8}{7.97}{N}
\Run{469.622}{503.59}{RomanRegular6}{5.978}{2}
\Run{74.88}{524.688}{RomanRegular12}{11.955}{\Fit{201.17}{otherwise. The first limit is attained at}}
\Run{279.948}{524.688}{MathItalic12}{11.955}{n}
\Run{290.265}{524.688}{RomanRegular12}{11.955}{=}
\Run{302.698}{524.688}{MathItalic12}{11.955}{N}
\Run{312.039}{526.482}{MathItalic8}{7.97}{k}
\Run{317.159}{524.688}{RomanRegular12}{11.955}{\Fit{115.188}{, and the second along}}
\Run{436.257}{524.688}{MathItalic12}{11.955}{n}
\Run{446.562}{524.688}{RomanRegular12}{11.955}{=}
\Run{458.996}{524.688}{MathItalic12}{11.955}{N}
\Run{468.344}{526.482}{MathItalic8}{7.97}{k}
\Run{472.967}{526.482}{RomanRegular8}{7.97}{\Fit{10.815}{+1}}
\Run{486.941}{524.688}{MathSymbols10}{11.955}{\Glyph{Minus}}
\Run{498.896}{524.688}{RomanRegular12}{11.955}{\Fit{9.11}{1.}}
\Run{86.835}{538.636}{RomanRegular12}{11.955}{\Fit{17.072}{Let}}
\Run{107.804}{538.636}{MathItalic12}{11.955}{\char34\relax}
\Run{113.284}{540.429}{MathItalic8}{7.97}{n}
\Run{122.822}{538.636}{RomanRegular12}{11.955}{\Fit{269.805}{be independent Bernoulli variables with parameter 1}}
\Run{392.627}{538.636}{MathItalic12}{11.955}{\char61\relax}
\Run{398.485}{538.636}{RomanRegular12}{11.955}{\Fit{61.796}{2, and write}}
\Run{195.138}{549.266}{LargeSymbols}{9.963}{\Glyph{LeftBraceTop}}
\Run{302.043}{549.266}{LargeSymbols}{9.963}{\Glyph{RightBraceTop}}
\Run{387.223}{549.664}{LargeSymbols}{9.963}{\Glyph{LeftParenTop}}
\Run{429.464}{549.664}{LargeSymbols}{9.963}{\Glyph{RightParenTop}}
\Run{195.138}{558.232}{LargeSymbols}{9.963}{\Glyph{LeftBraceMiddle}}
\Run{302.043}{558.232}{LargeSymbols}{9.963}{\Glyph{RightBraceMiddle}}
\Run{204.778}{560.225}{LargeSymbols}{9.963}{\Glyph{SumDisplay}}
\Run{224.174}{562.1}{MathItalic12}{11.955}{\char34\relax}
\Run{229.652}{563.893}{MathItalic8}{7.97}{n}
\Run{416.121}{562.1}{MathItalic12}{11.955}{\char34\relax}
\Run{421.599}{563.893}{MathItalic8}{7.97}{n}
\Run{387.223}{567.597}{LargeSymbols}{9.963}{\Glyph{LeftParenBottom}}
\Run{396.725}{560.225}{LargeSymbols}{9.963}{\Glyph{SumDisplay}}
\Run{429.464}{567.597}{LargeSymbols}{9.963}{\Glyph{RightParenBottom}}
\Run{440.174}{570.188}{MathItalic12}{11.955}{\char58\relax}
\Run{168.574}{570.188}{MathItalic12}{11.955}{K}
\Run{182.717}{570.188}{RomanRegular12}{11.955}{=}
\Run{240.839}{570.188}{RomanRegular12}{11.955}{:}
\Run{247.414}{570.188}{MathItalic12}{11.955}{\char34\relax}
\Run{252.889}{571.981}{MathItalic8}{7.97}{n}
\Run{261.847}{570.188}{MathSymbols10}{11.955}{\Glyph{In}}
\Run{273.145}{570.188}{MathSymbols10}{11.955}{\Glyph{LeftBrace}}
\Run{279.122}{570.188}{RomanRegular12}{11.955}{0}
\Run{284.98}{570.188}{MathItalic12}{11.955}{\char59\relax}
\Run{290.217}{570.188}{RomanRegular12}{11.955}{1}
\Run{296.075}{570.188}{MathSymbols10}{11.955}{\Glyph{RightBrace}}
\Run{341.548}{570.188}{MathItalic12}{11.955}{\char23\relax}
\Run{351.411}{570.188}{RomanRegular12}{11.955}{\Fit{33.726}{= Law}}
\Run{517.68}{570.188}{RomanRegular12}{11.955}{\Fit{20.826}{(37)}}
\Run{195.138}{576.165}{LargeSymbols}{9.963}{\Glyph{LeftBraceBottom}}
\Run{302.043}{576.165}{LargeSymbols}{9.963}{\Glyph{RightBraceBottom}}
\Run{312.891}{570.188}{MathItalic12}{11.955}{\char59\relax}
\Run{223.141}{578.388}{MathItalic12}{11.955}{P}
\Run{230.686}{580.182}{MathItalic8}{7.97}{n}
\Run{415.087}{578.388}{MathItalic12}{11.955}{P}
\Run{422.633}{580.182}{MathItalic8}{7.97}{n}
\Run{203.994}{582.158}{MathItalic8}{7.97}{n}
\Run{209.135}{582.158}{MathSymbols8}{7.97}{\Glyph{Geq}}
\Run{215.718}{582.158}{RomanRegular8}{7.97}{1}
\Run{395.941}{582.158}{MathItalic8}{7.97}{n}
\Run{401.082}{582.158}{MathSymbols8}{7.97}{\Glyph{Geq}}
\Run{407.665}{582.158}{RomanRegular8}{7.97}{1}
\Run{74.458}{601.926}{RomanRegular12}{12.015}{\Fit{66.363}{The measure}}
\Run{144.722}{601.926}{MathItalic12}{11.955}{\char23\relax}
\Run{155.16}{601.926}{RomanRegular12}{12.015}{\Fit{209.147}{is nonatomic and singular: every length-}}
\Run{364.28}{601.926}{MathItalic12}{11.955}{n}
\Run{375.167}{601.926}{RomanRegular12}{12.015}{\Fit{100.909}{cylinder has mass 2}}
\Run{476.066}{597.588}{MathSymbols8}{7.97}{\Glyph{Minus}}
\Run{482.649}{597.588}{MathItalic8}{7.97}{n}
\Run{488.288}{601.926}{RomanRegular12}{12.015}{\Fit{34.111}{, while}}
\Run{526.303}{601.926}{MathItalic12}{11.955}{K}
\Run{74.88}{615.874}{RomanRegular12}{12.074}{\Fit{173.025}{has Hausdorff dimension at most}}
\Run{252.101}{615.874}{RomanRegular12}{11.955}{\Fit{14.968}{log}}
\Run{269.209}{615.874}{RomanRegular12}{12.074}{2}
\Run{275.179}{615.874}{MathItalic12}{11.955}{\char61\relax}
\Run{283.034}{615.874}{RomanRegular12}{11.955}{\Fit{14.968}{log}}
\Run{300.133}{615.874}{RomanRegular12}{12.074}{\Fit{28.949}{8 = 1}}
\Run{329.066}{615.874}{MathItalic12}{11.955}{\char61\relax}
\Run{334.919}{615.874}{RomanRegular12}{12.074}{\Fit{202.218}{3. Its compact support is contained in}}
\Run{74.88}{629.822}{RomanRegular12}{11.955}{\Fit{9.182}{[0}}
\Run{84.062}{629.822}{MathItalic12}{11.955}{\char59\relax}
\Run{89.298}{629.822}{RomanRegular12}{11.955}{1}
\Run{95.156}{629.822}{MathItalic12}{11.955}{\char61\relax}
\Run{101.014}{629.822}{RomanRegular12}{11.955}{\Fit{12.362}{7].}}
\Run{74.88}{651.751}{RomanBold12}{11.955}{\Fit{68.874}{Lemma 4.1.}}
\Run{148.739}{651.751}{RomanItalic12}{11.955}{\Fit{48.586}{For every}}
\Run{201.509}{651.751}{MathItalic12}{11.955}{x}
\Run{211.468}{651.751}{MathSymbols10}{11.955}{\Glyph{In}}
\Run{222.766}{651.751}{MathItalic12}{11.955}{K}
\Run{233.585}{651.751}{RomanItalic12}{11.955}{,}
\Run{239.981}{677.333}{MathItalic12}{11.955}{d}
\Run{246.063}{679.823}{MathItalic8}{7.97}{\char23\relax}
\Run{251.245}{677.333}{RomanRegular12}{11.955}{(}
\Run{255.8}{677.333}{MathItalic12}{11.955}{x}
\Run{262.447}{677.333}{RomanRegular12}{11.955}{\Fit{26.17}{) = 0}}
\Run{288.617}{677.333}{MathItalic12}{11.955}{\char59\relax}
\Run{317.756}{677.333}{MathItalic12}{11.955}{d}
\Run{323.839}{679.126}{MathItalic8}{7.97}{\char23\relax}
\Run{329.021}{677.333}{RomanRegular12}{11.955}{(}
\Run{333.576}{677.333}{MathItalic12}{11.955}{x}
\Run{340.223}{677.333}{RomanRegular12}{11.955}{\Fit{16.988}{) =}}
\Run{361.719}{669.245}{RomanRegular12}{11.955}{1}
\Run{517.682}{677.333}{RomanRegular12}{11.955}{\Fit{20.826}{(38)}}
\Run{361.719}{685.533}{RomanRegular12}{11.955}{3}
\Run{368.768}{677.333}{MathItalic12}{11.955}{\char58\relax}
\Run{74.174}{701.41}{RomanItalic12}{11.955}{\Fit{50.845}{Moreover,}}
\Run{232.677}{717.12}{RomanRegular12}{11.955}{(}
\Run{237.232}{717.12}{MathItalic12}{11.955}{K}
\Run{250.705}{717.12}{MathSymbols10}{11.955}{\Glyph{Minus}}
\Run{262.661}{717.12}{MathItalic12}{11.955}{K}
\Run{273.48}{717.12}{RomanRegular12}{11.955}{)}
\Run{280.689}{717.12}{MathSymbols10}{11.955}{\Glyph{Cap}}
\Run{291.317}{717.12}{RomanRegular12}{11.955}{\Fit{10.413}{2(}}
\Run{301.73}{717.12}{MathItalic12}{11.955}{K}
\Run{315.204}{717.12}{MathSymbols10}{11.955}{\Glyph{Minus}}
\Run{327.171}{717.12}{MathItalic12}{11.955}{K}
\Run{337.99}{717.12}{RomanRegular12}{11.955}{\Fit{16.976}{) =}}
\Run{358.29}{717.12}{MathSymbols10}{11.955}{\Glyph{LeftBrace}}
\Run{364.268}{717.12}{RomanRegular12}{11.955}{0}
\Run{370.126}{717.12}{MathSymbols10}{11.955}{\Glyph{RightBrace}}
\Run{376.104}{717.12}{MathItalic12}{11.955}{\char58\relax}
\Run{517.713}{717.12}{RomanRegular12}{11.955}{\Fit{20.826}{(39)}}
\Rule{232.39}{478.781}{31.941}{0.398}
\Rule{354.904}{478.781}{31.941}{0.398}
\Rule{404.982}{478.781}{5.853}{0.398}
\Rule{223.141}{567.398}{13.182}{0.398}
\Rule{415.087}{567.398}{13.182}{0.398}
\Rule{239.981}{678.926}{6.083}{0.398}
\Rule{317.756}{667.835}{6.083}{0.398}
\Rule{361.719}{674.543}{5.853}{0.398}
\EndPage

% Original PDF page 14
\BeginPage
\Run{74.88}{60.932}{RomanRegular9}{8.966}{\Fit{9.217}{14}}
\Run{242.137}{60.932}{RomanRegular9}{8.966}{\Fit{127.726}{Y. DU, Z. WU, AND J. YANG}}
\Run{74.88}{84.842}{RomanItalic12}{11.955}{\Fit{30.797}{Proof.}}
\Run{110.662}{84.842}{RomanRegular12}{11.955}{\Fit{40.863}{Because}}
\Run{155.422}{84.842}{MathItalic12}{11.955}{b}
\Run{160.407}{86.635}{MathItalic8}{7.97}{n}
\Run{169.364}{84.842}{MathSymbols10}{11.955}{\Glyph{Geq}}
\Run{181.989}{84.842}{RomanRegular12}{11.955}{\Fit{104.393}{8, the tail after level}}
\Run{290.279}{84.842}{MathItalic12}{11.955}{n}
\Run{301.182}{84.842}{RomanRegular12}{11.955}{\Fit{50.857}{is at most}}
\Run{267.255}{100.561}{LargeSymbols}{9.963}{\Glyph{SumDisplay}}
\Run{328.463}{102.435}{RomanRegular12}{11.955}{1}
\Run{284.247}{110.523}{MathItalic12}{11.955}{P}
\Run{293.418}{105.587}{MathSymbols8}{7.97}{\Glyph{Minus}}
\Run{300.001}{105.587}{RomanRegular8}{7.97}{1}
\Run{308.058}{110.523}{MathSymbols10}{11.955}{\Glyph{Leq}}
\Run{342.103}{110.523}{MathItalic12}{11.955}{\char58\relax}
\Run{291.792}{113.479}{MathItalic8}{7.97}{j}
\Run{321.872}{118.724}{RomanRegular12}{11.955}{7}
\Run{327.73}{118.724}{MathItalic12}{11.955}{P}
\Run{335.271}{120.517}{MathItalic8}{7.97}{n}
\Run{266.646}{122.434}{MathItalic8}{7.97}{j}
\Run{270.535}{122.434}{MathItalic8}{7.97}{\char62\relax}
\Run{277.119}{122.434}{MathItalic8}{7.97}{n}
\Run{74.88}{141.687}{RomanRegular12}{12.074}{\Fit{72.873}{Distinct level-}}
\Run{147.762}{141.687}{MathItalic12}{11.955}{n}
\Run{158.739}{141.687}{RomanRegular12}{12.074}{\Fit{189.012}{cylinders are separated by at least 5}}
\Run{347.723}{141.687}{MathItalic12}{11.955}{\char61\relax}
\Run{353.576}{141.687}{RomanRegular12}{12.074}{\Fit{10.621}{(7}}
\Run{364.189}{141.687}{MathItalic12}{11.955}{P}
\Run{371.734}{143.48}{MathItalic8}{7.97}{n}
\Run{377.371}{141.687}{RomanRegular12}{12.074}{\Fit{159.746}{), while each such cylinder has}}
\Run{74.88}{155.634}{RomanRegular12}{11.955}{\Fit{97.638}{diameter at most 1}}
\Run{172.518}{155.634}{MathItalic12}{11.955}{\char61\relax}
\Run{178.376}{155.634}{RomanRegular12}{11.955}{\Fit{10.413}{(7}}
\Run{188.789}{155.634}{MathItalic12}{11.955}{P}
\Run{196.299}{157.427}{MathItalic8}{7.97}{n}
\Run{201.935}{155.634}{RomanRegular12}{11.955}{\Fit{70.548}{). Hence with}}
\Run{276.392}{155.634}{MathItalic12}{11.955}{r}
\Run{281.669}{157.427}{MathItalic8}{7.97}{n}
\Run{290.626}{155.634}{RomanRegular12}{11.955}{\Fit{18.291}{= 1}}
\Run{308.917}{155.634}{MathItalic12}{11.955}{\char61\relax}
\Run{314.776}{155.634}{RomanRegular12}{11.955}{\Fit{10.413}{(4}}
\Run{325.189}{155.634}{MathItalic12}{11.955}{P}
\Run{332.709}{157.427}{MathItalic8}{7.97}{n}
\Run{338.345}{155.634}{RomanRegular12}{11.955}{\Fit{56.584}{), for every}}
\Run{398.838}{155.634}{MathItalic12}{11.955}{x}
\Run{408.809}{155.634}{MathSymbols10}{11.955}{\Glyph{In}}
\Run{420.095}{155.634}{MathItalic12}{11.955}{K}
\Run{430.914}{155.634}{RomanRegular12}{11.955}{,}
\Run{258.937}{176.326}{MathItalic12}{11.955}{\char23\relax}
\Run{265.477}{176.326}{RomanRegular12}{11.955}{(}
\Run{270.031}{176.326}{MathItalic12}{11.955}{B}
\Run{279.536}{176.326}{RomanRegular12}{11.955}{(}
\Run{284.079}{176.326}{MathItalic12}{11.955}{x}
\Run{290.726}{176.326}{MathItalic12}{11.955}{\char59\relax}
\Run{295.974}{176.326}{MathItalic12}{11.955}{r}
\Run{301.248}{178.119}{MathItalic8}{7.97}{n}
\Run{306.884}{176.326}{RomanRegular12}{11.955}{\Fit{30.713}{)) = 2}}
\Run{337.588}{171.39}{MathSymbols8}{7.97}{\Glyph{Minus}}
\Run{344.171}{171.39}{MathItalic8}{7.97}{n}
\Run{349.811}{176.326}{MathItalic12}{11.955}{\char58\relax}
\Run{517.674}{176.326}{RomanRegular12}{11.955}{\Fit{20.826}{(40)}}
\Run{74.458}{197.017}{RomanRegular12}{12.074}{\Fit{431.179}{The ratios of the logarithms at these radii have lower limit zero and upper limit 1}}
\Run{505.578}{197.017}{MathItalic12}{11.955}{\char61\relax}
\Run{511.431}{197.017}{RomanRegular12}{12.074}{\Fit{26.132}{3, by}}
\Run{73.51}{210.965}{RomanRegular12}{11.955}{(}
\Run{78.065}{210.965}{RomanRegular12}{11.955}{\Fit{11.716}{36}}
\Run{89.781}{210.965}{RomanRegular12}{11.955}{\Fit{364.538}{). There are no larger limiting oscillations between successive radii: for}}
\Run{458.216}{210.965}{MathItalic12}{11.955}{r}
\Run{463.459}{212.758}{MathItalic8}{7.97}{n}
\Run{468.6}{212.758}{RomanRegular8}{7.97}{\Fit{10.815}{+1}}
\Run{483.236}{210.965}{MathSymbols10}{11.955}{\Glyph{Leq}}
\Run{495.861}{210.965}{MathItalic12}{11.955}{r}
\Run{504.779}{210.965}{MathSymbols10}{11.955}{\Glyph{Leq}}
\Run{517.392}{210.965}{MathItalic12}{11.955}{r}
\Run{522.672}{212.758}{MathItalic8}{7.97}{n}
\Run{528.308}{210.965}{RomanRegular12}{11.955}{,}
\Run{235.785}{232.608}{RomanRegular12}{11.955}{2}
\Run{241.638}{227.672}{MathSymbols8}{7.97}{\Glyph{Minus}}
\Run{248.221}{227.672}{RomanRegular8}{7.97}{(}
\Run{251.513}{227.672}{MathItalic8}{7.97}{n}
\Run{256.654}{227.672}{RomanRegular8}{7.97}{\Fit{14.107}{+1)}}
\Run{274.588}{232.608}{MathSymbols10}{11.955}{\Glyph{Leq}}
\Run{287.213}{232.608}{MathItalic12}{11.955}{\char23\relax}
\Run{293.752}{232.608}{RomanRegular12}{11.955}{(}
\Run{298.307}{232.608}{MathItalic12}{11.955}{B}
\Run{307.8}{232.608}{RomanRegular12}{11.955}{(}
\Run{312.354}{232.608}{MathItalic12}{11.955}{x}
\Run{319.002}{232.608}{MathItalic12}{11.955}{\char59\relax}
\Run{324.25}{232.608}{MathItalic12}{11.955}{r}
\Run{329.845}{232.608}{RomanRegular12}{11.955}{\Fit{9.11}{))}}
\Run{342.278}{232.608}{MathSymbols10}{11.955}{\Glyph{Leq}}
\Run{354.903}{232.608}{RomanRegular12}{11.955}{2}
\Run{360.741}{227.672}{MathSymbols8}{7.97}{\Glyph{Minus}}
\Run{367.324}{227.672}{MathItalic8}{7.97}{n}
\Run{372.964}{232.608}{MathItalic12}{11.955}{\char59\relax}
\Run{74.88}{253.3}{RomanRegular12}{11.955}{\Fit{37.731}{and log}}
\Run{114.762}{253.3}{MathItalic12}{11.955}{P}
\Run{122.295}{255.093}{MathItalic8}{7.97}{n}
\Run{131.252}{253.3}{MathSymbols10}{11.955}{\Glyph{Geq}}
\Run{143.877}{253.3}{MathItalic12}{11.955}{n}
\Run{152.855}{253.3}{RomanRegular12}{11.955}{\Fit{80.53}{log 8. Therefore}}
\Run{291.592}{280.418}{MathSymbols10}{11.955}{\Glyph{Leq}}
\Run{305.407}{272.331}{RomanRegular12}{11.955}{(}
\Run{309.962}{272.331}{MathItalic12}{11.955}{n}
\Run{319.61}{272.331}{RomanRegular12}{11.955}{\Fit{47.151}{+ 1) log 2}}
\Run{371.24}{280.418}{MathSymbols10}{11.955}{\Glyph{Leq}}
\Run{385.055}{272.331}{MathItalic12}{11.955}{n}
\Run{394.703}{272.331}{RomanRegular12}{11.955}{\Fit{17.622}{+ 1}}
\Run{195.239}{280.418}{RomanRegular12}{11.955}{0}
\Run{204.421}{280.418}{MathSymbols10}{11.955}{\Glyph{Leq}}
\Run{218.228}{272.331}{RomanRegular12}{11.955}{\Fit{14.968}{log}}
\Run{235.348}{272.331}{MathItalic12}{11.955}{\char23\relax}
\Run{241.887}{272.331}{RomanRegular12}{11.955}{(}
\Run{246.442}{272.331}{MathItalic12}{11.955}{B}
\Run{255.935}{272.331}{RomanRegular12}{11.955}{(}
\Run{260.49}{272.331}{MathItalic12}{11.955}{x}
\Run{267.137}{272.331}{MathItalic12}{11.955}{\char59\relax}
\Run{272.385}{272.331}{MathItalic12}{11.955}{r}
\Run{277.98}{272.331}{RomanRegular12}{11.955}{\Fit{9.11}{))}}
\Run{241.297}{288.619}{RomanRegular12}{11.955}{\Fit{14.968}{log}}
\Run{258.417}{288.619}{MathItalic12}{11.955}{r}
\Run{314.438}{288.619}{RomanRegular12}{11.955}{\Fit{25.536}{log(4}}
\Run{339.974}{288.619}{MathItalic12}{11.955}{P}
\Run{347.504}{290.412}{MathItalic8}{7.97}{n}
\Run{353.141}{288.619}{RomanRegular12}{11.955}{)}
\Run{392.264}{288.619}{RomanRegular12}{11.955}{3}
\Run{398.122}{288.619}{MathItalic12}{11.955}{n}
\Run{413.509}{280.418}{MathItalic12}{11.955}{\char58\relax}
\Run{74.458}{308.314}{RomanRegular12}{11.955}{\Fit{67.439}{This proves (}}
\Run{141.897}{308.314}{RomanRegular12}{11.955}{\Fit{11.716}{38}}
\Run{153.613}{308.314}{RomanRegular12}{11.955}{\Fit{53.344}{) for every}}
\Run{210.855}{308.314}{MathItalic12}{11.955}{x}
\Run{220.826}{308.314}{MathSymbols10}{11.955}{\Glyph{In}}
\Run{232.123}{308.314}{MathItalic12}{11.955}{K}
\Run{242.931}{308.314}{RomanRegular12}{11.955}{.}
\Run{86.835}{322.262}{RomanRegular12}{11.955}{\Fit{25.536}{For (}}
\Run{112.371}{322.262}{RomanRegular12}{11.955}{\Fit{11.716}{39}}
\Run{124.087}{322.262}{RomanRegular12}{11.955}{\Fit{51.826}{), suppose}}
\Run{179.823}{322.262}{MathItalic12}{11.955}{z}
\Run{189.112}{322.262}{MathSymbols10}{11.955}{\Glyph{In}}
\Run{200.409}{322.262}{RomanRegular12}{11.955}{(}
\Run{204.964}{322.262}{MathItalic12}{11.955}{K}
\Run{218.438}{322.262}{MathSymbols10}{11.955}{\Glyph{Minus}}
\Run{230.393}{322.262}{MathItalic12}{11.955}{K}
\Run{241.213}{322.262}{RomanRegular12}{11.955}{)}
\Run{248.422}{322.262}{MathSymbols10}{11.955}{\Glyph{Cap}}
\Run{259.05}{322.262}{RomanRegular12}{11.955}{\Fit{10.413}{2(}}
\Run{269.463}{322.262}{MathItalic12}{11.955}{K}
\Run{282.936}{322.262}{MathSymbols10}{11.955}{\Glyph{Minus}}
\Run{294.891}{322.262}{MathItalic12}{11.955}{K}
\Run{305.711}{322.262}{RomanRegular12}{11.955}{\Fit{39.667}{). Then}}
\Run{216.082}{336.264}{LargeSymbols}{9.963}{\Glyph{SumDisplay}}
\Run{235.698}{338.138}{MathItalic12}{11.955}{c}
\Run{240.736}{339.932}{MathItalic8}{7.97}{n}
\Run{193.698}{346.226}{RomanRegular12}{11.955}{\Fit{18.291}{0 =}}
\Run{248.821}{346.226}{MathItalic12}{11.955}{\char59\relax}
\Run{277.478}{346.226}{MathItalic12}{11.955}{c}
\Run{282.515}{348.02}{MathItalic8}{7.97}{n}
\Run{291.473}{346.226}{MathSymbols10}{11.955}{\Glyph{In}}
\Run{302.771}{346.226}{MathSymbols10}{11.955}{\Glyph{LeftBrace}}
\Run{308.748}{346.226}{MathSymbols10}{11.955}{\Glyph{Minus}}
\Run{318.049}{346.226}{RomanRegular12}{11.955}{3}
\Run{323.908}{346.226}{MathItalic12}{11.955}{\char59\relax}
\Run{329.144}{346.226}{MathSymbols10}{11.955}{\Glyph{Minus}}
\Run{338.445}{346.226}{RomanRegular12}{11.955}{2}
\Run{344.303}{346.226}{MathItalic12}{11.955}{\char59\relax}
\Run{349.551}{346.226}{MathSymbols10}{11.955}{\Glyph{Minus}}
\Run{358.853}{346.226}{RomanRegular12}{11.955}{1}
\Run{364.711}{346.226}{MathItalic12}{11.955}{\char59\relax}
\Run{369.959}{346.226}{RomanRegular12}{11.955}{0}
\Run{375.817}{346.226}{MathItalic12}{11.955}{\char59\relax}
\Run{381.053}{346.226}{RomanRegular12}{11.955}{1}
\Run{386.911}{346.226}{MathItalic12}{11.955}{\char59\relax}
\Run{392.16}{346.226}{RomanRegular12}{11.955}{2}
\Run{398.018}{346.226}{MathItalic12}{11.955}{\char59\relax}
\Run{403.254}{346.226}{RomanRegular12}{11.955}{3}
\Run{409.112}{346.226}{MathSymbols10}{11.955}{\Glyph{RightBrace}}
\Run{415.09}{346.226}{MathItalic12}{11.955}{\char59\relax}
\Run{234.444}{354.427}{MathItalic12}{11.955}{P}
\Run{241.99}{356.22}{MathItalic8}{7.97}{n}
\Run{215.297}{358.197}{MathItalic8}{7.97}{n}
\Run{220.438}{358.197}{MathSymbols8}{7.97}{\Glyph{Geq}}
\Run{227.021}{358.197}{RomanRegular8}{7.97}{1}
\Run{74.458}{377.244}{RomanRegular12}{11.955}{\Fit{29.912}{where}}
\Run{108.267}{377.244}{MathItalic12}{11.955}{c}
\Run{113.313}{379.037}{MathItalic8}{7.97}{n}
\Run{122.27}{377.244}{RomanRegular12}{11.955}{=}
\Run{134.703}{377.244}{MathItalic12}{11.955}{\char14\relax}
\Run{139.881}{379.037}{MathItalic8}{7.97}{n}
\Run{148.174}{377.244}{MathSymbols10}{11.955}{\Glyph{Minus}}
\Run{160.129}{377.244}{RomanRegular12}{11.955}{2}
\Run{165.987}{377.244}{MathItalic12}{11.955}{\char14\relax}
\Run{171.615}{372.905}{MathSymbols8}{7.97}{\Glyph{Prime}}
\Run{171.166}{380.199}{MathItalic8}{7.97}{n}
\Run{180.705}{377.244}{RomanRegular12}{11.955}{\Fit{18.865}{and}}
\Run{203.468}{377.244}{MathItalic12}{11.955}{\char14\relax}
\Run{208.652}{379.037}{MathItalic8}{7.97}{n}
\Run{214.288}{377.244}{MathItalic12}{11.955}{\char59\relax}
\Run{219.536}{377.244}{MathItalic12}{11.955}{\char14\relax}
\Run{225.165}{372.905}{MathSymbols8}{7.97}{\Glyph{Prime}}
\Run{224.717}{380.199}{MathItalic8}{7.97}{n}
\Run{233.674}{377.244}{MathSymbols10}{11.955}{\Glyph{In}}
\Run{244.972}{377.244}{MathSymbols10}{11.955}{\Glyph{LeftBrace}}
\Run{250.949}{377.244}{MathSymbols10}{11.955}{\Glyph{Minus}}
\Run{260.25}{377.244}{RomanRegular12}{11.955}{1}
\Run{266.108}{377.244}{MathItalic12}{11.955}{\char59\relax}
\Run{271.345}{377.244}{RomanRegular12}{11.955}{0}
\Run{277.203}{377.244}{MathItalic12}{11.955}{\char59\relax}
\Run{282.451}{377.244}{RomanRegular12}{11.955}{1}
\Run{288.309}{377.244}{MathSymbols10}{11.955}{\Glyph{RightBrace}}
\Run{294.287}{377.244}{RomanRegular12}{11.955}{\Fit{16.247}{. If}}
\Run{314.443}{377.244}{MathItalic12}{11.955}{c}
\Run{319.46}{379.037}{MathItalic8}{7.97}{m}
\Run{330.77}{377.244}{MathSymbols10}{11.955}{\Glyph{NegationSlash}}
\Run{330.77}{377.244}{RomanRegular12}{11.955}{\Fit{202.473}{= 0 is the first nonzero coefficient, then}}
\Run{248.401}{405.027}{MathSymbols10}{11.955}{\Glyph{Geq}}
\Run{267.057}{396.939}{RomanRegular12}{11.955}{1}
\Run{310.014}{395.064}{LargeSymbols}{9.963}{\Glyph{SumDisplay}}
\Run{330.005}{396.939}{MathSymbols10}{11.955}{\Glyph{VerticalBar}}
\Run{333.329}{396.939}{MathItalic12}{11.955}{c}
\Run{338.364}{398.732}{MathItalic8}{7.97}{n}
\Run{344}{396.939}{MathSymbols10}{11.955}{\Glyph{VerticalBar}}
\Run{373.419}{396.939}{RomanRegular12}{11.955}{3}
\Run{226.284}{396.939}{MathItalic12}{11.955}{c}
\Run{231.322}{398.732}{MathItalic8}{7.97}{m}
\Run{278.946}{405.027}{MathItalic12}{11.955}{\char59\relax}
\Run{351.837}{405.027}{MathSymbols10}{11.955}{\Glyph{Leq}}
\Run{388.235}{405.027}{MathItalic12}{11.955}{\char59\relax}
\Run{225.03}{413.227}{MathItalic12}{11.955}{P}
\Run{232.575}{415.021}{MathItalic8}{7.97}{m}
\Run{262.216}{413.227}{MathItalic12}{11.955}{P}
\Run{269.761}{415.021}{MathItalic8}{7.97}{m}
\Run{332.072}{413.227}{MathItalic12}{11.955}{P}
\Run{339.617}{415.021}{MathItalic8}{7.97}{n}
\Run{365.652}{413.227}{RomanRegular12}{11.955}{7}
\Run{371.51}{413.227}{MathItalic12}{11.955}{P}
\Run{379.05}{415.021}{MathItalic8}{7.97}{m}
\Run{307.602}{416.157}{MathItalic8}{7.97}{n}
\Run{312.743}{416.157}{MathItalic8}{7.97}{\char62\relax}
\Run{319.326}{416.157}{MathItalic8}{7.97}{m}
\Run{74.88}{434.163}{RomanRegular12}{12.074}{\Fit{133.991}{a contradiction. Thus all}}
\Run{213.571}{434.163}{MathItalic12}{11.955}{c}
\Run{218.609}{435.956}{MathItalic8}{7.97}{n}
\Run{228.971}{434.163}{RomanRegular12}{12.074}{\Fit{47.485}{= 0, and}}
\Run{281.171}{434.163}{MathItalic12}{11.955}{\char14\relax}
\Run{286.355}{435.956}{MathItalic8}{7.97}{n}
\Run{296.718}{434.163}{RomanRegular12}{12.074}{\Fit{19.999}{= 2}}
\Run{316.701}{434.163}{MathItalic12}{11.955}{\char14\relax}
\Run{322.334}{429.824}{MathSymbols8}{7.97}{\Glyph{Prime}}
\Run{321.886}{437.118}{MathItalic8}{7.97}{n}
\Run{332.25}{434.163}{RomanRegular12}{12.074}{\Fit{29.583}{forces}}
\Run{366.562}{434.163}{MathItalic12}{11.955}{\char14\relax}
\Run{371.747}{435.956}{MathItalic8}{7.97}{n}
\Run{382.109}{434.163}{RomanRegular12}{12.074}{=}
\Run{396.122}{434.163}{MathItalic12}{11.955}{\char14\relax}
\Run{401.755}{429.824}{MathSymbols8}{7.97}{\Glyph{Prime}}
\Run{401.307}{437.118}{MathItalic8}{7.97}{n}
\Run{411.67}{434.163}{RomanRegular12}{12.074}{\Fit{71.251}{= 0 for every}}
\Run{487.633}{434.163}{MathItalic12}{11.955}{n}
\Run{494.62}{434.163}{RomanRegular12}{12.074}{\Fit{42.497}{. Hence}}
\Run{74.88}{448.11}{MathItalic12}{11.955}{z}
\Run{84.169}{448.11}{RomanRegular12}{11.955}{\Fit{21.543}{= 0.}}
\Run{527.822}{448.11}{AMSOperators}{11.955}{\Glyph{QEDSquare}}
\Run{86.835}{470.316}{RomanRegular12}{12.074}{\Fit{450.348}{The following example shows that our coupling criterion applies to a singular measure}}
\Run{74.458}{484.264}{RomanRegular12}{11.907}{\Fit{462.713}{with distinct lower and upper pointwise dimensions, even though Host–Parreau translation}}
\Run{74.88}{498.211}{RomanRegular12}{11.955}{\Fit{58.927}{purity fails.}}
\Run{74.88}{520.197}{RomanBold12}{11.865}{\Fit{75.377}{Example 4.2.}}
\Run{155.239}{520.197}{RomanRegular12}{11.865}{\Fit{371.022}{There is a compactly supported, nonatomic, singular probability measure}}
\Run{530.078}{520.197}{MathItalic12}{11.955}{\char22\relax}
\Run{74.88}{534.145}{RomanRegular12}{11.955}{\Fit{12.362}{on}}
\Run{91.139}{534.145}{Blackboard}{11.955}{\char82\relax}
\Run{103.68}{534.145}{RomanRegular12}{11.955}{\Fit{51.12}{such that:}}
\Run{87.561}{552.077}{RomanRegular12}{11.955}{\Fit{12.362}{(i)}}
\Run{104.908}{552.077}{MathItalic12}{11.955}{d}
\Run{110.982}{554.568}{MathItalic8}{7.97}{\char22\relax}
\Run{116.574}{552.077}{RomanRegular12}{11.955}{(}
\Run{121.129}{552.077}{MathItalic12}{11.955}{x}
\Run{127.776}{552.077}{RomanRegular12}{11.955}{\Fit{48.933}{) = 0 and}}
\Run{180.595}{552.077}{MathItalic12}{11.955}{d}
\Run{186.677}{553.871}{MathItalic8}{7.97}{\char22\relax}
\Run{192.27}{552.077}{RomanRegular12}{11.955}{(}
\Run{196.825}{552.077}{MathItalic12}{11.955}{x}
\Run{203.472}{552.077}{RomanRegular12}{11.955}{\Fit{26.158}{) = 1}}
\Run{229.63}{552.077}{MathItalic12}{11.955}{\char61\relax}
\Run{235.488}{552.077}{RomanRegular12}{11.955}{\Fit{123.007}{3 at every point of supp}}
\Run{360.492}{552.077}{MathItalic12}{11.955}{\char22\relax}
\Run{367.533}{552.077}{RomanRegular12}{11.955}{;}
\Run{84.31}{568.073}{RomanRegular12}{11.955}{\Fit{15.613}{(ii)}}
\Run{104.909}{568.073}{MathItalic12}{11.955}{\char22\relax}
\Run{115.848}{568.073}{RomanRegular12}{11.955}{\Fit{261.998}{satisfies the uniform coupling criterion of Corollary}}
\Run{381.744}{568.073}{RomanRegular12}{11.955}{\Fit{14.968}{2.5}}
\Run{400.609}{568.073}{RomanRegular12}{11.955}{\Fit{22.763}{with}}
\Run{427.281}{568.073}{MathItalic12}{11.955}{\char20\relax}
\Run{437.335}{568.073}{RomanRegular12}{11.955}{\Fit{21.543}{= 1;}}
\Run{81.058}{584.013}{RomanRegular12}{11.955}{\Fit{18.865}{(iii)}}
\Run{104.909}{584.013}{MathItalic12}{11.955}{\char22\relax}
\Run{115.846}{584.013}{RomanRegular12}{11.931}{\Fit{423.295}{does not satisfy Host–Parreau translation purity, and its two positive-mass compo-}}
\Run{104.899}{597.961}{RomanRegular12}{11.955}{\Fit{266.876}{nents are mutually singular under every translation.}}
\Run{74.88}{619.946}{RomanItalic12}{11.955}{\Fit{30.797}{Proof.}}
\Run{110.064}{619.946}{RomanRegular12}{11.955}{\Fit{26.337}{With}}
\Run{140.299}{619.946}{MathItalic12}{11.955}{\char23\relax}
\Run{150.748}{619.946}{RomanRegular12}{11.955}{\Fit{32.638}{as in (}}
\Run{183.385}{619.946}{RomanRegular12}{11.955}{\Fit{11.716}{37}}
\Run{195.102}{619.946}{RomanRegular12}{11.955}{\Fit{24.711}{), let}}
\Run{223.722}{619.946}{MathItalic12}{11.955}{S}
\Run{230.895}{621.74}{RomanRegular8}{7.97}{2}
\Run{235.627}{619.946}{RomanRegular12}{11.955}{(}
\Run{240.182}{619.946}{MathItalic12}{11.955}{x}
\Run{246.829}{619.946}{RomanRegular12}{11.955}{\Fit{26.17}{) = 2}}
\Run{272.987}{619.946}{MathItalic12}{11.955}{x}
\Run{279.646}{619.946}{RomanRegular12}{11.955}{,}
\Run{286.795}{619.946}{MathItalic12}{11.955}{T}
\Run{293.65}{621.74}{RomanRegular8}{7.97}{4}
\Run{298.382}{619.946}{RomanRegular12}{11.955}{(}
\Run{302.937}{619.946}{MathItalic12}{11.955}{x}
\Run{309.584}{619.946}{RomanRegular12}{11.955}{\Fit{16.988}{) =}}
\Run{329.896}{619.946}{MathItalic12}{11.955}{x}
\Run{339.197}{619.946}{RomanRegular12}{11.955}{\Fit{77.458}{+ 4, and define}}
\Run{247.195}{640.638}{MathItalic12}{11.955}{\char22\relax}
\Run{257.56}{640.638}{RomanRegular12}{11.955}{=}
\Run{271.18}{635.931}{RomanRegular8}{7.97}{1}
\Run{517.683}{640.638}{RomanRegular12}{11.955}{\Fit{20.826}{(41)}}
\Run{271.18}{644.761}{RomanRegular8}{7.97}{2}
\Run{276.609}{640.638}{MathItalic12}{11.955}{\char23\relax}
\Run{285.803}{640.638}{RomanRegular12}{11.955}{+}
\Run{298.761}{635.931}{RomanRegular8}{7.97}{1}
\Run{298.761}{644.761}{RomanRegular8}{7.97}{2}
\Run{304.191}{640.638}{RomanRegular12}{11.955}{(}
\Run{308.746}{640.638}{MathItalic12}{11.955}{T}
\Run{315.604}{642.431}{RomanRegular8}{7.97}{4}
\Run{322.993}{640.638}{MathSymbols10}{11.955}{\Glyph{Circle}}
\Run{331.625}{640.638}{MathItalic12}{11.955}{S}
\Run{338.826}{642.431}{RomanRegular8}{7.97}{2}
\Run{343.559}{640.638}{RomanRegular12}{11.955}{)}
\Run{348.111}{642.431}{RomanRegular8}{7.97}{\#}
\Run{355.666}{640.638}{MathItalic12}{11.955}{\char23\relax}
\Run{361.56}{640.638}{MathItalic12}{11.955}{\char58\relax}
\Run{74.458}{661.33}{RomanRegular12}{11.895}{\Fit{135.79}{The two compact supports}}
\Run{214.143}{661.33}{MathItalic12}{11.955}{K}
\Run{228.866}{661.33}{RomanRegular12}{11.895}{\Fit{48.514}{and 4 + 2}}
\Run{277.364}{661.33}{MathItalic12}{11.955}{K}
\Run{292.087}{661.33}{RomanRegular12}{11.895}{\Fit{112.723}{are disjoint. For every}}
\Run{408.696}{661.33}{MathItalic12}{11.955}{x}
\Run{418.667}{661.33}{MathSymbols10}{11.955}{\Glyph{In}}
\Run{429.964}{661.33}{MathItalic12}{11.955}{K}
\Run{444.694}{661.33}{RomanRegular12}{11.895}{\Fit{92.863}{and all sufficiently}}
\Run{74.88}{675.277}{RomanRegular12}{11.835}{\Fit{26.197}{small}}
\Run{104.58}{675.277}{MathItalic12}{11.955}{r}
\Run{110.18}{675.277}{RomanRegular12}{11.835}{,}
\Run{116.952}{675.277}{MathItalic12}{11.955}{\char22\relax}
\Run{123.995}{675.277}{RomanRegular12}{11.835}{(}
\Run{128.456}{675.277}{MathItalic12}{11.955}{B}
\Run{137.952}{675.277}{RomanRegular12}{11.835}{(}
\Run{142.414}{675.277}{MathItalic12}{11.955}{x}
\Run{149.061}{675.277}{MathItalic12}{11.955}{\char59\relax}
\Run{154.309}{675.277}{MathItalic12}{11.955}{r}
\Run{159.91}{675.277}{RomanRegular12}{11.835}{\Fit{21.171}{)) =}}
\Run{184.397}{675.277}{MathItalic12}{11.955}{\char23\relax}
\Run{190.935}{675.277}{RomanRegular12}{11.835}{(}
\Run{195.396}{675.277}{MathItalic12}{11.955}{B}
\Run{204.892}{675.277}{RomanRegular12}{11.835}{(}
\Run{209.354}{675.277}{MathItalic12}{11.955}{x}
\Run{216.001}{675.277}{MathItalic12}{11.955}{\char59\relax}
\Run{221.249}{675.277}{MathItalic12}{11.955}{r}
\Run{226.85}{675.277}{RomanRegular12}{11.835}{\Fit{8.928}{))}}
\Run{235.773}{675.277}{MathItalic12}{11.955}{\char61\relax}
\Run{241.626}{675.277}{RomanRegular12}{11.835}{\Fit{30.708}{2. For}}
\Run{275.833}{675.277}{MathItalic12}{11.955}{x}
\Run{285.806}{675.277}{RomanRegular12}{11.835}{\Fit{36.355}{= 4 + 2}}
\Run{322.138}{675.277}{MathItalic12}{11.955}{y}
\Run{331.78}{675.277}{RomanRegular12}{11.835}{\Fit{22.307}{with}}
\Run{357.592}{675.277}{MathItalic12}{11.955}{y}
\Run{367.049}{675.277}{MathSymbols10}{11.955}{\Glyph{In}}
\Run{378.334}{675.277}{MathItalic12}{11.955}{K}
\Run{389.158}{675.277}{RomanRegular12}{11.835}{,}
\Run{395.93}{675.277}{MathItalic12}{11.955}{\char22\relax}
\Run{402.973}{675.277}{RomanRegular12}{11.835}{(}
\Run{407.434}{675.277}{MathItalic12}{11.955}{B}
\Run{416.93}{675.277}{RomanRegular12}{11.835}{(}
\Run{421.391}{675.277}{MathItalic12}{11.955}{x}
\Run{428.038}{675.277}{MathItalic12}{11.955}{\char59\relax}
\Run{433.286}{675.277}{MathItalic12}{11.955}{r}
\Run{438.888}{675.277}{RomanRegular12}{11.835}{\Fit{21.171}{)) =}}
\Run{463.375}{675.277}{MathItalic12}{11.955}{\char23\relax}
\Run{469.913}{675.277}{RomanRegular12}{11.835}{(}
\Run{474.374}{675.277}{MathItalic12}{11.955}{B}
\Run{483.87}{675.277}{RomanRegular12}{11.835}{(}
\Run{488.331}{675.277}{MathItalic12}{11.955}{y}
\Run{494.464}{675.277}{MathItalic12}{11.955}{\char59\relax}
\Run{499.712}{675.277}{MathItalic12}{11.955}{r}
\Run{505.307}{675.277}{MathItalic12}{11.955}{\char61\relax}
\Run{511.166}{675.277}{RomanRegular12}{11.835}{\Fit{14.668}{2))}}
\Run{525.824}{675.277}{MathItalic12}{11.955}{\char61\relax}
\Run{531.677}{675.277}{RomanRegular12}{11.835}{2}
\Run{74.88}{689.225}{RomanRegular12}{11.883}{\Fit{277.375}{at sufficiently small radii. These identities and Lemma}}
\Run{356.153}{689.225}{RomanRegular12}{11.883}{\Fit{14.788}{4.1}}
\Run{374.851}{689.225}{RomanRegular12}{11.883}{\Fit{164.49}{prove (i) at every support point.}}
\Run{86.835}{703.173}{RomanRegular12}{11.889}{\Fit{74.915}{For (ii), realise}}
\Run{165.642}{703.173}{MathItalic12}{11.955}{\char22\relax}
\Run{176.587}{703.173}{RomanRegular12}{11.889}{\Fit{12.214}{by}}
\Run{192.705}{703.173}{MathItalic12}{11.955}{X}
\Run{206.681}{703.173}{RomanRegular12}{11.889}{\Fit{18.126}{= 4}}
\Run{224.795}{703.173}{MathItalic12}{11.955}{S}
\Run{235.346}{703.173}{RomanRegular12}{11.889}{\Fit{33.627}{+ (1 +}}
\Run{271.613}{703.173}{MathItalic12}{11.955}{S}
\Run{279.509}{703.173}{RomanRegular12}{11.889}{)}
\Run{286.003}{695.203}{LargeSymbols}{9.963}{\Glyph{SumText}}
\Run{296.519}{705.664}{MathItalic8}{7.97}{n}
\Run{301.66}{705.664}{MathSymbols8}{7.97}{\Glyph{Geq}}
\Run{308.243}{705.664}{RomanRegular8}{7.97}{1}
\Run{314.969}{703.173}{MathItalic12}{11.955}{\char34\relax}
\Run{320.447}{704.966}{MathItalic8}{7.97}{n}
\Run{326.083}{703.173}{MathItalic12}{11.955}{\char61\relax}
\Run{331.941}{703.173}{MathItalic12}{11.955}{P}
\Run{339.482}{704.966}{MathItalic8}{7.97}{n}
\Run{345.118}{703.173}{RomanRegular12}{11.889}{\Fit{36.701}{, where}}
\Run{385.723}{703.173}{MathItalic12}{11.955}{S}
\Run{397.52}{703.173}{RomanRegular12}{11.889}{\Fit{139.602}{is an independent Bernoulli}}
\Run{74.575}{717.12}{RomanRegular12}{12.074}{\Fit{68.386}{variable. Use}}
\Run{146.888}{717.12}{MathSymbols10}{11.955}{\Glyph{CalligraphicF}}
\Run{155.48}{718.914}{MathItalic8}{7.97}{n}
\Run{164.486}{717.12}{RomanRegular12}{12.074}{=}
\Run{177.143}{717.12}{MathItalic12}{11.955}{\char27\relax}
\Run{184.226}{717.12}{RomanRegular12}{12.074}{(}
\Run{188.869}{717.12}{MathItalic12}{11.955}{S}
\Run{196.114}{717.12}{MathItalic12}{11.955}{\char59\relax}
\Run{201.35}{717.12}{MathItalic12}{11.955}{\char34\relax}
\Run{206.836}{718.914}{RomanRegular8}{7.97}{1}
\Run{211.568}{717.12}{MathItalic12}{11.955}{\char59\relax}
\Run{216.816}{717.12}{MathItalic12}{11.955}{\char58\relax}
\Run{222.053}{717.12}{MathItalic12}{11.955}{\char58\relax}
\Run{227.301}{717.12}{MathItalic12}{11.955}{\char58\relax}
\Run{232.549}{717.12}{MathItalic12}{11.955}{\char59\relax}
\Run{237.786}{717.12}{MathItalic12}{11.955}{\char34\relax}
\Run{243.267}{718.914}{MathItalic8}{7.97}{n}
\Run{248.904}{717.12}{RomanRegular12}{12.074}{\Fit{146.429}{). Conditional on an atom (}}
\Run{395.289}{717.12}{MathItalic12}{11.955}{S}
\Run{406.554}{717.12}{RomanRegular12}{12.074}{=}
\Run{419.211}{717.12}{MathItalic12}{11.955}{s}
\Run{424.722}{717.12}{MathItalic12}{11.955}{\char59\relax}
\Run{429.971}{717.12}{MathItalic12}{11.955}{\char34\relax}
\Run{435.447}{718.914}{RomanRegular8}{7.97}{1}
\Run{443.549}{717.12}{RomanRegular12}{12.074}{=}
\Run{456.206}{717.12}{MathItalic12}{11.955}{e}
\Run{461.632}{718.914}{RomanRegular8}{7.97}{1}
\Run{466.364}{717.12}{MathItalic12}{11.955}{\char59\relax}
\Run{471.612}{717.12}{MathItalic12}{11.955}{\char58\relax}
\Run{476.849}{717.12}{MathItalic12}{11.955}{\char58\relax}
\Run{482.097}{717.12}{MathItalic12}{11.955}{\char58\relax}
\Run{487.345}{717.12}{MathItalic12}{11.955}{\char59\relax}
\Run{492.582}{717.12}{MathItalic12}{11.955}{\char34\relax}
\Run{498.063}{718.914}{MathItalic8}{7.97}{n}
\Run{507.069}{717.12}{RomanRegular12}{12.074}{=}
\Run{519.726}{717.12}{MathItalic12}{11.955}{e}
\Run{525.151}{718.914}{MathItalic8}{7.97}{n}
\Run{530.787}{717.12}{RomanRegular12}{12.074}{\Fit{7.963}{),}}
\Rule{321.872}{107.733}{19.035}{0.398}
\Rule{218.228}{277.629}{68.848}{0.398}
\Rule{305.407}{277.629}{61.317}{0.398}
\Rule{385.055}{277.629}{27.259}{0.398}
\Rule{234.444}{343.436}{13.182}{0.398}
\Rule{225.03}{402.237}{15.534}{0.398}
\Rule{262.216}{402.237}{15.534}{0.398}
\Rule{330.005}{402.237}{17.316}{0.398}
\Rule{365.652}{402.237}{21.387}{0.398}
\Rule{104.899}{553.671}{6.083}{0.398}
\Rule{180.595}{542.58}{6.083}{0.398}
\Rule{271.18}{637.848}{4.234}{0.398}
\Rule{298.761}{637.848}{4.234}{0.398}
\EndPage

% Original PDF page 15
\BeginPage
\Run{225.652}{60.932}{RomanRegular9}{8.966}{\Fit{160.687}{POINTWISE-DIMENSION RIGIDITY}}
\Run{527.9}{60.932}{RomanRegular9}{8.966}{\Fit{9.217}{15}}
\Run{74.88}{84.842}{RomanRegular12}{12.045}{\Fit{51.365}{the law of}}
\Run{130.135}{84.842}{MathItalic12}{11.955}{X}
\Run{144.684}{84.842}{RomanRegular12}{12.045}{\Fit{168.682}{is the image of the same tail law}}
\Run{317.239}{84.842}{RomanRegular12}{11.955}{\Fit{21.304}{Law}}
\Run{338.638}{84.842}{RomanRegular12}{12.045}{(}
\Run{343.259}{76.872}{LargeSymbols}{9.963}{\Glyph{SumText}}
\Run{353.775}{87.333}{MathItalic8}{7.97}{j}
\Run{357.664}{87.333}{MathItalic8}{7.97}{\char62\relax}
\Run{364.248}{87.333}{MathItalic8}{7.97}{n}
\Run{371.874}{84.842}{MathItalic12}{11.955}{\char34\relax}
\Run{377.352}{86.635}{MathItalic8}{7.97}{j}
\Run{381.735}{84.842}{MathItalic12}{11.955}{\char61\relax}
\Run{387.593}{84.842}{MathItalic12}{11.955}{P}
\Run{395.133}{86.635}{MathItalic8}{7.97}{j}
\Run{399.515}{84.842}{RomanRegular12}{12.045}{\Fit{137.606}{) by the affine bi-Lipschitz}}
\Run{74.88}{98.79}{RomanRegular12}{11.955}{\Fit{22.117}{map}}
\Run{312.124}{108.361}{LargeSymbols}{9.963}{\Glyph{LeftParenTop}}
\Run{373.316}{108.361}{LargeSymbols}{9.963}{\Glyph{RightParenTop}}
\Run{340.698}{120.797}{MathItalic12}{11.955}{e}
\Run{346.123}{122.59}{MathItalic8}{7.97}{j}
\Run{312.124}{126.294}{LargeSymbols}{9.963}{\Glyph{LeftParenBottom}}
\Run{321.45}{118.922}{LargeSymbols}{9.963}{\Glyph{SumDisplay}}
\Run{373.316}{126.294}{LargeSymbols}{9.963}{\Glyph{RightParenBottom}}
\Run{384.026}{128.884}{MathItalic12}{11.955}{\char58\relax}
\Run{224.723}{128.884}{MathItalic12}{11.955}{y}
\Run{234.18}{128.884}{MathSymbols10}{11.955}{\Glyph{MapstoBar}}
\Run{234.18}{128.884}{MathSymbols10}{11.955}{\Glyph{Arrow}}
\Run{249.446}{128.884}{RomanRegular12}{11.955}{4}
\Run{255.304}{128.884}{MathItalic12}{11.955}{s}
\Run{263.482}{128.884}{RomanRegular12}{11.955}{\Fit{33.941}{+ (1 +}}
\Run{300.077}{128.884}{MathItalic12}{11.955}{s}
\Run{305.588}{128.884}{RomanRegular12}{11.955}{)}
\Run{355.418}{128.884}{RomanRegular12}{11.955}{+}
\Run{367.182}{128.884}{MathItalic12}{11.955}{y}
\Run{339.638}{137.085}{MathItalic12}{11.955}{P}
\Run{347.183}{138.878}{MathItalic8}{7.97}{j}
\Run{320.841}{140.855}{MathItalic8}{7.97}{j}
\Run{324.73}{140.855}{MathSymbols8}{7.97}{\Glyph{Leq}}
\Run{331.314}{140.855}{MathItalic8}{7.97}{n}
\Run{74.458}{161.353}{RomanRegular12}{11.895}{\Fit{462.726}{Thus any two conditional laws are carried exactly onto one another by a bi-Lipschitz affine}}
\Run{74.88}{175.301}{RomanRegular12}{11.955}{\Fit{267.785}{transformation, and their coupling coefficient is one.}}
\Run{86.835}{189.249}{RomanRegular12}{12.074}{\Fit{38.997}{Finally,}}
\Run{131.182}{189.249}{RomanRegular12}{11.955}{(}
\Run{135.737}{189.249}{RomanRegular12}{11.955}{\Fit{11.716}{39}}
\Run{147.453}{189.249}{RomanRegular12}{11.955}{)}
\Run{157.059}{189.249}{RomanRegular12}{12.074}{\Fit{63.508}{implies that}}
\Run{225.634}{189.249}{MathItalic12}{11.955}{K}
\Run{239.897}{189.249}{MathSymbols10}{11.955}{\Glyph{Cap}}
\Run{251.321}{189.249}{RomanRegular12}{12.074}{\Fit{10.621}{(2}}
\Run{261.935}{189.249}{MathItalic12}{11.955}{K}
\Run{276.202}{189.249}{RomanRegular12}{12.074}{+}
\Run{288.938}{189.249}{MathItalic12}{11.955}{t}
\Run{293.166}{189.249}{RomanRegular12}{12.074}{\Fit{205.803}{) contains at most one point for every}}
\Run{503.993}{189.249}{MathItalic12}{11.955}{t}
\Run{513.533}{189.249}{MathSymbols10}{11.955}{\Glyph{In}}
\Run{526.804}{189.249}{Blackboard}{11.955}{\char82\relax}
\Run{535.431}{189.249}{RomanRegular12}{12.074}{:}
\Run{74.88}{203.196}{RomanRegular12}{12.074}{\Fit{255.178}{differences of two such points would belong to (}}
\Run{330.038}{203.196}{MathItalic12}{11.955}{K}
\Run{344.061}{203.196}{MathSymbols10}{11.955}{\Glyph{Minus}}
\Run{356.579}{203.196}{MathItalic12}{11.955}{K}
\Run{367.388}{203.196}{RomanRegular12}{12.074}{)}
\Run{375.24}{203.196}{MathSymbols10}{11.955}{\Glyph{Cap}}
\Run{386.418}{203.196}{RomanRegular12}{12.074}{\Fit{10.621}{2(}}
\Run{397.031}{203.196}{MathItalic12}{11.955}{K}
\Run{411.054}{203.196}{MathSymbols10}{11.955}{\Glyph{Minus}}
\Run{423.572}{203.196}{MathItalic12}{11.955}{K}
\Run{434.381}{203.196}{RomanRegular12}{12.074}{\Fit{103.066}{). Both component}}
\Run{74.88}{217.144}{RomanRegular12}{11.955}{\Fit{140.689}{measures are nonatomic, so}}
\Run{226.385}{241.826}{MathItalic12}{11.955}{\char23\relax}
\Run{236.248}{241.826}{MathSymbols10}{11.955}{\Glyph{Perp}}
\Run{248.873}{241.826}{MathItalic12}{11.955}{T}
\Run{255.724}{243.619}{MathItalic8}{7.97}{t}
\Run{259.28}{241.826}{RomanRegular12}{11.955}{(}
\Run{263.835}{241.826}{MathItalic12}{11.955}{S}
\Run{271.032}{243.619}{RomanRegular8}{7.97}{2}
\Run{275.764}{241.826}{RomanRegular12}{11.955}{)}
\Run{280.316}{243.619}{RomanRegular8}{7.97}{\#}
\Run{287.871}{241.826}{MathItalic12}{11.955}{\char23\relax}
\Run{306.115}{241.826}{RomanRegular12}{11.955}{\Fit{44.88}{for every}}
\Run{354.904}{241.826}{MathItalic12}{11.955}{t}
\Run{362.448}{241.826}{MathSymbols10}{11.955}{\Glyph{In}}
\Run{373.745}{241.826}{Blackboard}{11.955}{\char82\relax}
\Run{382.377}{241.826}{MathItalic12}{11.955}{\char58\relax}
\Run{517.698}{241.826}{RomanRegular12}{11.955}{\Fit{20.826}{(42)}}
\Run{74.458}{266.507}{RomanRegular12}{11.835}{\Fit{34.41}{Taking}}
\Run{112.762}{266.507}{MathItalic12}{11.955}{E}
\Run{125.457}{266.507}{RomanRegular12}{11.835}{=}
\Run{137.709}{266.507}{MathItalic12}{11.955}{K}
\Run{152.433}{266.507}{RomanRegular12}{11.835}{\Fit{18.488}{and}}
\Run{174.823}{266.507}{MathItalic12}{11.955}{F}
\Run{187.355}{266.507}{RomanRegular12}{11.835}{\Fit{37.984}{= 4 + 2}}
\Run{225.322}{266.507}{MathItalic12}{11.955}{K}
\Run{240.046}{266.507}{RomanRegular12}{11.835}{\Fit{63.021}{in Definition}}
\Run{306.98}{266.507}{RomanRegular12}{11.835}{\Fit{14.669}{2.9}}
\Run{325.55}{266.507}{RomanRegular12}{11.835}{\Fit{24.276}{gives}}
\Run{353.72}{266.507}{MathItalic12}{11.955}{\char22\relax}
\Run{360.763}{266.507}{RomanRegular12}{11.835}{\Fit{8.928}{((}}
\Run{369.685}{266.507}{MathItalic12}{11.955}{E}
\Run{381.711}{266.507}{RomanRegular12}{11.835}{+}
\Run{393.294}{266.507}{MathItalic12}{11.955}{t}
\Run{397.521}{266.507}{RomanRegular12}{11.835}{)}
\Run{404.642}{266.507}{MathSymbols10}{11.955}{\Glyph{Cap}}
\Run{415.27}{266.507}{MathItalic12}{11.955}{F}
\Run{424.476}{266.507}{RomanRegular12}{11.835}{\Fit{73.753}{) = 0 for every}}
\Run{502.119}{266.507}{MathItalic12}{11.955}{t}
\Run{506.346}{266.507}{RomanRegular12}{11.835}{\Fit{30.766}{. This}}
\Run{74.88}{280.455}{RomanRegular12}{11.955}{\Fit{58.282}{proves (iii).}}
\Run{527.822}{280.455}{AMSOperators}{11.955}{\Glyph{QEDSquare}}
\Run{74.234}{304.72}{RomanItalic12}{11.835}{\Fit{38.37}{Remark}}
\Run{117.584}{304.72}{RomanRegular12}{11.835}{\Fit{14.669}{4.3}}
\Run{132.252}{304.72}{RomanItalic12}{11.835}{.}
\Run{140.688}{304.72}{RomanRegular12}{11.835}{\Fit{398.429}{No spectrality assertion is made for this example. Its purpose is to separate bi-}}
\Run{74.88}{318.668}{RomanRegular12}{11.835}{\Fit{462.294}{Lipschitz coupling from translation purity while retaining distinct lower and upper pointwise}}
\Run{74.88}{332.616}{RomanRegular12}{11.955}{\Fit{59.31}{dimensions.}}
\Run{74.88}{356.881}{RomanRegular12}{11.835}{\Fit{17.855}{4.2.}}
\Run{98.582}{356.881}{RomanBold12}{11.835}{\Fit{204.34}{Independent spectral constructions.}}
\Run{308.768}{356.881}{RomanRegular12}{11.835}{\Fit{228.756}{If a spectral measure is the law of a convergent}}
\Run{74.88}{370.829}{RomanRegular12}{11.859}{\Fit{235.902}{independent countably valued series, Corollary}}
\Run{314.687}{370.829}{RomanRegular12}{11.859}{\Fit{14.728}{3.2}}
\Run{333.321}{370.829}{RomanRegular12}{11.859}{\Fit{203.857}{gives separate constancy of its pointwise}}
\Run{74.88}{384.777}{RomanRegular12}{11.973}{\Fit{462.28}{dimensions. Its finite-prefix conditional laws are exact translates, so the pairwise coupling}}
\Run{74.88}{398.724}{RomanRegular12}{12.062}{\Fit{462.512}{coefficient is 1. Neither spectrality nor bounds on the digit cardinalities, probabilities, or}}
\Run{74.88}{412.672}{RomanRegular12}{11.955}{\Fit{183.596}{scales are needed for this argument.}}
\Run{86.835}{426.62}{RomanRegular12}{11.835}{\Fit{450.273}{Examples whose spectrality is independently established include the self-similar measures}}
\Run{74.88}{440.567}{RomanRegular12}{11.835}{\Fit{140.019}{of Jorgensen and Pedersen [}}
\Run{214.893}{440.567}{RomanRegular12}{11.955}{\Fit{11.716}{15}}
\Run{226.6}{440.567}{RomanRegular12}{11.835}{\Fit{116.165}{] and Łaba and Wang [}}
\Run{342.732}{440.567}{RomanRegular12}{11.955}{\Fit{11.716}{17}}
\Run{354.438}{440.567}{RomanRegular12}{11.835}{\Fit{183.111}{]; the self-affine measures covered by}}
\Run{74.88}{454.515}{RomanRegular12}{11.985}{\Fit{332.358}{the Hadamard-triple theorem of Dutkay, Haussermann and Lai [}}
\Run{407.188}{454.515}{RomanRegular12}{11.955}{8}
\Run{413.041}{454.515}{RomanRegular12}{11.985}{\Fit{124.547}{]; and the nonstationary}}
\Run{74.88}{468.463}{RomanRegular12}{11.835}{\Fit{217.638}{Cantor–Moran constructions of An and He [}}
\Run{292.485}{468.463}{RomanRegular12}{11.955}{2}
\Run{298.338}{468.463}{RomanRegular12}{11.835}{\Fit{94.807}{], An, He and Lau [}}
\Run{393.131}{468.463}{RomanRegular12}{11.955}{3}
\Run{398.984}{468.463}{RomanRegular12}{11.835}{\Fit{90.8}{], An, Fu and Lai [}}
\Run{489.777}{468.463}{RomanRegular12}{11.955}{1}
\Run{495.63}{468.463}{RomanRegular12}{11.835}{\Fit{41.498}{], and Li}}
\Run{74.88}{482.41}{RomanRegular12}{11.835}{\Fit{46.009}{and Wu [}}
\Run{120.884}{482.41}{RomanRegular12}{11.955}{\Fit{11.716}{21}}
\Run{132.59}{482.41}{RomanRegular12}{11.835}{\Fit{404.557}{], under their respective spectrality hypotheses. The equal-weight Cantor–Moran}}
\Run{74.88}{496.358}{RomanRegular12}{12.074}{\Fit{161.55}{measures of Lai, Shi and Xie [}}
\Run{236.419}{496.358}{RomanRegular12}{11.955}{\Fit{11.716}{18}}
\Run{248.125}{496.358}{RomanRegular12}{12.074}{\Fit{289.017}{] are also independent-digit convolutions. Their Salem}}
\Run{74.88}{510.306}{RomanRegular12}{11.955}{\Fit{254.443}{property is not needed for the rigidity conclusion.}}
\Run{86.835}{524.254}{RomanRegular12}{11.835}{\Fit{373.005}{A spectral measure with a convergent finite-state Markov coding satisfying}}
\Run{463.4}{524.254}{RomanRegular12}{11.955}{(}
\Run{467.955}{524.254}{RomanRegular12}{11.955}{\Fit{11.716}{33}}
\Run{479.671}{524.254}{RomanRegular12}{11.955}{)}
\Run{487.661}{524.254}{RomanRegular12}{11.835}{\Fit{49.454}{is likewise}}
\Run{74.88}{538.201}{RomanRegular12}{12.003}{\Fit{118.183}{covered by Proposition}}
\Run{196.967}{538.201}{RomanRegular12}{12.003}{\Fit{15.088}{3.5}}
\Run{212.055}{538.201}{RomanRegular12}{12.003}{\Fit{325.144}{. This is a conditional application: spectrality of such a coding}}
\Run{74.88}{552.149}{RomanRegular12}{11.955}{\Fit{381.514}{must be verified separately, and is not supplied by the Markov hypothesis.}}
\Run{86.835}{566.097}{RomanRegular12}{12.074}{\Fit{450.324}{The following example computes both dimensions and the coupling quantities, with a}}
\Run{74.88}{580.044}{RomanRegular12}{11.955}{\Fit{231.13}{self-contained proof of spectral completeness.}}
\Run{74.88}{604.985}{RomanBold12}{11.955}{\Fit{93.693}{Proposition 4.4.}}
\Run{173.558}{604.985}{RomanItalic12}{11.955}{\Fit{15.996}{Let}}
\Run{193.739}{604.985}{MathItalic12}{11.955}{L}
\Run{201.629}{606.779}{MathItalic8}{7.97}{k}
\Run{210.069}{604.985}{RomanRegular12}{11.955}{\Fit{18.291}{= 2}}
\Run{228.348}{600.647}{RomanRegular8}{7.97}{2}
\Run{232.582}{597.834}{MathItalic6}{5.978}{k}
\Run{237.653}{604.985}{RomanItalic12}{11.955}{,}
\Run{245.424}{604.985}{MathItalic12}{11.955}{N}
\Run{254.798}{606.779}{RomanRegular8}{7.97}{0}
\Run{262.851}{604.985}{RomanRegular12}{11.955}{\Fit{18.291}{= 0}}
\Run{281.142}{604.985}{RomanItalic12}{11.955}{,}
\Run{288.913}{604.985}{MathItalic12}{11.955}{N}
\Run{298.275}{606.779}{MathItalic8}{7.97}{k}
\Run{306.715}{604.985}{RomanRegular12}{11.955}{=}
\Run{319.141}{597.015}{LargeSymbols}{9.963}{\Glyph{SumText}}
\Run{329.657}{600.17}{MathItalic8}{7.97}{k}
\Run{329.657}{607.941}{MathItalic8}{7.97}{h}
\Run{334.535}{607.941}{RomanRegular8}{7.97}{\Fit{10.815}{=1}}
\Run{347.848}{604.985}{MathItalic12}{11.955}{L}
\Run{355.812}{606.779}{MathItalic8}{7.97}{h}
\Run{361.19}{604.985}{RomanItalic12}{11.955}{\Fit{60.374}{, and define}}
\Run{181.969}{619.671}{LargeSymbols}{9.963}{\Glyph{LeftBraceTop}}
\Run{431.866}{627.641}{MathItalic8}{7.97}{n}
\Run{181.969}{628.637}{LargeSymbols}{9.963}{\Glyph{LeftBraceMiddle}}
\Run{428.07}{630.63}{LargeSymbols}{9.963}{\Glyph{ProductDisplay}}
\Run{190.825}{632.583}{RomanRegular12}{11.955}{4}
\Run{196.683}{632.583}{MathItalic12}{11.955}{\char59\relax}
\Run{217.748}{632.583}{MathItalic12}{11.955}{N}
\Run{227.111}{634.376}{RomanRegular8}{7.97}{2}
\Run{231.343}{634.376}{MathItalic8}{7.97}{j}
\Run{235.232}{634.376}{MathSymbols8}{7.97}{\Glyph{Minus}}
\Run{241.816}{634.376}{RomanRegular8}{7.97}{2}
\Run{249.869}{632.583}{MathItalic12}{11.955}{\char60\relax}
\Run{262.302}{632.583}{MathItalic12}{11.955}{n}
\Run{272.62}{632.583}{MathSymbols10}{11.955}{\Glyph{Leq}}
\Run{285.232}{632.583}{MathItalic12}{11.955}{N}
\Run{294.596}{634.376}{RomanRegular8}{7.97}{2}
\Run{298.828}{634.376}{MathItalic8}{7.97}{j}
\Run{302.718}{634.376}{MathSymbols8}{7.97}{\Glyph{Minus}}
\Run{309.301}{634.376}{RomanRegular8}{7.97}{1}
\Run{314.033}{632.583}{MathItalic12}{11.955}{\char59\relax}
\Run{155.609}{640.593}{MathItalic12}{11.955}{b}
\Run{160.586}{642.386}{MathItalic8}{7.97}{n}
\Run{169.543}{640.593}{RomanRegular12}{11.955}{=}
\Run{344.383}{640.593}{MathItalic12}{11.955}{B}
\Run{353.276}{642.386}{RomanRegular8}{7.97}{0}
\Run{361.329}{640.593}{RomanRegular12}{11.955}{\Fit{18.291}{= 1}}
\Run{379.62}{640.593}{MathItalic12}{11.955}{\char59\relax}
\Run{396.812}{640.593}{MathItalic12}{11.955}{B}
\Run{405.7}{642.386}{MathItalic8}{7.97}{n}
\Run{414.657}{640.593}{RomanRegular12}{11.955}{=}
\Run{443.78}{640.593}{MathItalic12}{11.955}{b}
\Run{448.757}{642.386}{MathItalic8}{7.97}{j}
\Run{453.139}{640.593}{MathItalic12}{11.955}{\char58\relax}
\Run{181.969}{646.57}{LargeSymbols}{9.963}{\Glyph{LeftBraceBottom}}
\Run{190.825}{649.32}{RomanRegular12}{11.955}{\Fit{11.716}{16}}
\Run{202.541}{649.32}{MathItalic12}{11.955}{\char59\relax}
\Run{217.748}{649.32}{MathItalic12}{11.955}{N}
\Run{227.111}{651.113}{RomanRegular8}{7.97}{2}
\Run{231.343}{651.113}{MathItalic8}{7.97}{j}
\Run{235.232}{651.113}{MathSymbols8}{7.97}{\Glyph{Minus}}
\Run{241.816}{651.113}{RomanRegular8}{7.97}{1}
\Run{249.869}{649.32}{MathItalic12}{11.955}{\char60\relax}
\Run{262.302}{649.32}{MathItalic12}{11.955}{n}
\Run{272.62}{649.32}{MathSymbols10}{11.955}{\Glyph{Leq}}
\Run{285.232}{649.32}{MathItalic12}{11.955}{N}
\Run{294.596}{651.113}{RomanRegular8}{7.97}{2}
\Run{298.828}{651.113}{MathItalic8}{7.97}{j}
\Run{303.212}{649.32}{MathItalic12}{11.955}{\char59\relax}
\Run{427.083}{652.503}{MathItalic8}{7.97}{j}
\Run{430.972}{652.503}{RomanRegular8}{7.97}{\Fit{10.815}{=1}}
\Run{74.246}{676.233}{RomanItalic12}{11.955}{\Fit{15.996}{Let}}
\Run{94.426}{676.233}{RomanRegular12}{11.955}{(}
\Run{98.981}{676.233}{MathItalic12}{11.955}{\char34\relax}
\Run{104.461}{678.026}{MathItalic8}{7.97}{n}
\Run{110.098}{676.233}{RomanRegular12}{11.955}{)}
\Run{118.837}{676.233}{RomanItalic12}{11.955}{\Fit{201.015}{be independent Bernoulli variables with}}
\Run{324.036}{676.233}{Blackboard}{11.955}{\char80\relax}
\Run{331.341}{676.233}{RomanRegular12}{11.955}{(}
\Run{335.896}{676.233}{MathItalic12}{11.955}{\char34\relax}
\Run{341.362}{678.026}{MathItalic8}{7.97}{n}
\Run{350.319}{676.233}{RomanRegular12}{11.955}{\Fit{35.268}{= 0) =}}
\Run{388.91}{676.233}{Blackboard}{11.955}{\char80\relax}
\Run{396.215}{676.233}{RomanRegular12}{11.955}{(}
\Run{400.77}{676.233}{MathItalic12}{11.955}{\char34\relax}
\Run{406.233}{678.026}{MathItalic8}{7.97}{n}
\Run{415.19}{676.233}{RomanRegular12}{11.955}{\Fit{44.449}{= 1) = 1}}
\Run{459.639}{676.233}{MathItalic12}{11.955}{\char61\relax}
\Run{465.497}{676.233}{RomanRegular12}{11.955}{2}
\Run{475.54}{676.233}{RomanItalic12}{11.955}{\Fit{38.854}{and put}}
\Run{248.996}{695.38}{MathSymbols8}{7.97}{\Glyph{Infinity}}
\Run{246.035}{698.369}{LargeSymbols}{9.963}{\Glyph{SumDisplay}}
\Run{274.442}{700.243}{MathItalic12}{11.955}{\char34\relax}
\Run{279.92}{702.037}{MathItalic8}{7.97}{n}
\Run{218.849}{708.331}{MathItalic12}{11.955}{X}
\Run{232.825}{708.331}{RomanRegular12}{11.955}{=}
\Run{296.796}{708.331}{MathItalic12}{11.955}{\char59\relax}
\Run{325.955}{708.331}{MathItalic12}{11.955}{\char22\relax}
\Run{336.308}{708.331}{RomanRegular12}{11.955}{\Fit{38.4}{= Law(}}
\Run{374.708}{708.331}{MathItalic12}{11.955}{X}
\Run{385.36}{708.331}{RomanRegular12}{11.955}{)}
\Run{389.915}{708.331}{MathItalic12}{11.955}{\char58\relax}
\Run{517.692}{708.331}{RomanRegular12}{11.955}{\Fit{20.826}{(43)}}
\Run{264.398}{716.532}{RomanRegular12}{11.955}{2}
\Run{270.256}{716.532}{MathItalic12}{11.955}{B}
\Run{279.144}{718.325}{MathItalic8}{7.97}{n}
\Run{284.285}{718.325}{MathSymbols8}{7.97}{\Glyph{Minus}}
\Run{290.868}{718.325}{RomanRegular8}{7.97}{1}
\Run{245.251}{720.109}{MathItalic8}{7.97}{n}
\Run{250.392}{720.109}{RomanRegular8}{7.97}{\Fit{10.815}{=1}}
\Rule{339.638}{126.095}{11.927}{0.398}
\Rule{264.398}{705.541}{31.203}{0.398}
\EndPage

% Original PDF page 16
\BeginPage
\Run{74.88}{60.932}{RomanRegular9}{8.966}{\Fit{9.217}{16}}
\Run{242.137}{60.932}{RomanRegular9}{8.966}{\Fit{127.726}{Y. DU, Z. WU, AND J. YANG}}
\Run{73.038}{84.842}{RomanItalic12}{12.074}{\Fit{26.827}{Then}}
\Run{104.743}{84.842}{MathItalic12}{11.955}{\char22\relax}
\Run{116.663}{84.842}{RomanItalic12}{12.074}{\Fit{242.154}{is a compactly supported, nonatomic, singular}}
\Run{364.841}{84.842}{RomanRegular12}{12.074}{\Fit{40.851}{spectral}}
\Run{410.57}{84.842}{RomanItalic12}{12.074}{\Fit{126.577}{probability measure with}}
\Run{74.258}{98.79}{RomanItalic12}{11.955}{\Fit{44.987}{spectrum}}
\Run{381.861}{105.155}{LargeSymbols}{9.963}{\Glyph{RightBraceTop}}
\Run{260.214}{105.155}{LargeSymbols}{9.963}{\Glyph{LeftBraceTop}}
\Run{272.677}{113.125}{MathItalic8}{7.97}{m}
\Run{381.861}{114.121}{LargeSymbols}{9.963}{\Glyph{RightBraceMiddle}}
\Run{260.214}{114.121}{LargeSymbols}{9.963}{\Glyph{LeftBraceMiddle}}
\Run{243.531}{116.114}{LargeSymbols}{9.963}{\Glyph{UnionDisplay}}
\Run{269.227}{116.114}{LargeSymbols}{9.963}{\Glyph{SumDisplay}}
\Run{517.678}{126.076}{RomanRegular12}{11.955}{\Fit{20.826}{(44)}}
\Run{216.039}{126.076}{RomanRegular12}{11.955}{\Fit{20.563}{Λ =}}
\Run{285.767}{126.076}{MathItalic12}{11.955}{\char96\relax}
\Run{290.679}{127.87}{MathItalic8}{7.97}{j}
\Run{295.061}{126.076}{MathItalic12}{11.955}{B}
\Run{303.954}{127.87}{MathItalic8}{7.97}{j}
\Run{307.843}{127.87}{MathSymbols8}{7.97}{\Glyph{Minus}}
\Run{314.427}{127.87}{RomanRegular8}{7.97}{1}
\Run{322.477}{126.076}{RomanRegular12}{11.955}{:}
\Run{329.052}{126.076}{MathItalic12}{11.955}{\char96\relax}
\Run{333.962}{127.87}{MathItalic8}{7.97}{j}
\Run{341.665}{126.076}{MathSymbols10}{11.955}{\Glyph{In}}
\Run{352.963}{126.076}{MathSymbols10}{11.955}{\Glyph{LeftBrace}}
\Run{358.94}{126.076}{RomanRegular12}{11.955}{0}
\Run{364.798}{126.076}{MathItalic12}{11.955}{\char59\relax}
\Run{370.035}{126.076}{RomanRegular12}{11.955}{1}
\Run{375.893}{126.076}{MathSymbols10}{11.955}{\Glyph{RightBrace}}
\Run{381.861}{132.054}{LargeSymbols}{9.963}{\Glyph{RightBraceBottom}}
\Run{392.71}{126.076}{MathItalic12}{11.955}{\char58\relax}
\Run{260.214}{132.054}{LargeSymbols}{9.963}{\Glyph{LeftBraceBottom}}
\Run{269.07}{137.987}{MathItalic8}{7.97}{j}
\Run{272.959}{137.987}{RomanRegular8}{7.97}{\Fit{10.815}{=1}}
\Run{239.91}{138.047}{MathItalic8}{7.97}{m}
\Run{247.402}{138.047}{MathSymbols8}{7.97}{\Glyph{Geq}}
\Run{253.985}{138.047}{RomanRegular8}{7.97}{1}
\Run{74.234}{156.468}{RomanItalic12}{12.027}{\Fit{85.985}{For the filtration}}
\Run{164.401}{156.468}{MathSymbols10}{11.955}{\Glyph{CalligraphicF}}
\Run{172.994}{158.261}{MathItalic8}{7.97}{n}
\Run{181.952}{156.468}{RomanRegular12}{12.027}{=}
\Run{194.489}{156.468}{MathItalic12}{11.955}{\char27\relax}
\Run{201.571}{156.468}{RomanRegular12}{12.027}{(}
\Run{206.178}{156.468}{MathItalic12}{11.955}{\char34\relax}
\Run{211.656}{158.261}{RomanRegular8}{7.97}{1}
\Run{216.388}{156.468}{MathItalic12}{11.955}{\char59\relax}
\Run{221.636}{156.468}{MathItalic12}{11.955}{\char58\relax}
\Run{226.873}{156.468}{MathItalic12}{11.955}{\char58\relax}
\Run{232.121}{156.468}{MathItalic12}{11.955}{\char58\relax}
\Run{237.369}{156.468}{MathItalic12}{11.955}{\char59\relax}
\Run{242.606}{156.468}{MathItalic12}{11.955}{\char34\relax}
\Run{248.087}{158.261}{MathItalic8}{7.97}{n}
\Run{253.724}{156.468}{RomanRegular12}{12.027}{)}
\Run{258.334}{156.468}{RomanItalic12}{12.027}{\Fit{266.667}{, all pairwise bi-Lipschitz coupling coefficients equal}}
\Run{529.186}{156.468}{RomanRegular12}{12.027}{1}
\Run{535.115}{156.468}{RomanItalic12}{12.027}{,}
\Run{73.983}{170.416}{RomanItalic12}{12.074}{\Fit{311.869}{and the product-weight overlap-graph conductance is exactly}}
\Run{390.193}{170.416}{RomanRegular12}{12.074}{Φ}
\Run{398.795}{166.077}{RomanRegular8}{7.97}{\Fit{17.168}{prod}}
\Run{420.067}{170.416}{RomanRegular12}{12.074}{\Fit{18.865}{= 1}}
\Run{438.919}{170.416}{MathItalic12}{11.955}{\char61\relax}
\Run{444.772}{170.416}{RomanRegular12}{12.074}{2}
\Run{455.076}{170.416}{RomanItalic12}{12.074}{\Fit{46.424}{for every}}
\Run{505.809}{170.416}{MathItalic12}{11.955}{n}
\Run{516.401}{170.416}{MathSymbols10}{11.955}{\Glyph{Geq}}
\Run{529.285}{170.416}{RomanRegular12}{12.074}{1}
\Run{535.26}{170.416}{RomanItalic12}{12.074}{.}
\Run{398.795}{173.371}{MathItalic8}{7.97}{n}
\Run{74.222}{184.363}{RomanItalic12}{11.955}{\Fit{66.531}{Nevertheless,}}
\Run{180.376}{206.345}{MathItalic12}{11.955}{d}
\Run{186.459}{208.835}{MathItalic8}{7.97}{\char22\relax}
\Run{192.051}{206.345}{RomanRegular12}{11.955}{(}
\Run{196.606}{206.345}{MathItalic12}{11.955}{x}
\Run{203.253}{206.345}{RomanRegular12}{11.955}{\Fit{16.988}{) =}}
\Run{224.75}{198.257}{RomanRegular12}{11.955}{1}
\Run{260.953}{206.345}{MathItalic12}{11.955}{d}
\Run{267.036}{208.138}{MathItalic8}{7.97}{\char22\relax}
\Run{272.628}{206.345}{RomanRegular12}{11.955}{(}
\Run{277.183}{206.345}{MathItalic12}{11.955}{x}
\Run{283.83}{206.345}{RomanRegular12}{11.955}{\Fit{16.988}{) =}}
\Run{305.327}{198.257}{RomanRegular12}{11.955}{1}
\Run{324.331}{206.345}{RomanItalic12}{11.955}{\Fit{45.442}{for every}}
\Run{373.957}{206.345}{MathItalic12}{11.955}{x}
\Run{383.928}{206.345}{MathSymbols10}{11.955}{\Glyph{In}}
\Run{395.213}{206.345}{RomanRegular12}{11.955}{\Fit{24.138}{supp}}
\Run{421.336}{206.345}{MathItalic12}{11.955}{\char22\relax}
\Run{428.377}{206.345}{MathItalic12}{11.955}{\char58\relax}
\Run{517.682}{206.345}{RomanRegular12}{11.955}{\Fit{20.826}{(45)}}
\Run{224.75}{214.545}{RomanRegular12}{11.955}{4}
\Run{231.799}{206.345}{MathItalic12}{11.955}{\char59\relax}
\Run{305.327}{214.545}{RomanRegular12}{11.955}{2}
\Run{74.246}{229.262}{RomanItalic12}{11.955}{\Fit{68.181}{In particular,}}
\Run{146.611}{229.262}{MathItalic12}{11.955}{\char22\relax}
\Run{157.837}{229.262}{RomanItalic12}{11.955}{\Fit{127.921}{is not exact dimensional.}}
\Run{74.88}{251.923}{RomanItalic12}{11.955}{\Fit{30.797}{Proof.}}
\Run{110.662}{251.923}{RomanRegular12}{11.955}{\Fit{17.072}{Let}}
\Run{316.503}{262.715}{MathItalic8}{7.97}{n}
\Run{198.191}{265.704}{LargeSymbols}{9.963}{\Glyph{SumDisplay}}
\Run{311.877}{265.704}{LargeSymbols}{9.963}{\Glyph{SumDisplay}}
\Run{226.423}{267.579}{MathItalic12}{11.955}{\char34\relax}
\Run{231.901}{269.372}{MathItalic8}{7.97}{j}
\Run{338.212}{267.579}{MathItalic12}{11.955}{w}
\Run{346.579}{269.372}{MathItalic8}{7.97}{j}
\Run{169.338}{275.667}{MathItalic12}{11.955}{T}
\Run{176.199}{277.46}{MathItalic8}{7.97}{n}
\Run{185.156}{275.667}{RomanRegular12}{11.955}{=}
\Run{247.523}{275.667}{MathItalic12}{11.955}{\char59\relax}
\Run{276.18}{275.667}{MathItalic12}{11.955}{s}
\Run{281.693}{277.46}{MathItalic8}{7.97}{n}
\Run{286.834}{277.46}{MathItalic8}{7.97}{\char59\relax}
\Run{289.185}{277.46}{MathItalic8}{7.97}{w}
\Run{299.294}{275.667}{RomanRegular12}{11.955}{=}
\Run{372.462}{275.667}{RomanRegular12}{11.955}{(}
\Run{377.017}{275.667}{MathItalic12}{11.955}{w}
\Run{389.032}{275.667}{MathSymbols10}{11.955}{\Glyph{In}}
\Run{400.318}{275.667}{MathSymbols10}{11.955}{\Glyph{LeftBrace}}
\Run{406.295}{275.667}{RomanRegular12}{11.955}{0}
\Run{412.153}{275.667}{MathItalic12}{11.955}{\char59\relax}
\Run{417.402}{275.667}{RomanRegular12}{11.955}{1}
\Run{423.26}{275.667}{MathSymbols10}{11.955}{\Glyph{RightBrace}}
\Run{429.221}{270.731}{MathItalic8}{7.97}{n}
\Run{434.858}{275.667}{RomanRegular12}{11.955}{)}
\Run{439.413}{275.667}{MathItalic12}{11.955}{\char58\relax}
\Run{216.379}{283.868}{RomanRegular12}{11.955}{2}
\Run{222.237}{283.868}{MathItalic12}{11.955}{B}
\Run{231.125}{285.661}{MathItalic8}{7.97}{j}
\Run{235.014}{285.661}{MathSymbols8}{7.97}{\Glyph{Minus}}
\Run{241.598}{285.661}{RomanRegular8}{7.97}{1}
\Run{329.612}{283.868}{RomanRegular12}{11.955}{2}
\Run{335.47}{283.868}{MathItalic12}{11.955}{B}
\Run{344.358}{285.661}{MathItalic8}{7.97}{j}
\Run{348.247}{285.661}{MathSymbols8}{7.97}{\Glyph{Minus}}
\Run{354.831}{285.661}{RomanRegular8}{7.97}{1}
\Run{197.582}{287.578}{MathItalic8}{7.97}{j}
\Run{201.471}{287.578}{MathItalic8}{7.97}{\char62\relax}
\Run{208.055}{287.578}{MathItalic8}{7.97}{n}
\Run{311.72}{287.578}{MathItalic8}{7.97}{j}
\Run{315.609}{287.578}{RomanRegular8}{7.97}{\Fit{10.815}{=1}}
\Run{74.88}{304.907}{RomanRegular12}{11.955}{\Fit{26.66}{Since}}
\Run{105.438}{304.907}{MathItalic12}{11.955}{b}
\Run{110.423}{306.7}{MathItalic8}{7.97}{j}
\Run{118.126}{304.907}{MathSymbols10}{11.955}{\Glyph{Geq}}
\Run{130.751}{304.907}{RomanRegular12}{11.955}{\Fit{9.11}{4,}}
\Run{285.771}{317.944}{LargeSymbols}{9.963}{\Glyph{SumDisplay}}
\Run{316.007}{319.819}{RomanRegular12}{11.955}{1}
\Run{359.504}{319.819}{RomanRegular12}{11.955}{2}
\Run{234.932}{327.906}{RomanRegular12}{11.955}{0}
\Run{244.114}{327.906}{MathSymbols10}{11.955}{\Glyph{Leq}}
\Run{256.726}{327.906}{MathItalic12}{11.955}{T}
\Run{263.586}{329.7}{MathItalic8}{7.97}{n}
\Run{272.543}{327.906}{MathSymbols10}{11.955}{\Glyph{Leq}}
\Run{338.424}{327.906}{MathSymbols10}{11.955}{\Glyph{Leq}}
\Run{373.817}{327.906}{MathItalic12}{11.955}{\char58\relax}
\Run{517.674}{327.906}{RomanRegular12}{11.955}{\Fit{20.826}{(46)}}
\Run{303.959}{336.107}{RomanRegular12}{11.955}{2}
\Run{309.817}{336.107}{MathItalic12}{11.955}{B}
\Run{318.705}{337.9}{MathItalic8}{7.97}{j}
\Run{322.594}{337.9}{MathSymbols8}{7.97}{\Glyph{Minus}}
\Run{329.178}{337.9}{RomanRegular8}{7.97}{1}
\Run{352.239}{336.107}{RomanRegular12}{11.955}{3}
\Run{358.097}{336.107}{MathItalic12}{11.955}{B}
\Run{366.985}{337.9}{MathItalic8}{7.97}{n}
\Run{285.162}{339.817}{MathItalic8}{7.97}{j}
\Run{289.051}{339.817}{MathItalic8}{7.97}{\char62\relax}
\Run{295.635}{339.817}{MathItalic8}{7.97}{n}
\Run{74.88}{357.08}{RomanRegular12}{12.074}{\Fit{245.471}{If two points of the support have different first}}
\Run{324.487}{357.08}{MathItalic12}{11.955}{n}
\Run{335.635}{357.08}{RomanRegular12}{12.074}{\Fit{55.374}{digits, and}}
\Run{395.166}{357.08}{MathItalic12}{11.955}{j}
\Run{404.443}{357.08}{MathSymbols10}{11.955}{\Glyph{Leq}}
\Run{417.51}{357.08}{MathItalic12}{11.955}{n}
\Run{428.652}{357.08}{RomanRegular12}{12.074}{\Fit{108.468}{is their first differing}}
\Run{74.88}{371.028}{RomanRegular12}{11.955}{\Fit{447.949}{position, then the leading digit separation minus the entire possible later tail is at least}}
\Run{239.885}{389.803}{RomanRegular12}{11.955}{1}
\Run{281.427}{389.803}{RomanRegular12}{11.955}{2}
\Run{324.296}{389.803}{RomanRegular12}{11.955}{1}
\Run{367.793}{389.803}{RomanRegular12}{11.955}{4}
\Run{261.639}{397.89}{MathSymbols10}{11.955}{\Glyph{Minus}}
\Run{298.434}{397.89}{MathSymbols10}{11.955}{\Glyph{Geq}}
\Run{346.714}{397.89}{MathSymbols10}{11.955}{\Glyph{Geq}}
\Run{382.106}{397.89}{MathItalic12}{11.955}{\char58\relax}
\Run{227.838}{406.091}{RomanRegular12}{11.955}{2}
\Run{233.696}{406.091}{MathItalic12}{11.955}{B}
\Run{242.584}{407.884}{MathItalic8}{7.97}{j}
\Run{246.473}{407.884}{MathSymbols8}{7.97}{\Glyph{Minus}}
\Run{253.057}{407.884}{RomanRegular8}{7.97}{1}
\Run{274.789}{406.091}{RomanRegular12}{11.955}{3}
\Run{280.647}{406.091}{MathItalic12}{11.955}{B}
\Run{289.535}{407.884}{MathItalic8}{7.97}{j}
\Run{312.249}{406.091}{RomanRegular12}{11.955}{3}
\Run{318.107}{406.091}{MathItalic12}{11.955}{B}
\Run{326.995}{407.884}{MathItalic8}{7.97}{j}
\Run{330.884}{407.884}{MathSymbols8}{7.97}{\Glyph{Minus}}
\Run{337.468}{407.884}{RomanRegular8}{7.97}{1}
\Run{360.528}{406.091}{RomanRegular12}{11.955}{3}
\Run{366.386}{406.091}{MathItalic12}{11.955}{B}
\Run{375.274}{407.884}{MathItalic8}{7.97}{n}
\Run{74.88}{427.51}{RomanRegular12}{12.074}{\Fit{124.601}{Consequently, the level-}}
\Run{199.487}{427.51}{MathItalic12}{11.955}{n}
\Run{210.651}{427.51}{RomanRegular12}{12.074}{\Fit{196.975}{cylinders are disjoint, have measure 2}}
\Run{407.61}{423.171}{MathSymbols8}{7.97}{\Glyph{Minus}}
\Run{414.193}{423.171}{MathItalic8}{7.97}{n}
\Run{424.01}{427.51}{RomanRegular12}{12.074}{\Fit{113.444}{and diameter at most}}
\Run{74.587}{441.457}{RomanRegular12}{11.955}{2}
\Run{80.445}{441.457}{MathItalic12}{11.955}{\char61\relax}
\Run{86.303}{441.457}{RomanRegular12}{11.955}{\Fit{10.413}{(3}}
\Run{96.716}{441.457}{MathItalic12}{11.955}{B}
\Run{105.591}{443.251}{MathItalic8}{7.97}{n}
\Run{111.227}{441.457}{RomanRegular12}{11.955}{\Fit{222.905}{), and their mutual distance is greater than}}
\Run{338.029}{441.457}{MathItalic12}{11.955}{B}
\Run{347.497}{437.119}{MathSymbols8}{7.97}{\Glyph{Minus}}
\Run{354.08}{437.119}{RomanRegular8}{7.97}{1}
\Run{346.894}{444.413}{MathItalic8}{7.97}{n}
\Run{358.816}{441.457}{RomanRegular12}{11.955}{\Fit{76.418}{. In particular,}}
\Run{215.907}{453.767}{LargeSymbols}{9.963}{\Glyph{LeftParenBig}}
\Run{273.169}{453.767}{LargeSymbols}{9.963}{\Glyph{RightParenBig}}
\Run{208.864}{465.323}{MathItalic12}{11.955}{\char22\relax}
\Run{221.857}{465.323}{MathItalic12}{11.955}{B}
\Run{231.349}{465.323}{RomanRegular12}{11.955}{(}
\Run{235.904}{465.323}{MathItalic12}{11.955}{x}
\Run{242.551}{465.323}{MathItalic12}{11.955}{\char59\relax}
\Run{247.8}{465.323}{MathItalic12}{11.955}{B}
\Run{257.298}{460.387}{MathSymbols8}{7.97}{\Glyph{Minus}}
\Run{263.881}{460.387}{RomanRegular8}{7.97}{1}
\Run{282.439}{465.323}{RomanRegular12}{11.955}{\Fit{18.291}{= 2}}
\Run{300.718}{460.387}{MathSymbols8}{7.97}{\Glyph{Minus}}
\Run{307.301}{460.387}{MathItalic8}{7.97}{n}
\Run{336.353}{465.323}{RomanRegular12}{11.955}{(}
\Run{340.908}{465.323}{MathItalic12}{11.955}{x}
\Run{350.879}{465.323}{MathSymbols10}{11.955}{\Glyph{In}}
\Run{362.164}{465.323}{RomanRegular12}{11.955}{\Fit{24.138}{supp}}
\Run{388.286}{465.323}{MathItalic12}{11.955}{\char22\relax}
\Run{395.328}{465.323}{RomanRegular12}{11.955}{)}
\Run{399.883}{465.323}{MathItalic12}{11.955}{\char58\relax}
\Run{517.678}{465.323}{RomanRegular12}{11.955}{\Fit{20.826}{(47)}}
\Run{256.694}{468.279}{MathItalic8}{7.97}{n}
\Run{268.616}{465.323}{RomanRegular12}{11.955}{)}
\Run{74.458}{489.189}{RomanRegular12}{12.074}{\Fit{55.167}{The ratios}}
\Run{134.961}{489.189}{MathItalic12}{11.955}{B}
\Run{143.854}{490.983}{MathItalic8}{7.97}{n}
\Run{148.995}{490.983}{RomanRegular8}{7.97}{\Fit{10.815}{+1}}
\Run{160.31}{489.189}{MathItalic12}{11.955}{\char61\relax}
\Run{166.168}{489.189}{MathItalic12}{11.955}{B}
\Run{175.056}{490.983}{MathItalic8}{7.97}{n}
\Run{186.036}{489.189}{RomanRegular12}{12.074}{\Fit{50.131}{belong to}}
\Run{241.491}{489.189}{MathSymbols10}{11.955}{\Glyph{LeftBrace}}
\Run{247.468}{489.189}{RomanRegular12}{12.074}{4}
\Run{253.438}{489.189}{MathItalic12}{11.955}{\char59\relax}
\Run{258.683}{489.189}{RomanRegular12}{12.074}{\Fit{11.95}{16}}
\Run{270.623}{489.189}{MathSymbols10}{11.955}{\Glyph{RightBrace}}
\Run{276.6}{489.189}{RomanRegular12}{12.074}{\Fit{260.58}{, so monotonicity of ball mass and interpolation}}
\Run{74.88}{503.137}{RomanRegular12}{11.955}{\Fit{175.777}{between the successive radii imply}}
\Run{255.185}{522.736}{MathItalic12}{11.955}{n}
\Run{264.175}{522.736}{RomanRegular12}{11.955}{\Fit{22.966}{log 2}}
\Run{399.277}{522.736}{MathItalic12}{11.955}{n}
\Run{408.267}{522.736}{RomanRegular12}{11.955}{\Fit{22.978}{log 2}}
\Run{176.334}{530.824}{MathItalic12}{11.955}{d}
\Run{182.417}{533.314}{MathItalic8}{7.97}{\char22\relax}
\Run{188.009}{530.824}{RomanRegular12}{11.955}{(}
\Run{192.564}{530.824}{MathItalic12}{11.955}{x}
\Run{199.211}{530.824}{RomanRegular12}{11.955}{\Fit{51.945}{) = lim inf}}
\Run{288.322}{530.824}{MathItalic12}{11.955}{\char59\relax}
\Run{316.978}{530.824}{MathItalic12}{11.955}{d}
\Run{323.061}{532.617}{MathItalic8}{7.97}{\char22\relax}
\Run{328.653}{530.824}{RomanRegular12}{11.955}{(}
\Run{333.208}{530.824}{MathItalic12}{11.955}{x}
\Run{339.855}{530.824}{RomanRegular12}{11.955}{\Fit{56.237}{) = lim sup}}
\Run{432.414}{530.824}{MathItalic12}{11.955}{\char58\relax}
\Run{517.678}{530.824}{RomanRegular12}{11.955}{\Fit{20.826}{(48)}}
\Run{224.717}{536.801}{MathItalic8}{7.97}{n}
\Run{229.858}{536.801}{MathSymbols8}{7.97}{\Glyph{Arrow}}
\Run{238.33}{536.801}{MathSymbols8}{7.97}{\Glyph{Infinity}}
\Run{255.337}{539.025}{RomanRegular12}{11.955}{\Fit{14.968}{log}}
\Run{272.457}{539.025}{MathItalic12}{11.955}{B}
\Run{281.338}{540.818}{MathItalic8}{7.97}{n}
\Run{399.429}{539.025}{RomanRegular12}{11.955}{\Fit{14.968}{log}}
\Run{416.549}{539.025}{MathItalic12}{11.955}{B}
\Run{425.431}{540.818}{MathItalic8}{7.97}{n}
\Run{367.085}{539.126}{MathItalic8}{7.97}{n}
\Run{372.226}{539.126}{MathSymbols8}{7.97}{\Glyph{Arrow}}
\Run{380.698}{539.126}{MathSymbols8}{7.97}{\Glyph{Infinity}}
\Run{74.88}{559.237}{RomanRegular12}{11.835}{\Fit{40.046}{Because}}
\Run{118.625}{559.237}{MathItalic12}{11.955}{L}
\Run{126.589}{561.031}{MathItalic8}{7.97}{k}
\Run{131.709}{559.237}{MathItalic12}{11.955}{\char61\relax}
\Run{137.562}{559.237}{RomanRegular12}{11.835}{(}
\Run{142.023}{559.237}{MathItalic12}{11.955}{L}
\Run{149.988}{561.031}{RomanRegular8}{7.97}{1}
\Run{156.946}{559.237}{RomanRegular12}{11.835}{+}
\Run{168.095}{559.237}{MathSymbols10}{11.955}{\Glyph{Dot}}
\Run{173.415}{559.237}{MathSymbols10}{11.955}{\Glyph{Dot}}
\Run{178.723}{559.237}{MathSymbols10}{11.955}{\Glyph{Dot}}
\Run{184.269}{559.237}{RomanRegular12}{11.835}{+}
\Run{195.418}{559.237}{MathItalic12}{11.955}{L}
\Run{203.383}{561.031}{MathItalic8}{7.97}{k}
\Run{208.006}{561.031}{MathSymbols8}{7.97}{\Glyph{Minus}}
\Run{214.589}{561.031}{RomanRegular8}{7.97}{1}
\Run{219.323}{559.237}{RomanRegular12}{11.835}{)}
\Run{227.105}{559.237}{MathSymbols10}{11.955}{\Glyph{Arrow}}
\Run{242.384}{559.237}{MathSymbols10}{11.955}{\Glyph{Infinity}}
\Run{254.336}{559.237}{RomanRegular12}{11.835}{\Fit{189.848}{, the proportion of 4’s among the first}}
\Run{447.838}{559.237}{MathItalic12}{11.955}{N}
\Run{457.211}{561.031}{RomanRegular8}{7.97}{2}
\Run{461.443}{561.031}{MathItalic8}{7.97}{j}
\Run{465.333}{561.031}{MathSymbols8}{7.97}{\Glyph{Minus}}
\Run{471.916}{561.031}{RomanRegular8}{7.97}{1}
\Run{480.34}{559.237}{RomanRegular12}{11.835}{\Fit{56.776}{bases tends}}
\Run{74.88}{573.185}{RomanRegular12}{11.955}{\Fit{251.215}{to 1, while the proportion of 16’s among the first}}
\Run{329.992}{573.185}{MathItalic12}{11.955}{N}
\Run{339.316}{574.978}{RomanRegular8}{7.97}{2}
\Run{343.548}{574.978}{MathItalic8}{7.97}{j}
\Run{351.834}{573.185}{RomanRegular12}{11.955}{\Fit{139.697}{bases tends to 1. Therefore}}
\Run{216.506}{593.803}{MathItalic12}{11.955}{N}
\Run{225.88}{595.596}{RomanRegular8}{7.97}{2}
\Run{230.112}{595.596}{MathItalic8}{7.97}{j}
\Run{234.002}{595.596}{MathSymbols8}{7.97}{\Glyph{Minus}}
\Run{240.585}{595.596}{RomanRegular8}{7.97}{1}
\Run{247.309}{593.803}{RomanRegular12}{11.955}{\Fit{22.978}{log 2}}
\Run{348.121}{593.803}{MathItalic12}{11.955}{N}
\Run{357.495}{595.596}{RomanRegular8}{7.97}{2}
\Run{361.727}{595.596}{MathItalic8}{7.97}{j}
\Run{368.104}{593.803}{RomanRegular12}{11.955}{\Fit{22.978}{log 2}}
\Run{194.749}{601.89}{RomanRegular12}{11.955}{\Fit{16.259}{lim}}
\Run{274.787}{601.89}{RomanRegular12}{11.955}{=}
\Run{288.408}{593.803}{RomanRegular12}{11.955}{1}
\Run{326.36}{601.89}{RomanRegular12}{11.955}{\Fit{16.259}{lim}}
\Run{395.581}{601.89}{RomanRegular12}{11.955}{=}
\Run{409.203}{593.803}{RomanRegular12}{11.955}{1}
\Run{192.497}{608.82}{MathItalic8}{7.97}{j}
\Run{196.386}{608.82}{MathSymbols8}{7.97}{\Glyph{Arrow}}
\Run{204.859}{608.82}{MathSymbols8}{7.97}{\Glyph{Infinity}}
\Run{324.113}{608.82}{MathItalic8}{7.97}{j}
\Run{328.002}{608.82}{MathSymbols8}{7.97}{\Glyph{Arrow}}
\Run{336.475}{608.82}{MathSymbols8}{7.97}{\Glyph{Infinity}}
\Run{218.295}{610.091}{RomanRegular12}{11.955}{\Fit{14.968}{log}}
\Run{235.415}{610.091}{MathItalic12}{11.955}{B}
\Run{244.297}{611.884}{MathItalic8}{7.97}{N}
\Run{251.018}{613.099}{RomanRegular6}{5.978}{2}
\Run{254.67}{613.099}{MathItalic6}{5.978}{j}
\Run{258.078}{613.099}{MathSymbols6}{5.978}{\Glyph{Minus}}
\Run{263.834}{613.099}{RomanRegular6}{5.978}{1}
\Run{288.408}{610.091}{RomanRegular12}{11.955}{2}
\Run{295.456}{601.89}{MathItalic12}{11.955}{\char59\relax}
\Run{349.205}{610.091}{RomanRegular12}{11.955}{\Fit{14.968}{log}}
\Run{366.325}{610.091}{MathItalic12}{11.955}{B}
\Run{375.206}{611.884}{MathItalic8}{7.97}{N}
\Run{381.927}{613.099}{RomanRegular6}{5.978}{2}
\Run{385.579}{613.099}{MathItalic6}{5.978}{j}
\Run{409.203}{610.091}{RomanRegular12}{11.955}{4}
\Run{416.251}{601.89}{MathItalic12}{11.955}{\char58\relax}
\Run{74.88}{632.15}{RomanRegular12}{12.074}{\Fit{74.995}{Every ratio in}}
\Run{154.98}{632.15}{RomanRegular12}{11.955}{(}
\Run{159.535}{632.15}{RomanRegular12}{11.955}{\Fit{11.716}{48}}
\Run{171.251}{632.15}{RomanRegular12}{11.955}{)}
\Run{180.856}{632.15}{RomanRegular12}{12.074}{\Fit{74.873}{lies between 1}}
\Run{255.735}{632.15}{MathItalic12}{11.955}{\char61\relax}
\Run{261.588}{632.15}{RomanRegular12}{12.074}{\Fit{41.327}{4 and 1}}
\Run{302.897}{632.15}{MathItalic12}{11.955}{\char61\relax}
\Run{308.75}{632.15}{RomanRegular12}{12.074}{\Fit{53.801}{2, proving}}
\Run{367.761}{632.15}{RomanRegular12}{11.955}{(}
\Run{372.316}{632.15}{RomanRegular12}{11.955}{\Fit{11.716}{45}}
\Run{384.032}{632.15}{RomanRegular12}{11.955}{)}
\Run{388.571}{632.15}{RomanRegular12}{12.074}{\Fit{59.618}{. Equation}}
\Run{453.297}{632.15}{RomanRegular12}{11.955}{(}
\Run{457.852}{632.15}{RomanRegular12}{11.955}{\Fit{11.716}{47}}
\Run{469.568}{632.15}{RomanRegular12}{11.955}{)}
\Run{479.173}{632.15}{RomanRegular12}{12.074}{\Fit{57.96}{also proves}}
\Run{74.88}{646.098}{RomanRegular12}{12.009}{\Fit{245.176}{nonatomicity. The support can be covered by 2}}
\Run{320.026}{641.759}{MathItalic8}{7.97}{n}
\Run{329.55}{646.098}{RomanRegular12}{12.009}{\Fit{145.924}{intervals of length at most 2}}
\Run{475.445}{646.098}{MathItalic12}{11.955}{\char61\relax}
\Run{481.298}{646.098}{RomanRegular12}{12.009}{\Fit{10.507}{(3}}
\Run{491.797}{646.098}{MathItalic12}{11.955}{B}
\Run{500.69}{647.891}{MathItalic8}{7.97}{n}
\Run{506.326}{646.098}{RomanRegular12}{12.009}{\Fit{30.796}{), and}}
\Run{74.88}{660.045}{MathItalic12}{11.955}{B}
\Run{83.772}{661.839}{MathItalic8}{7.97}{n}
\Run{92.73}{660.045}{MathSymbols10}{11.955}{\Glyph{Geq}}
\Run{105.355}{660.045}{RomanRegular12}{11.955}{4}
\Run{111.202}{655.707}{MathItalic8}{7.97}{n}
\Run{116.838}{660.045}{RomanRegular12}{11.955}{\Fit{59.178}{; hence dim}}
\Run{176.077}{661.839}{MathItalic8}{7.97}{H}
\Run{186.138}{660.045}{RomanRegular12}{11.955}{\Fit{24.126}{supp}}
\Run{212.26}{660.045}{MathItalic12}{11.955}{\char22\relax}
\Run{222.613}{660.045}{MathSymbols10}{11.955}{\Glyph{Leq}}
\Run{235.238}{660.045}{RomanRegular12}{11.955}{1}
\Run{241.096}{660.045}{MathItalic12}{11.955}{\char61\relax}
\Run{246.954}{660.045}{RomanRegular12}{11.955}{\Fit{23.492}{2, so}}
\Run{274.344}{660.045}{MathItalic12}{11.955}{\char22\relax}
\Run{285.283}{660.045}{RomanRegular12}{11.955}{\Fit{55.424}{is singular.}}
\Run{86.238}{673.993}{RomanRegular12}{11.955}{\Fit{299.31}{We next establish spectrality, including completeness. Put}}
\Run{178.412}{685.24}{LargeSymbols}{9.963}{\Glyph{LeftBraceTop}}
\Run{300.059}{685.24}{LargeSymbols}{9.963}{\Glyph{RightBraceTop}}
\Run{391.381}{685.638}{LargeSymbols}{9.963}{\Glyph{LeftParenTop}}
\Run{449.135}{685.638}{LargeSymbols}{9.963}{\Glyph{RightParenTop}}
\Run{192.05}{693.21}{MathItalic8}{7.97}{n}
\Run{404.881}{693.21}{MathItalic8}{7.97}{n}
\Run{178.412}{694.206}{LargeSymbols}{9.963}{\Glyph{LeftBraceMiddle}}
\Run{300.059}{694.206}{LargeSymbols}{9.963}{\Glyph{RightBraceMiddle}}
\Run{187.424}{696.199}{LargeSymbols}{9.963}{\Glyph{SumDisplay}}
\Run{400.255}{696.199}{LargeSymbols}{9.963}{\Glyph{SumDisplay}}
\Run{428.035}{698.074}{MathItalic12}{11.955}{\char34\relax}
\Run{433.513}{699.867}{MathItalic8}{7.97}{j}
\Run{391.381}{703.571}{LargeSymbols}{9.963}{\Glyph{LeftParenBottom}}
\Run{449.135}{703.571}{LargeSymbols}{9.963}{\Glyph{RightParenBottom}}
\Run{459.845}{706.161}{MathItalic12}{11.955}{\char58\relax}
\Run{148.904}{706.161}{RomanRegular12}{11.955}{Λ}
\Run{157.029}{707.955}{MathItalic8}{7.97}{n}
\Run{165.986}{706.161}{RomanRegular12}{11.955}{=}
\Run{203.964}{706.161}{MathItalic12}{11.955}{\char96\relax}
\Run{208.876}{707.955}{MathItalic8}{7.97}{j}
\Run{213.258}{706.161}{MathItalic12}{11.955}{B}
\Run{222.151}{707.955}{MathItalic8}{7.97}{j}
\Run{226.04}{707.955}{MathSymbols8}{7.97}{\Glyph{Minus}}
\Run{232.624}{707.955}{RomanRegular8}{7.97}{1}
\Run{240.675}{706.161}{RomanRegular12}{11.955}{:}
\Run{247.25}{706.161}{MathItalic12}{11.955}{\char96\relax}
\Run{252.16}{707.955}{MathItalic8}{7.97}{j}
\Run{259.863}{706.161}{MathSymbols10}{11.955}{\Glyph{In}}
\Run{271.161}{706.161}{MathSymbols10}{11.955}{\Glyph{LeftBrace}}
\Run{277.138}{706.161}{RomanRegular12}{11.955}{0}
\Run{282.996}{706.161}{MathItalic12}{11.955}{\char59\relax}
\Run{288.233}{706.161}{RomanRegular12}{11.955}{1}
\Run{294.091}{706.161}{MathSymbols10}{11.955}{\Glyph{RightBrace}}
\Run{339.564}{706.161}{MathItalic12}{11.955}{\char22\relax}
\Run{346.606}{707.955}{MathItalic8}{7.97}{n}
\Run{355.563}{706.161}{RomanRegular12}{11.955}{\Fit{33.738}{= Law}}
\Run{178.412}{712.139}{LargeSymbols}{9.963}{\Glyph{LeftBraceBottom}}
\Run{300.059}{712.139}{LargeSymbols}{9.963}{\Glyph{RightBraceBottom}}
\Run{310.907}{706.161}{MathItalic12}{11.955}{\char59\relax}
\Run{417.991}{714.362}{RomanRegular12}{11.955}{2}
\Run{423.849}{714.362}{MathItalic12}{11.955}{B}
\Run{432.737}{716.155}{MathItalic8}{7.97}{j}
\Run{436.626}{716.155}{MathSymbols8}{7.97}{\Glyph{Minus}}
\Run{443.21}{716.155}{RomanRegular8}{7.97}{1}
\Run{187.267}{718.072}{MathItalic8}{7.97}{j}
\Run{191.156}{718.072}{RomanRegular8}{7.97}{\Fit{10.815}{=1}}
\Run{400.098}{718.072}{MathItalic8}{7.97}{j}
\Run{403.987}{718.072}{RomanRegular8}{7.97}{\Fit{10.815}{=1}}
\Rule{180.376}{207.938}{6.083}{0.398}
\Rule{224.75}{203.555}{5.853}{0.398}
\Rule{260.953}{196.847}{6.083}{0.398}
\Rule{305.327}{203.555}{5.853}{0.398}
\Rule{216.379}{272.877}{29.949}{0.398}
\Rule{329.612}{272.877}{29.949}{0.398}
\Rule{303.959}{325.117}{29.949}{0.398}
\Rule{352.239}{325.117}{20.382}{0.398}
\Rule{227.838}{395.101}{29.949}{0.398}
\Rule{274.789}{395.101}{19.128}{0.398}
\Rule{312.249}{395.101}{29.949}{0.398}
\Rule{360.528}{395.101}{20.382}{0.398}
\Rule{176.334}{532.418}{6.083}{0.398}
\Rule{255.185}{528.034}{31.941}{0.398}
\Rule{316.978}{521.326}{6.083}{0.398}
\Rule{399.277}{528.034}{31.941}{0.398}
\Rule{216.506}{599.101}{53.764}{0.398}
\Rule{288.408}{599.101}{5.853}{0.398}
\Rule{348.121}{599.101}{42.944}{0.398}
\Rule{409.203}{599.101}{5.853}{0.398}
\Rule{417.991}{703.372}{29.949}{0.398}
\EndPage

% Original PDF page 17
\BeginPage
\Run{225.652}{60.932}{RomanRegular9}{8.966}{\Fit{160.687}{POINTWISE-DIMENSION RIGIDITY}}
\Run{527.9}{60.932}{RomanRegular9}{8.966}{\Fit{9.217}{17}}
\Run{74.88}{84.842}{RomanRegular12}{12.074}{\Fit{7.951}{If}}
\Run{86.935}{84.842}{MathItalic12}{11.955}{\char21\relax}
\Run{97.42}{84.842}{MathSymbols10}{11.955}{\Glyph{NegationSlash}}
\Run{97.42}{84.842}{RomanRegular12}{12.074}{=}
\Run{110.364}{84.842}{MathItalic12}{11.955}{\char21\relax}
\Run{117.192}{80.504}{MathSymbols8}{7.97}{\Glyph{Prime}}
\Run{124.086}{84.842}{RomanRegular12}{12.074}{\Fit{42.363}{are in Λ}}
\Run{166.443}{86.635}{MathItalic8}{7.97}{n}
\Run{172.079}{84.842}{RomanRegular12}{12.074}{\Fit{26.706}{, and}}
\Run{202.881}{84.842}{MathItalic12}{11.955}{j}
\Run{212.496}{84.842}{RomanRegular12}{12.074}{\Fit{229.887}{is their first differing frequency digit, then (}}
\Run{442.367}{84.842}{MathItalic12}{11.955}{\char21\relax}
\Run{451.979}{84.842}{MathSymbols10}{11.955}{\Glyph{Minus}}
\Run{464.078}{84.842}{MathItalic12}{11.955}{\char21\relax}
\Run{470.905}{80.504}{MathSymbols8}{7.97}{\Glyph{Prime}}
\Run{473.7}{84.842}{RomanRegular12}{12.074}{)}
\Run{478.343}{84.842}{MathItalic12}{11.955}{\char61\relax}
\Run{484.201}{84.842}{MathItalic12}{11.955}{B}
\Run{493.089}{86.635}{MathItalic8}{7.97}{j}
\Run{496.978}{86.635}{MathSymbols8}{7.97}{\Glyph{Minus}}
\Run{503.562}{86.635}{RomanRegular8}{7.97}{1}
\Run{512.391}{84.842}{RomanRegular12}{12.074}{\Fit{24.73}{is an}}
\Run{74.88}{98.79}{RomanRegular12}{11.955}{\Fit{127.538}{odd integer because each}}
\Run{206.316}{98.79}{MathItalic12}{11.955}{b}
\Run{211.289}{100.583}{MathItalic8}{7.97}{i}
\Run{218.572}{98.79}{RomanRegular12}{11.955}{\Fit{63.135}{is even. The}}
\Run{285.617}{98.79}{MathItalic12}{11.955}{j}
\Run{291.128}{98.79}{RomanRegular12}{11.955}{\Fit{98.379}{th Fourier factor of}}
\Run{393.417}{98.79}{MathItalic12}{11.955}{\char22\relax}
\Run{400.443}{100.583}{MathItalic8}{7.97}{n}
\Run{409.982}{98.79}{RomanRegular12}{11.955}{\Fit{45.334}{vanishes:}}
\Run{247.501}{112.191}{LargeSymbols}{9.963}{\Glyph{LeftParenBig}}
\Run{238.46}{115.66}{RomanRegular12}{11.955}{1}
\Run{253.451}{123.748}{RomanRegular12}{11.955}{\Fit{17.622}{1 +}}
\Run{273.727}{123.748}{MathItalic12}{11.955}{e}
\Run{279.147}{118.812}{MathSymbols8}{7.97}{\Glyph{Minus}}
\Run{285.73}{118.812}{MathItalic8}{7.97}{\char25\relax}
\Run{290.879}{118.812}{MathItalic8}{7.97}{i}
\Run{293.764}{118.812}{RomanRegular8}{7.97}{(}
\Run{297.056}{118.812}{MathItalic8}{7.97}{\char21\relax}
\Run{301.997}{118.812}{MathSymbols8}{7.97}{\Glyph{Minus}}
\Run{308.581}{118.812}{MathItalic8}{7.97}{\char21\relax}
\Run{313.525}{115.999}{MathSymbols6}{5.978}{\Glyph{Prime}}
\Run{316.21}{118.812}{RomanRegular8}{7.97}{)}
\Run{319.502}{118.812}{MathItalic8}{7.97}{\char61\relax}
\Run{323.734}{118.812}{MathItalic8}{7.97}{B}
\Run{330.125}{120.027}{MathItalic6}{5.978}{j}
\Run{333.532}{120.027}{MathSymbols6}{5.978}{\Glyph{Minus}}
\Run{339.289}{120.027}{RomanRegular6}{5.978}{1}
\Run{343.935}{112.191}{LargeSymbols}{9.963}{\Glyph{RightParenBig}}
\Run{353.205}{123.748}{RomanRegular12}{11.955}{\Fit{18.291}{= 0}}
\Run{371.496}{123.748}{MathItalic12}{11.955}{\char58\relax}
\Run{238.46}{131.949}{RomanRegular12}{11.955}{2}
\Run{74.458}{147.318}{RomanRegular12}{12.056}{\Fit{56.476}{Thus the 2}}
\Run{130.932}{142.98}{MathItalic8}{7.97}{n}
\Run{140.464}{147.318}{RomanRegular12}{12.056}{\Fit{137.099}{exponentials indexed by Λ}}
\Run{277.551}{149.112}{MathItalic8}{7.97}{n}
\Run{287.083}{147.318}{RomanRegular12}{12.056}{\Fit{181.623}{form an orthonormal basis of the 2}}
\Run{468.659}{142.98}{MathItalic8}{7.97}{n}
\Run{474.295}{147.318}{RomanRegular12}{12.056}{\Fit{62.823}{-point space}}
\Run{74.88}{161.266}{MathItalic12}{11.955}{L}
\Run{82.844}{156.928}{RomanRegular8}{7.97}{2}
\Run{87.576}{161.266}{RomanRegular12}{11.955}{(}
\Run{92.131}{161.266}{MathItalic12}{11.955}{\char22\relax}
\Run{99.171}{163.059}{MathItalic8}{7.97}{n}
\Run{104.808}{161.266}{RomanRegular12}{11.955}{\Fit{154.557}{). They are also orthogonal in}}
\Run{263.274}{161.266}{MathItalic12}{11.955}{L}
\Run{271.195}{156.928}{RomanRegular8}{7.97}{2}
\Run{275.927}{161.266}{RomanRegular12}{11.955}{(}
\Run{280.482}{161.266}{MathItalic12}{11.955}{\char22\relax}
\Run{287.524}{161.266}{RomanRegular12}{11.955}{\Fit{22.177}{), so}}
\Run{313.61}{161.266}{MathSymbols10}{11.955}{\Glyph{LeftBrace}}
\Run{319.587}{161.266}{MathItalic12}{11.955}{e}
\Run{325.004}{163.059}{MathItalic8}{7.97}{\char21\relax}
\Run{333.763}{161.266}{RomanRegular12}{11.955}{:}
\Run{340.338}{161.266}{MathItalic12}{11.955}{\char21\relax}
\Run{350.476}{161.266}{MathSymbols10}{11.955}{\Glyph{In}}
\Run{361.774}{161.266}{RomanRegular12}{11.955}{Λ}
\Run{369.904}{161.266}{MathSymbols10}{11.955}{\Glyph{RightBrace}}
\Run{379.791}{161.266}{RomanRegular12}{11.955}{\Fit{129.188}{is an orthonormal family.}}
\Run{86.413}{175.214}{RomanRegular12}{11.955}{\Fit{203.442}{To prove completeness, observe that for}}
\Run{293.764}{175.214}{MathItalic12}{11.955}{\char21\relax}
\Run{303.902}{175.214}{MathSymbols10}{11.955}{\Glyph{In}}
\Run{315.2}{175.214}{RomanRegular12}{11.955}{Λ}
\Run{323.305}{177.007}{MathItalic8}{7.97}{n}
\Run{328.942}{175.214}{RomanRegular12}{11.955}{,}
\Run{294.612}{188.983}{MathItalic8}{7.97}{n}
\Run{289.986}{191.972}{LargeSymbols}{9.963}{\Glyph{SumDisplay}}
\Run{245.267}{201.935}{RomanRegular12}{11.955}{0}
\Run{254.449}{201.935}{MathSymbols10}{11.955}{\Glyph{Leq}}
\Run{267.061}{201.935}{MathItalic12}{11.955}{\char21\relax}
\Run{277.211}{201.935}{MathSymbols10}{11.955}{\Glyph{Leq}}
\Run{306.526}{201.935}{MathItalic12}{11.955}{B}
\Run{315.418}{203.728}{MathItalic8}{7.97}{j}
\Run{319.307}{203.728}{MathSymbols8}{7.97}{\Glyph{Minus}}
\Run{325.891}{203.728}{RomanRegular8}{7.97}{1}
\Run{333.942}{201.935}{MathSymbols10}{11.955}{\Glyph{Leq}}
\Run{347.757}{193.847}{MathItalic12}{11.955}{B}
\Run{356.65}{195.64}{MathItalic8}{7.97}{n}
\Run{352.095}{210.135}{RomanRegular12}{11.955}{3}
\Run{363.482}{201.935}{MathItalic12}{11.955}{\char58\relax}
\Run{289.829}{213.846}{MathItalic8}{7.97}{j}
\Run{293.718}{213.846}{RomanRegular8}{7.97}{\Fit{10.815}{=1}}
\Run{74.88}{232.375}{RomanRegular12}{11.967}{\Fit{14.495}{By}}
\Run{93.388}{232.375}{RomanRegular12}{11.955}{(}
\Run{97.943}{232.375}{RomanRegular12}{11.955}{\Fit{11.716}{46}}
\Run{109.659}{232.375}{RomanRegular12}{11.955}{)}
\Run{114.199}{232.375}{RomanRegular12}{11.967}{\Fit{70.497}{, the phases 2}}
\Run{184.688}{232.375}{MathItalic12}{11.955}{\char25\relax}
\Run{191.754}{232.375}{MathItalic12}{11.955}{\char21\relax}
\Run{198.58}{232.375}{MathItalic12}{11.955}{T}
\Run{205.447}{234.168}{MathItalic8}{7.97}{n}
\Run{214.987}{232.375}{RomanRegular12}{11.967}{\Fit{163.287}{lie in an arc of length at most 4}}
\Run{378.24}{232.375}{MathItalic12}{11.955}{\char25\relax}
\Run{385.306}{232.375}{MathItalic12}{11.955}{\char61\relax}
\Run{391.162}{232.375}{RomanRegular12}{11.967}{\Fit{146.193}{9. Consequently, the Fourier}}
\Run{74.88}{246.323}{RomanRegular12}{11.955}{\Fit{125.279}{transform of the tail law}}
\Run{204.056}{246.323}{MathItalic12}{11.955}{\char26\relax}
\Run{210.074}{248.116}{MathItalic8}{7.97}{n}
\Run{219.031}{246.323}{RomanRegular12}{11.955}{\Fit{38.388}{= Law(}}
\Run{257.419}{246.323}{MathItalic12}{11.955}{T}
\Run{264.269}{248.116}{MathItalic8}{7.97}{n}
\Run{269.906}{246.323}{RomanRegular12}{11.955}{\Fit{148.089}{) obeys the uniform estimate}}
\Run{223.918}{266.291}{RomanRegular12}{11.955}{\Fit{13.33}{inf}}
\Run{517.706}{266.291}{RomanRegular12}{11.955}{\Fit{20.826}{(49)}}
\Run{223.027}{273.281}{MathItalic8}{7.97}{n}
\Run{228.168}{273.281}{MathSymbols8}{7.97}{\Glyph{Geq}}
\Run{234.751}{273.281}{RomanRegular8}{7.97}{1}
\Run{244.668}{266.291}{RomanRegular12}{11.955}{\Fit{13.33}{inf}}
\Run{240.978}{273.642}{MathItalic8}{7.97}{\char21\relax}
\Run{245.919}{273.642}{MathSymbols8}{7.97}{\Glyph{In}}
\Run{251.562}{273.642}{RomanRegular8}{7.97}{Λ}
\Run{257.436}{274.639}{MathItalic6}{5.978}{n}
\Run{264.527}{266.291}{MathSymbols10}{11.955}{\Glyph{VerticalBar}}
\Run{269.075}{265.433}{LargeSymbols}{9.963}{\Glyph{WideHat}}
\Run{267.848}{266.291}{MathItalic12}{11.955}{\char26\relax}
\Run{273.886}{268.085}{MathItalic8}{7.97}{n}
\Run{279.522}{266.291}{RomanRegular12}{11.955}{(}
\Run{284.077}{266.291}{MathItalic12}{11.955}{\char21\relax}
\Run{290.903}{266.291}{RomanRegular12}{11.955}{)}
\Run{295.458}{266.291}{MathSymbols10}{11.955}{\Glyph{VerticalBar}}
\Run{302.105}{266.291}{MathSymbols10}{11.955}{\Glyph{Geq}}
\Run{314.718}{266.291}{RomanRegular12}{11.955}{\Fit{26.086}{cos(2}}
\Run{340.804}{266.291}{MathItalic12}{11.955}{\char25\relax}
\Run{347.87}{266.291}{MathItalic12}{11.955}{\char61\relax}
\Run{353.728}{266.291}{RomanRegular12}{11.955}{\Fit{10.413}{9)}}
\Run{367.465}{266.291}{MathItalic12}{11.955}{\char62\relax}
\Run{379.898}{266.291}{RomanRegular12}{11.955}{0}
\Run{385.756}{266.291}{MathItalic12}{11.955}{\char58\relax}
\Run{74.88}{292.127}{RomanRegular12}{12.074}{\Fit{17.413}{Let}}
\Run{96.772}{292.127}{MathItalic12}{11.955}{g}
\Run{107.113}{292.127}{MathSymbols10}{11.955}{\Glyph{In}}
\Run{119.403}{292.127}{MathItalic12}{11.955}{L}
\Run{127.359}{287.788}{RomanRegular8}{7.97}{2}
\Run{132.091}{292.127}{RomanRegular12}{12.074}{(}
\Run{136.734}{292.127}{MathItalic12}{11.955}{\char22\relax}
\Run{143.777}{292.127}{RomanRegular12}{12.074}{\Fit{128.747}{) be orthogonal to every}}
\Run{276.968}{292.127}{MathItalic12}{11.955}{e}
\Run{282.393}{293.92}{MathItalic8}{7.97}{\char21\relax}
\Run{287.831}{292.127}{RomanRegular12}{12.074}{\Fit{44.936}{, and let}}
\Run{337.245}{292.127}{MathItalic12}{11.955}{g}
\Run{342.85}{293.92}{MathItalic8}{7.97}{n}
\Run{352.969}{292.127}{RomanRegular12}{12.074}{\Fit{184.171}{be its conditional expectation with}}
\Run{74.88}{306.075}{RomanRegular12}{12.074}{\Fit{96.433}{respect to the first}}
\Run{175.218}{306.075}{MathItalic12}{11.955}{n}
\Run{186.115}{306.075}{RomanRegular12}{12.074}{\Fit{155.685}{digits, viewed as a function of}}
\Run{345.698}{306.075}{MathItalic12}{11.955}{X}
\Run{356.353}{306.075}{RomanRegular12}{12.074}{\Fit{143.576}{. The finite Fourier basis of}}
\Run{503.827}{306.075}{MathItalic12}{11.955}{L}
\Run{511.792}{301.736}{RomanRegular8}{7.97}{2}
\Run{516.524}{306.075}{RomanRegular12}{12.074}{(}
\Run{521.167}{306.075}{MathItalic12}{11.955}{\char22\relax}
\Run{528.21}{307.868}{MathItalic8}{7.97}{n}
\Run{533.847}{306.075}{RomanRegular12}{12.074}{)}
\Run{74.88}{320.022}{RomanRegular12}{11.955}{\Fit{27.318}{and (}}
\Run{102.198}{320.022}{RomanRegular12}{11.955}{\Fit{11.716}{49}}
\Run{113.914}{320.022}{RomanRegular12}{11.955}{\Fit{32.853}{) yield}}
\Run{202.449}{326.143}{LargeSymbols}{9.963}{\Glyph{SumDisplay}}
\Run{222.415}{336.105}{MathSymbols10}{11.955}{\Glyph{VerticalBar}}
\Run{225.739}{336.105}{MathSymbols10}{11.955}{\Glyph{LeftAngle}}
\Run{230.389}{336.105}{MathItalic12}{11.955}{g}
\Run{235.99}{337.899}{MathItalic8}{7.97}{n}
\Run{241.627}{336.105}{MathItalic12}{11.955}{\char59\relax}
\Run{246.875}{336.105}{MathItalic12}{11.955}{e}
\Run{252.296}{337.899}{MathItalic8}{7.97}{\char21\relax}
\Run{257.734}{336.105}{MathSymbols10}{11.955}{\Glyph{RightAngle}}
\Run{262.384}{338.109}{MathItalic8}{7.97}{L}
\Run{268.143}{335.84}{RomanRegular6}{5.978}{2}
\Run{272.294}{338.109}{RomanRegular8}{7.97}{(}
\Run{275.586}{338.109}{MathItalic8}{7.97}{\char22\relax}
\Run{280.679}{338.109}{RomanRegular8}{7.97}{)}
\Run{284.473}{336.105}{MathSymbols10}{11.955}{\Glyph{VerticalBar}}
\Run{287.794}{331.169}{RomanRegular8}{7.97}{2}
\Run{295.847}{336.105}{MathSymbols10}{11.955}{\Glyph{Geq}}
\Run{308.472}{336.105}{RomanRegular12}{11.955}{\Fit{15.673}{cos}}
\Run{324.139}{331.169}{RomanRegular8}{7.97}{2}
\Run{328.871}{336.105}{RomanRegular12}{11.955}{\Fit{10.413}{(2}}
\Run{339.284}{336.105}{MathItalic12}{11.955}{\char25\relax}
\Run{346.35}{336.105}{MathItalic12}{11.955}{\char61\relax}
\Run{352.208}{336.105}{RomanRegular12}{11.955}{\Fit{10.413}{9)}}
\Run{364.605}{336.105}{MathSymbols10}{11.955}{\Glyph{Norm}}
\Run{370.583}{336.105}{MathItalic12}{11.955}{g}
\Run{376.18}{337.899}{MathItalic8}{7.97}{n}
\Run{381.816}{336.105}{MathSymbols10}{11.955}{\Glyph{Norm}}
\Run{387.793}{331.169}{RomanRegular8}{7.97}{2}
\Run{387.793}{339.061}{MathItalic8}{7.97}{L}
\Run{393.553}{336.792}{RomanRegular6}{5.978}{2}
\Run{397.704}{339.061}{RomanRegular8}{7.97}{(}
\Run{400.996}{339.061}{MathItalic8}{7.97}{\char22\relax}
\Run{406.089}{339.061}{RomanRegular8}{7.97}{)}
\Run{409.883}{336.105}{MathItalic12}{11.955}{\char58\relax}
\Run{198.866}{348.438}{MathItalic8}{7.97}{\char21\relax}
\Run{203.807}{348.438}{MathSymbols8}{7.97}{\Glyph{In}}
\Run{209.45}{348.438}{RomanRegular8}{7.97}{Λ}
\Run{215.324}{349.434}{MathItalic6}{5.978}{n}
\Run{74.88}{363.242}{RomanRegular12}{11.907}{\Fit{203.107}{On the other hand, the orthogonality of}}
\Run{281.83}{363.242}{MathItalic12}{11.955}{g}
\Run{291.762}{363.242}{RomanRegular12}{11.907}{\Fit{40.998}{to every}}
\Run{336.649}{363.242}{MathItalic12}{11.955}{e}
\Run{342.074}{365.036}{MathItalic8}{7.97}{\char21\relax}
\Run{347.512}{363.242}{RomanRegular12}{11.907}{\Fit{189.836}{, together with Bessel’s inequality for}}
\Run{74.88}{377.19}{RomanRegular12}{11.955}{\Fit{119.038}{the orthonormal family}}
\Run{197.827}{377.19}{MathSymbols10}{11.955}{\Glyph{LeftBrace}}
\Run{203.805}{377.19}{MathItalic12}{11.955}{e}
\Run{209.197}{378.983}{MathItalic8}{7.97}{\char21\relax}
\Run{217.956}{377.19}{RomanRegular12}{11.955}{:}
\Run{224.531}{377.19}{MathItalic12}{11.955}{\char21\relax}
\Run{234.681}{377.19}{MathSymbols10}{11.955}{\Glyph{In}}
\Run{245.967}{377.19}{RomanRegular12}{11.955}{Λ}
\Run{254.094}{378.983}{MathItalic8}{7.97}{n}
\Run{259.73}{377.19}{MathSymbols10}{11.955}{\Glyph{RightBrace}}
\Run{269.605}{377.19}{RomanRegular12}{11.955}{\Fit{20.168}{give}}
\Run{185.932}{388.192}{LargeSymbols}{9.963}{\Glyph{SumDisplay}}
\Run{273.25}{388.192}{LargeSymbols}{9.963}{\Glyph{SumDisplay}}
\Run{205.898}{398.155}{MathSymbols10}{11.955}{\Glyph{VerticalBar}}
\Run{209.222}{398.155}{MathSymbols10}{11.955}{\Glyph{LeftAngle}}
\Run{213.872}{398.155}{MathItalic12}{11.955}{g}
\Run{219.474}{399.948}{MathItalic8}{7.97}{n}
\Run{225.11}{398.155}{MathItalic12}{11.955}{\char59\relax}
\Run{230.358}{398.155}{MathItalic12}{11.955}{e}
\Run{235.78}{399.948}{MathItalic8}{7.97}{\char21\relax}
\Run{241.218}{398.155}{MathSymbols10}{11.955}{\Glyph{RightAngle}}
\Run{245.869}{398.155}{MathSymbols10}{11.955}{\Glyph{VerticalBar}}
\Run{249.188}{393.219}{RomanRegular8}{7.97}{2}
\Run{257.241}{398.155}{RomanRegular12}{11.955}{=}
\Run{293.216}{398.155}{MathSymbols10}{11.955}{\Glyph{VerticalBar}}
\Run{296.54}{398.155}{MathSymbols10}{11.955}{\Glyph{LeftAngle}}
\Run{301.19}{398.155}{MathItalic12}{11.955}{g}
\Run{306.791}{399.948}{MathItalic8}{7.97}{n}
\Run{315.084}{398.155}{MathSymbols10}{11.955}{\Glyph{Minus}}
\Run{327.039}{398.155}{MathItalic12}{11.955}{g}
\Run{333.077}{398.155}{MathItalic12}{11.955}{\char59\relax}
\Run{338.325}{398.155}{MathItalic12}{11.955}{e}
\Run{343.743}{399.948}{MathItalic8}{7.97}{\char21\relax}
\Run{349.181}{398.155}{MathSymbols10}{11.955}{\Glyph{RightAngle}}
\Run{353.832}{398.155}{MathSymbols10}{11.955}{\Glyph{VerticalBar}}
\Run{357.152}{393.219}{RomanRegular8}{7.97}{2}
\Run{365.205}{398.155}{MathSymbols10}{11.955}{\Glyph{Leq}}
\Run{377.83}{398.155}{MathSymbols10}{11.955}{\Glyph{Norm}}
\Run{383.807}{398.155}{MathItalic12}{11.955}{g}
\Run{389.407}{399.948}{MathItalic8}{7.97}{n}
\Run{397.7}{398.155}{MathSymbols10}{11.955}{\Glyph{Minus}}
\Run{409.655}{398.155}{MathItalic12}{11.955}{g}
\Run{415.693}{398.155}{MathSymbols10}{11.955}{\Glyph{Norm}}
\Run{421.667}{393.219}{RomanRegular8}{7.97}{2}
\Run{421.667}{401.11}{RomanRegular8}{7.97}{2}
\Run{426.399}{398.155}{MathItalic12}{11.955}{\char58\relax}
\Run{182.349}{410.487}{MathItalic8}{7.97}{\char21\relax}
\Run{187.29}{410.487}{MathSymbols8}{7.97}{\Glyph{In}}
\Run{192.933}{410.487}{RomanRegular8}{7.97}{Λ}
\Run{198.807}{411.484}{MathItalic6}{5.978}{n}
\Run{269.667}{410.487}{MathItalic8}{7.97}{\char21\relax}
\Run{274.608}{410.487}{MathSymbols8}{7.97}{\Glyph{In}}
\Run{280.251}{410.487}{RomanRegular8}{7.97}{Λ}
\Run{286.125}{411.484}{MathItalic6}{5.978}{n}
\Run{74.446}{428.972}{RomanRegular12}{11.835}{\Fit{215.693}{As the digits are uniquely recoverable from}}
\Run{293.801}{428.972}{MathItalic12}{11.955}{X}
\Run{308.144}{428.972}{RomanRegular12}{11.835}{\Fit{77.244}{on the support,}}
\Run{389.109}{428.972}{MathItalic12}{11.955}{g}
\Run{394.714}{430.765}{MathItalic8}{7.97}{n}
\Run{403.671}{428.972}{MathSymbols10}{11.955}{\Glyph{Arrow}}
\Run{418.95}{428.972}{MathItalic12}{11.955}{g}
\Run{428.669}{428.972}{RomanRegular12}{11.835}{\Fit{9.56}{in}}
\Run{441.917}{428.972}{MathItalic12}{11.955}{L}
\Run{449.882}{424.633}{RomanRegular8}{7.97}{2}
\Run{454.614}{428.972}{RomanRegular12}{11.835}{(}
\Run{459.075}{428.972}{MathItalic12}{11.955}{\char22\relax}
\Run{466.118}{428.972}{RomanRegular12}{11.835}{\Fit{71.011}{), and the two}}
\Run{74.88}{442.919}{RomanRegular12}{11.955}{\Fit{90.465}{inequalities imply}}
\Run{169.254}{442.919}{MathItalic12}{11.955}{g}
\Run{178.603}{442.919}{RomanRegular12}{11.955}{\Fit{219.82}{= 0. This proves completeness and hence (}}
\Run{398.424}{442.919}{RomanRegular12}{11.955}{\Fit{11.716}{44}}
\Run{410.14}{442.919}{RomanRegular12}{11.955}{\Fit{7.807}{).}}
\Run{86.835}{456.867}{RomanRegular12}{11.835}{\Fit{107.858}{Finally, given a prefix}}
\Run{198.036}{456.867}{MathItalic12}{11.955}{w}
\Run{206.725}{456.867}{RomanRegular12}{11.835}{\Fit{101.532}{, independence gives}}
\Run{311.627}{456.867}{RomanRegular12}{11.955}{\Fit{21.304}{Law}}
\Run{333.027}{456.867}{RomanRegular12}{11.835}{(}
\Run{337.488}{456.867}{MathItalic12}{11.955}{X}
\Run{351.464}{456.867}{MathSymbols10}{11.955}{\Glyph{VerticalBar}}
\Run{358.111}{456.867}{MathItalic12}{11.955}{\char34\relax}
\Run{363.584}{458.66}{RomanRegular8}{7.97}{1}
\Run{371.637}{456.867}{RomanRegular12}{11.835}{=}
\Run{383.88}{456.867}{MathItalic12}{11.955}{w}
\Run{392.248}{458.66}{RomanRegular8}{7.97}{1}
\Run{396.98}{456.867}{MathItalic12}{11.955}{\char59\relax}
\Run{402.228}{456.867}{MathItalic12}{11.955}{\char58\relax}
\Run{407.465}{456.867}{MathItalic12}{11.955}{\char58\relax}
\Run{412.713}{456.867}{MathItalic12}{11.955}{\char58\relax}
\Run{417.961}{456.867}{MathItalic12}{11.955}{\char59\relax}
\Run{423.198}{456.867}{MathItalic12}{11.955}{\char34\relax}
\Run{428.679}{458.66}{MathItalic8}{7.97}{n}
\Run{437.636}{456.867}{RomanRegular12}{11.835}{=}
\Run{449.88}{456.867}{MathItalic12}{11.955}{w}
\Run{458.248}{458.66}{MathItalic8}{7.97}{n}
\Run{463.884}{456.867}{RomanRegular12}{11.835}{\Fit{24.498}{) = (}}
\Run{488.371}{456.867}{MathItalic12}{11.955}{T}
\Run{495.232}{458.66}{MathItalic8}{7.97}{s}
\Run{499.148}{459.657}{MathItalic6}{5.978}{n}
\Run{503.751}{459.657}{MathItalic6}{5.978}{\char59\relax}
\Run{506.022}{459.657}{MathItalic6}{5.978}{w}
\Run{512.514}{456.867}{RomanRegular12}{11.835}{)}
\Run{516.975}{458.66}{RomanRegular8}{7.97}{\#}
\Run{524.531}{456.867}{MathItalic12}{11.955}{\char26\relax}
\Run{530.568}{458.66}{MathItalic8}{7.97}{n}
\Run{536.205}{456.867}{RomanRegular12}{11.835}{.}
\Run{74.458}{470.815}{RomanRegular12}{12.045}{\Fit{298.886}{Thus every two conditional laws are exact translates, and}}
\Run{377.2}{470.815}{MathItalic12}{11.955}{c}
\Run{382.238}{472.608}{MathItalic8}{7.97}{n}
\Run{387.379}{472.608}{MathItalic8}{7.97}{\char59\relax}
\Run{389.73}{472.608}{MathItalic8}{7.97}{i}
\Run{392.615}{472.608}{MathItalic8}{7.97}{j}
\Run{400.314}{470.815}{RomanRegular12}{12.045}{\Fit{136.829}{= 1. Since every atom has}}
\Run{74.88}{484.763}{RomanRegular12}{12.056}{\Fit{35.114}{mass 2}}
\Run{109.987}{480.424}{MathSymbols8}{7.97}{\Glyph{Minus}}
\Run{116.57}{480.424}{MathItalic8}{7.97}{n}
\Run{122.21}{484.763}{RomanRegular12}{12.056}{\Fit{297.383}{, for any nonempty proper set of atoms with total weight}}
\Run{423.426}{484.763}{MathItalic12}{11.955}{p}
\Run{429.301}{484.763}{RomanRegular12}{12.056}{\Fit{84.44}{, the quotient in}}
\Run{517.679}{484.763}{RomanRegular12}{11.955}{(}
\Run{522.234}{484.763}{RomanRegular12}{11.955}{\Fit{11.716}{17}}
\Run{533.95}{484.763}{RomanRegular12}{11.955}{)}
\Run{74.88}{498.71}{RomanRegular12}{11.955}{\Fit{161.682}{for the product-weight choice is}}
\Run{240.139}{517.018}{MathItalic12}{11.955}{p}
\Run{246.009}{517.018}{RomanRegular12}{11.955}{\Fit{10.413}{(1}}
\Run{259.076}{517.018}{MathSymbols10}{11.955}{\Glyph{Minus}}
\Run{271.031}{517.018}{MathItalic12}{11.955}{p}
\Run{276.901}{517.018}{RomanRegular12}{11.955}{)}
\Run{226.307}{533.307}{RomanRegular12}{11.955}{\Fit{19.511}{min}}
\Run{245.878}{533.307}{MathSymbols10}{11.955}{\Glyph{LeftBrace}}
\Run{251.855}{533.307}{MathItalic12}{11.955}{p}
\Run{257.725}{533.307}{MathItalic12}{11.955}{\char59\relax}
\Run{262.962}{533.307}{RomanRegular12}{11.955}{1}
\Run{271.486}{533.307}{MathSymbols10}{11.955}{\Glyph{Minus}}
\Run{283.441}{533.307}{MathItalic12}{11.955}{p}
\Run{289.311}{533.307}{MathSymbols10}{11.955}{\Glyph{RightBrace}}
\Run{299.806}{525.106}{RomanRegular12}{11.955}{\Fit{34.228}{= max}}
\Run{334.237}{525.106}{MathSymbols10}{11.955}{\Glyph{LeftBrace}}
\Run{340.215}{525.106}{MathItalic12}{11.955}{p}
\Run{346.085}{525.106}{MathItalic12}{11.955}{\char59\relax}
\Run{351.321}{525.106}{RomanRegular12}{11.955}{1}
\Run{359.845}{525.106}{MathSymbols10}{11.955}{\Glyph{Minus}}
\Run{371.8}{525.106}{MathItalic12}{11.955}{p}
\Run{377.67}{525.106}{MathSymbols10}{11.955}{\Glyph{RightBrace}}
\Run{383.648}{525.106}{MathItalic12}{11.955}{\char58\relax}
\Run{74.446}{553.142}{RomanRegular12}{11.835}{\Fit{188.875}{As one may select precisely half the 2}}
\Run{263.322}{548.803}{MathItalic8}{7.97}{n}
\Run{272.743}{553.142}{RomanRegular12}{11.835}{\Fit{121.472}{atoms, its minimum is 1}}
\Run{394.209}{553.142}{MathItalic12}{11.955}{\char61\relax}
\Run{400.062}{553.142}{RomanRegular12}{11.835}{\Fit{86.781}{2. This verifies Φ}}
\Run{486.847}{548.803}{RomanRegular8}{7.97}{\Fit{17.168}{prod}}
\Run{507.845}{553.142}{RomanRegular12}{11.835}{\Fit{17.984}{= 1}}
\Run{525.824}{553.142}{MathItalic12}{11.955}{\char61\relax}
\Run{531.677}{553.142}{RomanRegular12}{11.835}{2}
\Run{486.847}{556.097}{MathItalic8}{7.97}{n}
\Run{74.88}{567.089}{RomanRegular12}{11.955}{\Fit{126.893}{and completes the proof.}}
\Run{527.839}{567.089}{AMSOperators}{11.955}{\Glyph{QEDSquare}}
\Run{74.88}{590.289}{RomanRegular12}{11.835}{\Fit{17.855}{4.3.}}
\Run{98.582}{590.289}{RomanBold12}{11.835}{\Fit{192.097}{The remaining spectral questions.}}
\Run{296.537}{590.289}{RomanRegular12}{11.835}{\Fit{240.684}{The spectral example shows that strong coupling}}
\Run{74.88}{604.237}{RomanRegular12}{11.835}{\Fit{462.294}{does not force exact dimensionality. The general rigidity question for the compactly supported}}
\Run{74.88}{618.185}{RomanRegular12}{11.955}{\Fit{241.997}{singular spectral class remains unresolved here.}}
\Run{74.88}{639.757}{RomanBold12}{12.045}{\Fit{78.753}{Question 4.5.}}
\Run{158.62}{639.757}{RomanRegular12}{12.045}{\Fit{379.034}{Does every compactly supported continuous singular spectral probability}}
\Run{74.88}{653.705}{RomanRegular12}{12.074}{\Fit{59.947}{measure on}}
\Run{139.638}{653.705}{Blackboard}{11.955}{\char82\relax}
\Run{153.089}{653.705}{RomanRegular12}{12.074}{\Fit{384.389}{have lower and upper pointwise dimensions that are separately constant}}
\Run{74.88}{667.653}{RomanRegular12}{11.955}{\Fit{100.22}{almost everywhere?}}
\Run{86.835}{689.225}{RomanRegular12}{12.074}{\Fit{46.436}{Theorem}}
\Run{138.795}{689.225}{RomanRegular12}{12.074}{\Fit{15.267}{2.4}}
\Run{159.598}{689.225}{RomanRegular12}{12.074}{\Fit{377.767}{supplies a sufficient overlap mechanism, but we do not know whether}}
\Run{74.88}{703.173}{RomanRegular12}{11.961}{\Fit{462.638}{spectrality forces that stronger property. The atomic separation of graph criteria does not}}
\Run{74.88}{717.12}{RomanRegular12}{11.955}{\Fit{237.861}{provide a new continuous spectral application.}}
\Rule{238.46}{120.958}{5.853}{0.398}
\Rule{347.757}{199.145}{14.529}{0.398}
\Rule{226.307}{522.316}{68.982}{0.398}
\EndPage

% Original PDF page 18
\BeginPage
\Run{74.88}{60.932}{RomanRegular9}{8.966}{\Fit{9.217}{18}}
\Run{242.137}{60.932}{RomanRegular9}{8.966}{\Fit{127.726}{Y. DU, Z. WU, AND J. YANG}}
\Run{74.88}{84.842}{RomanBold12}{12.074}{\Fit{79.629}{Question 4.6.}}
\Run{159.716}{84.842}{RomanRegular12}{12.074}{\Fit{379.414}{Can positive reversible-kernel conductance be verified for a class of con-}}
\Run{74.88}{98.79}{RomanRegular12}{11.955}{\Fit{462.618}{tinuous singular, nonproduct spectral measures without a common conditional-component}}
\Run{74.88}{112.738}{RomanRegular12}{12.074}{\Fit{462.262}{minorization? Alternatively, can spectral completeness imply the pointwise-dimension}}
\Run{74.88}{126.685}{RomanRegular12}{11.955}{\Fit{228.428}{zero–one laws through a weaker mechanism?}}
\Run{86.835}{148.846}{RomanRegular12}{12.074}{\Fit{450.275}{These questions concern a further use of spectral completeness. The independent and}}
\Run{74.88}{162.794}{RomanRegular12}{11.955}{\Fit{403.751}{Markov applications proved above obtain rigidity from their coding properties.}}
\Run{102.968}{192.702}{SmallCaps}{11.955}{\Fit{55.484}{Appendix}}
\Run{162.971}{192.702}{RomanRegular12}{11.955}{\Fit{12.027}{A.}}
\Run{180.844}{192.702}{SmallCaps}{11.955}{\Fit{328.553}{Information concentration and exact dimensionality}}
\Run{86.835}{213.623}{RomanRegular12}{12.074}{\Fit{281.323}{The coupling and tail criteria allow distinct constants}}
\Run{372.168}{213.623}{MathItalic12}{11.955}{c}
\Run{377.206}{215.416}{MathSymbols8}{7.97}{\Glyph{Minus}}
\Run{388.339}{213.623}{RomanRegular12}{12.074}{\Fit{19.243}{and}}
\Run{411.624}{213.623}{MathItalic12}{11.955}{c}
\Run{416.662}{215.416}{RomanRegular8}{7.97}{+}
\Run{423.747}{213.623}{RomanRegular12}{12.074}{\Fit{113.37}{. This appendix gives}}
\Run{74.88}{227.571}{RomanRegular12}{12.074}{\Fit{462.286}{an independent sufficient condition for their equality. Its proof uses concentration and a}}
\Run{74.88}{241.518}{RomanRegular12}{11.955}{\Fit{362.541}{comparison of dyadic cubes with balls, without coupling or spectrality.}}
\Run{86.835}{255.466}{RomanRegular12}{11.955}{\Fit{17.072}{Let}}
\Run{107.804}{255.466}{MathItalic12}{11.955}{Q}
\Run{117.077}{257.259}{MathItalic8}{7.97}{n}
\Run{122.713}{255.466}{RomanRegular12}{11.955}{(}
\Run{127.268}{255.466}{MathItalic12}{11.955}{x}
\Run{133.915}{255.466}{RomanRegular12}{11.955}{\Fit{203.298}{) be the half-open dyadic cube of side 2}}
\Run{337.213}{251.128}{MathSymbols8}{7.97}{\Glyph{Minus}}
\Run{343.796}{251.128}{MathItalic8}{7.97}{n}
\Run{353.338}{255.466}{RomanRegular12}{11.955}{\Fit{53.021}{containing}}
\Run{410.257}{255.466}{MathItalic12}{11.955}{x}
\Run{416.904}{255.466}{RomanRegular12}{11.955}{\Fit{47.486}{, and put}}
\Run{303.386}{266.502}{LargeSymbols}{9.963}{\Glyph{IntegralDisplay}}
\Run{388.83}{266.502}{LargeSymbols}{9.963}{\Glyph{IntegralDisplay}}
\Run{137.841}{280.56}{MathItalic12}{11.955}{I}
\Run{143.004}{282.353}{MathItalic8}{7.97}{n}
\Run{148.641}{280.56}{RomanRegular12}{11.955}{(}
\Run{153.196}{280.56}{MathItalic12}{11.955}{x}
\Run{159.843}{280.56}{RomanRegular12}{11.955}{\Fit{16.988}{) =}}
\Run{180.143}{280.56}{MathSymbols10}{11.955}{\Glyph{Minus}}
\Run{191.441}{280.56}{RomanRegular12}{11.955}{\Fit{14.968}{log}}
\Run{208.56}{280.56}{MathItalic12}{11.955}{\char22\relax}
\Run{215.602}{280.56}{RomanRegular12}{11.955}{(}
\Run{220.157}{280.56}{MathItalic12}{11.955}{Q}
\Run{229.409}{282.353}{MathItalic8}{7.97}{n}
\Run{235.046}{280.56}{RomanRegular12}{11.955}{(}
\Run{239.601}{280.56}{MathItalic12}{11.955}{x}
\Run{246.248}{280.56}{RomanRegular12}{11.955}{\Fit{9.11}{))}}
\Run{255.358}{280.56}{MathItalic12}{11.955}{\char59\relax}
\Run{272.31}{280.56}{MathItalic12}{11.955}{H}
\Run{282.004}{282.353}{MathItalic8}{7.97}{n}
\Run{290.961}{280.56}{RomanRegular12}{11.955}{=}
\Run{315.342}{280.56}{MathItalic12}{11.955}{I}
\Run{320.505}{282.353}{MathItalic8}{7.97}{n}
\Run{330.126}{280.56}{RomanRegular12}{11.955}{d}
\Run{336.63}{280.56}{MathItalic12}{11.955}{\char22\relax}
\Run{343.671}{280.56}{MathItalic12}{11.955}{\char59\relax}
\Run{360.624}{280.56}{MathItalic12}{11.955}{V}
\Run{367.447}{282.353}{MathItalic8}{7.97}{n}
\Run{376.404}{280.56}{RomanRegular12}{11.955}{=}
\Run{398.792}{280.56}{RomanRegular12}{11.955}{(}
\Run{403.347}{280.56}{MathItalic12}{11.955}{I}
\Run{408.508}{282.353}{MathItalic8}{7.97}{n}
\Run{416.801}{280.56}{MathSymbols10}{11.955}{\Glyph{Minus}}
\Run{428.756}{280.56}{MathItalic12}{11.955}{H}
\Run{438.455}{282.353}{MathItalic8}{7.97}{n}
\Run{444.091}{280.56}{RomanRegular12}{11.955}{)}
\Run{448.643}{275.624}{RomanRegular8}{7.97}{2}
\Run{457.361}{280.56}{RomanRegular12}{11.955}{d}
\Run{463.865}{280.56}{MathItalic12}{11.955}{\char22\relax}
\Run{470.906}{280.56}{MathItalic12}{11.955}{\char58\relax}
\Run{517.675}{280.56}{RomanRegular12}{11.955}{\Fit{20.826}{(50)}}
\Run{74.88}{304.923}{RomanRegular12}{12.074}{\Fit{462.262}{Only scales at which these moments are finite will be used. For compactly supported}}
\Run{74.88}{318.871}{RomanRegular12}{11.955}{\Fit{198.564}{measures they are finite at every scale.}}
\Run{86.835}{332.819}{RomanRegular12}{11.835}{\Fit{450.32}{A bounded exponential moment controls the difference between ball and cube information}}
\Run{74.88}{346.767}{RomanRegular12}{11.955}{\Fit{111.279}{at every integer scale.}}
\Run{477.702}{359.257}{MathSymbols10}{11.955}{\Glyph{Radical}}
\Run{74.88}{369.396}{RomanBold12}{12.021}{\Fit{73.028}{Lemma A.1.}}
\Run{152.876}{369.396}{RomanItalic12}{12.021}{\Fit{16.184}{Let}}
\Run{173.201}{369.396}{MathItalic12}{11.955}{\char22\relax}
\Run{184.415}{369.396}{RomanItalic12}{12.021}{\Fit{183.791}{be any Borel probability measure on}}
\Run{372.361}{369.396}{Blackboard}{11.955}{\char82\relax}
\Run{380.995}{365.057}{MathItalic8}{7.97}{d}
\Run{385.85}{369.396}{RomanItalic12}{12.021}{\Fit{60.917}{, and define}}
\Run{450.944}{369.396}{MathItalic12}{11.955}{r}
\Run{456.219}{371.189}{MathItalic8}{7.97}{n}
\Run{465.176}{369.396}{RomanRegular12}{12.021}{=}
\Run{487.665}{369.396}{MathItalic12}{11.955}{d}
\Run{495.74}{369.396}{RomanRegular12}{12.021}{2}
\Run{501.657}{365.057}{MathSymbols8}{7.97}{\Glyph{Minus}}
\Run{508.24}{365.057}{MathItalic8}{7.97}{n}
\Run{518.051}{369.396}{RomanItalic12}{12.021}{\Fit{18.734}{and}}
\Run{74.88}{383.343}{MathItalic12}{11.955}{A}
\Run{83.655}{385.137}{MathItalic8}{7.97}{n}
\Run{89.291}{383.343}{RomanRegular12}{11.955}{(}
\Run{93.846}{383.343}{MathItalic12}{11.955}{x}
\Run{100.493}{383.343}{RomanRegular12}{11.955}{\Fit{16.988}{) =}}
\Run{120.805}{383.343}{MathSymbols10}{11.955}{\Glyph{Minus}}
\Run{132.091}{383.343}{RomanRegular12}{11.955}{\Fit{14.968}{log}}
\Run{149.21}{383.343}{MathItalic12}{11.955}{\char22\relax}
\Run{156.252}{383.343}{RomanRegular12}{11.955}{(}
\Run{160.807}{383.343}{MathItalic12}{11.955}{B}
\Run{170.299}{383.343}{RomanRegular12}{11.955}{(}
\Run{174.854}{383.343}{MathItalic12}{11.955}{x}
\Run{181.501}{383.343}{MathItalic12}{11.955}{\char59\relax}
\Run{186.75}{383.343}{MathItalic12}{11.955}{r}
\Run{192.009}{385.137}{MathItalic8}{7.97}{n}
\Run{197.645}{383.343}{RomanRegular12}{11.955}{\Fit{9.11}{))}}
\Run{206.755}{383.343}{RomanItalic12}{11.955}{\Fit{107.752}{. There is a constant}}
\Run{318.691}{383.343}{MathItalic12}{11.955}{K}
\Run{328.639}{385.137}{MathItalic8}{7.97}{d}
\Run{337.679}{383.343}{RomanItalic12}{11.955}{\Fit{46.326}{such that}}
\Run{303.277}{394.379}{LargeSymbols}{9.963}{\Glyph{IntegralDisplay}}
\Run{212.507}{408.437}{RomanRegular12}{11.955}{0}
\Run{221.689}{408.437}{MathSymbols10}{11.955}{\Glyph{Leq}}
\Run{234.313}{408.437}{MathItalic12}{11.955}{I}
\Run{239.463}{410.231}{MathItalic8}{7.97}{n}
\Run{247.756}{408.437}{MathSymbols10}{11.955}{\Glyph{Minus}}
\Run{259.711}{408.437}{MathItalic12}{11.955}{A}
\Run{268.487}{410.231}{MathItalic8}{7.97}{n}
\Run{274.123}{408.437}{MathItalic12}{11.955}{\char59\relax}
\Run{315.233}{408.437}{MathItalic12}{11.955}{e}
\Run{320.658}{403.501}{MathItalic8}{7.97}{I}
\Run{324.33}{404.497}{MathItalic6}{5.978}{n}
\Run{329.429}{403.501}{MathSymbols8}{7.97}{\Glyph{Minus}}
\Run{336.012}{403.501}{MathItalic8}{7.97}{A}
\Run{342.358}{404.497}{MathItalic6}{5.978}{n}
\Run{351.94}{408.437}{RomanRegular12}{11.955}{d}
\Run{358.444}{408.437}{MathItalic12}{11.955}{\char22\relax}
\Run{368.809}{408.437}{MathSymbols10}{11.955}{\Glyph{Leq}}
\Run{381.433}{408.437}{MathItalic12}{11.955}{K}
\Run{391.386}{410.231}{MathItalic8}{7.97}{d}
\Run{396.241}{408.437}{MathItalic12}{11.955}{\char58\relax}
\Run{517.682}{408.437}{RomanRegular12}{11.955}{\Fit{20.826}{(51)}}
\Run{73.505}{433.531}{RomanItalic12}{11.955}{\Fit{66.65}{Consequently}}
\Run{144.34}{433.531}{RomanRegular12}{11.955}{(}
\Run{148.894}{433.531}{MathItalic12}{11.955}{I}
\Run{154.054}{435.325}{MathItalic8}{7.97}{n}
\Run{159.69}{433.531}{RomanRegular12}{11.955}{(}
\Run{164.245}{433.531}{MathItalic12}{11.955}{x}
\Run{170.892}{433.531}{RomanRegular12}{11.955}{)}
\Run{178.101}{433.531}{MathSymbols10}{11.955}{\Glyph{Minus}}
\Run{190.056}{433.531}{MathItalic12}{11.955}{A}
\Run{198.834}{435.325}{MathItalic8}{7.97}{n}
\Run{204.471}{433.531}{RomanRegular12}{11.955}{(}
\Run{209.026}{433.531}{MathItalic12}{11.955}{x}
\Run{215.673}{433.531}{RomanRegular12}{11.955}{\Fit{9.11}{))}}
\Run{224.783}{433.531}{MathItalic12}{11.955}{\char61\relax}
\Run{230.641}{433.531}{MathItalic12}{11.955}{n}
\Run{240.958}{433.531}{MathSymbols10}{11.955}{\Glyph{Arrow}}
\Run{256.225}{433.531}{RomanRegular12}{11.955}{0}
\Run{266.267}{433.531}{RomanItalic12}{11.955}{\Fit{14.502}{for}}
\Run{284.953}{433.531}{MathItalic12}{11.955}{\char22\relax}
\Run{291.995}{433.531}{RomanItalic12}{11.955}{\Fit{68.3}{-almost every}}
\Run{364.479}{433.531}{MathItalic12}{11.955}{x}
\Run{371.126}{433.531}{RomanItalic12}{11.955}{.}
\Run{74.88}{455.692}{RomanItalic12}{11.955}{\Fit{30.797}{Proof.}}
\Run{110.235}{455.692}{RomanRegular12}{11.997}{\Fit{48.095}{The cube}}
\Run{162.246}{455.692}{MathItalic12}{11.955}{Q}
\Run{171.517}{457.486}{MathItalic8}{7.97}{n}
\Run{177.153}{455.692}{RomanRegular12}{11.997}{(}
\Run{181.737}{455.692}{MathItalic12}{11.955}{x}
\Run{188.389}{455.692}{RomanRegular12}{11.997}{\Fit{83.502}{) is contained in}}
\Run{275.784}{455.692}{MathItalic12}{11.955}{B}
\Run{285.28}{455.692}{RomanRegular12}{11.997}{(}
\Run{289.864}{455.692}{MathItalic12}{11.955}{x}
\Run{296.511}{455.692}{MathItalic12}{11.955}{\char59\relax}
\Run{301.759}{455.692}{MathItalic12}{11.955}{r}
\Run{307.036}{457.486}{MathItalic8}{7.97}{n}
\Run{312.672}{455.692}{RomanRegular12}{11.997}{\Fit{224.465}{). Each source cube has at most a bounded}}
\Run{74.88}{469.64}{RomanRegular12}{11.835}{\Fit{462.258}{number of possible target cubes meeting a ball centered in the source cube; each target cube}}
\Run{74.88}{483.588}{RomanRegular12}{12.074}{\Fit{462.262}{likewise has at most a bounded number of possible source cubes. Thus, by nonnegative}}
\Run{74.88}{497.535}{RomanRegular12}{11.955}{\Fit{59.908}{summation,}}
\Run{332.391}{510.902}{LargeSymbols}{9.963}{\Glyph{IntegralDisplay}}
\Run{140.072}{510.902}{LargeSymbols}{9.963}{\Glyph{IntegralDisplay}}
\Run{153.223}{516.873}{MathItalic12}{11.955}{\char22\relax}
\Run{160.265}{516.873}{RomanRegular12}{11.955}{(}
\Run{164.82}{516.873}{MathItalic12}{11.955}{B}
\Run{174.312}{516.873}{RomanRegular12}{11.955}{(}
\Run{178.867}{516.873}{MathItalic12}{11.955}{x}
\Run{185.514}{516.873}{MathItalic12}{11.955}{\char59\relax}
\Run{190.762}{516.873}{MathItalic12}{11.955}{r}
\Run{196.038}{518.666}{MathItalic8}{7.97}{n}
\Run{201.675}{516.873}{RomanRegular12}{11.955}{\Fit{9.11}{))}}
\Run{273.607}{514.998}{LargeSymbols}{9.963}{\Glyph{SumDisplay}}
\Run{313.567}{516.873}{RomanRegular12}{11.955}{1}
\Run{215.96}{524.961}{RomanRegular12}{11.955}{d}
\Run{222.464}{524.961}{MathItalic12}{11.955}{\char22\relax}
\Run{229.505}{524.961}{RomanRegular12}{11.955}{(}
\Run{234.06}{524.961}{MathItalic12}{11.955}{x}
\Run{240.707}{524.961}{RomanRegular12}{11.955}{\Fit{16.988}{) =}}
\Run{158.595}{533.162}{MathItalic12}{11.955}{\char22\relax}
\Run{165.637}{533.162}{RomanRegular12}{11.955}{(}
\Run{170.192}{533.162}{MathItalic12}{11.955}{Q}
\Run{179.462}{534.955}{MathItalic8}{7.97}{n}
\Run{185.098}{533.162}{RomanRegular12}{11.955}{(}
\Run{189.653}{533.162}{MathItalic12}{11.955}{x}
\Run{196.3}{533.162}{RomanRegular12}{11.955}{\Fit{9.11}{))}}
\Run{303.784}{533.162}{MathItalic12}{11.955}{\char22\relax}
\Run{310.826}{533.162}{RomanRegular12}{11.955}{(}
\Run{315.381}{533.162}{MathItalic12}{11.955}{Q}
\Run{324.658}{533.162}{RomanRegular12}{11.955}{)}
\Run{337.926}{533.54}{MathItalic8}{7.97}{Q}
\Run{347.077}{524.961}{MathItalic12}{11.955}{\char22\relax}
\Run{354.119}{524.961}{RomanRegular12}{11.955}{(}
\Run{358.674}{524.961}{MathItalic12}{11.955}{B}
\Run{368.166}{524.961}{RomanRegular12}{11.955}{(}
\Run{372.721}{524.961}{MathItalic12}{11.955}{x}
\Run{379.368}{524.961}{MathItalic12}{11.955}{\char59\relax}
\Run{384.616}{524.961}{MathItalic12}{11.955}{r}
\Run{389.892}{526.754}{MathItalic8}{7.97}{n}
\Run{395.529}{524.961}{RomanRegular12}{11.955}{\Fit{19.595}{)) d}}
\Run{415.124}{524.961}{MathItalic12}{11.955}{\char22\relax}
\Run{422.165}{524.961}{RomanRegular12}{11.955}{(}
\Run{426.72}{524.961}{MathItalic12}{11.955}{x}
\Run{433.367}{524.961}{RomanRegular12}{11.955}{)}
\Run{441.246}{524.961}{MathSymbols10}{11.955}{\Glyph{Leq}}
\Run{453.87}{524.961}{MathItalic12}{11.955}{K}
\Run{463.821}{526.754}{MathItalic8}{7.97}{d}
\Run{468.676}{524.961}{MathItalic12}{11.955}{\char58\relax}
\Run{261.009}{537.58}{MathItalic8}{7.97}{Q}
\Run{267.672}{537.58}{RomanRegular8}{7.97}{:}
\Run{271.434}{537.58}{MathItalic8}{7.97}{\char22\relax}
\Run{276.527}{537.58}{RomanRegular8}{7.97}{(}
\Run{279.818}{537.58}{MathItalic8}{7.97}{Q}
\Run{286.481}{537.58}{RomanRegular8}{7.97}{)}
\Run{289.773}{537.58}{MathItalic8}{7.97}{\char62\relax}
\Run{296.356}{537.58}{RomanRegular8}{7.97}{0}
\Run{74.458}{557.582}{RomanRegular12}{11.955}{\Fit{67.439}{This proves (}}
\Run{141.897}{557.582}{RomanRegular12}{11.955}{\Fit{11.716}{51}}
\Run{153.613}{557.582}{RomanRegular12}{11.955}{\Fit{60.983}{). For every}}
\Run{218.494}{557.582}{MathItalic12}{11.955}{\char34\relax}
\Run{227.293}{557.582}{MathItalic12}{11.955}{\char62\relax}
\Run{239.727}{557.582}{RomanRegular12}{11.955}{\Fit{84.631}{0, it follows that}}
\Run{234.701}{578.58}{MathItalic12}{11.955}{\char22\relax}
\Run{241.743}{578.58}{MathSymbols10}{11.955}{\Glyph{LeftBrace}}
\Run{247.72}{578.58}{MathItalic12}{11.955}{I}
\Run{252.885}{580.374}{MathItalic8}{7.97}{n}
\Run{261.178}{578.58}{MathSymbols10}{11.955}{\Glyph{Minus}}
\Run{273.133}{578.58}{MathItalic12}{11.955}{A}
\Run{281.908}{580.374}{MathItalic8}{7.97}{n}
\Run{290.865}{578.58}{MathItalic12}{11.955}{\char62\relax}
\Run{303.298}{578.58}{MathItalic12}{11.955}{\char34\relax}
\Run{308.774}{578.58}{MathItalic12}{11.955}{n}
\Run{315.768}{578.58}{MathSymbols10}{11.955}{\Glyph{RightBrace}}
\Run{325.069}{578.58}{MathSymbols10}{11.955}{\Glyph{Leq}}
\Run{337.682}{578.58}{MathItalic12}{11.955}{K}
\Run{347.633}{580.374}{MathItalic8}{7.97}{d}
\Run{352.489}{578.58}{MathItalic12}{11.955}{e}
\Run{357.914}{573.644}{MathSymbols8}{7.97}{\Glyph{Minus}}
\Run{364.497}{573.644}{MathItalic8}{7.97}{\char34\relax}
\Run{368.411}{573.644}{MathItalic8}{7.97}{n}
\Run{374.047}{578.58}{MathItalic12}{11.955}{\char58\relax}
\Run{74.446}{599.579}{RomanRegular12}{11.955}{\Fit{307.536}{Apply Borel–Cantelli and then take a countable sequence of}}
\Run{385.879}{599.579}{MathItalic12}{11.955}{\char34\relax}
\Run{395.264}{599.579}{RomanRegular12}{11.955}{\Fit{80.65}{tending to zero.}}
\Run{527.859}{599.579}{AMSOperators}{11.955}{\Glyph{QEDSquare}}
\Run{86.835}{622.16}{RomanRegular12}{11.955}{\Fit{305.336}{Concentration on a sequence dense in relative scale suffices.}}
\Run{74.88}{644.32}{RomanBold12}{12.068}{\Fit{73.581}{Lemma A.2.}}
\Run{153.444}{644.32}{RomanItalic12}{12.068}{\Fit{16.312}{Let}}
\Run{173.907}{644.32}{MathItalic12}{11.955}{\char22\relax}
\Run{185.132}{644.32}{RomanItalic12}{12.068}{\Fit{172.673}{be a Borel probability measure on}}
\Run{361.974}{644.32}{Blackboard}{11.955}{\char82\relax}
\Run{370.608}{639.982}{MathItalic8}{7.97}{d}
\Run{375.464}{644.32}{RomanItalic12}{12.068}{\Fit{74.446}{. Suppose that}}
\Run{454.089}{644.32}{MathItalic12}{11.955}{H}
\Run{463.788}{646.114}{MathItalic8}{7.97}{n}
\Run{468.926}{647.329}{MathItalic6}{5.978}{j}
\Run{477.51}{644.32}{RomanItalic12}{12.068}{\Fit{18.883}{and}}
\Run{500.574}{644.32}{MathItalic12}{11.955}{V}
\Run{507.399}{646.114}{MathItalic8}{7.97}{n}
\Run{512.537}{647.329}{MathItalic6}{5.978}{j}
\Run{521.12}{644.32}{RomanItalic12}{12.068}{\Fit{16.008}{are}}
\Run{74.88}{658.268}{RomanItalic12}{11.955}{\Fit{155.728}{finite along increasing integers}}
\Run{234.793}{658.268}{MathItalic12}{11.955}{n}
\Run{241.767}{660.061}{MathItalic8}{7.97}{j}
\Run{249.47}{658.268}{MathSymbols10}{11.955}{\Glyph{Arrow}}
\Run{264.749}{658.268}{MathSymbols10}{11.955}{\Glyph{Infinity}}
\Run{276.704}{658.268}{RomanItalic12}{11.955}{\Fit{98.786}{, and that for some}}
\Run{379.674}{658.268}{MathItalic12}{11.955}{D}
\Run{393.04}{658.268}{MathSymbols10}{11.955}{\Glyph{Geq}}
\Run{405.653}{658.268}{RomanRegular12}{11.955}{0}
\Run{411.511}{658.268}{RomanItalic12}{11.955}{,}
\Run{263.792}{676.419}{LargeSymbols}{9.963}{\Glyph{SumDisplay}}
\Run{281.371}{677.827}{MathItalic12}{11.955}{V}
\Run{288.195}{679.62}{MathItalic8}{7.97}{n}
\Run{293.333}{680.836}{MathItalic6}{5.978}{j}
\Run{365.524}{677.827}{MathItalic12}{11.955}{H}
\Run{375.223}{679.62}{MathItalic8}{7.97}{n}
\Run{380.361}{680.836}{MathItalic6}{5.978}{j}
\Run{179.496}{678.294}{MathItalic12}{11.955}{n}
\Run{186.484}{680.087}{MathItalic8}{7.97}{j}
\Run{190.373}{680.087}{RomanRegular8}{7.97}{\Fit{10.815}{+1}}
\Run{206.203}{686.381}{MathSymbols10}{11.955}{\Glyph{Minus}}
\Run{213.508}{686.381}{MathSymbols10}{11.955}{\Glyph{Arrow}}
\Run{228.786}{686.381}{RomanRegular12}{11.955}{1}
\Run{234.644}{686.381}{MathItalic12}{11.955}{\char59\relax}
\Run{302.251}{686.381}{MathItalic12}{11.955}{\char60\relax}
\Run{314.684}{686.381}{MathSymbols10}{11.955}{\Glyph{Infinity}}
\Run{326.64}{686.381}{MathItalic12}{11.955}{\char59\relax}
\Run{517.684}{686.381}{RomanRegular12}{11.955}{\Fit{20.826}{(52)}}
\Run{184.906}{694.582}{MathItalic12}{11.955}{n}
\Run{191.894}{696.375}{MathItalic8}{7.97}{j}
\Run{283.693}{694.582}{MathItalic12}{11.955}{n}
\Run{290.68}{690.464}{RomanRegular8}{7.97}{2}
\Run{356.981}{694.582}{MathItalic12}{11.955}{n}
\Run{363.969}{696.375}{MathItalic8}{7.97}{j}
\Run{370.344}{694.582}{RomanRegular12}{11.955}{\Fit{22.978}{log 2}}
\Run{397.821}{686.381}{MathSymbols10}{11.955}{\Glyph{Minus}}
\Run{405.126}{686.381}{MathSymbols10}{11.955}{\Glyph{Arrow}}
\Run{420.404}{686.381}{MathItalic12}{11.955}{D}
\Run{430.447}{686.381}{MathItalic12}{11.955}{\char58\relax}
\Run{290.68}{697.327}{MathItalic8}{7.97}{j}
\Run{269.046}{698.292}{MathItalic8}{7.97}{j}
\Run{73.038}{717.12}{RomanItalic12}{11.955}{\Fit{26.301}{Then}}
\Run{103.524}{717.12}{MathItalic12}{11.955}{\char22\relax}
\Run{114.75}{717.12}{RomanItalic12}{11.955}{\Fit{236.414}{is exact dimensional with pointwise dimension}}
\Run{355.348}{717.12}{MathItalic12}{11.955}{D}
\Run{369.575}{717.12}{RomanItalic12}{11.955}{\Fit{96.55}{almost everywhere.}}
\Rule{487.665}{359.257}{6.083}{0.478}
\Rule{153.223}{522.171}{57.556}{0.398}
\Rule{303.784}{522.171}{25.419}{0.398}
\Rule{179.496}{683.592}{22.19}{0.398}
\Rule{281.371}{683.592}{16.363}{0.398}
\Rule{356.981}{683.592}{36.323}{0.398}
\EndPage

% Original PDF page 19
\BeginPage
\Run{225.652}{60.932}{RomanRegular9}{8.966}{\Fit{160.687}{POINTWISE-DIMENSION RIGIDITY}}
\Run{527.9}{60.932}{RomanRegular9}{8.966}{\Fit{9.217}{19}}
\Run{74.88}{84.842}{RomanItalic12}{11.955}{\Fit{30.797}{Proof.}}
\Run{110.662}{84.842}{RomanRegular12}{11.955}{\Fit{47.964}{For every}}
\Run{162.524}{84.842}{MathItalic12}{11.955}{\char34\relax}
\Run{171.323}{84.842}{MathItalic12}{11.955}{\char62\relax}
\Run{183.756}{84.842}{RomanRegular12}{11.955}{\Fit{158.885}{0, Chebyshev’s inequality gives}}
\Run{186.415}{94.425}{LargeSymbols}{9.963}{\Glyph{SumDisplay}}
\Run{202.798}{104.388}{MathItalic12}{11.955}{\char22\relax}
\Run{209.84}{104.388}{MathSymbols10}{11.955}{\Glyph{LeftBrace}}
\Run{215.817}{104.388}{MathSymbols10}{11.955}{\Glyph{VerticalBar}}
\Run{219.141}{104.388}{MathItalic12}{11.955}{I}
\Run{224.302}{106.181}{MathItalic8}{7.97}{n}
\Run{229.44}{107.396}{MathItalic6}{5.978}{j}
\Run{236.498}{104.388}{MathSymbols10}{11.955}{\Glyph{Minus}}
\Run{248.453}{104.388}{MathItalic12}{11.955}{H}
\Run{258.152}{106.181}{MathItalic8}{7.97}{n}
\Run{263.29}{107.396}{MathItalic6}{5.978}{j}
\Run{267.691}{104.388}{MathSymbols10}{11.955}{\Glyph{VerticalBar}}
\Run{274.338}{104.388}{MathItalic12}{11.955}{\char62\relax}
\Run{286.76}{104.388}{MathItalic12}{11.955}{\char34\relax}
\Run{292.235}{104.388}{MathItalic12}{11.955}{n}
\Run{299.224}{106.181}{MathItalic8}{7.97}{j}
\Run{303.606}{104.388}{MathSymbols10}{11.955}{\Glyph{RightBrace}}
\Run{312.907}{104.388}{MathSymbols10}{11.955}{\Glyph{Leq}}
\Run{325.532}{104.388}{MathItalic12}{11.955}{\char34\relax}
\Run{331.002}{99.452}{MathSymbols8}{7.97}{\Glyph{Minus}}
\Run{337.585}{99.452}{RomanRegular8}{7.97}{2}
\Run{344.313}{94.425}{LargeSymbols}{9.963}{\Glyph{SumDisplay}}
\Run{360.696}{104.388}{MathItalic12}{11.955}{V}
\Run{367.52}{106.181}{MathItalic8}{7.97}{n}
\Run{372.659}{107.396}{MathItalic6}{5.978}{j}
\Run{377.059}{104.388}{MathItalic12}{11.955}{\char61\relax}
\Run{382.917}{104.388}{MathItalic12}{11.955}{n}
\Run{389.9}{99.452}{RomanRegular8}{7.97}{2}
\Run{389.9}{107.344}{MathItalic8}{7.97}{j}
\Run{397.953}{104.388}{MathItalic12}{11.955}{\char60\relax}
\Run{410.386}{104.388}{MathSymbols10}{11.955}{\Glyph{Infinity}}
\Run{422.342}{104.388}{MathItalic12}{11.955}{\char58\relax}
\Run{191.668}{116.299}{MathItalic8}{7.97}{j}
\Run{349.566}{116.299}{MathItalic8}{7.97}{j}
\Run{74.88}{134.074}{RomanRegular12}{12.074}{\Fit{233.314}{Borel–Cantelli and the entropy limit imply}}
\Run{314.054}{134.074}{MathItalic12}{11.955}{I}
\Run{319.217}{135.867}{MathItalic8}{7.97}{n}
\Run{324.355}{137.082}{MathItalic6}{5.978}{j}
\Run{328.756}{134.074}{RomanRegular12}{12.074}{(}
\Run{333.399}{134.074}{MathItalic12}{11.955}{x}
\Run{340.051}{134.074}{RomanRegular12}{12.074}{)}
\Run{344.694}{134.074}{MathItalic12}{11.955}{\char61\relax}
\Run{350.547}{134.074}{RomanRegular12}{12.074}{(}
\Run{355.191}{134.074}{MathItalic12}{11.955}{n}
\Run{362.178}{135.867}{MathItalic8}{7.97}{j}
\Run{368.553}{134.074}{RomanRegular12}{11.955}{\Fit{14.968}{log}}
\Run{385.661}{134.074}{RomanRegular12}{12.074}{\Fit{10.621}{2)}}
\Run{402.98}{134.074}{MathSymbols10}{11.955}{\Glyph{Arrow}}
\Run{421.642}{134.074}{MathItalic12}{11.955}{D}
\Run{437.575}{134.074}{RomanRegular12}{12.074}{\Fit{101.823}{almost everywhere.}}
\Run{74.88}{148.207}{RomanRegular12}{12.074}{\Fit{38.644}{Lemma}}
\Run{118.377}{148.207}{RomanRegular12}{12.074}{\Fit{18.243}{A.1}}
\Run{141.473}{148.207}{RomanRegular12}{12.074}{\Fit{126.028}{gives the same limit for}}
\Run{272.341}{148.207}{MathItalic12}{11.955}{A}
\Run{281.116}{150}{MathItalic8}{7.97}{n}
\Run{286.254}{151.215}{MathItalic6}{5.978}{j}
\Run{290.655}{148.207}{RomanRegular12}{12.074}{\Fit{38.571}{. Since}}
\Run{334.083}{148.207}{MathItalic12}{11.955}{A}
\Run{342.858}{150}{MathItalic8}{7.97}{n}
\Run{353.348}{148.207}{RomanRegular12}{12.074}{\Fit{110.017}{is nondecreasing and}}
\Run{468.209}{148.207}{MathItalic12}{11.955}{n}
\Run{475.197}{150}{MathItalic8}{7.97}{j}
\Run{479.086}{150}{RomanRegular8}{7.97}{\Fit{10.815}{+1}}
\Run{490.4}{148.207}{MathItalic12}{11.955}{\char61\relax}
\Run{496.258}{148.207}{MathItalic12}{11.955}{n}
\Run{503.24}{150}{MathItalic8}{7.97}{j}
\Run{512.564}{148.207}{MathSymbols10}{11.955}{\Glyph{Arrow}}
\Run{529.461}{148.207}{RomanRegular12}{12.074}{\Fit{9.292}{1,}}
\Run{74.88}{162.34}{RomanRegular12}{11.997}{\Fit{149.366}{monotone interpolation gives}}
\Run{228.12}{162.34}{MathItalic12}{11.955}{A}
\Run{236.895}{164.133}{MathItalic8}{7.97}{n}
\Run{242.531}{162.34}{RomanRegular12}{11.997}{(}
\Run{247.116}{162.34}{MathItalic12}{11.955}{x}
\Run{253.768}{162.34}{RomanRegular12}{11.997}{)}
\Run{258.352}{162.34}{MathItalic12}{11.955}{\char61\relax}
\Run{264.205}{162.34}{RomanRegular12}{11.997}{(}
\Run{268.789}{162.34}{MathItalic12}{11.955}{n}
\Run{277.779}{162.34}{RomanRegular12}{11.955}{\Fit{14.968}{log}}
\Run{294.877}{162.34}{RomanRegular12}{11.997}{\Fit{10.486}{2)}}
\Run{308.682}{162.34}{MathSymbols10}{11.955}{\Glyph{Arrow}}
\Run{323.961}{162.34}{MathItalic12}{11.955}{D}
\Run{334.007}{162.34}{RomanRegular12}{11.997}{\Fit{203.12}{. Interpolation between successive radii}}
\Run{74.88}{176.288}{MathItalic12}{11.955}{r}
\Run{80.155}{178.081}{MathItalic8}{7.97}{n}
\Run{89.693}{176.288}{RomanRegular12}{11.955}{\Fit{170.589}{then gives the asserted ball limit.}}
\Run{527.827}{176.288}{AMSOperators}{11.955}{\Glyph{QEDSquare}}
\Run{86.835}{196.684}{RomanRegular12}{11.955}{\Fit{347.562}{An all-scale polynomial variance bound is a convenient special case.}}
\Run{74.88}{217.825}{RomanBold12}{11.955}{\Fit{84.2}{Corollary A.3.}}
\Run{164.066}{217.825}{RomanItalic12}{11.955}{\Fit{40.349}{Suppose}}
\Run{208.599}{217.825}{MathItalic12}{11.955}{H}
\Run{218.223}{219.618}{MathItalic8}{7.97}{n}
\Run{228.044}{217.825}{RomanItalic12}{11.955}{\Fit{18.531}{and}}
\Run{250.759}{217.825}{MathItalic12}{11.955}{V}
\Run{257.583}{219.618}{MathItalic8}{7.97}{n}
\Run{267.404}{217.825}{RomanItalic12}{11.955}{\Fit{120.759}{are finite and, for some}}
\Run{392.348}{217.825}{MathItalic12}{11.955}{D}
\Run{405.714}{217.825}{MathSymbols10}{11.955}{\Glyph{Geq}}
\Run{418.338}{217.825}{RomanRegular12}{11.955}{0}
\Run{428.381}{217.825}{RomanItalic12}{11.955}{\Fit{18.531}{and}}
\Run{451.096}{217.825}{MathItalic12}{11.955}{\char14\relax}
\Run{460.05}{217.825}{MathItalic12}{11.955}{\char62\relax}
\Run{472.484}{217.825}{RomanRegular12}{11.955}{0}
\Run{478.342}{217.825}{RomanItalic12}{11.955}{,}
\Run{229.688}{234.582}{MathItalic12}{11.955}{H}
\Run{239.387}{236.375}{MathItalic8}{7.97}{n}
\Run{319.627}{242.669}{MathItalic12}{11.955}{V}
\Run{326.448}{244.463}{MathItalic8}{7.97}{n}
\Run{335.405}{242.669}{RomanRegular12}{11.955}{=}
\Run{347.838}{242.669}{MathItalic12}{11.955}{O}
\Run{357.104}{242.669}{RomanRegular12}{11.955}{(}
\Run{361.659}{242.669}{MathItalic12}{11.955}{n}
\Run{368.642}{237.733}{RomanRegular8}{7.97}{2}
\Run{372.874}{237.733}{MathSymbols8}{7.97}{\Glyph{Minus}}
\Run{379.457}{237.733}{MathItalic8}{7.97}{\char14\relax}
\Run{384.007}{242.669}{RomanRegular12}{11.955}{)}
\Run{388.562}{242.669}{MathItalic12}{11.955}{\char58\relax}
\Run{517.678}{242.669}{RomanRegular12}{11.955}{\Fit{20.826}{(53)}}
\Run{221.385}{250.87}{MathItalic12}{11.955}{n}
\Run{230.375}{250.87}{RomanRegular12}{11.955}{\Fit{22.966}{log 2}}
\Run{257.843}{242.669}{MathSymbols10}{11.955}{\Glyph{Minus}}
\Run{265.148}{242.669}{MathSymbols10}{11.955}{\Glyph{Arrow}}
\Run{280.426}{242.669}{MathItalic12}{11.955}{D}
\Run{290.469}{242.669}{MathItalic12}{11.955}{\char59\relax}
\Run{73.038}{267.693}{RomanItalic12}{11.955}{\Fit{26.301}{Then}}
\Run{103.524}{267.693}{MathItalic12}{11.955}{\char22\relax}
\Run{114.75}{267.693}{RomanItalic12}{11.955}{\Fit{236.414}{is exact dimensional with pointwise dimension}}
\Run{355.348}{267.693}{MathItalic12}{11.955}{D}
\Run{369.575}{267.693}{RomanItalic12}{11.955}{\Fit{96.55}{almost everywhere.}}
\Run{74.88}{288.834}{RomanItalic12}{11.955}{\Fit{30.797}{Proof.}}
\Run{110.656}{288.834}{RomanRegular12}{12.074}{\Fit{37.546}{Choose}}
\Run{153.157}{288.834}{MathItalic12}{11.955}{p}
\Run{164.156}{288.834}{MathItalic12}{11.955}{\char62\relax}
\Run{178.394}{288.834}{RomanRegular12}{11.955}{\Fit{21.782}{max}}
\Run{200.38}{288.834}{MathSymbols10}{11.955}{\Glyph{LeftBrace}}
\Run{206.356}{288.834}{RomanRegular12}{12.074}{1}
\Run{212.326}{288.834}{MathItalic12}{11.955}{\char59\relax}
\Run{217.57}{288.834}{RomanRegular12}{12.074}{1}
\Run{223.541}{288.834}{MathItalic12}{11.955}{\char61\relax}
\Run{229.399}{288.834}{MathItalic12}{11.955}{\char14\relax}
\Run{235.03}{288.834}{MathSymbols10}{11.955}{\Glyph{RightBrace}}
\Run{245.966}{288.834}{RomanRegular12}{12.074}{\Fit{38.863}{and set}}
\Run{289.788}{288.834}{MathItalic12}{11.955}{n}
\Run{296.776}{290.627}{MathItalic8}{7.97}{j}
\Run{306.284}{288.834}{RomanRegular12}{12.074}{=}
\Run{320.696}{288.834}{MathSymbols10}{11.955}{\Glyph{LeftFloor}}
\Run{326.004}{288.834}{MathItalic12}{11.955}{j}
\Run{331.525}{284.495}{MathItalic8}{7.97}{p}
\Run{336.286}{288.834}{MathSymbols10}{11.955}{\Glyph{RightFloor}}
\Run{346.562}{288.834}{RomanRegular12}{12.074}{\Fit{44.448}{for large}}
\Run{395.955}{288.834}{MathItalic12}{11.955}{j}
\Run{401.471}{288.834}{RomanRegular12}{12.074}{\Fit{38.888}{. Then}}
\Run{445.331}{288.834}{MathItalic12}{11.955}{n}
\Run{452.319}{290.627}{MathItalic8}{7.97}{j}
\Run{456.208}{290.627}{RomanRegular8}{7.97}{\Fit{10.815}{+1}}
\Run{467.521}{288.834}{MathItalic12}{11.955}{\char61\relax}
\Run{473.379}{288.834}{MathItalic12}{11.955}{n}
\Run{480.362}{290.627}{MathItalic8}{7.97}{j}
\Run{489.87}{288.834}{MathSymbols10}{11.955}{\Glyph{Arrow}}
\Run{506.951}{288.834}{RomanRegular12}{12.074}{\Fit{30.181}{1 and}}
\Run{74.88}{294.811}{LargeSymbols}{9.963}{\Glyph{SumText}}
\Run{527.841}{302.781}{AMSOperators}{11.955}{\Glyph{QEDSquare}}
\Run{85.396}{305.272}{MathItalic8}{7.97}{j}
\Run{91.77}{302.781}{MathItalic12}{11.955}{V}
\Run{98.595}{304.575}{MathItalic8}{7.97}{n}
\Run{103.733}{305.79}{MathItalic6}{5.978}{j}
\Run{108.134}{302.781}{MathItalic12}{11.955}{\char61\relax}
\Run{113.992}{302.781}{MathItalic12}{11.955}{n}
\Run{120.974}{298.443}{RomanRegular8}{7.97}{2}
\Run{120.974}{305.737}{MathItalic8}{7.97}{j}
\Run{129.027}{302.781}{MathItalic12}{11.955}{\char60\relax}
\Run{141.46}{302.781}{MathSymbols10}{11.955}{\Glyph{Infinity}}
\Run{153.416}{302.781}{RomanRegular12}{11.955}{\Fit{81.451}{. Apply Lemma}}
\Run{238.776}{302.781}{RomanRegular12}{11.955}{\Fit{17.885}{A.2}}
\Run{256.661}{302.781}{RomanRegular12}{11.955}{.}
\Run{86.835}{323.178}{RomanRegular12}{11.955}{\Fit{432.491}{For nonstationary Bernoulli digits this condition has a direct entropy interpretation.}}
\Run{74.88}{344.319}{RomanBold12}{11.937}{\Fit{83.96}{Corollary A.4.}}
\Run{163.834}{344.319}{RomanItalic12}{11.937}{\Fit{15.936}{Let}}
\Run{183.896}{344.319}{MathItalic12}{11.955}{B}
\Run{192.789}{346.112}{MathItalic8}{7.97}{j}
\Run{201.359}{344.319}{RomanItalic12}{11.937}{\Fit{260.092}{be independent Bernoulli variables with parameters}}
\Run{465.62}{344.319}{MathItalic12}{11.955}{p}
\Run{471.495}{346.112}{MathItalic8}{7.97}{j}
\Run{479.204}{344.319}{MathSymbols10}{11.955}{\Glyph{In}}
\Run{490.501}{344.319}{RomanRegular12}{11.937}{[}
\Run{493.812}{344.319}{MathItalic12}{11.955}{\char17\relax}
\Run{500.017}{344.319}{MathItalic12}{11.955}{\char59\relax}
\Run{505.26}{344.319}{RomanRegular12}{11.937}{1}
\Run{513.755}{344.319}{MathSymbols10}{11.955}{\Glyph{Minus}}
\Run{525.71}{344.319}{MathItalic12}{11.955}{\char17\relax}
\Run{531.917}{344.319}{RomanRegular12}{11.937}{]}
\Run{535.159}{344.319}{RomanItalic12}{11.937}{,}
\Run{74.114}{358.266}{RomanItalic12}{11.955}{\Fit{28.848}{where}}
\Run{107.146}{358.266}{RomanRegular12}{11.955}{0}
\Run{116.328}{358.266}{MathItalic12}{11.955}{\char60\relax}
\Run{128.761}{358.266}{MathItalic12}{11.955}{\char17\relax}
\Run{138.278}{358.266}{MathItalic12}{11.955}{\char60\relax}
\Run{150.711}{358.266}{RomanRegular12}{11.955}{1}
\Run{156.569}{358.266}{MathItalic12}{11.955}{\char61\relax}
\Run{162.427}{358.266}{RomanRegular12}{11.955}{2}
\Run{168.285}{358.266}{RomanItalic12}{11.955}{\Fit{42.74}{, and let}}
\Run{215.209}{358.266}{MathItalic12}{11.955}{\char22\relax}
\Run{226.435}{358.266}{RomanItalic12}{11.955}{\Fit{64.259}{be the law of}}
\Run{294.844}{350.296}{LargeSymbols}{9.963}{\Glyph{SumText}}
\Run{305.36}{360.757}{MathItalic8}{7.97}{j}
\Run{309.249}{360.757}{MathSymbols8}{7.97}{\Glyph{Geq}}
\Run{315.833}{360.757}{RomanRegular8}{7.97}{1}
\Run{322.556}{358.266}{RomanRegular12}{11.955}{2}
\Run{328.409}{353.928}{MathSymbols8}{7.97}{\Glyph{Minus}}
\Run{334.992}{353.928}{MathItalic8}{7.97}{j}
\Run{339.377}{358.266}{MathItalic12}{11.955}{B}
\Run{348.27}{360.06}{MathItalic8}{7.97}{j}
\Run{352.652}{358.266}{RomanItalic12}{11.955}{\Fit{17.06}{. If}}
\Run{205.076}{372.997}{MathItalic8}{7.97}{n}
\Run{214.998}{374.392}{LargeSymbols}{9.963}{\Glyph{LeftParenBig}}
\Run{381.235}{374.392}{LargeSymbols}{9.963}{\Glyph{RightParenBig}}
\Run{200.45}{375.986}{LargeSymbols}{9.963}{\Glyph{SumDisplay}}
\Run{190.685}{377.861}{RomanRegular12}{11.955}{1}
\Run{220.948}{385.949}{MathSymbols10}{11.955}{\Glyph{Minus}}
\Run{230.249}{385.949}{MathItalic12}{11.955}{p}
\Run{236.121}{387.742}{MathItalic8}{7.97}{j}
\Run{242.496}{385.949}{RomanRegular12}{11.955}{\Fit{14.968}{log}}
\Run{259.616}{385.949}{MathItalic12}{11.955}{p}
\Run{265.479}{387.742}{MathItalic8}{7.97}{j}
\Run{272.518}{385.949}{MathSymbols10}{11.955}{\Glyph{Minus}}
\Run{284.473}{385.949}{RomanRegular12}{11.955}{\Fit{10.413}{(1}}
\Run{297.54}{385.949}{MathSymbols10}{11.955}{\Glyph{Minus}}
\Run{309.507}{385.949}{MathItalic12}{11.955}{p}
\Run{315.366}{387.742}{MathItalic8}{7.97}{j}
\Run{319.748}{385.949}{RomanRegular12}{11.955}{\Fit{32.088}{) log(1}}
\Run{354.49}{385.949}{MathSymbols10}{11.955}{\Glyph{Minus}}
\Run{366.445}{385.949}{MathItalic12}{11.955}{p}
\Run{372.3}{387.742}{MathItalic8}{7.97}{j}
\Run{376.683}{385.949}{RomanRegular12}{11.955}{)}
\Run{390.506}{385.949}{MathSymbols10}{11.955}{\Glyph{Minus}}
\Run{397.811}{385.949}{MathSymbols10}{11.955}{\Glyph{Arrow}}
\Run{413.089}{385.949}{MathItalic12}{11.955}{h}
\Run{419.832}{385.949}{MathItalic12}{11.955}{\char59\relax}
\Run{190.118}{394.149}{MathItalic12}{11.955}{n}
\Run{200.293}{397.859}{MathItalic8}{7.97}{j}
\Run{204.182}{397.859}{RomanRegular8}{7.97}{\Fit{10.815}{=1}}
\Run{73.983}{415.634}{RomanItalic12}{11.955}{\Fit{21.818}{then}}
\Run{99.985}{415.634}{MathItalic12}{11.955}{\char22\relax}
\Run{111.211}{415.634}{RomanItalic12}{11.955}{\Fit{236.414}{is exact dimensional with pointwise dimension}}
\Run{351.81}{415.634}{MathItalic12}{11.955}{h}
\Run{358.552}{415.634}{MathItalic12}{11.955}{\char61\relax}
\Run{366.407}{415.634}{RomanRegular12}{11.955}{\Fit{22.966}{log 2}}
\Run{393.557}{415.634}{RomanItalic12}{11.955}{\Fit{96.55}{almost everywhere.}}
\Run{74.88}{436.775}{RomanItalic12}{11.955}{\Fit{30.797}{Proof.}}
\Run{110.235}{436.775}{RomanRegular12}{12.062}{\Fit{427.254}{The parameter bounds make ambiguous binary expansions a null set. Off that set}}
\Run{74.88}{450.723}{RomanRegular12}{11.955}{\Fit{128.53}{the dyadic information is}}
\Run{228.63}{463.738}{MathItalic8}{7.97}{n}
\Run{224.004}{466.727}{LargeSymbols}{9.963}{\Glyph{SumDisplay}}
\Run{197.301}{476.689}{MathItalic12}{11.955}{I}
\Run{202.464}{478.483}{MathItalic8}{7.97}{n}
\Run{211.421}{476.689}{RomanRegular12}{11.955}{=}
\Run{238.552}{476.689}{RomanRegular12}{11.955}{[}
\Run{241.876}{476.689}{MathSymbols10}{11.955}{\Glyph{Minus}}
\Run{251.177}{476.689}{MathItalic12}{11.955}{B}
\Run{260.064}{478.483}{MathItalic8}{7.97}{j}
\Run{266.439}{476.689}{RomanRegular12}{11.955}{\Fit{14.968}{log}}
\Run{283.559}{476.689}{MathItalic12}{11.955}{p}
\Run{289.422}{478.483}{MathItalic8}{7.97}{j}
\Run{296.461}{476.689}{MathSymbols10}{11.955}{\Glyph{Minus}}
\Run{308.416}{476.689}{RomanRegular12}{11.955}{\Fit{10.413}{(1}}
\Run{321.483}{476.689}{MathSymbols10}{11.955}{\Glyph{Minus}}
\Run{333.45}{476.689}{MathItalic12}{11.955}{B}
\Run{342.326}{478.483}{MathItalic8}{7.97}{j}
\Run{346.708}{476.689}{RomanRegular12}{11.955}{\Fit{32.088}{) log(1}}
\Run{381.45}{476.689}{MathSymbols10}{11.955}{\Glyph{Minus}}
\Run{393.405}{476.689}{MathItalic12}{11.955}{p}
\Run{399.261}{478.483}{MathItalic8}{7.97}{j}
\Run{403.643}{476.689}{RomanRegular12}{11.955}{\Fit{7.807}{)]}}
\Run{411.45}{476.689}{MathItalic12}{11.955}{\char58\relax}
\Run{223.847}{488.6}{MathItalic8}{7.97}{j}
\Run{227.736}{488.6}{RomanRegular8}{7.97}{\Fit{10.815}{=1}}
\Run{74.458}{505.644}{RomanRegular12}{11.835}{\Fit{322.837}{These summands are independent and uniformly bounded. Thus}}
\Run{400.716}{505.644}{MathItalic12}{11.955}{H}
\Run{410.415}{507.437}{MathItalic8}{7.97}{n}
\Run{419.474}{505.644}{RomanRegular12}{11.835}{\Fit{118.086}{is the displayed entropy}}
\Run{74.88}{519.592}{RomanRegular12}{11.955}{\Fit{43.636}{sum and}}
\Run{122.426}{519.592}{MathItalic12}{11.955}{V}
\Run{129.244}{521.385}{MathItalic8}{7.97}{n}
\Run{138.202}{519.592}{RomanRegular12}{11.955}{=}
\Run{150.635}{519.592}{MathItalic12}{11.955}{O}
\Run{159.573}{521.385}{MathItalic8}{7.97}{\char17\relax}
\Run{164.607}{519.592}{RomanRegular12}{11.955}{(}
\Run{169.162}{519.592}{MathItalic12}{11.955}{n}
\Run{176.156}{519.592}{RomanRegular12}{11.955}{\Fit{95.941}{). Apply Corollary}}
\Run{276.006}{519.592}{RomanRegular12}{11.955}{\Fit{17.885}{A.3}}
\Run{293.891}{519.592}{RomanRegular12}{11.955}{.}
\Run{527.854}{519.592}{AMSOperators}{11.955}{\Glyph{QEDSquare}}
\Run{154.134}{544.401}{SmallCaps}{11.955}{\Fit{55.484}{Appendix}}
\Run{214.137}{544.401}{RomanRegular12}{11.955}{\Fit{11.537}{B.}}
\Run{231.52}{544.401}{SmallCaps}{11.955}{\Fit{226.372}{Periodic fibers and local dimensions}}
\Run{86.835}{565.323}{RomanRegular12}{12.056}{\Fit{450.324}{Finite unions of lattice cosets in a spectrum impose a finite-rank condition on periodic}}
\Run{74.88}{579.271}{RomanRegular12}{12.074}{\Fit{462.274}{fibers. Related local-translation and periodic-frequency structures for spectral sets are}}
\Run{74.88}{593.218}{RomanRegular12}{11.985}{\Fit{208.496}{discussed by Dutkay and Haussermann [}}
\Run{283.363}{593.218}{RomanRegular12}{11.955}{7}
\Run{289.216}{593.218}{RomanRegular12}{11.985}{\Fit{152.53}{] and Dutkay and Jorgensen [}}
\Run{441.719}{593.218}{RomanRegular12}{11.955}{9}
\Run{447.572}{593.218}{RomanRegular12}{11.985}{\Fit{91.494}{]. The dimension-}}
\Run{74.88}{607.166}{RomanRegular12}{11.955}{\Fit{398.897}{distribution identity below is a separate consequence of bi-Lipschitz mixtures.}}
\Run{74.88}{628.307}{RomanBold12}{11.955}{\Fit{96.526}{Proposition B.1.}}
\Run{176.392}{628.307}{RomanItalic12}{11.955}{\Fit{15.996}{Let}}
\Run{196.572}{628.307}{MathItalic12}{11.955}{\char22\relax}
\Run{207.798}{628.307}{RomanItalic12}{11.955}{\Fit{180.392}{be a spectral probability measure on}}
\Run{392.374}{628.307}{Blackboard}{11.955}{\char82\relax}
\Run{405.19}{628.307}{RomanItalic12}{11.955}{\Fit{80.554}{with a spectrum}}
\Run{251.897}{641.322}{MathItalic8}{7.97}{m}
\Run{250.107}{644.311}{LargeSymbols}{9.963}{\Glyph{UnionDisplay}}
\Run{224.224}{654.273}{RomanRegular12}{11.955}{Λ}
\Run{235.677}{654.273}{MathSymbols10}{11.955}{\Glyph{Subset}}
\Run{262.994}{654.273}{RomanRegular12}{11.955}{(}
\Run{267.549}{654.273}{MathItalic12}{11.955}{\char12\relax}
\Run{274.155}{656.067}{MathItalic8}{7.97}{j}
\Run{281.194}{654.273}{RomanRegular12}{11.955}{+}
\Run{292.958}{654.273}{MathItalic12}{11.955}{T}
\Run{301.442}{649.337}{MathSymbols8}{7.97}{\Glyph{Minus}}
\Run{308.025}{649.337}{RomanRegular8}{7.97}{1}
\Run{312.761}{654.273}{Blackboard}{11.955}{\char90\relax}
\Run{320.735}{654.273}{RomanRegular12}{11.955}{)}
\Run{325.29}{654.273}{MathItalic12}{11.955}{\char59\relax}
\Run{354.449}{654.273}{MathItalic12}{11.955}{T}
\Run{366.249}{654.273}{MathItalic12}{11.955}{\char62\relax}
\Run{378.682}{654.273}{RomanRegular12}{11.955}{0}
\Run{384.54}{654.273}{MathItalic12}{11.955}{\char58\relax}
\Run{517.697}{654.273}{RomanRegular12}{11.955}{\Fit{20.826}{(54)}}
\Run{248.29}{666.184}{MathItalic8}{7.97}{j}
\Run{252.179}{666.184}{RomanRegular8}{7.97}{\Fit{10.815}{=1}}
\Run{74.246}{683.959}{RomanItalic12}{12.009}{\Fit{16.14}{Let}}
\Run{94.572}{683.959}{MathItalic12}{11.955}{\char23\relax}
\Run{105.286}{683.959}{RomanItalic12}{12.009}{\Fit{107.238}{be its pushforward to}}
\Run{216.71}{683.959}{RomanRegular12}{12.009}{\Fit{9.252}{[0}}
\Run{225.948}{683.959}{MathItalic12}{11.955}{\char59\relax}
\Run{231.196}{683.959}{MathItalic12}{11.955}{T}
\Run{239.679}{683.959}{RomanRegular12}{12.009}{)}
\Run{248.449}{683.959}{RomanItalic12}{12.009}{\Fit{121.472}{under reduction modulo}}
\Run{374.08}{683.959}{MathItalic12}{11.955}{T}
\Run{382.567}{683.959}{RomanItalic12}{12.009}{\Fit{43.028}{, and let}}
\Run{429.777}{683.959}{MathItalic12}{11.955}{\char22\relax}
\Run{436.82}{685.752}{MathItalic8}{7.97}{u}
\Run{446.397}{683.959}{RomanItalic12}{12.009}{\Fit{90.386}{be the conditional}}
\Run{74.114}{697.907}{RomanItalic12}{11.955}{\Fit{62.621}{measures on}}
\Run{140.92}{697.907}{MathItalic12}{11.955}{u}
\Run{150.233}{697.907}{RomanRegular12}{11.955}{+}
\Run{161.997}{697.907}{MathItalic12}{11.955}{T}
\Run{170.485}{697.907}{Blackboard}{11.955}{\char90\relax}
\Run{178.459}{697.907}{RomanItalic12}{11.955}{\Fit{35.268}{. Then}}
\Run{207.971}{717.121}{RomanRegular12}{11.955}{\Fit{35.878}{\# supp}}
\Run{245.833}{717.121}{MathItalic12}{11.955}{\char22\relax}
\Run{252.883}{718.914}{MathItalic8}{7.97}{u}
\Run{261.605}{717.121}{MathSymbols10}{11.955}{\Glyph{Leq}}
\Run{274.23}{717.121}{MathItalic12}{11.955}{m}
\Run{296.43}{717.121}{RomanItalic12}{11.955}{\Fit{14.502}{for}}
\Run{315.116}{717.121}{MathItalic12}{11.955}{\char23\relax}
\Run{321.656}{717.121}{RomanItalic12}{11.955}{\Fit{68.3}{-almost every}}
\Run{394.14}{717.121}{MathItalic12}{11.955}{u}
\Run{400.799}{717.121}{MathItalic12}{11.955}{\char58\relax}
\Run{517.697}{717.121}{RomanRegular12}{11.955}{\Fit{20.826}{(55)}}
\Rule{221.385}{239.879}{31.941}{0.398}
\Rule{190.118}{383.159}{6.988}{0.398}
\EndPage

% Original PDF page 20
\BeginPage
\Run{74.88}{60.932}{RomanRegular9}{8.966}{\Fit{9.217}{20}}
\Run{242.137}{60.932}{RomanRegular9}{8.966}{\Fit{127.726}{Y. DU, Z. WU, AND J. YANG}}
\Run{74.234}{84.842}{RomanItalic12}{11.835}{\Fit{176.679}{For every Borel probability measure}}
\Run{254.761}{84.842}{MathItalic12}{11.955}{\char22\relax}
\Run{261.804}{84.842}{RomanItalic12}{11.835}{\Fit{76.319}{, irrespective of}}
\Run{344.047}{84.842}{RomanRegular12}{11.955}{(}
\Run{348.602}{84.842}{RomanRegular12}{11.955}{\Fit{11.716}{54}}
\Run{360.318}{84.842}{RomanRegular12}{11.955}{)}
\Run{368.726}{84.842}{RomanItalic12}{11.835}{\Fit{168.407}{or spectrality, the joint dimension}}
\Run{73.983}{98.79}{RomanItalic12}{11.955}{\Fit{72.186}{distribution of}}
\Run{150.353}{98.79}{MathItalic12}{11.955}{\char22\relax}
\Run{161.579}{98.79}{RomanItalic12}{11.955}{\Fit{153.481}{equals that of its periodization}}
\Run{319.244}{98.79}{MathItalic12}{11.955}{\char23\relax}
\Run{329.968}{98.79}{RomanItalic12}{11.955}{\Fit{120.006}{viewed as a measure on}}
\Run{454.158}{98.79}{Blackboard}{11.955}{\char82\relax}
\Run{462.79}{98.79}{RomanItalic12}{11.955}{.}
\Run{74.88}{119.891}{RomanItalic12}{11.955}{\Fit{30.797}{Proof.}}
\Run{110.059}{119.891}{RomanRegular12}{11.835}{\Fit{28.025}{Write}}
\Run{141.843}{119.891}{MathItalic12}{11.955}{p}
\Run{147.718}{121.684}{MathItalic8}{7.97}{k}
\Run{152.838}{119.891}{RomanRegular12}{11.835}{(}
\Run{157.299}{119.891}{MathItalic12}{11.955}{u}
\Run{163.961}{119.891}{RomanRegular12}{11.835}{\Fit{16.707}{) =}}
\Run{183.987}{119.891}{MathItalic12}{11.955}{\char22\relax}
\Run{191.03}{121.684}{MathItalic8}{7.97}{u}
\Run{196.431}{119.891}{RomanRegular12}{11.835}{(}
\Run{200.892}{119.891}{MathSymbols10}{11.955}{\Glyph{LeftBrace}}
\Run{206.87}{119.891}{MathItalic12}{11.955}{u}
\Run{215.91}{119.891}{RomanRegular12}{11.835}{+}
\Run{227.209}{119.891}{MathItalic12}{11.955}{k}
\Run{233.701}{119.891}{MathItalic12}{11.955}{T}
\Run{242.189}{119.891}{MathSymbols10}{11.955}{\Glyph{RightBrace}}
\Run{248.163}{119.891}{RomanRegular12}{11.835}{\Fit{173.527}{), choosing measurable versions. If}}
\Run{426.281}{119.891}{RomanRegular12}{11.955}{(}
\Run{430.836}{119.891}{RomanRegular12}{11.955}{\Fit{11.716}{55}}
\Run{442.552}{119.891}{RomanRegular12}{11.955}{)}
\Run{450.856}{119.891}{RomanRegular12}{11.835}{\Fit{86.711}{fails, countability}}
\Run{74.88}{133.838}{RomanRegular12}{11.955}{\Fit{110.43}{gives distinct integers}}
\Run{189.208}{133.838}{MathItalic12}{11.955}{k}
\Run{195.297}{135.632}{RomanRegular8}{7.97}{0}
\Run{200.029}{133.838}{MathItalic12}{11.955}{\char59\relax}
\Run{205.277}{133.838}{MathItalic12}{11.955}{\char58\relax}
\Run{210.514}{133.838}{MathItalic12}{11.955}{\char58\relax}
\Run{215.762}{133.838}{MathItalic12}{11.955}{\char58\relax}
\Run{221.01}{133.838}{MathItalic12}{11.955}{\char59\relax}
\Run{226.247}{133.838}{MathItalic12}{11.955}{k}
\Run{232.338}{135.632}{MathItalic8}{7.97}{m}
\Run{244.229}{133.838}{RomanRegular12}{11.955}{\Fit{18.865}{and}}
\Run{266.992}{133.838}{MathItalic12}{11.955}{\char34\relax}
\Run{275.791}{133.838}{MathItalic12}{11.955}{\char62\relax}
\Run{288.224}{133.838}{RomanRegular12}{11.955}{\Fit{127.108}{0 such that the Borel set}}
\Run{215.446}{152.981}{MathItalic12}{11.955}{E}
\Run{228.13}{152.981}{RomanRegular12}{11.955}{=}
\Run{240.564}{152.981}{MathSymbols10}{11.955}{\Glyph{LeftBrace}}
\Run{246.541}{152.981}{MathItalic12}{11.955}{u}
\Run{256.524}{152.981}{RomanRegular12}{11.955}{:}
\Run{263.099}{152.981}{MathItalic12}{11.955}{p}
\Run{268.967}{154.775}{MathItalic8}{7.97}{k}
\Run{273.376}{155.771}{MathItalic6}{5.978}{r}
\Run{278.033}{152.981}{RomanRegular12}{11.955}{(}
\Run{282.588}{152.981}{MathItalic12}{11.955}{u}
\Run{289.247}{152.981}{RomanRegular12}{11.955}{)}
\Run{297.125}{152.981}{MathSymbols10}{11.955}{\Glyph{Geq}}
\Run{309.738}{152.981}{MathItalic12}{11.955}{\char34\relax}
\Run{319.123}{152.981}{RomanRegular12}{11.955}{\Fit{23.743}{for 0}}
\Run{346.19}{152.981}{MathSymbols10}{11.955}{\Glyph{Leq}}
\Run{358.814}{152.981}{MathItalic12}{11.955}{r}
\Run{367.733}{152.981}{MathSymbols10}{11.955}{\Glyph{Leq}}
\Run{380.346}{152.981}{MathItalic12}{11.955}{m}
\Run{390.591}{152.981}{MathSymbols10}{11.955}{\Glyph{RightBrace}}
\Run{74.88}{172.124}{RomanRegular12}{11.955}{\Fit{60.29}{has positive}}
\Run{139.079}{172.124}{MathItalic12}{11.955}{\char23\relax}
\Run{145.619}{172.124}{RomanRegular12}{11.955}{\Fit{187.768}{-measure. Choose a nonzero vector (}}
\Run{333.387}{172.124}{MathItalic12}{11.955}{a}
\Run{339.502}{173.918}{RomanRegular8}{7.97}{0}
\Run{344.235}{172.124}{MathItalic12}{11.955}{\char59\relax}
\Run{349.483}{172.124}{MathItalic12}{11.955}{\char58\relax}
\Run{354.72}{172.124}{MathItalic12}{11.955}{\char58\relax}
\Run{359.968}{172.124}{MathItalic12}{11.955}{\char58\relax}
\Run{365.216}{172.124}{MathItalic12}{11.955}{\char59\relax}
\Run{370.453}{172.124}{MathItalic12}{11.955}{a}
\Run{376.6}{173.918}{MathItalic8}{7.97}{m}
\Run{384.589}{172.124}{RomanRegular12}{11.955}{\Fit{56.716}{) satisfying}}
\Run{222.282}{185.733}{MathItalic8}{7.97}{m}
\Run{218.832}{188.721}{LargeSymbols}{9.963}{\Glyph{SumDisplay}}
\Run{235.458}{198.684}{MathItalic12}{11.955}{a}
\Run{241.603}{200.477}{MathItalic8}{7.97}{r}
\Run{246.158}{198.684}{MathItalic12}{11.955}{e}
\Run{251.583}{193.748}{MathSymbols8}{7.97}{\Glyph{Minus}}
\Run{258.166}{193.748}{RomanRegular8}{7.97}{2}
\Run{262.398}{193.748}{MathItalic8}{7.97}{\char25\relax}
\Run{267.547}{193.748}{MathItalic8}{7.97}{i}
\Run{270.432}{193.748}{MathItalic8}{7.97}{\char12\relax}
\Run{275.187}{194.963}{MathItalic6}{5.978}{j}
\Run{279.09}{193.748}{MathItalic8}{7.97}{k}
\Run{283.499}{194.744}{MathItalic6}{5.978}{r}
\Run{287.657}{193.748}{MathItalic8}{7.97}{T}
\Run{297.583}{198.684}{RomanRegular12}{11.955}{\Fit{18.291}{= 0}}
\Run{327.579}{198.684}{RomanRegular12}{11.955}{\Fit{10.413}{(1}}
\Run{341.315}{198.684}{MathSymbols10}{11.955}{\Glyph{Leq}}
\Run{353.928}{198.684}{MathItalic12}{11.955}{j}
\Run{362.763}{198.684}{MathSymbols10}{11.955}{\Glyph{Leq}}
\Run{375.387}{198.684}{MathItalic12}{11.955}{m}
\Run{385.633}{198.684}{RomanRegular12}{11.955}{)}
\Run{390.188}{198.684}{MathItalic12}{11.955}{\char58\relax}
\Run{218.588}{210.462}{MathItalic8}{7.97}{r}
\Run{222.653}{210.462}{RomanRegular8}{7.97}{\Fit{10.815}{=0}}
\Run{74.88}{225.886}{RomanRegular12}{11.955}{\Fit{172.251}{Define a function on the fibers by}}
\Run{265.378}{234.402}{LargeSymbols}{9.963}{\Glyph{LeftBraceTop}}
\Run{265.378}{243.368}{LargeSymbols}{9.963}{\Glyph{LeftBraceMiddle}}
\Run{274.234}{247.314}{MathItalic12}{11.955}{a}
\Run{280.379}{249.107}{MathItalic8}{7.97}{r}
\Run{284.933}{247.314}{MathItalic12}{11.955}{\char61\relax}
\Run{290.791}{247.314}{MathItalic12}{11.955}{p}
\Run{296.662}{249.107}{MathItalic8}{7.97}{k}
\Run{301.071}{250.103}{MathItalic6}{5.978}{r}
\Run{305.727}{247.314}{RomanRegular12}{11.955}{(}
\Run{310.282}{247.314}{MathItalic12}{11.955}{u}
\Run{316.941}{247.314}{RomanRegular12}{11.955}{)}
\Run{321.496}{247.314}{MathItalic12}{11.955}{\char59\relax}
\Run{336.452}{247.314}{MathItalic12}{11.955}{u}
\Run{346.434}{247.314}{MathSymbols10}{11.955}{\Glyph{In}}
\Run{357.732}{247.314}{MathItalic12}{11.955}{E}
\Run{367.093}{247.314}{MathItalic12}{11.955}{\char59\relax}
\Run{376.239}{247.314}{MathItalic12}{11.955}{k}
\Run{386.054}{247.314}{RomanRegular12}{11.955}{=}
\Run{398.475}{247.314}{MathItalic12}{11.955}{k}
\Run{404.562}{249.107}{MathItalic8}{7.97}{r}
\Run{409.117}{247.314}{MathItalic12}{11.955}{\char59\relax}
\Run{198.436}{255.324}{MathItalic12}{11.955}{g}
\Run{204.473}{255.324}{RomanRegular12}{11.955}{(}
\Run{209.028}{255.324}{MathItalic12}{11.955}{u}
\Run{218.341}{255.324}{RomanRegular12}{11.955}{+}
\Run{230.105}{255.324}{MathItalic12}{11.955}{k}
\Run{236.597}{255.324}{MathItalic12}{11.955}{T}
\Run{245.085}{255.324}{RomanRegular12}{11.955}{\Fit{16.976}{) =}}
\Run{265.378}{261.301}{LargeSymbols}{9.963}{\Glyph{LeftBraceBottom}}
\Run{274.234}{264.051}{RomanRegular12}{11.955}{0}
\Run{280.092}{264.051}{MathItalic12}{11.955}{\char59\relax}
\Run{336.461}{264.051}{RomanRegular12}{11.955}{\Fit{48.191}{otherwise}}
\Run{384.64}{264.051}{MathItalic12}{11.955}{\char58\relax}
\Run{74.458}{285.934}{RomanRegular12}{12.074}{\Fit{215.595}{This is a nonzero measurable function in}}
\Run{294.484}{285.934}{MathItalic12}{11.955}{L}
\Run{302.449}{281.596}{RomanRegular8}{7.97}{2}
\Run{307.181}{285.934}{RomanRegular12}{12.074}{(}
\Run{311.824}{285.934}{MathItalic12}{11.955}{\char22\relax}
\Run{318.867}{285.934}{RomanRegular12}{12.074}{\Fit{37.802}{), since}}
\Run{361.123}{285.934}{MathSymbols10}{11.955}{\Glyph{Norm}}
\Run{367.101}{285.934}{MathItalic12}{11.955}{g}
\Run{373.138}{285.934}{MathSymbols10}{11.955}{\Glyph{Norm}}
\Run{379.112}{281.596}{RomanRegular8}{7.97}{2}
\Run{456.124}{288.425}{MathItalic8}{7.97}{r}
\Run{462.671}{285.934}{MathSymbols10}{11.955}{\Glyph{VerticalBar}}
\Run{465.995}{285.934}{MathItalic12}{11.955}{a}
\Run{472.137}{287.727}{MathItalic8}{7.97}{r}
\Run{476.692}{285.934}{MathSymbols10}{11.955}{\Glyph{VerticalBar}}
\Run{480.013}{281.596}{RomanRegular8}{7.97}{2}
\Run{484.745}{285.934}{RomanRegular12}{12.074}{\Fit{27.584}{. For}}
\Run{516.763}{285.934}{MathItalic12}{11.955}{\char21\relax}
\Run{527.834}{285.934}{RomanRegular12}{12.074}{=}
\Run{379.112}{288.89}{RomanRegular8}{7.97}{2}
\Run{388.087}{285.934}{MathSymbols10}{11.955}{\Glyph{Leq}}
\Run{401.632}{285.934}{MathItalic12}{11.955}{\char34\relax}
\Run{407.106}{281.596}{MathSymbols8}{7.97}{\Glyph{Minus}}
\Run{413.689}{281.596}{RomanRegular8}{7.97}{1}
\Run{418.425}{285.934}{MathItalic12}{11.955}{\char23\relax}
\Run{424.963}{285.934}{RomanRegular12}{12.074}{(}
\Run{429.606}{285.934}{MathItalic12}{11.955}{E}
\Run{438.972}{285.934}{RomanRegular12}{12.074}{)}
\Run{445.608}{277.964}{LargeSymbols}{9.963}{\Glyph{SumText}}
\Run{74.88}{299.882}{MathItalic12}{11.955}{\char12\relax}
\Run{81.488}{301.675}{MathItalic8}{7.97}{j}
\Run{88.527}{299.882}{RomanRegular12}{11.955}{+}
\Run{100.291}{299.882}{MathItalic12}{11.955}{\char96\relax}
\Run{105.205}{299.882}{MathItalic12}{11.955}{\char61\relax}
\Run{111.063}{299.882}{MathItalic12}{11.955}{T}
\Run{119.551}{299.882}{RomanRegular12}{11.955}{\Fit{161.049}{, integration on each fiber gives}}
\Run{376.862}{313.844}{MathItalic8}{7.97}{m}
\Run{138.307}{316.833}{LargeSymbols}{9.963}{\Glyph{SumDisplay}}
\Run{373.412}{316.833}{LargeSymbols}{9.963}{\Glyph{SumDisplay}}
\Run{390.038}{326.796}{MathItalic12}{11.955}{a}
\Run{396.183}{328.589}{MathItalic8}{7.97}{r}
\Run{400.738}{326.796}{MathItalic12}{11.955}{e}
\Run{406.163}{321.859}{MathSymbols8}{7.97}{\Glyph{Minus}}
\Run{412.746}{321.859}{RomanRegular8}{7.97}{2}
\Run{416.978}{321.859}{MathItalic8}{7.97}{\char25\relax}
\Run{422.127}{321.859}{MathItalic8}{7.97}{i}
\Run{425.012}{321.859}{MathItalic8}{7.97}{\char12\relax}
\Run{429.767}{323.075}{MathItalic6}{5.978}{j}
\Run{433.67}{321.859}{MathItalic8}{7.97}{k}
\Run{438.079}{322.856}{MathItalic6}{5.978}{r}
\Run{442.237}{321.859}{MathItalic8}{7.97}{T}
\Run{452.163}{326.796}{RomanRegular12}{11.955}{\Fit{18.291}{= 0}}
\Run{470.454}{326.796}{MathItalic12}{11.955}{\char58\relax}
\Run{154.69}{326.796}{MathItalic12}{11.955}{g}
\Run{160.727}{326.796}{RomanRegular12}{11.955}{(}
\Run{165.282}{326.796}{MathItalic12}{11.955}{u}
\Run{174.595}{326.796}{RomanRegular12}{11.955}{+}
\Run{186.359}{326.796}{MathItalic12}{11.955}{k}
\Run{192.851}{326.796}{MathItalic12}{11.955}{T}
\Run{201.339}{326.796}{RomanRegular12}{11.955}{)}
\Run{205.894}{326.796}{MathItalic12}{11.955}{e}
\Run{211.311}{321.859}{MathSymbols8}{7.97}{\Glyph{Minus}}
\Run{217.894}{321.859}{RomanRegular8}{7.97}{2}
\Run{222.126}{321.859}{MathItalic8}{7.97}{\char25\relax}
\Run{227.275}{321.859}{MathItalic8}{7.97}{i}
\Run{230.16}{321.859}{MathItalic8}{7.97}{\char21\relax}
\Run{235.102}{321.859}{RomanRegular8}{7.97}{(}
\Run{238.393}{321.859}{MathItalic8}{7.97}{u}
\Run{243.295}{321.859}{RomanRegular8}{7.97}{+}
\Run{249.878}{321.859}{MathItalic8}{7.97}{k}
\Run{254.501}{321.859}{MathItalic8}{7.97}{T}
\Run{260.606}{321.859}{RomanRegular8}{7.97}{)}
\Run{264.406}{326.796}{MathItalic12}{11.955}{p}
\Run{270.281}{328.589}{MathItalic8}{7.97}{k}
\Run{275.401}{326.796}{RomanRegular12}{11.955}{(}
\Run{279.956}{326.796}{MathItalic12}{11.955}{u}
\Run{286.615}{326.796}{RomanRegular12}{11.955}{\Fit{16.988}{) =}}
\Run{306.915}{326.796}{RomanBold12}{11.955}{1}
\Run{313.639}{328.589}{MathItalic8}{7.97}{E}
\Run{320.79}{326.796}{RomanRegular12}{11.955}{(}
\Run{325.345}{326.796}{MathItalic12}{11.955}{u}
\Run{332.004}{326.796}{RomanRegular12}{11.955}{)}
\Run{336.559}{326.796}{MathItalic12}{11.955}{e}
\Run{341.982}{321.859}{MathSymbols8}{7.97}{\Glyph{Minus}}
\Run{348.565}{321.859}{RomanRegular8}{7.97}{2}
\Run{352.797}{321.859}{MathItalic8}{7.97}{\char25\relax}
\Run{357.946}{321.859}{MathItalic8}{7.97}{i}
\Run{360.831}{321.859}{MathItalic8}{7.97}{\char21\relax}
\Run{365.773}{321.859}{MathItalic8}{7.97}{u}
\Run{373.168}{338.574}{MathItalic8}{7.97}{r}
\Run{377.233}{338.574}{RomanRegular8}{7.97}{\Fit{10.807}{=0}}
\Run{143.191}{338.972}{MathItalic8}{7.97}{k}
\Run{74.458}{354.396}{RomanRegular12}{11.955}{\Fit{25.752}{Thus}}
\Run{104.107}{354.396}{MathItalic12}{11.955}{g}
\Run{114.042}{354.396}{RomanRegular12}{11.955}{\Fit{280.624}{is orthogonal to all basis exponentials, a contradiction.}}
\Run{86.835}{368.343}{RomanRegular12}{11.835}{\Fit{197.241}{For the distribution assertion, partition}}
\Run{287.67}{368.343}{Blackboard}{11.955}{\char82\relax}
\Run{299.94}{368.343}{RomanRegular12}{11.835}{\Fit{26.256}{into [}}
\Run{326.263}{368.343}{MathItalic12}{11.955}{k}
\Run{332.755}{368.343}{MathItalic12}{11.955}{T}
\Run{340.585}{368.343}{MathItalic12}{11.955}{\char59\relax}
\Run{345.833}{368.343}{RomanRegular12}{11.835}{(}
\Run{350.294}{368.343}{MathItalic12}{11.955}{k}
\Run{358.895}{368.343}{RomanRegular12}{11.835}{\Fit{21.241}{+ 1)}}
\Run{380.127}{368.343}{MathItalic12}{11.955}{T}
\Run{388.614}{368.343}{RomanRegular12}{11.835}{\Fit{148.537}{) and translate the restriction}}
\Run{74.88}{382.291}{RomanRegular12}{12.074}{\Fit{9.621}{of}}
\Run{89.353}{382.291}{MathItalic12}{11.955}{\char22\relax}
\Run{101.25}{382.291}{RomanRegular12}{12.074}{\Fit{34.046}{on the}}
\Run{140.146}{382.291}{MathItalic12}{11.955}{k}
\Run{146.636}{382.291}{RomanRegular12}{12.074}{\Fit{72.763}{th interval by}}
\Run{224.244}{382.291}{MathSymbols10}{11.955}{\Glyph{Minus}}
\Run{233.545}{382.291}{MathItalic12}{11.955}{k}
\Run{240.025}{382.291}{MathItalic12}{11.955}{T}
\Run{248.519}{382.291}{RomanRegular12}{12.074}{\Fit{57.521}{, obtaining}}
\Run{310.871}{382.291}{MathItalic12}{11.955}{\char23\relax}
\Run{316.655}{384.084}{MathItalic8}{7.97}{k}
\Run{321.775}{382.291}{RomanRegular12}{12.074}{\Fit{38.571}{. Then}}
\Run{365.204}{382.291}{MathItalic12}{11.955}{\char23\relax}
\Run{376.684}{382.291}{RomanRegular12}{12.074}{=}
\Run{390.913}{374.321}{LargeSymbols}{9.963}{\Glyph{SumText}}
\Run{401.429}{384.782}{MathItalic8}{7.97}{k}
\Run{408.542}{382.291}{MathItalic12}{11.955}{\char23\relax}
\Run{414.325}{384.084}{MathItalic8}{7.97}{k}
\Run{424.3}{382.291}{RomanRegular12}{12.074}{\Fit{19.243}{and}}
\Run{448.392}{382.291}{MathItalic12}{11.955}{\char22\relax}
\Run{460.377}{382.291}{RomanRegular12}{12.074}{=}
\Run{474.606}{374.321}{LargeSymbols}{9.963}{\Glyph{SumText}}
\Run{485.122}{384.782}{MathItalic8}{7.97}{k}
\Run{490.242}{382.291}{RomanRegular12}{12.074}{(}
\Run{494.885}{382.291}{MathItalic12}{11.955}{T}
\Run{501.746}{384.084}{MathItalic8}{7.97}{k}
\Run{506.369}{384.084}{MathItalic8}{7.97}{T}
\Run{512.973}{382.291}{RomanRegular12}{12.074}{)}
\Run{517.616}{384.084}{RomanRegular8}{7.97}{\#}
\Run{525.171}{382.291}{MathItalic12}{11.955}{\char23\relax}
\Run{530.955}{384.084}{MathItalic8}{7.97}{k}
\Run{536.075}{382.291}{RomanRegular12}{12.074}{.}
\Run{74.283}{396.239}{RomanRegular12}{12.068}{\Fit{39.788}{Writing}}
\Run{117.937}{396.239}{MathItalic12}{11.955}{\char23\relax}
\Run{123.72}{398.032}{MathItalic8}{7.97}{k}
\Run{132.161}{396.239}{RomanRegular12}{12.068}{=}
\Run{144.76}{396.239}{MathItalic12}{11.955}{w}
\Run{153.128}{398.032}{MathItalic8}{7.97}{k}
\Run{158.247}{396.239}{MathItalic12}{11.955}{\char23\relax}
\Run{168.663}{396.239}{RomanRegular12}{12.068}{\Fit{25.254}{gives}}
\Run{197.796}{388.269}{LargeSymbols}{9.963}{\Glyph{SumText}}
\Run{208.312}{398.729}{MathItalic8}{7.97}{k}
\Run{215.425}{396.239}{MathItalic12}{11.955}{w}
\Run{223.792}{398.032}{MathItalic8}{7.97}{k}
\Run{232.233}{396.239}{RomanRegular12}{12.068}{\Fit{173.757}{= 1 almost everywhere. Theorem}}
\Run{409.864}{396.239}{RomanRegular12}{12.068}{\Fit{21.222}{2.14}}
\Run{434.96}{396.239}{RomanRegular12}{12.068}{\Fit{102.624}{proves the joint-law}}
\Run{74.88}{410.186}{RomanRegular12}{11.955}{\Fit{41.628}{identity.}}
\Run{527.822}{410.186}{AMSOperators}{11.955}{\Glyph{QEDSquare}}
\Run{86.835}{430.496}{RomanRegular12}{12.015}{\Fit{450.316}{The finite fiber-rank conclusion alone supplies no zero–one law for the periodization. If}}
\Run{74.88}{444.444}{MathItalic12}{11.955}{\char23\relax}
\Run{85.791}{444.444}{RomanRegular12}{12.074}{\Fit{451.799}{independently satisfies a coupling or tail criterion, the dimension-distribution identity}}
\Run{74.88}{458.391}{RomanRegular12}{11.955}{\Fit{115.655}{transfers its rigidity to}}
\Run{194.432}{458.391}{MathItalic12}{11.955}{\char22\relax}
\Run{201.474}{458.391}{RomanRegular12}{11.955}{.}
\Run{271.144}{482.998}{SmallCaps}{11.955}{\Fit{69.723}{References}}
\Run{79.861}{501.927}{RomanRegular10}{9.963}{\Fit{138.211}{[1] L. An, X. Fu and C.-K. Lai,}}
\Run{221.38}{501.927}{RomanItalic10}{9.963}{\Fit{315.037}{On spectral Cantor–Moran measures and a variant of Bourgain’s sum of}}
\Run{94.829}{513.883}{RomanItalic10}{9.963}{\Fit{54.625}{sine problem}}
\Run{149.454}{513.883}{RomanRegular10}{9.963}{\Fit{56.468}{, Adv. Math.}}
\Run{209.25}{513.883}{RomanBold10}{9.963}{\Fit{17.186}{349}}
\Run{229.753}{513.883}{RomanRegular10}{9.963}{\Fit{66.421}{(2019), 84–124.}}
\Run{79.861}{525.838}{RomanRegular10}{9.963}{\Fit{119.232}{[2] L.-X. An and X.-G. He,}}
\Run{202.411}{525.838}{RomanItalic10}{9.963}{\Fit{153.215}{A class of spectral Moran measures}}
\Run{355.626}{525.838}{RomanRegular10}{9.963}{\Fit{71.98}{, J. Funct. Anal.}}
\Run{430.923}{525.838}{RomanBold10}{9.963}{\Fit{17.185}{266}}
\Run{451.436}{525.838}{RomanRegular10}{9.963}{\Fit{71.402}{(2014), 343–354.}}
\Run{79.861}{537.793}{RomanRegular10}{9.963}{\Fit{10.521}{[3]}}
\Run{95.358}{537.793}{RomanRegular10}{10.062}{\Fit{158.606}{L.-X. An, X.-G. He and K.-S. Lau,}}
\Run{258.07}{537.793}{RomanItalic10}{10.062}{\Fit{199.04}{Spectrality of a class of infinite convolutions}}
\Run{457.11}{537.793}{RomanRegular10}{10.062}{\Fit{58.898}{, Adv. Math.}}
\Run{519.951}{537.793}{RomanBold10}{10.062}{\Fit{17.529}{283}}
\Run{94.193}{549.748}{RomanRegular10}{9.963}{\Fit{71.402}{(2015), 362–376.}}
\Run{79.861}{561.703}{RomanRegular10}{9.963}{\Fit{10.521}{[4]}}
\Run{95.358}{561.703}{RomanRegular10}{9.862}{\Fit{122.198}{B. Bárány and A. Käenmäki,}}
\Run{220.251}{561.703}{RomanItalic10}{9.862}{\Fit{315.61}{Ledrappier–Young formula and exact dimensionality of self-affine measures}}
\Run{535.861}{561.703}{RomanRegular10}{9.862}{,}
\Run{94.98}{573.658}{RomanRegular10}{9.963}{\Fit{50.381}{Adv. Math.}}
\Run{148.688}{573.658}{RomanBold10}{9.963}{\Fit{17.186}{318}}
\Run{169.191}{573.658}{RomanRegular10}{9.963}{\Fit{66.421}{(2017), 88–129.}}
\Run{79.861}{585.614}{RomanRegular10}{9.963}{\Fit{10.521}{[5]}}
\Run{95.358}{585.614}{RomanRegular10}{10.012}{\Fit{134.955}{R. Cawley and R. D. Mauldin,}}
\Run{233.623}{585.614}{RomanItalic10}{10.012}{\Fit{199.081}{Multifractal decompositions of Moran fractals}}
\Run{432.704}{585.614}{RomanRegular10}{10.012}{\Fit{56.952}{, Adv. Math.}}
\Run{492.967}{585.614}{RomanBold10}{10.012}{\Fit{11.572}{92}}
\Run{507.849}{585.614}{RomanRegular10}{10.012}{\Fit{30.75}{(1992),}}
\Run{94.86}{597.569}{RomanRegular10}{9.963}{\Fit{37.639}{196–236.}}
\Run{79.861}{609.524}{RomanRegular10}{9.963}{\Fit{10.521}{[6]}}
\Run{95.358}{609.524}{RomanRegular10}{10.062}{\Fit{129.015}{D. E. Dutkay and C.-K. Lai,}}
\Run{228.051}{609.524}{RomanItalic10}{10.062}{\Fit{196.632}{Uniformity of measures with Fourier frames}}
\Run{424.683}{609.524}{RomanRegular10}{10.062}{\Fit{58.126}{, Adv. Math.}}
\Run{486.417}{609.524}{RomanBold10}{10.062}{\Fit{17.529}{252}}
\Run{507.553}{609.524}{RomanRegular10}{10.062}{\Fit{31.055}{(2014),}}
\Run{95.358}{621.479}{RomanRegular10}{9.963}{\Fit{37.639}{684–707.}}
\Run{79.861}{633.434}{RomanRegular10}{9.963}{\Fit{10.521}{[7]}}
\Run{95.358}{633.434}{RomanRegular10}{9.918}{\Fit{152.823}{D. E. Dutkay and J. Haussermann,}}
\Run{251.498}{633.434}{RomanItalic10}{9.918}{\Fit{188.227}{Local translations associated to spectral sets}}
\Run{439.726}{633.434}{RomanRegular10}{9.918}{\Fit{77.414}{, Contemp. Math.}}
\Run{520.457}{633.434}{RomanBold10}{9.918}{\Fit{17.031}{626}}
\Run{94.193}{645.389}{RomanRegular10}{9.963}{\Fit{71.402}{(2014), 107–120.}}
\Run{79.861}{657.345}{RomanRegular10}{9.963}{\Fit{10.521}{[8]}}
\Run{95.358}{657.345}{RomanRegular10}{9.943}{\Fit{199.705}{D. E. Dutkay, J. Haussermann and C.-K. Lai,}}
\Run{298.387}{657.345}{RomanItalic10}{9.943}{\Fit{237.451}{Hadamard triples generate self-affine spectral measures}}
\Run{535.839}{657.345}{RomanRegular10}{9.943}{,}
\Run{95}{669.3}{RomanRegular10}{9.963}{\Fit{108.632}{Trans. Amer. Math. Soc.}}
\Run{206.95}{669.3}{RomanBold10}{9.963}{\Fit{17.186}{371}}
\Run{227.463}{669.3}{RomanRegular10}{9.963}{\Fit{81.364}{(2019), 1439–1481.}}
\Run{79.861}{681.255}{RomanRegular10}{9.963}{\Fit{10.521}{[9]}}
\Run{95.358}{681.255}{RomanRegular10}{10.062}{\Fit{168.748}{D. E. Dutkay and P. E. T. Jorgensen,}}
\Run{267.52}{681.255}{RomanItalic10}{10.062}{\Fit{142.236}{Unitary groups and spectral sets}}
\Run{409.756}{681.255}{RomanRegular10}{10.062}{\Fit{73.49}{, J. Funct. Anal.}}
\Run{486.64}{681.255}{RomanBold10}{10.062}{\Fit{17.529}{268}}
\Run{507.564}{681.255}{RomanRegular10}{10.062}{\Fit{31.055}{(2015),}}
\Run{95.109}{693.21}{RomanRegular10}{9.963}{\Fit{47.601}{2102–2141.}}
\Run{74.88}{705.165}{RomanRegular10}{9.963}{\Fit{15.502}{[10]}}
\Run{95.358}{705.165}{RomanRegular10}{10.062}{\Fit{68.349}{K. J. Falconer,}}
\Run{168.666}{705.165}{RomanItalic10}{10.062}{\Fit{286.686}{Fractal Geometry: Mathematical Foundations and Applications}}
\Run{455.352}{705.165}{RomanRegular10}{10.062}{\Fit{83.246}{, third ed., Wiley,}}
\Run{95.358}{717.12}{RomanRegular10}{9.963}{\Fit{74.56}{Chichester, 2014.}}
\EndPage

% Original PDF page 21
\BeginPage
\Run{225.652}{60.932}{RomanRegular9}{8.966}{\Fit{160.687}{POINTWISE-DIMENSION RIGIDITY}}
\Run{527.9}{60.932}{RomanRegular9}{8.966}{\Fit{9.217}{21}}
\Run{74.88}{84.842}{RomanRegular10}{9.963}{\Fit{15.502}{[11]}}
\Run{95.358}{84.842}{RomanRegular10}{9.978}{\Fit{48.434}{D.-J. Feng,}}
\Run{147.109}{84.842}{RomanItalic10}{9.978}{\Fit{300.184}{Dimension of invariant measures for affine iterated function systems}}
\Run{447.293}{84.842}{RomanRegular10}{9.978}{\Fit{69.638}{, Duke Math. J.}}
\Run{520.239}{84.842}{RomanBold10}{9.978}{\Fit{17.237}{172}}
\Run{94.193}{96.797}{RomanRegular10}{9.963}{\Fit{99.088}{(2023), no. 4, 701–774.}}
\Run{74.88}{108.752}{RomanRegular10}{9.963}{\Fit{15.502}{[12]}}
\Run{95.358}{108.753}{RomanRegular10}{10.062}{\Fit{99.23}{D.-J. Feng and H. Hu,}}
\Run{197.901}{108.753}{RomanItalic10}{10.062}{\Fit{203.887}{Dimension theory of iterated function systems}}
\Run{401.789}{108.753}{RomanRegular10}{10.062}{\Fit{120.703}{, Comm. Pure Appl. Math.}}
\Run{525.804}{108.753}{RomanBold10}{10.062}{\Fit{11.686}{62}}
\Run{94.193}{120.708}{RomanRegular10}{9.963}{\Fit{81.364}{(2009), 1435–1500.}}
\Run{74.88}{132.663}{RomanRegular10}{9.963}{\Fit{15.502}{[13]}}
\Run{95.358}{132.663}{RomanRegular10}{9.862}{\Fit{103.745}{B. Host and F. Parreau,}}
\Run{202.403}{132.663}{RomanItalic10}{9.862}{\Fit{181.188}{Sur une notion de pureté pour les mesures}}
\Run{383.592}{132.663}{RomanRegular10}{9.862}{\Fit{155.579}{, C. R. Acad. Sci. Paris Sér. I Math.}}
\Run{95.072}{144.618}{RomanBold10}{9.963}{\Fit{17.185}{306}}
\Run{115.575}{144.618}{RomanRegular10}{9.963}{\Fit{71.412}{(1988), 409–412.}}
\Run{74.88}{156.573}{RomanRegular10}{9.963}{\Fit{96.677}{[14] J. E. Hutchinson,}}
\Run{174.885}{156.573}{RomanItalic10}{9.963}{\Fit{116.264}{Fractals and self-similarity}}
\Run{291.148}{156.573}{RomanRegular10}{9.963}{\Fit{106.998}{, Indiana Univ. Math. J.}}
\Run{401.474}{156.573}{RomanBold10}{9.963}{\Fit{11.457}{30}}
\Run{416.248}{156.573}{RomanRegular10}{9.963}{\Fit{99.088}{(1981), no. 5, 713–747.}}
\Run{74.88}{168.528}{RomanRegular10}{9.963}{\Fit{15.502}{[15]}}
\Run{95.358}{168.528}{RomanRegular10}{9.973}{\Fit{157.115}{P. E. T. Jorgensen and S. Pedersen,}}
\Run{255.787}{168.528}{RomanItalic10}{9.973}{\Fit{151.495}{Dense analytic subspaces in fractal}}
\Run{410.735}{168.528}{MathItalic10}{9.963}{L}
\Run{417.515}{164.913}{RomanRegular7}{6.974}{2}
\Run{421.984}{168.528}{RomanItalic10}{9.973}{\Fit{30.107}{-spaces}}
\Run{452.091}{168.528}{RomanRegular10}{9.973}{\Fit{70.547}{, J. Anal. Math.}}
\Run{525.952}{168.528}{RomanBold10}{9.973}{\Fit{11.48}{75}}
\Run{94.193}{180.484}{RomanRegular10}{9.963}{\Fit{71.402}{(1998), 185–228.}}
\Run{74.88}{192.439}{RomanRegular10}{9.963}{\Fit{15.502}{[16]}}
\Run{95.358}{192.439}{RomanRegular10}{9.862}{\Fit{158.313}{A. Käenmäki, B. Li and V. Suomala,}}
\Run{256.883}{192.439}{RomanItalic10}{9.862}{\Fit{175.32}{Local dimensions in Moran constructions}}
\Run{432.203}{192.439}{RomanRegular10}{9.862}{\Fit{58.853}{, Nonlinearity}}
\Run{494.328}{192.439}{RomanBold10}{9.862}{\Fit{11.228}{29}}
\Run{508.738}{192.439}{RomanRegular10}{9.862}{\Fit{29.837}{(2016),}}
\Run{95.358}{204.394}{RomanRegular10}{9.963}{\Fit{65.325}{no. 3, 807–822.}}
\Run{74.879}{216.349}{RomanRegular10}{9.963}{\Fit{115.845}{[17] I. Łaba and Y. Wang,}}
\Run{194.042}{216.349}{RomanItalic10}{9.963}{\Fit{125.409}{On spectral Cantor measures}}
\Run{319.451}{216.349}{RomanRegular10}{9.963}{\Fit{71.98}{, J. Funct. Anal.}}
\Run{394.758}{216.349}{RomanBold10}{9.963}{\Fit{17.185}{193}}
\Run{415.261}{216.349}{RomanRegular10}{9.963}{\Fit{71.402}{(2002), 409–420.}}
\Run{74.879}{228.304}{RomanRegular10}{9.963}{\Fit{15.502}{[18]}}
\Run{95.358}{228.304}{RomanRegular10}{10.062}{\Fit{159.49}{C.-K. Lai, R. Shi and Y.-H. Xie,}}
\Run{261.23}{228.304}{RomanItalic10}{10.062}{\Fit{274.512}{A new type of deterministic Salem sets and its spectrality}}
\Run{535.742}{228.304}{RomanRegular10}{10.062}{,}
\Run{95.358}{240.259}{RomanRegular10}{9.963}{\Fit{108.523}{arXiv:2609.22772 (2026).}}
\Run{74.879}{252.215}{RomanRegular10}{9.963}{\Fit{15.502}{[19]}}
\Run{95.358}{252.215}{RomanRegular10}{9.873}{\Fit{74.725}{J. Li and M. Wu,}}
\Run{173.409}{252.215}{RomanItalic10}{9.873}{\Fit{313.632}{Pointwise dimensions of general Moran measures with open set condition}}
\Run{487.041}{252.215}{RomanRegular10}{9.873}{\Fit{50.149}{, Sci. China}}
\Run{95.358}{264.17}{RomanRegular10}{9.963}{\Fit{26.301}{Math.}}
\Run{124.977}{264.17}{RomanBold10}{9.963}{\Fit{11.457}{54}}
\Run{139.761}{264.17}{RomanRegular10}{9.963}{\Fit{71.402}{(2011), 699–710.}}
\Run{74.879}{276.125}{RomanRegular10}{9.963}{\Fit{15.502}{[20]}}
\Run{95.358}{276.125}{RomanRegular10}{9.868}{\Fit{74.678}{J. Li and M. Wu,}}
\Run{173.369}{276.125}{RomanItalic10}{9.868}{\Fit{288.547}{The pseudo pointwise dimensions for a class of self-affine measures}}
\Run{465.62}{276.125}{RomanRegular10}{9.868}{\Fit{73.544}{(in Chinese), Sci.}}
\Run{95.358}{288.08}{RomanRegular10}{9.963}{\Fit{46.236}{Sin. Math.}}
\Run{144.912}{288.08}{RomanBold10}{9.963}{\Fit{11.457}{56}}
\Run{159.696}{288.08}{RomanRegular10}{9.963}{\Fit{58.122}{(2026), no. 8.}}
\Run{74.879}{300.035}{RomanRegular10}{9.963}{\Fit{15.502}{[21]}}
\Run{95.358}{300.035}{RomanRegular10}{9.923}{\Fit{72.382}{J. Li and Z. Wu,}}
\Run{171.071}{300.035}{RomanItalic10}{9.923}{\Fit{364.758}{On the intermediate value property of spectra for a class of Moran spectral measures}}
\Run{535.829}{300.035}{RomanRegular10}{9.923}{,}
\Run{94.98}{311.99}{RomanRegular10}{9.963}{\Fit{133.728}{Appl. Comput. Harmon. Anal.}}
\Run{232.026}{311.99}{RomanBold10}{9.963}{\Fit{11.457}{68}}
\Run{246.8}{311.99}{RomanRegular10}{9.963}{\Fit{66.431}{(2024), 101606.}}
\Run{74.88}{323.946}{RomanRegular10}{9.963}{\Fit{15.502}{[22]}}
\Run{95.358}{323.946}{RomanRegular10}{9.868}{\Fit{46.355}{P. Mattila,}}
\Run{145.026}{323.946}{RomanItalic10}{9.868}{\Fit{339.672}{Geometry of Sets and Measures in Euclidean Spaces: Fractals and Rectifiability}}
\Run{484.698}{323.946}{RomanRegular10}{9.868}{\Fit{52.492}{, Cambridge}}
\Run{95.358}{335.901}{RomanRegular10}{9.963}{\Fit{153.215}{University Press, Cambridge, 1995.}}
\Run{74.879}{347.856}{RomanRegular10}{9.963}{\Fit{15.502}{[23]}}
\Run{95.358}{347.856}{RomanRegular10}{9.862}{\Fit{48.29}{F. Parreau,}}
\Run{146.645}{347.856}{RomanItalic10}{9.862}{\Fit{174.237}{Ergodicité et pureté des produits de Riesz}}
\Run{320.882}{347.856}{RomanRegular10}{9.862}{\Fit{131.493}{, Ann. Inst. Fourier (Grenoble)}}
\Run{455.294}{347.856}{RomanBold10}{9.862}{\Fit{11.228}{40}}
\Run{469.441}{347.856}{RomanRegular10}{9.862}{\Fit{69.73}{(1990), 391–405.}}
\Run{74.88}{359.811}{RomanRegular10}{9.963}{\Fit{15.502}{[24]}}
\Run{95.358}{359.811}{RomanRegular10}{9.862}{\Fit{46.386}{B. Saussol,}}
\Run{144.809}{359.811}{RomanItalic10}{9.862}{\Fit{223.864}{Recurrence rate in rapidly mixing dynamical systems}}
\Run{368.673}{359.811}{RomanRegular10}{9.862}{\Fit{122.901}{, Discrete Contin. Dyn. Syst.}}
\Run{494.572}{359.811}{RomanBold10}{9.862}{\Fit{11.228}{15}}
\Run{508.797}{359.811}{RomanRegular10}{9.862}{\Fit{29.837}{(2006),}}
\Run{95.109}{371.766}{RomanRegular10}{9.963}{\Fit{37.639}{259–267.}}
\Run{74.88}{383.721}{RomanRegular10}{9.963}{\Fit{15.502}{[25]}}
\Run{95.358}{383.721}{RomanRegular10}{9.913}{\Fit{53.881}{L.-S. Young,}}
\Run{152.563}{383.721}{RomanItalic10}{9.913}{\Fit{194.153}{Dimension, entropy and Lyapunov exponents}}
\Run{346.716}{383.721}{RomanRegular10}{9.913}{\Fit{149.404}{, Ergodic Theory Dynam. Systems}}
\Run{499.444}{383.721}{RomanBold10}{9.913}{2}
\Run{508.439}{383.721}{RomanRegular10}{9.913}{\Fit{30.141}{(1982),}}
\Run{94.86}{395.677}{RomanRegular10}{9.963}{\Fit{37.639}{109–124.}}
\Run{86.835}{418.092}{SmallCaps}{10.062}{\Fit{452.467}{Y. Du, School of Mathematics and Statistics, Hubei University, Wuhan 430062, P. R.}}
\Run{74.88}{430.048}{SmallCaps}{9.963}{\Fit{29.161}{China}}
\Run{86.835}{442.003}{RomanItalic10}{9.963}{\Fit{60.872}{Email address}}
\Run{148.085}{442.003}{RomanRegular10}{9.963}{:}
\Run{156.1}{442.003}{Mono}{9.963}{\Fit{94.147}{Duyali\_123@126.com}}
\Run{86.835}{462.327}{SmallCaps}{9.963}{\Fit{290.669}{Z. Wu, School of Mathematics and Information Science,}}
\Run{74.88}{474.282}{SmallCaps}{9.963}{\Fit{280.806}{Guangzhou University, Guangzhou 510006, P. R. China}}
\Run{86.835}{486.237}{RomanItalic10}{9.963}{\Fit{60.872}{Email address}}
\Run{148.085}{486.237}{RomanRegular10}{9.963}{:}
\Run{155.278}{486.237}{Mono}{9.963}{\Fit{104.607}{zhiyi\_wu2021@163.com}}
\Run{86.835}{506.561}{SmallCaps}{9.963}{\Fit{385.234}{J. Yang, School of Mathematics and Statistics, Anhui Normal University,}}
\Run{74.88}{518.516}{SmallCaps}{9.963}{\Fit{213.479}{241002 Wuhu, People’s Republic of China}}
\Run{86.835}{530.471}{RomanItalic10}{9.963}{\Fit{60.872}{Email address}}
\Run{148.085}{530.471}{RomanRegular10}{9.963}{:}
\Run{156.1}{530.471}{Mono}{9.963}{\Fit{135.99}{y.jiaojiao1025@ahnu.edu.cn}}
\EndPage

\end{document}